\documentclass[oneside,12pt]{amsart}

\usepackage[T1]{fontenc}
\usepackage{lmodern}
\usepackage[utf8]{inputenc}

\usepackage{amsmath,amssymb,amsfonts,amsthm,mathtools}
\usepackage{mathrsfs}

\usepackage{booktabs,longtable,array}
\usepackage{tikz}
\usetikzlibrary{arrows.meta,positioning,calc,fit}
\usepackage{enumitem}
\usepackage{microtype}
\microtypesetup{expansion=false}

\usepackage{url}
\usepackage[hidelinks]{hyperref}
\theoremstyle{plain}
\newtheorem{theorem}{Theorem}[section]
\newtheorem{proposition}[theorem]{Proposition}
\newtheorem{lemma}[theorem]{Lemma}
\newtheorem{corollary}[theorem]{Corollary}

\theoremstyle{definition}
\newtheorem{definition}[theorem]{Definition}

\theoremstyle{remark}
\newtheorem{remark}[theorem]{Remark}
\newtheorem{example}[theorem]{Example}

\newcommand{\m}{\mathfrak m}
\newcommand{\h}{\mathfrak h}
\newcommand{\p}{\mathfrak p}
\newcommand{\q}{\mathfrak q}
\newcommand{\g}{\mathfrak g}

\newcommand{\C}{\mathbb C}
\newcommand{\R}{\mathbb R}
\newcommand{\Q}{\mathbb Q}
\newcommand{\Z}{\mathbb Z}
\newcommand{\ad}{\operatorname{ad}}
\newcommand{\Sym}{\operatorname{Sym}}
\newcommand{\Span}{\operatorname{span}}

\newcommand{\diag}{\operatorname{diag}}
\newcommand{\tr}{\operatorname{tr}}
\newcommand{\Id}{\operatorname{Id}}
\newcommand{\Kry}{\mathcal K}
\newcommand{\sR}{\mathscr R}

\title[Minimal polynomials on Tamaru spaces]{Minimal Polynomials on Tamaru Spaces}
\author{Tillmann Jentsch}
\address{Unidad Cuernavaca del Instituto de Matem\'aticas, Universidad Nacional Aut\'onoma de M\'exico, Avenida Universidad s/n, Lomas de Chamilpa, 62210 Cuernavaca, Morelos, MEXICO (Guest visitor)}
\email{tilljentsch@gmail.com}
\hypersetup{
 pdftitle={Minimal Polynomials on Tamaru Spaces},
 pdfsubject={Minimal polynomials of symmetrized curvature jets},
 pdfauthor={Tillmann Jentsch},
 pdfkeywords={minimal polynomial, symmetrized curvature jet, geodesic-orbit space, Tamaru space, Jacobi operator, transport spectrum, Krylov space}
}

\begin{document}\sloppy
\raggedbottom

\begin{abstract}
We determine the degree of the minimal polynomial of the Jacobi curvature
jet for all fifteen entries in Tamaru's Condition-I classification, at
every admissible rank and every positive metric parameter. By Jacobi-jet
duality, we show that in all fifteen Condition-II cases, at every
admissible rank and every positive dual metric parameter, the degree equals
the generic degree of the corresponding compact model at the same rank.
\end{abstract}

\maketitle

\section{Introduction}

On a round sphere, the Jacobi operator is constant in a parallel frame
along every geodesic. Rescale the fibres of the complex Hopf fibration and
the operator starts to vary. Yet along a generic geodesic its derivatives
satisfy a shortest recurrence of order three, whatever the non-round
metric in the family. The degree drops to one only at the round metric.
The cubic relation for complex Hopf metrics was established by Jentsch
and Weingart \cite[Theorem~2.8]{JentschWeingart2021}. Must a drop
always signal a metric with extra geometric symmetry?

On the octonionic Hopf sphere \(S^{15}\), the degree is usually five.
It falls to three at \(t=4/5\), although the metric is neither locally
symmetric nor Einstein. The two frequencies seen by curvature coincide:
\[
 P_{\min}(X,\lambda)=
 \lambda\bigl(\lambda^2+\tfrac15 g_{4/5}(X,X)\bigr)
\]
This global polynomial depends only on speed, although isotropy is not
transitive on the unit tangent sphere. It is minimal along a generic
geodesic; on a purely vertical geodesic the Jacobi operator is parallel.
The new feature is the octonionic example, not the occurrence of
non-round isotropic cubic relations (see Section~\ref{sec:concluding}).

\begin{center}
\small
\begin{tabular}{@{}p{.46\linewidth}p{.20\linewidth}p{.24\linewidth}@{}}
\toprule
Compact family & Special \(t\) & Generic \(\to\) special degree\\
\midrule
\hyperref[thm:r31-complete]{Complex Hopf metrics on \(S^{2\ell+1}\)} & \(2\ell/(\ell+1)\) (round) & \(3\to1\)\\
\hyperref[thm:r32-octonionic]{Octonionic Hopf metrics on \(S^{15}\)} & \(4/5\) & \(5\to3\)\\
\hyperref[thm:r33-so10]{\(SO(10)/(\operatorname{Spin}(7)\times SO(2))\)} & \(4/5\) & \(45\to21\)\\
\bottomrule
\end{tabular}
\par\smallskip
\footnotesize Ratios use the normalization of each linked family.
\end{center}

\emph{The classification.}
\hyperref[tab:compact-degrees]{Table~\ref*{tab:compact-degrees}}
gives the generic degree and all exceptions in Tamaru's fifteen compact
families, at every admissible rank. On the noncompact duals
the degree always equals the generic compact degree at the same rank
(Section~\ref{sec:condition-ii}).

Why do the degrees change? A homogeneous geodesic provides two ways of
comparing tangent spaces: parallel transport and the isometries whose
orbit traces the geodesic. Their difference acts on the Jacobi operator
by a commutator. Its spectrum supplies possible frequencies; the Jacobi
operator determines which actually occur in the curvature jet. One can
therefore lose a factor by merging two visible frequencies, as on
\(S^{15}\), or by losing the curvature component carrying that frequency,
as at the round metric. Conversely, a change in the transport kernel
need not change the degree at all: the EIII circle bundle still has
degree nine at \(t=4/3\), where its transport kernel changes
(Theorem~\ref{thm:eiii-all-t}). The calculations below track both the
frequencies and their visibility in curvature.

For the octonionic sphere the round value is \(t=4\); thus \(t=4/5\)
means scaling the vertical part of the unit-round metric by \(1/5\),
up to overall homothety (Lemma~\ref{lem:r32-model}).
The non-round Einstein value in this convention is \(t=12/11\)
\cite[\S3]{BPRZ2021}. The same parameter \(t=4/5\) also singles out an
independent spinorial phenomenon on this sphere. Agricola, Hofmann and Lawn
construct the invariant spinor for the entire metric family
\cite[Theorem~5.10]{AgricolaHofmannLawn2023}. In a separate spinorial
calculation, its generic recurrence degree drops from twelve to ten:
a pair of eigenvalues remains in the spin transport spectrum but is no
longer seen by that spinor. This is not a classification result of the
present paper.

\paragraph{Reading the proofs.}
Sections~\ref{sec:formalism} and~\ref{sec:stabilization} explain how
transport bounds and curvature visibility are separated. Exact
determinant certificates establish sharpness in the finite models;
Section~\ref{sec:reproducibility} explains what is certified and what
the numerical supplement merely illustrates.

\subsection*{From homogeneous transport to the recurrence}

The spaces in Tamaru's Condition-I classification \cite{Tamaru1999}
come from triples \(K\subset H\subset G\), with \((G,H)\) a compact,
effective, irreducible symmetric pair. The total space \(G/K\) carries
the associated two-summand metrics \(g_t\), \(t>0\). We call these total
spaces \emph{Tamaru spaces}. The lowest-dimensional overlap
\(SU(2)/SU(1)\) in row (1.5) is included with its Berger metrics; its
non-round homogeneous geodesics are realized by \(U(2)\) rather than
\(SU(2)\) (Remark~\ref{rem:r31-isometry}). The positive dual metric
parameter \(u\) is compared with \(s=-u\) in the complexified compact
family.

At the base point $o$, put $\m=T_oM$ and
\[
 \sR_o^j(X)Y=\bigl(\nabla^j_{X,\ldots,X}R\bigr)_o(Y,X)X,
 \qquad j\ge0
\]
Thus $\sR_o^j$ is a homogeneous polynomial map of degree $j+2$ with
values in the self-adjoint endomorphisms of $\m$. Let $\mathcal P(\m)$
denote the algebra of real polynomial functions on $\m$. The symmetrized curvature jet defines the $\mathcal P(\m)$-linear map
\[
 \operatorname{Eval}_o:\mathcal P(\m)[\lambda]\longrightarrow
 \mathcal P(\m;\operatorname{End}(\m)),\qquad
 \operatorname{Eval}_o(\lambda^j)=\sR_o^j
\]
Since geodesic-orbit spaces are $C_0$-spaces, the kernel of this map is
generated by a unique monic homogeneous polynomial
\cite[Theorem~1.6]{JentschC0}, the \emph{minimal polynomial}
\[
 P_{\min}(M,g,o)(X,\lambda)
 =\lambda^k+a_1(X)\lambda^{k-1}+\cdots+a_k(X),
 \qquad a_i\in\mathcal P^i(\m)
\]
In the terminology of \cite{JentschC0}, a monic homogeneous polynomial
in the kernel is called admissible. Thus $k$ is the least degree of an
admissible polynomial, and
\[
 \sR_o^k=-\sum_{i=1}^k a_i\sR_o^{k-i}
\] By homogeneity these polynomials at the
various base points assemble to $P_{\min}(M,g)$; their coefficients are
Killing tensors invariant under the full isometry group
\cite[Theorem~1.11]{JentschC0}. Write
\[
 k_{\min}(M,g)=\deg_\lambda P_{\min}(M,g),\qquad
 P_{\min,X}(\lambda)=P_{\min}(M,g,o)(X,\lambda)
\]

To describe the jet on a homogeneous geodesic, choose a reductive
decomposition of the transitive Lie algebra, with tangent complement
$\m$. For $X\in\m$ let $A(X)=X+Z(X)$ be a geodesic generator, where
$Z(X)$ belongs to the isotropy algebra, so that
$\gamma(s)=\exp(sA(X))\cdot o$. Set $R_X=\sR_o^0(X)$. The invariant
connection in the homogeneous moving frame has the constant coefficient
$C_X=\Lambda_X+\ad(Z(X))|_{\m}\in\mathfrak{so}(\m,g)$, where $\Lambda$
is the Levi--Civita connection map. In particular $C_XX=0$. Its action on
endomorphisms is denoted by $D_X=\ad(C_X)$.

\begin{lemma}[Homogeneous transport identity]\label{lem:homogeneous-transport}
In the moving homogeneous frame \(dL_{\exp(sA(X))}\), a vector field represented by \(y(s)\in\m\) is parallel precisely when
\[
 y'(s)+C_Xy(s)=0
\]
If \(P_s:T_oM\to T_{\gamma(s)}M\) denotes Levi--Civita parallel transport, then
\[
 P_s^{-1}R_{\dot\gamma(s)}P_s=e^{sC_X}R_Xe^{-sC_X}
\]
Consequently
\[
 \sR_o^j(X)=D_X^jR_X
\]
\end{lemma}

\begin{proof}
The invariant connection formula and the isotropy correction give
\[
 \nabla_{\dot\gamma}\bigl(dL_{\exp(sA(X))}y(s)\bigr)
 =dL_{\exp(sA(X))}\bigl(y'(s)+C_Xy(s)\bigr).
\]
Hence \(P_s=dL_{\exp(sA(X))}e^{-sC_X}\).  In the homogeneous frame the curvature tensor and tangent vector are constant, so conjugating the Jacobi operator by \(P_s\) gives the displayed identity.  Differentiating at \(s=0\) proves the claim.
\end{proof}

The problem thus reduces, for each $X$, to the study of the cyclic subspace
\[
 \Kry_X=\Span\{R_X,D_XR_X,D_X^2R_X,\ldots\}
\]
The commutator $D_X$ is skew-adjoint for the Hilbert--Schmidt inner product
and preserves the space of self-adjoint endomorphisms. Denote the ordinary minimal polynomial of $D_X|_{\Kry_X}$ by $m_X$,
with $m_X=1$ when $R_X=0$. Its degree is $k(X)=\dim\Kry_X$. On the
nonempty Zariski-open set $U(o)$ on
which the dimension is maximal, this ordinary polynomial is precisely
$P_{\min,X}$ and its degree equals $k_{\min}(M,g)$
\cite[Theorem~1.7 and Corollary~1.8]{JentschC0}. At nongeneric tangent
vectors $m_X$ may be a proper divisor of $P_{\min,X}$. Notice that
$m_X$ is independent of the choice of geodesic generator: its cyclic
sequence is the intrinsic sequence $\sR_o^j(X)$, by
Lemma~\ref{lem:homogeneous-transport}.

The spectral description explains why the minimal polynomial is not in
general the minimal polynomial of the transport action on an arbitrary
invariant space containing $R_X$. For a nonzero frequency $\mu$ of
$D_X$, let $\Pi_\mu$ be the orthogonal projection onto
$\ker(D_X^2+\mu^2\Id)$. A nonzero component $\Pi_\mu R_X$ generates a
real two-dimensional rotation space, independently of the multiplicity of
the frequency in the ambient representation. The stationary component
contributes one dimension if it is nonzero. Since every nonflat homogeneous
Riemannian manifold has nonzero Ricci tensor
\cite{AlekseevskiiKimelfeld1975}, the trace of $R_X$ is generically nonzero,
whereas every nonstationary component is traceless. At a point of $U(o)$ where the Ricci form is nonzero, the cyclic
dimension is odd. Since this dimension is constant on $U(o)$ and each
nonstationary component contributes two dimensions, the stationary
component must be nonzero throughout $U(o)$. Consequently, on $U(o)$,
\[
 P_{\min,X}(\lambda)=\lambda
 \prod_{\substack{\mu>0\\\Pi_\mu R_X\ne0}}(\lambda^2+\mu^2)
\]
where the frequencies in the product are distinct. The even-indexed
coefficients are strictly positive on $U(o)$ and nonnegative everywhere
by continuity; the odd-indexed coefficients vanish. A metric parameter may
change the degree either by identifying frequencies or by making a
curvature component vanish identically. A change in the transport kernel
need not have either effect.

The distinction between these two mechanisms is central to the
classification. An invariant space containing $R_X$ that is fixed over a
normal-form slice often makes the transport spectrum accessible. Its
operator minimal polynomial gives an upper polynomial, whereas its
curvature projections determine which factors actually occur. The
algebraic descent and the curvature support arguments are developed in
Sections~\ref{sec:formalism} and \ref{sec:stabilization}. In the principal
families the latter require comparisons of whole spectral subspaces as
well as control of individual curvature blocks. In the smaller models one
can frequently determine the cyclic degree directly.

\begin{remark}[Genericity convention]\label{rem:generic}
Throughout, ``generic'' means on a nonempty Zariski-open subset of the
chosen algebraic normal-form slice. The regular parts of the orthogonal,
unitary and skew-Takagi normal forms used below represent a dense open
subset of the tangent representation.
\end{remark}

\section{Classification of the minimal-polynomial degree}\label{sec:summary}

\paragraph{How to read the table.}
Fix a row and a rank. For each fixed \(t\), the global degree
\(k_{\min}(g_t)\) is the degree along a generic tangent direction.
The \emph{generic degree} in the table then means the default value as
\(t\) varies: it applies to every positive \(t\) except those listed.
An entry \(t\mapsto d\) gives the actual degree \(d\) at that metric;
a dash means there are no exceptions. Ratios are in the normalization of
each family. Tamaru's row numbers \cite{Tamaru1999} link to the
corresponding proofs. In rows (1.6) and (1.7), \(m=\binom{n+1}{2}\).

\begin{longtable}{@{}p{9mm}>{\raggedright\arraybackslash}p{61mm}>{\raggedright\arraybackslash}p{30mm}>{\raggedright\arraybackslash}p{61mm}@{}}
\caption{The compact classification, at every admissible rank and positive metric parameter.}\label{tab:compact-degrees}\\
\toprule
Row & Total space and rank & Generic degree & Exceptional parameters \(t\mapsto k_{\min}(g_t)\)\\
\midrule
\endfirsthead
\toprule
Row & Total space and rank & Generic degree & Exceptional parameters \(t\mapsto k_{\min}(g_t)\)\\
\midrule
\endhead
\bottomrule
\endfoot
\hyperref[sec:soodd]{(1.1)} & \(SO(2n+1)/U(n)\), \(n\ge4\) & \((\lfloor n^2/2\rfloor+1)^2\) & \(1\mapsto2n(n-1)+1,\;2\mapsto1\)\\
 & \(n=3\) & \(25\) & \(2/3,\;6/5\mapsto17;\;1\mapsto13;\;2\mapsto1\)\\
 & \(n=2\) & \(7\) & \(1\mapsto5,\;2\mapsto1\)\\
\addlinespace
\hyperref[sec:so4n]{(1.2)} & \(SO(4n+1)/SU(2n)\), \(n\ge3\) & \(1+2n^2(2n+1)^2\) & \(1\mapsto32n^2+16n+3,\;2\mapsto9\)\\
 & \(n=2\) & \(201\) & \(1\mapsto161,\;2\mapsto9\)\\
 & \(n=1\) & \(5\) & \(2/5\mapsto3,\;2\mapsto1\)\\
\addlinespace
\hyperref[thm:r33-so8]{(1.3)} & \(SO(8)/G_2\) & \(17\) & \(1\mapsto9,\;3\mapsto1\)\\
\hyperref[thm:r32-octonionic]{(1.4)} & \(\operatorname{Spin}(9)/\operatorname{Spin}(7)\cong S^{15}\) & \(5\) & \(4/5\mapsto3,\;4\mapsto1\)\\
\hyperref[thm:r31-complete]{(1.5)} & \(SU(\ell+1)/SU(\ell)\cong S^{2\ell+1}\), \(\ell\ge1\) & \(3\) & \(2\ell/(\ell+1)\mapsto1\)\\
\addlinespace
\hyperref[sec:su-sp]{(1.6)} & \(SU(2n+1)/(U(1)\times Sp(n))\), \(n\ge4\) & \(3m^2+m+1\) & \(1\mapsto6n(2n-1)+1,\;2\mapsto2m^2+1\)\\
 & \(n=3\) & \(115\) & \(1,\;6/5\mapsto91;\;2\mapsto73\)\\
 & \(n=2\) & \(25\) & \mbox{\(4/5\mapsto9,\;4/3\mapsto21\)},\quad \mbox{\(2\mapsto19,\;4\mapsto21\)}\\
\addlinespace
\hyperref[sec:su-spn]{(1.7)} & \(SU(2n+1)/Sp(n)\), \(n\ge3\) & \(3m^2+m+1\) & \(1\mapsto6n(2n-1)+1,\;2\mapsto2m^2+1\)\\
 & \(n=2\) & \(31\) & \(2\mapsto19\)\\
 & \(n=1\) & \(3\) & \(4/3\mapsto1\)\\
\addlinespace
\hyperref[thm:r30-cp]{(1.8)} & \(Sp(n+1)/(U(1)\times Sp(n))\cong\C P^{2n+1}\), \(n\ge1\) & \(7\) & \(1\mapsto5,\;2\mapsto1\)\\
\hyperref[thm:r30-sphere]{(1.9)} & \(Sp(n+1)/Sp(n)\cong S^{4n+3}\), \(n\ge1\) & \(5\) & \(2/5\mapsto3,\;2\mapsto1\)\\
\addlinespace
\hyperref[thm:r33-hermitian]{(2.1)} & AIII circle bundles, \(r\ge2,\ n\ge1\) & \(9\) & ---\\
\hyperref[thm:r33-hermitian]{(2.2)} & \(SO(4r+2)/SU(2r+1)\) (DIII), \(r\ge2\) & \(9\) & ---\\
\hyperref[thm:eiii-all-t]{(2.3)} & \(E_6/\operatorname{Spin}(10)\) (EIII) & \(9\) & ---\\
\addlinespace
\hyperref[thm:r34-so9]{(3.1)} & \(SO(9)/(G_2\times SO(2))\) & \(201\) & \(3/2\mapsto163\)\\
\hyperref[thm:r33-so10]{(3.2)} & \(SO(10)/(\operatorname{Spin}(7)\times SO(2))\) & \(45\) & \mbox{\(4/7\mapsto41,\;4/5\mapsto21\)},\quad \mbox{\(4/3\mapsto29,\;4\mapsto35\)}\\
\hyperref[thm:r34-so11]{(3.3)} & \(SO(11)/(\operatorname{Spin}(7)\times SO(3))\) & \(243\) & \(12/13,\;12/11\mapsto225;\;4/3\mapsto29\)\\
\end{longtable}

\paragraph{Noncompact duals.}
For each of the fifteen Condition-II rows at the same admissible rank,
the degree at every positive dual ratio \(u\) is the corresponding
\emph{generic degree} in Table~\ref{tab:compact-degrees}; there are no
exceptional positive dual ratios. See the classification in
Section~\ref{sec:condition-ii}.

Two comparisons make the role of curvature support visible in the table.
The unitary families (1.6) and (1.7) have the same generic formula at
higher rank but different lower-rank exceptions: the rank-three drop at
\(t=6/5\) in the circle quotient is absent on \(SU(7)/Sp(3)\).
Meanwhile all three Hermitian circle rows have degree nine throughout
their metric lines, including the EIII transport-kernel value mentioned
in the introduction. The rank, the metric parameter, and the support of
curvature each matter; none can be read from the others.

\paragraph{Guide to the proofs.}
Sections~\ref{sec:formalism} and~\ref{sec:stabilization} separate the
operator bound from the curvature-visible factors. The proofs of the
principal families then combine this separation with rank induction.
For the three isolated rows in group (3), exact parameter-dependent
minors certify that there are no further exceptional ratios.
Section~\ref{sec:condition-ii} explains why the corresponding degrees
stay constant on the positive dual lines.

\newpage
\setcounter{tocdepth}{1}
\tableofcontents

\section{Adapted subspaces and candidate polynomials}\label{sec:formalism}

We first make precise the choice of an invariant space on which to study
the commutator action $D_X$. In a normal-form calculation the isotropy
allows one to use the same invariant space for an entire algebraic family
of tangent vectors. This is a different construction from the cyclic
space $\Kry_X$, which varies with $X$.

\begin{definition}[Adapted subspace]\label{def:adapted-subspace}
Let \(\Sigma\subset\m\) be an irreducible algebraic parameter set.  A fixed real subspace
\[
 \mathcal W\subset\Sym(\m)
\]
is called an \emph{adapted subspace over \(\Sigma\)} if, for every \(X\in\Sigma\),
\[
 R_X\in\mathcal W,
 \qquad
 D_X\mathcal W\subset\mathcal W.
\]
Here \(\mathcal W\) is independent of \(X\).  The first condition places the curvature operators in \(\mathcal W\), while the second makes \(D_X|_{\mathcal W}\) well defined throughout the family.  No minimality of \(\mathcal W\) is required.
\end{definition}

\begin{lemma}[Smallest adapted subspace]\label{lem:smallest-adapted-subspace}
For every algebraic parameter set \(\Sigma\) there is a smallest adapted subspace.  It is
\[
 \mathcal W_{\Sigma}^{\min}
 =\Span_{\mathbb R}\bigl\{
 D_{X_1}\cdots D_{X_k}R_Y:
 k\ge0,\ X_1,\ldots,X_k,Y\in\Sigma
 \bigr\}.
\]
In particular, adapted subspaces always exist; one may always take \(\Sym(\m)\).
\end{lemma}

\begin{proof}
Since \(C_X\) is skew-adjoint, \([C_X,S]\) is self-adjoint whenever \(S\) is self-adjoint.  Hence all displayed words lie in \(\Sym(\m)\).  The displayed space contains every \(R_Y\) and is preserved by every \(D_X\), since applying one more \(D_X\) only adds one more word of the same form.  It is finite-dimensional because it is contained in \(\Sym(\m)\).  Any adapted subspace contains all the displayed words and hence contains \(\mathcal W_{\Sigma}^{\min}\).
\end{proof}

For a fixed \(X\in\Sigma\), the pointwise curvature Krylov space is
\[
 \mathcal K_X
 =\Span_{\mathbb R}\{R_X,D_XR_X,D_X^2R_X,\ldots\}.
\]
Thus
\[
 \boxed{\mathcal K_X\subset\mathcal W_{\Sigma}^{\min}\subset\mathcal W.}
\]
The first inclusion is the diagonal specialization \(Y=X_1=\cdots=X_k=X\) of the common closure above.  In the construction of \(\mathcal W_{\Sigma}^{\min}\), by contrast, the curvature direction \(Y\) and the successive transport directions \(X_1,\ldots,X_k\) vary independently.  In applications we often use a larger adapted subspace suggested by symmetry because it has a simpler block description.

The polynomial of the operator on $\mathcal W$ and the polynomial of
its cyclic vector have different roles. The former gives an upper bound
for the degree; the latter is intrinsic even if the geodesic generator
and the adapted subspace are not unique. We first discuss the algebraic
coefficients of the operator polynomial and then determine precisely
which of its factors belong to the curvature sequence.

\begin{lemma}[Genericity on a normal-form slice]\label{lem:slice-genericity}
Suppose that the isotropy saturation of an irreducible real algebraic
normal-form set $\Sigma$ is Zariski dense in $\m$. Then
$\Sigma\cap U(o)$ is nonempty and Zariski open in $\Sigma$. In particular,
any upper bound for $\dim\Kry_X$ on a nonempty Zariski-open subset of
$\Sigma$ bounds $k_{\min}(M,g)$, without any assumption on the polynomial
descent of the operator spectrum.
\end{lemma}
\begin{proof}
Put $d=k_{\min}(M,g)$. The locus where the first $d$ intrinsic curvature
jets are dependent is defined by the maximal minors of their column
matrix in a fixed basis of $\Sym(\m)$. It is a proper isotropy-invariant
algebraic subset, by Lemma~\ref{lem:homogeneous-transport} and the
characterization of $U(o)$ in the Introduction. If it contained $\Sigma$,
it would contain its saturation, a contradiction. Irreducibility then
implies that $\Sigma\cap U(o)$ meets every nonempty Zariski-open subset
of $\Sigma$.
\end{proof}

\subsection*{Algebraic transport and splitting fields}

Put
\[
 A=\mathbb R[\Sigma],\qquad K=\operatorname{Frac}(A)
\]
We assume throughout the descent argument that \(A\) is integrally closed; this holds for the affine normal-form spaces used below.  Algebraic eigenvalue branches are considered after complexification.

The map \(X\mapsto C_X\) need not itself be polynomial.  In the examples, however, its spectral data are algebraic.  We assume that the relevant restricted operator spectrum is represented by a fixed finite set of algebraic branches on a nonempty Zariski-open subset of the slice. This is verified by the explicit transport presentations in the applications. Algebraicity of individual eigenvalues alone does not specify which of them occur on an adapted subspace.

\begin{lemma}[Algebraic transport presentation]\label{lem:transport-algebraic}
Let \(q\in A\) be nonzero and put \(A_q=A[q^{-1}]\).  Suppose that on \(\Sigma_q\) either
\begin{enumerate}
\item a transport block of \(C_X\) is represented by a finite matrix with entries in \(A_q\), or
\item its squared transport frequencies are roots of a monic characteristic, Gram, or Takagi polynomial with coefficients in \(A_q\).
\end{enumerate}
Then the corresponding transport eigenvalue branches are integral over \(A_q\).  In particular they generate a finite algebraic extension of \(K\).
\end{lemma}

\begin{proof}
In the first case the eigenvalues satisfy the monic characteristic polynomial of the displayed matrix.  In the second case the squared frequencies are integral over \(A_q\); each frequency is integral over the ring obtained by adjoining its square, and transitivity of integrality gives integrality over \(A_q\).
\end{proof}

When branchwise notation is needed, fix a finite normal splitting extension \(L/K\) containing the relevant transport eigenvalues.  After localizing away from denominator and discriminant loci, the simple branches and their spectral projectors can be labeled algebraically in \(L\), while structural repeated eigenspaces are retained through their algebraic cluster projectors.  This extension is used only for branchwise bookkeeping.  When a divisor or valuation is required below, we pass to the normalization of the relevant localization in \(L\).

If \(i\vartheta_\alpha\) and \(i\vartheta_\beta\) are eigenvalue branches of \(C_X\), then the corresponding endomorphism block has adjoint eigenvalue
\[
 i(\vartheta_\beta-\vartheta_\alpha)
\]
for \(D_X\).  Hence the adjoint spectrum is algebraic in the same finite splitting extension.

\begin{lemma}[Adjoint branches]\label{lem:adjoint-branches}
Every adjoint eigenvalue branch formed in such a splitting extension is integral over the same localized coordinate ring after a finite integral extension.
\end{lemma}

\begin{proof}
Integral elements form a ring.  The signed differences \(\vartheta_\beta-\vartheta_\alpha\) are therefore integral whenever the transport eigenvalue branches are integral.
\end{proof}

\paragraph{Terminology.}
Some of the language below is reminiscent of spectral perturbation theory: frequencies may collide, and spectral components may enter or leave the curvature support.  The arguments themselves are formulated in terms of exact transport decompositions, the spectral packets of \(D_X\), and the curvature projections onto those packets; local perturbative expansions are used only where stated.

We call a real algebraic branch \(\vartheta_\alpha\) with transport eigenvalue \(i\vartheta_\alpha\) a \emph{signed transport branch}.  On a chosen real component, a pair \(\pm i\omega\), \(\omega>0\), determines a \emph{positive transport frequency}; when the algebraic dependence matters we speak of a positive transport-frequency branch.  A repeated semisimple transport eigenspace is a \emph{transport cluster}.  It is \emph{structural} when the multiplicity is forced identically by the representation or the chosen decoupled model, and \emph{accidental} when it occurs only on a proper algebraic locus and splits on a nonempty generic branch-separation locus.  A \emph{signed adjoint branch} is a difference \(\vartheta_\beta-\vartheta_\alpha\), and a \emph{positive adjoint-frequency branch} is its positive magnitude \(\mu\).  We reserve \emph{packet} for the real spectral subspace of \(D_X\) attached to such a branch, as in Definition~\ref{def:packets-support}.  A labeled family \(\widetilde{\mathcal F}\) records formal occurrences before branch identifications are imposed, while \(\mathcal F\) denotes the corresponding set of distinct positive branches.  Each \(\mu\in\mathcal F\) contributes the factor \(\lambda^2+\mu^2\).  A packet is \emph{curvature-visible} when the curvature has nonzero projection onto it.

\paragraph{Boundary models.}
In several families we set selected horizontal or off-block coordinates equal to zero while retaining the diagonal, Takagi, or vertical parameters which carry the leading transport spectrum.  We call the resulting algebraic subfamily a \emph{decoupled boundary slice}; the restricted transport generator and its spectrum are the \emph{boundary model} and the \emph{boundary spectrum}.  The word ``boundary'' is used only in this algebraic sense.  A \emph{boundary coincidence} is an equality of labeled spectral expressions on this slice and affects the candidate polynomial only when it persists after the suppressed coordinates are restored.  A \emph{boundary kernel event} is defined similarly and need not give a collision of generic transport branches.

For a fixed adapted subspace \(\mathcal W\), a \emph{candidate-spectrum degeneration} is a distinguished metric ratio at which branches of its candidate polynomial become identified or disappear; this notion is therefore relative to the chosen adapted subspace.  A \emph{kernel event without candidate-polynomial degree drop} changes a transport kernel or multiplicity without changing the generic candidate polynomial.  More generally, a \emph{curvature-support reduction} means that one or more candidate packets are curvature-invisible.  We reserve \emph{curvature-support collapse} for a distinguished metric ratio at which support is lost relative to the nearby generic regime while the corresponding spectral branch remains present.  When only a structural annihilator has been identified, we use the phrase \emph{structural-annihilator spectral degeneration}.  More than one of these phenomena may occur at the same ratio.

For an adapted subspace \(\mathcal W\), only some of these adjoint branches occur in \(D_X|_{\mathcal W}\).  On a nonempty generic branch-separation locus, after fixing labels in a finite splitting extension and retaining structural repeated eigenspaces as clusters, let
\[
 \pm i\mu_1,\ldots,\pm i\mu_r
\]
be the distinct nonzero branches which occur, with \(\mu_\alpha>0\) on a chosen real component.  Let \(\varepsilon_{\mathcal W}=1\) if zero occurs generically in \(D_X|_{\mathcal W}\), and \(\varepsilon_{\mathcal W}=0\) otherwise.  The generic operator polynomial is
\begin{equation}\label{eq:generic-operator-minpoly}
 \widehat P_{\mathcal W}(\lambda)
 =\lambda^{\varepsilon_{\mathcal W}}
  \prod_{\alpha=1}^{r}(\lambda^2+\mu_\alpha^2).
\end{equation}
This is the ordinary minimal polynomial of the semisimple operator \(D_X|_{\mathcal W}\) at a generic branch-separation point. Its cyclic polynomial on \(R_X\) retains precisely the curvature-visible factors.

\subsection*{Integral descent and the candidate polynomial}

The individual branches in \eqref{eq:generic-operator-minpoly} lie in a finite splitting extension.  The complete product does not depend on their labeling.

\begin{lemma}[Integral descent]\label{lem:integral-descent}
Assume that the roots occurring in \eqref{eq:generic-operator-minpoly} are integral over \(A_q\), and that the complete set of roots is stable under the Galois action of a finite normal splitting extension of \(K\).  Then
\[
 \widehat P_{\mathcal W}(\lambda)\in A_q[\lambda].
\]
If the roots are integral over \(A\), then
\[
 \widehat P_{\mathcal W}(\lambda)\in A[\lambda].
\]
\end{lemma}

\begin{proof}
Every coefficient of \(\widehat P_{\mathcal W}\) is a symmetric polynomial in integral elements and is therefore integral over the corresponding coordinate ring.  The complete root set is Galois-stable, hence these coefficients lie in \(K\).  Since \(A_q\) and \(A\) are integrally closed,
\[
 K\cap\overline{A_q}^{\,\mathrm{int}}=A_q,
 \qquad
 K\cap\overline A^{\,\mathrm{int}}=A.
\]
\end{proof}

For rational normal-form presentations the first conclusion may leave denominators.  In the families below they disappear after the complete sign/permutation family is rewritten through characteristic, Gram, or Takagi invariants; the few larger algebraic blocks are handled by complete conjugacy products or resultants.  We use the term candidate polynomial only after this descent to \(A[\lambda]\); an intermediate operator polynomial in \(K[\lambda]\) is only a rational presentation of the generic operator minimal polynomial.

\begin{definition}[Candidate polynomial]\label{def:candidate-polynomial}
If the generic operator polynomial \(\widehat P_{\mathcal W}\) descends to \(A[\lambda]\), we denote the descended monic polynomial by
\[
 P_{\mathcal W}^{\mathrm{cand}}(\lambda)\in A[\lambda]
\]
and call it the \emph{candidate polynomial associated with \(\mathcal W\)}.  Equivalently, on a nonempty generic branch-separation locus it is the minimal polynomial of \(D_X|_{\mathcal W}\).  Since an adapted subspace need not be minimal, the candidate polynomial may depend on the chosen \(\mathcal W\).
\end{definition}

On the generic branch-separation locus, \(R_X\in\mathcal W\) gives
\[
 P_{\mathcal W}^{\mathrm{cand}}(X,D_X)R_X=0.
\]
After normal-form descent, the resulting polynomial curvature identity extends globally and gives the divisibility \(P_{\min}\mid P_{\mathcal W}^{\mathrm{cand}}\).  The candidate polynomial can be too long: it records the full spectrum of \(D_X|_{\mathcal W}\), whereas the curvature polynomial retains only those packets met by the cyclic vector \(R_X\).  Equality is therefore a separate curvature-support statement, not part of the definition.

\begin{definition}[Structural curvature annihilator]\label{def:structural-annihilator}
A monic polynomial
\[
 A_X(\lambda)=\lambda^d+a_1(X)\lambda^{d-1}+\cdots+a_d(X)
\]
with polynomial coefficients on the chosen normal-form set is called a \emph{structural curvature annihilator} if
\[
 A_X(D_X)R_X=0
\]
on a nonempty algebraic open set (and hence, after polynomial descent, identically on the isotropy saturation).  Unlike a candidate polynomial, a structural annihilator is not required to be the minimal polynomial of \(D_X\) on a fixed \(X\)-independent subspace.  Consequently it gives the upper bound
\[
 m_X\mid A_X,
\]
at every point where the annihilation holds, but it carries no separate operator-minimality assertion.  We use this term when the displayed upper polynomial is obtained directly from the curvature sequence without identifying it as the generic minimal polynomial on an explicit adapted subspace.
\end{definition}

\begin{proposition}[Structural-annihilator descent]\label{prop:structural-annihilator-descent}
Let \(\Sigma\) be an irreducible algebraic normal-form set whose isotropy saturation is Zariski dense in \(\m\).  Let \(A_X(\lambda)\) be a structural curvature annihilator on \(\Sigma\), and suppose that each coefficient of \(A_X\) is the restriction of an isotropy-invariant polynomial function on \(\m\).  Then these coefficients define a unique monic global invariant polynomial
\[
 A(M,g,o)\in\mathcal P(\m)[\lambda]
\]
with
\[
 A(X,D_X)R_X=0
\]
for every \(X\in\m\).
\end{proposition}

\begin{proof}
Extend the coefficients by the assumed invariant polynomial functions, obtaining a monic element \(A\in\mathcal P(\m)[\lambda]\).  The tensor \(\operatorname{Eval}_o(A)\) is polynomial in the tangent variable by the global symmetrized-curvature-jet construction recalled in the Introduction.  Its restriction to $\Sigma$ vanishes on a nonempty Zariski-open subset and hence on the whole irreducible slice. By isotropy equivariance and density of the saturation, $\operatorname{Eval}_o(A)=0$ identically.  Uniqueness follows from equality of the invariant polynomial coefficients on the Zariski-dense isotropy saturation of the slice.
\end{proof}

\begin{corollary}[Generic operator minimal polynomial]\label{cor:generic-separateness}
There is a nonempty Zariski-open subset \(U_{\mathcal W}\subset\Sigma\) such that for every \(X\in U_{\mathcal W}\),
\begin{equation}\label{eq:candidate-generic-minpoly}
 P_{\mathcal W}^{\mathrm{cand}}(X,\lambda)
 =m_{D_X|_{\mathcal W}}(\lambda).
\end{equation}
Its distinct spectral values are separated there; structural multiplicities remain inside their eigenspaces.
\end{corollary}

\begin{proof}
The distinct branch values in \eqref{eq:generic-operator-minpoly} are separated in the splitting field, so the discriminant of their square-free product is nonzero.  On the nonempty Zariski-open set where this discriminant and the localized denominators do not vanish, no accidental collision occurs among these spectral values; structural multiplicities remain within their algebraic eigenspaces.  Since \(D_X|_{\mathcal W}\) is skew-adjoint, it is semisimple and its minimal polynomial is the square-free product over the distinct spectral values that occur.
\end{proof}

A collision on a proper tangent locus does not change the generic candidate polynomial.  If two labeled adjoint expressions coincide identically at a distinguished metric ratio, however, they represent a single algebraic branch and the candidate polynomial is recomputed at that ratio.  Since \(D_X|_{\mathcal W}\) is skew-adjoint, the candidate polynomial is square free on the generic branch-separation locus.  It remains to determine which labeled expressions represent genuinely distinct algebraic branches of the operator minimal polynomial.

The same construction gives the analogue of the principal-ideal statement from the \(C_0\)-space setting.  Define
\[
 \mathcal I_{\mathcal W}^{\mathrm{gen}}
 =\{Q\in A[\lambda]:
 Q(X,D_X)|_{\mathcal W}=0
 \text{ on a nonempty Zariski-open subset of }\Sigma\}.
\]

\begin{proposition}[Principal generic annihilator ideal]\label{prop:generic-annihilator-ideal}
If \(P_{\mathcal W}^{\mathrm{cand}}\) exists, then
\[
 \mathcal I_{\mathcal W}^{\mathrm{gen}}
 =\bigl(P_{\mathcal W}^{\mathrm{cand}}\bigr).
\]
\end{proposition}

\begin{proof}
Let \(Q\in\mathcal I_{\mathcal W}^{\mathrm{gen}}\).  Divide in \(A[\lambda]\) by the monic polynomial \(P_{\mathcal W}^{\mathrm{cand}}\):
\[
 Q=H P_{\mathcal W}^{\mathrm{cand}}+S,
 \qquad
 \deg_\lambda S<\deg_\lambda P_{\mathcal W}^{\mathrm{cand}}.
\]
On the nonempty open set on which \eqref{eq:candidate-generic-minpoly} holds and \(Q\) annihilates \(D_X|_{\mathcal W}\), the remainder also annihilates \(D_X|_{\mathcal W}\).  Minimality gives \(S(X,\lambda)=0\).  Its coefficients vanish on a nonempty open subset of the irreducible set \(\Sigma\), hence vanish identically.
\end{proof}

\begin{proposition}[Normal-form descent]\label{prop:normal-form-descent}
Let \(\Sigma\) be an irreducible algebraic normal-form set with Zariski-dense isotropy saturation and let \(\mathcal W\) be an adapted subspace over \(\Sigma\).  Suppose that the candidate polynomial exists on \(\Sigma\) and that its coefficients are restrictions of isotropy-invariant polynomial functions on \(\m\).  Then there is a unique monic polynomial
\[
 P_{\mathcal W}^{\mathrm{cand}}(M,g,o)\in\mathcal P(\m)[\lambda]
\]
whose restriction to \(\Sigma\) is \(P_{\mathcal W}^{\mathrm{cand}}\).  On the generic subset \(U_{\mathcal W}\subset\Sigma\) of Corollary~\ref{cor:generic-separateness}, its specialization is the minimal polynomial of \(D_X|_{\mathcal W}\).  If \(X=hY\) with \(Y\in U_{\mathcal W}\) and \(h\) in the isotropy group, transport the chosen geodesic generator at $Y$ by $h$. For the resulting operator at $X$, the same specialization is the minimal polynomial on \(h\mathcal W h^{-1}\).
\end{proposition}

\begin{proof}
The invariant polynomial coefficients extend from the normal-form set by hypothesis.  Uniqueness follows from the Zariski density of the isotropy saturation of \(\Sigma\).  The operator statement on \(U_{\mathcal W}\) is Corollary~\ref{cor:generic-separateness}.  With this transported choice of geodesic generator, isotropy equivariance conjugates \(D_Y|_{\mathcal W}\) to \(D_X|_{h\mathcal W h^{-1}}\), so the same minimal polynomial applies on the isotropy saturation of \(U_{\mathcal W}\).
\end{proof}

\subsection*{Curvature annihilation}

\begin{lemma}[Candidate divisibility]\label{lem:candidate-divisibility}
Let \(\mathcal W\) be an adapted subspace on a normal-form set whose isotropy saturation is generically dense, and let
\[
 P_{\mathcal W}^{\mathrm{cand}}(M,g,o)\in\mathcal P(\m)[\lambda]
\]
be the descended candidate polynomial of \(D_X|_{\mathcal W}\).  Then
\[
 \operatorname{Eval}_o(P_{\mathcal W}^{\mathrm{cand}})=0,
 \qquad
 P_{\min}(M,g,o)\mid P_{\mathcal W}^{\mathrm{cand}}(M,g,o).
\]
\end{lemma}

\begin{proof}
On the nonempty generic set \(U_{\mathcal W}\subset\Sigma\), the candidate polynomial is the operator minimal polynomial of \(D_X|_{\mathcal W}\); since \(R_X\in\mathcal W\), it therefore annihilates \(R_X\).  By Lemma~\ref{lem:homogeneous-transport}, this generic relation is
\[
 \sR_o^d(X)+a_1(X)\sR_o^{d-1}(X)+\cdots+a_d(X)\sR_o^0(X)=0.
\]
After normal-form descent its left-hand side is an isotropy-equivariant polynomial in $X$. Its restriction to $\Sigma$ vanishes on a nonempty Zariski-open subset and hence on all of $\Sigma$. By density of the saturation it vanishes on $\m$. This argument uses the intrinsic jet and does not require a globally equivariant selection of geodesic generators.  The global divisibility follows from \cite[Theorem~1.6]{JentschC0}.
\end{proof}

\section{Curvature support and bridge diagrams}\label{sec:stabilization}

Let \(P_{\mathcal W}^{\mathrm{cand}}\) be the candidate polynomial associated with an adapted subspace in the sense of Definition~\ref{def:candidate-polynomial}, and let \(X\) lie in the generic branch-separation set of Section~\ref{sec:formalism}.  Write
\[
 P_{\mathcal W,X}^{\mathrm{cand}}(\lambda)
 =\lambda^{\varepsilon_X}
  \prod_{\mu\in\mathscr F_X^{\mathrm{cand}}}(\lambda^2+\mu^2)
\]
for its square-free factorization into distinct positive adjoint-frequency branches.  These roots determine the transport packets.  Curvature selects the packets with nonzero projection of \(R_X\); their square-free product will be denoted by \(P_X^{\mathrm{curv}}\).  The following spectral description identifies this product with $m_X$ and hence with $P_{\min,X}$ on $U(o)$.

\subsection*{Packets and curvature support}

\begin{definition}[Adjoint packets and curvature saturation]\label{def:packets-support}
Fix an adapted subspace \(\mathcal W\).  For \(\mu>0\) let
\[
 \mathcal E_X^{\mathcal W}(\mu)
 =\ker\!\left((D_X|_{\mathcal W})^2+\mu^2\Id_{\mathcal W}\right),
 \qquad
 \mathcal E_X^{\mathcal W}(0)=\ker(D_X|_{\mathcal W}).
\]
A nonzero \(\mathcal E_X^{\mathcal W}(\mu)\) is an \emph{adjoint-frequency packet of the adapted subspace}; \(\mathcal E_X^{\mathcal W}(0)\) is its \emph{stationary packet}.  Let \(\Pi_\mu^{\mathcal W}\) denote the corresponding real spectral projection.  Since \(R_X\in\mathcal W\), a packet is \emph{curvature-visible} if
\[
 \Pi_\mu^{\mathcal W}R_X\ne0.
\]
Put
\[
 P_X^{\mathrm{curv}}(\lambda)
 =\lambda^{\delta_X}
  \prod_{\substack{\mu\in\mathscr F_X^{\mathrm{cand}}\\ \Pi_\mu^{\mathcal W}R_X\ne0}}
  (\lambda^2+\mu^2),
\]
where \(\delta_X=1\) precisely when \(\Pi_0^{\mathcal W}R_X\ne0\).  We call this the \emph{curvature-supported polynomial}.  When its coefficients descend polynomially from the normal-form set, the descended polynomial is denoted by \(P^{\mathrm{curv}}\).  The candidate polynomial is \emph{curvature-saturated at \(X\)} if
\[
 P_X^{\mathrm{curv}}=P_{\mathcal W,X}^{\mathrm{cand}}.
\]
More generally, a divisor \(Q_X\mid P_{\mathcal W,X}^{\mathrm{cand}}\) is called a \emph{saturated curvature divisor} only when it already annihilates the curvature sequence, \(Q_X(D_X)R_X=0\), and every packet retained by \(Q_X\) is curvature-visible.
\end{definition}

The quantifier in this definition is over \emph{transport branches}, not over every individual transport block carrying the same frequency.  If a positive branch \(\mu\) is represented by several pairs of transport eigenspaces, then
\[
 \mathcal E_X^{\mathcal W}(\mu)_\C
 =\mathcal W_\C\cap
 \left(\bigoplus_{|\vartheta_\beta-\vartheta_\alpha|=\mu}
  P_\beta\operatorname{End}(\m_\C)P_\alpha\right)
\]
and saturation of that branch requires only
\[
 \Pi_\mu^{\mathcal W} R_X\ne0.
\]
Equivalently, it is enough that at least one admissible pair \(E_\alpha,E_\beta\) representing \(\mu\) carry a nonzero curvature block
\[
 P_\beta R_XP_\alpha\ne0.
\]
There is no requirement that every block with the same adjoint frequency be nonzero.  This distinction is important whenever several transport pairs represent one and the same transport branch.

\begin{remark}[A packet is not an individual transport block]\label{rem:packet-not-block}
Invariance under \(D_X\) does not imply invariance under every pair of
transport projectors. The intersection with \(\mathcal W_\C\) in the
packet formula is taken \emph{after} the direct sum, not term by term.
For an exact linear-algebra example, put
\[
 J=\begin{pmatrix}0&-1\\1&0\end{pmatrix},\quad
 H=\begin{pmatrix}1&0\\0&-1\end{pmatrix},\quad
 C=\diag(J,2J,3J),\quad
 A=\diag(H,0_2,0_2),
\]
\[
 B=\begin{pmatrix}0_2&0_2&I_2\\0_2&0_2&0_2\\I_2&0_2&0_2\end{pmatrix},
 \qquad R=A+B,\quad D=\ad(C),\quad
 \mathcal W=\Span_\R\{R,DR\}.
\]
Then \(D^2R=-4R\), so \(\mathcal W\) is \(D\)-invariant and
\(\dim\mathcal W=2\). The two conjugate first-block transport projections
of \(R\) sum to \(A\), but
\(\dim\Span\{R,DR,A\}=3\); hence \(A\notin\mathcal W\).
The full frequency-two packet projection of \(R\) is nevertheless
\(R\in\mathcal W\). This linear-algebra example illustrates why the projection onto a
complete frequency space, rather than onto an individual transport block,
is the relevant operation.
\end{remark}

\begin{lemma}[Packet-support principle]\label{lem:packet}
At any $X$, the orthogonal spectral decomposition of the skew-adjoint
operator $D_X|_{\mathcal W}$ gives
\[
 m_X(\lambda)=\lambda^{\delta_X}
 \prod_{\substack{\mu>0\\\Pi_\mu^{\mathcal W}R_X\ne0}}
 (\lambda^2+\mu^2)
\]
where the product is over distinct positive frequencies of the operator
at $X$ and $\delta_X=1$ if and only if $\Pi_0^{\mathcal W}R_X\ne0$.
If the candidate polynomial specializes to the operator minimal
polynomial at $X$, then $m_X=P_X^{\mathrm{curv}}$. In particular, on
$U(o)$ in the branch-separation locus the candidate polynomial is sharp
if and only if all its packets are curvature-visible.
\end{lemma}

\begin{proof}
The invariant subspace $\mathcal W$ is reducing, since $D_X$ is
skew-adjoint. Its frequency projections are polynomials in $D_X^2$,
obtained by interpolation at the distinct eigenvalues $-\mu^2$ and,
when present, zero. Hence $\Kry_X$ contains every component
$S_\mu=\Pi_\mu^{\mathcal W}R_X$. For $\mu>0$ and $S_\mu\ne0$,
$S_\mu$ and $D_XS_\mu$ are orthogonal, with
$\|D_XS_\mu\|^2=\mu^2\|S_\mu\|^2$. They span a rotation plane with
minimal polynomial $\lambda^2+\mu^2$. The nonzero stationary component
spans a line with minimal polynomial $\lambda$. These mutually orthogonal
cyclic spaces sum to $\Kry_X$, since their sum is invariant and contains
$R_X$. Their minimal polynomials are pairwise relatively prime, so the
minimal polynomial of the sum is their product. The remaining assertions
follow from the definition of $U(o)$.
\end{proof}

In particular the curvature-supported polynomial, unlike the operator
polynomial on $\mathcal W$, is independent of the choice of adapted
subspace and geodesic generator. There is also a useful distinction
between descent of the full operator polynomial and descent of its
curvature-supported factor.

\begin{corollary}[Descent of the curvature-supported factor]\label{cor:curv-factor-descent}
Under the hypotheses of Lemma~\ref{lem:slice-genericity}, let $Q$ be a
monic product of distinct generic operator factors, defined over a finite
splitting extension of $K$. Suppose that on a nonempty Zariski-open
subset of $\Sigma$ it annihilates $R_X$ and every retained frequency is
curvature-visible (including zero if retained). Then $Q$ is the
restriction of $P_{\min}(M,g,o)$, and in particular belongs to
$A[\lambda]$. No polynomial descent of the omitted operator factors is
needed.
\end{corollary}
\begin{proof}
The packet-support principle gives $Q(X,\lambda)=m_X(\lambda)$ on the
specified open set. Intersect with $U(o)$ using
Lemma~\ref{lem:slice-genericity}. There $m_X=P_{\min,X}$; equality of the
algebraic branches on this dense locus identifies the product with the
restriction of the intrinsic polynomial. Uniqueness among invariant
polynomial extensions follows from density of the isotropy saturation.
\end{proof}

\begin{lemma}[Stationary curvature component]\label{lem:stationary}
Let \((M,g)\) be a connected nonflat homogeneous Riemannian manifold and let \(\mathcal W\subset\Sym(\m)\) be an adapted subspace over a normal-form slice whose isotropy saturation is Zariski dense.  Then the stationary packet of \(R_X\) inside \(\mathcal W\) is curvature-visible on a nonempty Zariski-open subset:
\[
 \Pi^{\mathcal W}_0R_X\ne0.
\]
\end{lemma}

\begin{proof}
Every nonzero adjoint-frequency component in \(\mathcal W\) has trace zero, because it lies in a nonzero eigenspace of the commutator action.  Since \(R_X\in\mathcal W\) and
\[
 \operatorname{tr}R_X=\operatorname{Ric}(X,X),
\]
a nonzero Ricci value forces the adapted-subspace stationary projection \(\Pi^{\mathcal W}_0R_X\) to be nonzero.  A nonflat homogeneous Riemannian manifold is not Ricci-flat~\cite{AlekseevskiiKimelfeld1975}. Since the Ricci form is isotropy invariant and the slice has Zariski-dense isotropy saturation, it cannot vanish identically on the slice.
\end{proof}

For the Tamaru principal families, this supplies the stationary factor \(\lambda\) in the candidate polynomial.

\subsection*{Transport vertices and curvature bridges}

After passing to a finite splitting extension, work on a nonempty branch-separation locus on which the simple transport eigenspaces are individually labeled and structural repeated eigenspaces are retained as clusters.  Write
\[
 C_XE_\alpha=i\vartheta_\alpha E_\alpha,
 \qquad P_\alpha:\m_\C\to E_\alpha
\]
for the complex transport eigenspaces and their spectral projectors.  Then
\[
 D_X(P_\beta S P_\alpha)
 =i(\vartheta_\beta-\vartheta_\alpha)P_\beta S P_\alpha.
\]
Thus a nonzero curvature block
\[
 P_\beta R_XP_\alpha\ne0
\]
shows that the adjoint-frequency packet of frequency
\(|\vartheta_\beta-\vartheta_\alpha|\) is curvature-visible.  If several ordered pairs yield the same branch \(\mu\), one nonzero block already suffices.

Accordingly, the support graph should not be read as a graph-theoretic reformulation of saturation.  Its vertices are transport eigenspaces, while saturation is indexed by distinct transport branches.  In particular, mere connectedness of the support graph does not prove saturation: a connected graph may still miss a candidate polynomial frequency arising from a non-adjacent pair of transport vertices.  The role of the bridge and residue arguments is to manufacture enough \emph{direct support blocks} to cover every distinct retained transport branch.

\begin{definition}[Support edge and bridge edge]\label{def:spectral-bridge}
A \emph{support edge} between transport vertices \(E_\alpha,E_\beta\), with loops allowed, means
\[
 P_\beta R_XP_\alpha\ne0.
\]
It is drawn solid.  Let \(X_0\) lie in the smooth branch-separation locus; when the two vertices are simple transport eigenspaces, let
\[
 X(u)=X_0+uw+O(u^2),
 \qquad
 C_{X(u)}=C_{X_0}+u\dot C_0[w]+O(u^2).
\]
A \emph{bridge edge} between \(E_\alpha\) and \(E_\beta\) means
\[
 B_{\beta\alpha}[w]
 :=P_\beta\dot C_0[w]P_\alpha\ne0
\]
for some tangent direction \(w\).  It is drawn dashed.  For a repeated semisimple transport cluster we use the corresponding algebraic cluster projector.
\end{definition}

All bridge variables below are tangent-vector coordinates; the metric ratio is held fixed.  At a distinguished metric ratio the specialized candidate polynomial is first recomputed and support is then considered for its packets.  A \emph{marked control} is a tangent-coordinate variation chosen for one specified bridge edge, and its nonzero bridge coefficient is the \emph{marked bridge}.

The graphs needed below are local.  A one-edge move has two or three vertices; a two-edge move has three.  They record the exact variation word which has to survive.

\begin{figure}[ht!]
\centering
\begin{tikzpicture}[
 scale=.9,transform shape,
 >=Latex,
 vert/.style={circle,draw,minimum size=7mm,inner sep=1pt,font=\small},
 core/.style={vert,very thick},
 support/.style={line width=1.05pt},
 bridge/.style={densely dashed,line width=.9pt},
 every node/.style={font=\small}
]
\node[vert] (b) at (0,0) {$E_b$};
\node[vert] (nu) at (4.0,0) {$E_\nu$};
\node[core] (a) at (2.0,-1.15) {$E_a$};
\draw[support] (b)--(a);
\draw[bridge] (a)--(nu);
\draw[support] (b)--(nu);
\node[font=\scriptsize] at (1.0,-0.78) {$R_{ba}\ne0$};
\node[font=\scriptsize] at (3.0,-0.78) {$B_{\nu a}\ne0$};
\node[font=\scriptsize] at (2.0,0.43) {target support};
\node[align=center] at (2.0,-2.10) {one bridge: old--new support};
\begin{scope}[xshift=6.35cm]
\node[vert] (n1) at (0,0) {$E_{\nu_1}$};
\node[vert] (n2) at (4.0,0) {$E_{\nu_2}$};
\node[core] (aa) at (2.0,-1.15) {$E_a$};
\draw[bridge] (n1)--(aa);
\draw[bridge] (aa)--(n2);
\draw[support] (n1)--(n2);
\node[font=\scriptsize] at (1.0,-0.78) {$B_{a\nu_1}\ne0$};
\node[font=\scriptsize] at (3.0,-0.78) {$B_{\nu_2a}\ne0$};
\node[font=\scriptsize] at (2.0,-1.70) {seed $R_{aa}\ne0$};
\node[font=\scriptsize] at (2.0,0.43) {target support};
\node[align=center] at (2.0,-2.10) {two bridges: new--new support};
\end{scope}
\end{tikzpicture}
\caption{The two local bridge diagrams used in the support proofs.  Vertices are transport spectral subspaces.  Dashed edges are first-order bridges; solid edges are nonzero curvature blocks.  Each solid edge certifies the transport branch determined by the corresponding spectral gap.  Saturation does not mean graph connectedness: after propagation, the solid edges must collectively meet every retained transport branch, although one nonzero edge is enough when several transport pairs represent the same branch.  In the right-hand diagram the conclusion is the direct support edge between the two new vertices, not a loop at the old vertex.  The old diagonal block is only the seed in the mixed bridge word.}
\label{fig:elementary-propagation}
\end{figure}
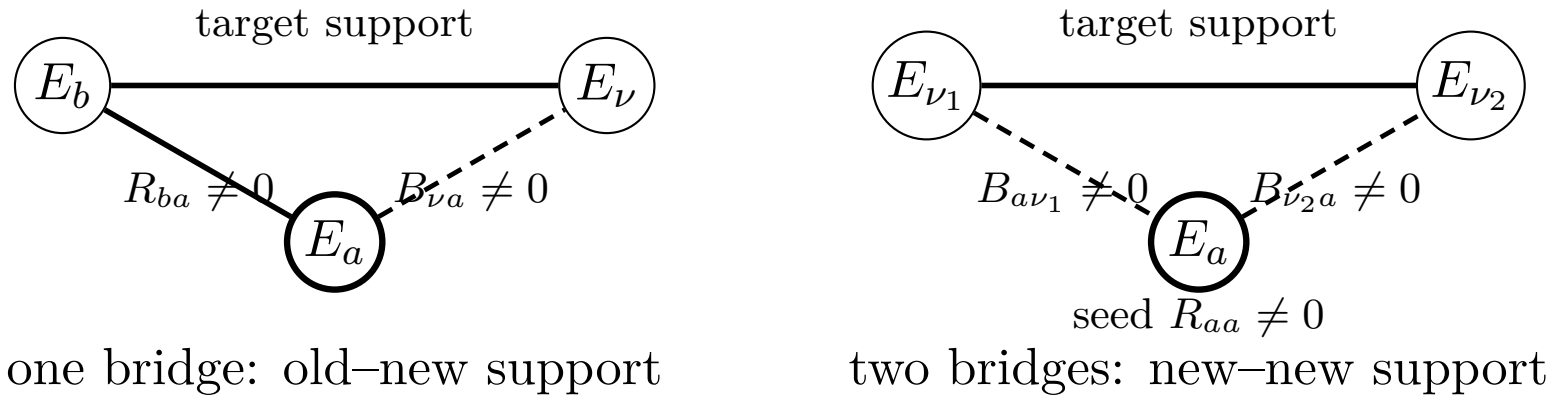

For the left diagram the distinguished first-order word is
\[
 P_bR_{X_0}P_a\,B_{a\nu}[w]
 \quad\text{or its transpose,}
\]
according to which endpoint is moved.  For the right diagram the distinguished mixed word is
\[
 \boxed{
 P_{\nu_1}\dot C_0[w_1]P_a\,
 R_{X_0}\,
 P_a\dot C_0[w_2]P_{\nu_2}.}
\]
The latter is quadratic in the independent bridge controls, but it uses only first derivatives of the transport generator.  Once isolated, its conclusion is the direct support edge \(P_{\nu_1}R_XP_{\nu_2}\ne0\); the old diagonal block \(P_aR_{X_0}P_a\) is only the seed in the word.  The displayed word uses no second derivative of $C_X$; other terms in the mixed derivative must nevertheless be excluded or controlled, including terms involving second derivatives.

\begin{lemma}[Local bridge propagation]\label{lem:bridge-propagation}
Suppose a support edge in the curvature-supported core and a bridge edge share a transport vertex.  If, in the corresponding first variation of the target curvature block, the bridge word is nonzero and has strictly smaller valuation than all competing terms, then the target old--new block is not identically zero.  Likewise, if \(P_aR_{X_0}P_a\ne0\) and the two bridge coefficients in the right-hand diagram of Figure~\ref{fig:elementary-propagation} are nonzero, then a nonzero isolated mixed bridge word implies that the new--new block \(P_{\nu_1}R_XP_{\nu_2}\) is not identically zero.
\end{lemma}

\begin{proof}
In each case the distinguished bridge word is a coefficient of the relevant first or mixed derivative.  If its valuation is strictly smaller than every competing contribution, it cannot cancel.  Hence the target curvature block is a nonzero algebraic function in the chosen splitting extension.
\end{proof}

\begin{proposition}[Graph criterion for curvature saturation]\label{prop:graph-saturation}
Let \(P_{\mathcal W,X}^{\mathrm{cand}}\) be a square-free candidate polynomial with distinct positive branch set \(\mathscr F_X^{\mathrm{cand}}\).  Suppose that for every \(\mu\in\mathscr F_X^{\mathrm{cand}}\) there is at least one admissible pair of transport eigenspaces \(E_\alpha,E_\beta\) such that
\[
 |\vartheta_\beta-\vartheta_\alpha|=\mu,
 \qquad
 P_\beta R_XP_\alpha\ne0.
\]
If, in addition, \(\Pi_0^{\mathcal W}R_X\ne0\) whenever the candidate polynomial contains the factor \(\lambda\), then the candidate polynomial is curvature-saturated at \(X\).

More generally, let \(Q_X\mid P_{\mathcal W,X}^{\mathrm{cand}}\) be a divisor which already satisfies
\[
 Q_X(D_X)R_X=0
\]
(equivalently, every omitted transport packet is curvature-invisible).  If every positive branch retained by \(Q_X\) has at least one nonzero support block as above, and its stationary packet is visible whenever \(\lambda\mid Q_X\), then \(Q_X=m_X\), and this equals $P_{\min,X}$ for $X\in U(o)$.
\end{proposition}

\begin{proof}
Let \(\Pi_\mu^{\rm amb}\) be the real frequency projector of \(D_X\)
on the full symmetric-endomorphism space. Since \(D_X\) is skew-adjoint
and \(\mathcal W\) is invariant, \(\mathcal W\) is reducing. Thus
\(\Pi_\mu^{\rm amb}R_X=\Pi_\mu^{\mathcal W}R_X\).
In the complex transport decomposition, distinct ordered matrix blocks
are orthogonal for the Hilbert--Schmidt product, and
\[
 \|\Pi_\mu^{\mathcal W}R_X\|_{\rm HS}^2
 =\sum_{|\vartheta_\beta-\vartheta_\alpha|=\mu}
  \|P_\beta R_XP_\alpha\|_{\rm HS}^2.
\]
Therefore one nonzero block suffices, even though that individual block
need not belong to \(\mathcal W_\C\). This proves visibility for every
retained positive frequency.  The stationary assumption supplies the zero-frequency packet.  For the full candidate polynomial, Lemma~\ref{lem:packet} gives saturation.  For a divisor, the additional annihilation hypothesis removes every omitted packet, while visibility of every retained packet prevents deletion of any retained factor; Lemma~\ref{lem:packet} therefore gives \(Q_X=m_X\).
\end{proof}

The diagrams below are used to produce one nonzero curvature component in each retained transport packet; they do not assert that every matrix block in that packet is nonzero.

\subsection*{Inherited cores}

\begin{lemma}[\(C_0\)-divisibility under totally geodesic restriction]\label{lem:c0-tg-divisibility}
Let \(N\subset M\) be a connected totally geodesic submanifold, equipped with the induced metric, and suppose that both \(M\) and \(N\) are \(C_0\)-spaces. For every \(p\in N\),
\[
 P_{\min}(N,g|_N,p)\mid P_{\min}(M,g,p)|_{T_pN}
 \qquad\text{in }\mathcal P(T_pN)[\lambda]
\]
where the polynomial coefficients are taken at the indicated base point. If both spaces admit global minimal polynomials assembling these fiberwise polynomials, as they do in the homogeneous case considered here, then
\[
 P_{\min}(N,g|_N)\mid P_{\min}(M,g)|_{TN}
 \qquad\text{in }\mathcal P(TN)[\lambda].
\]
\end{lemma}

\begin{proof}
Along a geodesic tangent to \(N\), total geodesicity identifies the intrinsic symmetrized curvature sequence with the tangential restriction of the ambient sequence. At \(p\), the restricted ambient polynomial is therefore an admissible annihilator of the intrinsic sequence, and the principal-ideal characterization of the minimal polynomial gives fiberwise divisibility. When the global minimal polynomials exist, monic polynomial division gives the global quotient, whose remainder vanishes at every base point.
\end{proof}
Total geodesicity by itself gives only the divisibility in Lemma~\ref{lem:c0-tg-divisibility}.  In a rank induction we call the lower-rank member a \emph{curvature-supported core} only when the family-specific homogeneous model also identifies the lower-rank transport generator and spectral projectors with the corresponding ambient restrictions along tangent geodesics.  Indeed, if $i:T_oN\to T_oM$ is the inclusion and the chosen transport
generators satisfy $C_X^Mi=iC_X^N$, skew-adjointness makes $i(T_oN)$
a reducing subspace. The spectral projection of $C_X^M$ for an eigenvalue
$\eta$ restricts to that of $C_X^N$ (zero if $\eta$ is absent). Since
$R_X^Mi=iR_X^N$ by total geodesicity, compression of any ambient
curvature block to $T_oN$ is exactly the corresponding intrinsic block.
Thus a nonzero intrinsic block has a nonzero ambient extension, including
when a new normal eigenspace shares its eigenvalue. This does not identify
the entire ambient eigenspace with the old one. Nor does it alone prove
nonvanishing of projections onto individual eigenlines after a repeated
boundary eigenvalue splits; that requires the family-specific variation
calculation.

\subsection*{Noncancellation along bridge paths}

The same target block can be reached by several variation routes.  We use two characteristic-zero devices to isolate the displayed bridge word.

\begin{lemma}[Lexicographic path lemma]\label{lem:lex}
Let \(K\) be a coefficient field containing all previously chosen parameters.  Work with a valuation trivial on $K$, and let \(u_1,\ldots,u_r\) be new variables assigned strictly separated valuations
\[
 0<N_1\ll N_2\ll\cdots\ll N_r.
\]
Assume that a target curvature coefficient has a path expansion in monomials in the \(u_j\), and that one path has strictly smaller valuation than every competing nonzero contribution (with equal monomials first collected) and has nonzero edge coefficients in \(K\).  Then the target coefficient is not identically zero.
\end{lemma}

\begin{proof}
The unique term of lowest valuation cannot be canceled by terms of larger valuation.  Its edge-product coefficient is nonzero.
\end{proof}

The rational-function version is useful when the spectral projectors are written through resolvents.

\begin{lemma}[One-step spectral-gap residue lemma]\label{lem:residue}
Let \(K\) be the function field generated by the previously chosen parameters and old spectral data, and let \(L/K(u)\) be a finite extension on which the relevant simple transport branches \(\vartheta_a,\vartheta_\nu\) are labeled.  Let \(\mathfrak p\) be a prime divisor of the normalization contained in
\[
 \vartheta_\nu-\vartheta_a=0,
\]
and assume this gap has valuation one at \(\mathfrak p\).  Let \(\pi\) be a uniformizer.  Suppose that an already supported scalar curvature coefficient \(S_{ba}\) and a bridge coefficient \(B_{a\nu}[w]\) have nonzero residues at \(\mathfrak p\), while the target coefficient has the form
\[
 \frac{S_{ba}B_{a\nu}[w]}{\pi}+F,
 \qquad v_{\mathfrak p}(F)\ge0.
\]
Then the target curvature coefficient is not identically zero.
\end{lemma}

\begin{proof}
Multiply by \(\pi\) and reduce in the residue field.  The pole term has nonzero residue and the regular part vanishes after multiplication by \(\pi\).
\end{proof}

\begin{lemma}[Ordered residue flag]\label{lem:ordered-residue}
Let \(K_0\subset K_1\subset\cdots\subset K_r\) be successive coefficient fields and let \(\mathfrak p_j\) be prime divisors on the corresponding normalizations in the chosen splitting extensions.  Suppose at each stage that the valuation is trivial on \(K_{j-1}\), the previously propagated coefficient and the chosen bridge coefficient have nonzero residues, and every competing term is regular after equal pole terms have been collected.  Then the curvature support propagates through all \(r\) stages.
\end{lemma}

\begin{proof}
Apply Lemma~\ref{lem:residue} successively.
\end{proof}

\begin{lemma}[Edge-seeded ordered-residue propagation]\label{lem:edge-seeded-residue}
Work in a common finite splitting extension on a branch-separation locus of simple transport eigenlines. Let \(T\) be a spanning tree on a finite set of transport vertices.  Assume that
\begin{enumerate}
\item every tree edge \(E_a-E_\nu\) is already a curvature-support edge,
\[
 P_\nu R_XP_a\not\equiv0,
\]
and is also represented by a nonzero first-order transport bridge;
\item the vertices can be added successively along \(T\) so that, when \(E_\nu\) is attached to an earlier vertex \(E_a\), the bridge variable is new over the coefficient field generated at the preceding stages;
\item for the simple gap \(\vartheta_\nu-\vartheta_a\), the corresponding prime divisor may be chosen with valuation one on the gap and trivial valuation on the preceding coefficient field; the bridge numerator is a unit there;
\item after collecting equal-pole contributions, the residue of the indicated product term is unchanged and the remaining terms, including direct curvature variation, are regular at the selected gap divisor.
\end{enumerate}
Then every curvature block between two distinct vertices of \(T\) is a nonzero algebraic function.  For repeated vertices the same conclusion requires, in addition, that each propagated product of the two block residues be nonzero.
\end{lemma}

\begin{proof}
Start with the first tree edge, which is curvature-supported by hypothesis.  Suppose complete off-diagonal support has been obtained on a connected set \(S\), and attach \(E_\nu\) to \(E_a\in S\).  The edge \(E_a-E_\nu\) itself is already supported.  For \(E_b\in S\setminus\{E_a\}\), the first variation of the target block \(P_bR_XP_\nu\) contains the simple-pole term
\[
 \frac{P_bR_XP_a\,P_a\dot C[w]P_\nu}
 {i(\vartheta_\nu-\vartheta_a)}
\]
The previously propagated scalar coefficient is nonzero in the old coefficient field and is therefore a unit at the chosen divisor. Its product with the bridge residue is nonzero, while the competing terms are regular by hypothesis.  Lemma~\ref{lem:residue} gives \(P_bR_XP_\nu\not\equiv0\).  Repeating this for every \(b\in S\setminus\{a\}\) gives complete off-diagonal support on \(S\cup\{\nu\}\).  Induction proves the assertion.  For a structural cluster the same residue argument applies using the cluster projector and the reduced resolvent, provided the product of the two block residues is nonzero. Two nonzero block residues need not have nonzero product.
\end{proof}

\begin{remark}[Structural clusters]\label{rem:cluster-residue}
If a vertex is a repeated semisimple transport cluster, use its algebraic cluster projector and the reduced resolvent on the complementary spectral subspace.  Structural multiplicities are kept as clusters; only accidental multiplicities are split when a simple-branch calculation requires it.  If a structural cluster splits only after a Schur-compression calculation, the eigenlines of the first nonzero effective Schur operator will be called \emph{effective cluster eigenlines}; they are not new transport eigenspaces at the unperturbed boundary point.
\end{remark}

\subsection*{When the candidate polynomial is not sharp}
The candidate polynomial need not be sharp when some of its packets are curvature-invisible.  The following table records the principal-family instances; the lower-dimensional Hopf rows in Sections~\ref{sec:additional-series} and~\ref{sec:isolated-entries} exhibit the same mechanism directly.

\begin{center}
\begingroup
\small
\setlength{\tabcolsep}{4pt}
\renewcommand{\arraystretch}{1.16}
\begin{tabular}{p{0.27\textwidth}p{0.47\textwidth}p{0.19\textwidth}}
\toprule
family and regime & why the candidate polynomial is not sharp & retained curvature polynomial / degree \\
\midrule
$SO(2n+1)/U(n)$, $n=2$, $t\ne1,2$
& The full candidate polynomial has degree $9$.  Its $E_+$ zero line is $\mathbb RX$, so $R_XX=0$ removes the corresponding zero-to-rotation factor.
& The retained divisor has degree $7=k_{\min}$. \\
\addlinespace
$SO(2n+1)/U(n)$, $t=2$
& The metric is symmetric, so every nonstationary transport packet is curvature-invisible.
& $P_{\min}=\lambda$. \\
\addlinespace
$SU(2n+1)/(U(1)\times Sp(n))$, $n=2$, $t\ne1,2$
& The fixed candidate polynomial has degree $31$, but the structural zero line $v_0$ satisfies $C_+v_0=R_+v_0=0$.  Thus its zero-to-rotation factors do not enter the curvature cyclic module; at $t=4/5,4/3,4$ further support degeneracies occur.
& $k_{\min}=25$ generically; $9,21,21$ at $4/5,4/3,4$. \\
\addlinespace
$SU(2n+1)/(U(1)\times Sp(n))$, $t=2$
& The rank-one endpoint identity leaves only the nonstationary packets generated by $u\otimes u^\flat$; the other transport packets are curvature-invisible.
& $k_{\min}=2\binom{n+1}{2}^{2}+1$. \\
\addlinespace
$SO(4n+1)/SU(2n)$, $n\ge2$, $\tau\ne1,2$
& The unique zero transport line is $\mathbb RX$ and $R_XX=0$.  Hence all zero-to-rotation factors $\lambda^2+\omega_i^2$ are deleted from the candidate polynomial.
& $\deg P^{\mathrm{cand}}=1+2N_n(N_n+1)$, but $k_{\min}=1+2N_n^2$. \\
\addlinespace
$SO(4n+1)/SU(2n)$, $n\ge2$, $\tau=1$
& The geodesic zero line again removes the zero-to-rotation packets.  In rank two the structural $2|s|$ packet is additionally curvature-invisible.
& Equality $2(4n+1)^2+1$ for $n\ge3$ and $161$ for $n=2$; see Theorem~\ref{thm:normal-so4n}. \\
\addlinespace
$SU(2n+1)/Sp(n)$, $t=2$
& The rank-one defect $[C_X,R_X]=-2[C_X,u\otimes u^\flat]$ retains only doubles, sums, and differences of the $S_+$ transport frequencies seen by $u$.
& $k_{\min}=2\binom{n+1}{2}^{2}+1$. \\
\bottomrule
\end{tabular}
\endgroup
\end{center}

Every row in the table exhibits a curvature-support reduction: one or more branches are present in the adapted-subspace spectrum but have zero curvature projection.  In the generic regimes this invisibility is persistent and is not called a collapse.  At a distinguished parameter, we speak of a curvature-support collapse only when support that is present in the nearby generic regime is lost.  This is different from a candidate-spectrum degeneration, which changes the candidate polynomial itself.  After the invisible packets are removed, the family proofs establish saturation of the retained divisor.

\section{\texorpdfstring{The family \(SO(2n+1)/U(n)\)}{The family SO(2n+1)/U(n)}}\label{sec:soodd}

We write the reductive complement in the block matrix model of
$\mathfrak{so}(2n+1)$ as
\[
 \m=\mathfrak v\oplus\mathfrak b,
 \qquad \mathfrak v=\{B\in\mathfrak{so}(2n):BJ=-JB\},
 \quad\mathfrak b=\R^{2n}
\]
where $J$ is the standard complex structure and $(B,x)$ represents the
skew matrix with upper-left block $B$ and last column $(x,0)^T$. Put
$Q=-\frac12\tr$ and $g_t=tQ|_{\mathfrak v}+Q|_{\mathfrak b}$.
The bracket in these coordinates is
\[
 [(B,x),(D,y)]=([B,D]-xy^T+yx^T,By-Dx)
\]
Since $[\mathfrak v,\mathfrak v]\subset\mathfrak u(n)$,
$[\mathfrak v,\mathfrak b]\subset\mathfrak b$ and
$[\mathfrak b,\mathfrak b]\subset\mathfrak{so}(2n)$, the homogeneous
Koszul formula, using the invariance of $Q$, gives
\begin{equation}\label{eq:soodd-koszul}
 \Lambda_{(B,x)}(D,y)=
 \left(\frac12\operatorname{pr}_{\mathfrak v}(-xy^T+yx^T),
 (1-t/2)By-(t/2)Dx\right)
\end{equation}
Here $\operatorname{pr}_{\mathfrak v}H=(H+JHJ)/2$. Indeed the
vertical--vertical connection term vanishes, the horizontal--horizontal
term is half the vertical component of the bracket, and pairing the
mixed terms with a horizontal vector in the Koszul formula gives the
coefficients $1-t/2$ and $-t/2$, respectively.

Identify $\R^{2n}=\R^n\oplus i\R^n$, and use $\kappa$ for complex
conjugation, acting also on $\m\cong(\C^n\oplus\Lambda^2\C^n)_\R$.
Its two real eigenspaces $E_+,E_-$ are identified with
$\mathfrak{so}(n)\oplus\R^n$ by
\[
 (A,x)_+\longleftrightarrow
 \left(\begin{pmatrix}A&0\\0&-A\end{pmatrix},\binom{x}{0}\right),\qquad
 (A,x)_-\longleftrightarrow
 \left(\begin{pmatrix}0&A\\A&0\end{pmatrix},\binom{0}{x}\right)
\]
The identification is the same as
$E_+=\R^n\oplus\Lambda^2\R^n$ and
$E_-=i\R^n\oplus i\Lambda^2\R^n$, with the vertical matrix written first
in the matrix formulas below. Write $q=\lfloor n/2\rfloor$,
$\epsilon_n=n-2q$, and put
\[
 J_2=\begin{pmatrix}0&1\\-1&0\end{pmatrix}
\]
The real normal-form slice is
\[
 \Sigma_{\R}=\left\{(x,A):
 A=\bigoplus_{j=1}^q\rho_jJ_2\oplus0_{\epsilon_n},\quad
 x=\sum_{j=1}^qs_je_{2j-1}+\epsilon_ns_0e_n\right\}\subset E_+
\]
For regular skew-Takagi data the stabilizer of $A$ contains an $SU(2)$
in each two-plane, acting transitively on its unit sphere, and, in odd
dimension, a $U(1)$ on the remaining complex line. Thus the residual
stabilizer puts the vector component in the displayed real form. The
isotropy saturation of the slice is Zariski dense; consequently
Lemma~\ref{lem:slice-genericity} applies.

For $X=(x,A)\in E_+$ choose the isotropy correction
\[
 Z(X)=(t-1)\begin{pmatrix}A&0\\0&A\end{pmatrix}\in\mathfrak u(n)
\]
Equation~\eqref{eq:soodd-koszul} gives $\Lambda_XX=(0,(1-t)Ax)$ in
the plus-sector coordinates, whereas $[Z(X),X]=(0,(t-1)Ax)$.
Hence $C_XX=0$ for $C_X=\Lambda_X+\ad(Z(X))|_\m$, so that
$X+Z(X)$ is a geodesic generator. Both the metric and the chosen
isotropy correction respect $\kappa$. Substituting the two block matrices
into \eqref{eq:soodd-koszul} gives, in the coordinates $(B,y)$ of each
sector,
\begin{equation}\label{eq:soodd-transport-blocks}
 C_X^\pm(B,y)=\left((t-1)[A,B]-\frac14x\wedge y,
 c_\pm(t)Ay-\frac t2Bx\right)
\end{equation}
where $x\wedge y=xy^T-yx^T$ and
\[
 c_+(t)=\frac t2,\qquad c_-(t)=\frac{3t-4}{2}
\]
The vertical component in both sectors follows from the projection
$\operatorname{pr}_{\mathfrak v}$, which contributes a factor $1/2$,
and the horizontal term $By$ in the Koszul formula changes sign in the
minus sector. This explains the difference between the two coefficients
$c_\pm(t)$. In particular the displayed transport model is a polynomial
choice on the slice, not a claim about a globally defined equivariant
geodesic generator.

\subsection{The candidate polynomial}
Since \(\kappa\) is an isometric automorphism and fixes every \(X\in\Sigma_{\R}\), equivariance of the curvature construction gives
\[
 \kappa R_X=R_X\kappa.
\]
Thus both \(C_X\) and \(R_X\) preserve \(E_+\oplus E_-\).  Moreover \(R_X\) is self-adjoint and \(C_X\) is skew-adjoint; consequently \([C_X,S]\) is self-adjoint whenever \(S\) is.  Hence
\[
 \mathcal W:=\Sym(E_+)\oplus\Sym(E_-)
 \subset\operatorname{End}(\m)
\]
is \(D_X=[C_X,\,\cdot\,]\)-invariant, contains \(R_X\), and therefore contains the entire Krylov sequence
\[
 R_X,D_XR_X,D_X^2R_X,\ldots.
\]
This is the reduction from the full commutator spectrum on \(\operatorname{End}(\m)\): all cross terms \(\operatorname{Hom}(E_+,E_-)\oplus\operatorname{Hom}(E_-,E_+)\) are absent from the curvature Krylov module for \(X\in\Sigma_{\R}\).

Put
\[
 r_n=\left\lfloor\frac{n^2}{4}\right\rfloor,\qquad
 \ell_n=\left\lfloor\frac{n+1}{2}\right\rfloor
\]
As shown below, each sector has at most $r_n$ positive rotation
frequencies, counting multiplicities, and its kernel has dimension at
least $\ell_n$. The maximal count with simple nonzero spectrum is the
one required for the nonendpoint induction in ranks $n\ge4$; it will be
proved rather than assumed. On a generic branch-separation locus at a
fixed metric ratio, denote the distinct positive frequencies of
$C_X^\pm$ by $\omega_i^\pm$. The possible positive frequencies of the
commutator on $\Sym(E_\pm)$ are
\[
 \omega_i^\pm,\qquad 2\omega_i^\pm,\qquad
 \omega_i^\pm+\omega_j^\pm,\qquad
 |\omega_i^\pm-\omega_j^\pm|\qquad(i<j)
\]
The first type comes from the zero eigenspace, the second from a rotation
plane, and the last two from distinct rotation planes. Equal expressions
represent the same frequency. If $\mathscr F_{n,t}$ is the set of
distinct positive adjoint-frequency branches in the two sectors, the
generic operator polynomial on the adapted subspace is
\[
 \widehat P^{\mathrm{cand}}_{n,t}(\lambda)
 =\lambda\prod_{\mu\in\mathscr F_{n,t}}(\lambda^2+\mu^2)
\]
The zero eigenvalue occurs because the identity on either sector commutes
with transport.

\begin{proposition}[Adapted subspace for \(SO(2n+1)/U(n)\)]\label{prop:soodd-transport}
For every fixed $t>0$, the generic operator polynomial on the real
normal-form slice belongs to $\R[\Sigma_{\R}][\lambda]$. Denote it by
$P^{\mathrm{cand}}_{n,t}$. Its specialization annihilates $R_X$ for every
$X\in\Sigma_{\R}$, and
\[
 P_{\min}(M,g_t,o)|_{\Sigma_{\R}}\mid P^{\mathrm{cand}}_{n,t}
 \quad\text{in }\R[\Sigma_{\R}][\lambda]
\]
In particular $k_{\min}(M,g_t)\le\deg_\lambda P^{\mathrm{cand}}_{n,t}$.
If a divisor is shown to annihilate the curvature sequence and to have
all its retained frequencies curvature-visible on a generic subset of
the slice, it is the restriction of the global minimal polynomial.
\end{proposition}
\begin{proof}
The polynomial transport matrices \eqref{eq:soodd-transport-blocks}
induce a polynomial matrix for $D_X|_{\mathcal W}$ in a fixed basis of
$\mathcal W$. Its eigenvalues are integral over the polynomial coordinate
ring $\R[\Sigma_{\R}]$, and their distinct generic set is Galois stable,
being the root set of its characteristic polynomial. The integral-descent
lemma gives $P^{\mathrm{cand}}_{n,t}\in\R[\Sigma_{\R}][\lambda]$.
Skew-adjointness gives the displayed square-free product on the
branch-separation locus. Since $R_X$ belongs to $\mathcal W$, this
polynomial annihilates the cyclic sequence there. By the polynomial
curvature-jet identity it annihilates it on the whole slice.

Divide $P^{\mathrm{cand}}_{n,t}$ by the monic restriction of the global
minimal polynomial. The remainder vanishes on the intersection of the
branch-separation locus with $U(o)$, by pointwise cyclic minimality.
This intersection is nonempty by Lemma~\ref{lem:slice-genericity}, so the
remainder vanishes identically. The degree bound follows, and the last
assertion is Corollary~\ref{cor:curv-factor-descent}.
\end{proof}

The divisibility and descent just proved take place in the coordinate ring of the slice.
An invariant polynomial extension of the whole operator product to $\m$
is a separate question, since the chosen real form and hence the adapted
space depend on the tangent vector. It is not needed for the degree
calculation or for identification of the saturated curvature polynomial.

\begin{proposition}[A priori upper bound without rank induction]
\label{prop:soodd-r15-upper}
Put $r_n=\lfloor n^2/4\rfloor$. For every positive metric parameter,
\[
 k_{\min}(SO(2n+1)/U(n),g_t)\le 1+4r_n(r_n+1)
 =\bigl(\lfloor n^2/2\rfloor+1\bigr)^2.
\]
This estimate uses neither additive separation nor a curvature bridge argument.
\end{proposition}
\begin{proof}
On the skew-Takagi slice write $n=2q+\epsilon$, $\epsilon\in\{0,1\}$,
\[
 A=\operatorname{diag}(\rho_1J_2,\ldots,\rho_qJ_2,0_\epsilon),
 \quad x=(u_1,0,\ldots,u_q,0,u_{q+1})^T,
\]
where the last coordinate occurs only when $\epsilon=1$.
Let $S=\operatorname{diag}(1,-1,\ldots,1,-1,1_\epsilon)$.
Then $SAS=-A$ and $Sx=x$. On each real sector, represented by
$(B,y)\in\mathfrak{so}(n)\oplus\mathbb R^n$, the involution
\[
 \mathcal T(B,y)=(SBS,-Sy)
\]
anticommutes with $C_X^\pm$. Indeed this follows term by term from
$[A,B]$, $x\wedge y$, $Ay$ and $Bx$ in the displayed transport formula.
To count their dimensions, $S$ has $p=q+\epsilon_n$ positive and $q$
negative coordinate directions. On $\mathfrak{so}(n)$ the positive
space for conjugation by $S$ has dimension $\binom p2+\binom q2$ and
the negative space has dimension $pq$. On the vector component the
involution is $-S$. Thus the positive dimension of $\mathcal T$ is
$\binom p2+\binom q2+q=q(q+\epsilon_n)=r_n$, while the negative
dimension is $pq+p=r_n+\ell_n$. Thus a sector has at most $r_n$
positive rotation frequencies and a kernel of dimension at least $\ell_n$.
There are at most $r_n$ zero-to-rotation, $r_n$ doubled, and
$2\binom{r_n}{2}$ sum/difference frequencies in its symmetric endomorphisms.
The two sectors therefore contribute at most $2r_n(r_n+1)$ distinct
positive frequencies in total. A single stationary factor gives the stated
bound. Coincident frequencies or invisible packets can only reduce it.
Lemma~\ref{lem:slice-genericity} transfers this bound to the global
minimal-polynomial degree.
\end{proof}

\subsection{Rank induction and sharpness away from the endpoints}
Fix $t>0$, $t\ne1,2$, and $n\ge4$. The rank step $n\mapsto n+2$
preserves the real normal form and the metric ratio. In addition to the
old transport frequencies it produces $n+1$ new positive frequencies
in each sector. We first determine their spectral separation and then
prove that the curvature has a nonzero projection onto each of the
resulting adjoint-frequency spaces.

\subsubsection{Geometry of the rank step}
The standard block inclusion
\[
 M_n:=SO(2n+1)/U(n)
 \hookrightarrow
 M_{n+2}:=SO(2n+5)/U(n+2)
\]
preserves the Tamaru metric ratio.  More precisely, the reference form of the larger orthogonal group restricts to a positive common scalar multiple of the reference form of the smaller group; the same scalar multiplies both isotropy summands.  Thus the induced metric on \(M_n\) is homothetic to the member with the same parameter \(t\).  At the base point there is an orthogonal decomposition
\[
 \m_{n+2}=\m_n\oplus\nu_n,
 \qquad
 [\m_n,\nu_n]_{\m_{n+2}}\subset\nu_n,
\]
and the block subalgebra also gives \([\m_n,\m_n]_{\m_{n+2}}\subset\m_n\).  The homogeneous Koszul formula therefore has no normal component on pairs of vectors tangent to \(\m_n\), so the inclusion is totally geodesic.

A constant homothety does not change the Levi--Civita connection. For
$X=(x,A)$ in the old slice, its extension at zero new coordinates is
$(x\oplus0,A\oplus0)$. The explicit formula for $Z(X)$ extends by
zero, and \eqref{eq:soodd-transport-blocks} intertwines the old and
ambient transport generators in both sectors. As explained after
Lemma~\ref{lem:c0-tg-divisibility}, the orthogonal tangent compression
of each ambient spectral block is therefore the old spectral block.
In particular, a nonzero old curvature block remains nonzero as an
ambient block, even if a normal eigenspace carries the same eigenvalue.
This gives the inherited core at zero new coordinates. In the boundary
model with $A$ extended by a nonzero transverse two-plane, further
persistence of the old blocks must be checked from the block formula
and curvature, as done below. The induction hypotheses are full
separation of the old candidate frequencies and full support of those
frequencies.

\subsubsection{The transverse transport spectrum}
Extend the old data by $A^\sharp=A\oplus\sigma J_2$ and
$x^\sharp=(x,0)$, where $\sigma$ is initially real. In either sector,
\eqref{eq:soodd-transport-blocks} preserves the orthogonal decomposition
into the old space, the new vertical line $\mathfrak{so}(2)$ and the
middle space of cross-block matrices and new horizontal vectors. The
operator on the old space is unchanged, and that on the new vertical
line is zero. The middle space has real dimension $2(n+1)$.
Write \(r=r_n\) and
\[
 s=r_{n+2}-r_n=n+1.
\]
If \(\omega_1,\ldots,\omega_r\) are the inherited positive transport-frequency branches in one real block and \(\eta_1,\ldots,\eta_s\) are the new ones, then the \emph{labeled} adjoint branches involving at least one new transport branch are
\[
 \eta_a,\quad 2\eta_a,
 \qquad
 |\eta_a\pm\omega_i|,
 \qquad
 |\eta_a\pm\eta_b|.
\]
Before any separation statement is made, this labeled list has
\[
 2s+2rs+2\binom{s}{2}=s(2r+s+1)
\]
entries in one block.  Thus \(2s(2r+s+1)\) is the maximal number of new positive adjoint branches in the two blocks.  It becomes an actual increment in the square-free candidate polynomial only after generic separateness has been proved.

For the separation calculation put
\[
 d:=t-1,
 \qquad
 K:=\frac t8,
 \qquad
 \Delta_\delta:=c_\delta-d,
 \qquad \delta\in\{+,-\}.
\]
Thus
\[
 \Delta_+=-\frac{t-2}{2},
 \qquad
 \Delta_-=+\frac{t-2}{2}.
\]
To compute the middle block, complexify the sector and choose a unit
vector $u\in\C^2$ with $J_2u=iu$. A cross-block matrix and a new
horizontal vector of this helicity are represented by
\[
 B=\begin{pmatrix}0&vu^T\\-uv^T&0\end{pmatrix},\qquad
 y=\binom{0}{bu},\qquad (v,b)\in\C^n\oplus\C
\]
Since $u^TJ_2=-iu^T$, the restriction of $C_X^\delta$ to these coordinates
is
\[
 \begin{pmatrix}d(A+i\sigma I)&-x/4\\(t/2)x^T&i c_\delta\sigma\end{pmatrix}
\]
The opposite helicity is its complex conjugate. Let $Ae_j=ia_je_j$ in
an orthonormal complex eigenbasis, $x=\sum_j\zeta_je_j$, and
$q_j=|\zeta_j|^2$. For distinct $a_j$ and nonzero $q_j$, the Schur
complement at an eigenvalue $i\theta$ gives
\begin{equation}\label{eq:soodd-secular}
 \theta-c_\delta\sigma
 -K\sum_{j=1}^n\frac{q_j}{\theta-d(\sigma+a_j)}=0
\end{equation}
Multiplying by the product of the denominators gives the entire monic
middle characteristic polynomial in the signed frequency variable.
At a pole its value is nonzero, since the corresponding $q_j$ is nonzero.
For regular real normal-form data the nonzero $a_j$ occur in opposite
pairs with equal residues $q_j=s_k^2/2$; the possible zero pole has
residue $s_0^2$.

Besides the root \(\theta_0^\delta\) associated with the arrowhead vertex, there is one root \(\theta_j^\delta\) near each pole.  Their asymptotic expansions are
\begin{equation}
 \theta_j^\delta
 =d\sigma+d a_j
 -\frac{Kq_j}{\Delta_\delta}\sigma^{-1}
 +B_j^\delta\sigma^{-2}+O(\sigma^{-3}),
 \label{eq:soodd-theta-j-r4}
\end{equation}
\begin{equation}
 \theta_0^\delta
 =c_\delta\sigma
 +\frac{Kq_0}{\Delta_\delta}\sigma^{-1}
 +O(\sigma^{-2}),
 \qquad q_0=\|x\|^2,
 \label{eq:soodd-theta-zero-r4}
\end{equation}
where
\begin{equation}
 B_j^\delta
 =\frac{Kq_j}{\Delta_\delta^2}
 \left(
 K\sum_{\ell\ne j}\frac{q_\ell}{d(a_j-a_\ell)}-d a_j
 \right).
 \label{eq:soodd-Bj}
\end{equation}
These expansions follow by substituting
$\theta=d\sigma+da_j+u_j\sigma^{-1}+v_j\sigma^{-2}$ in the secular
equation and equating the coefficients of $\sigma$ and $1$; the
remaining root follows from the trace. In particular the root at the
arrowhead vertex is not identically zero even if $c_\delta=0$, since
$Kq_0/\Delta_\delta\ne0$. To distinguish all adjoint gaps, however, we
use the full algebraic continuation rather than a finite asymptotic
comparison.

\subsubsection{Additive separation at a fixed metric ratio}
\label{subsec:soodd-r19}
We now compare the adjoint frequencies for a fixed metric ratio
$t>0$, $t\ne1,2$, and old rank $n\ge4$. Put $m=n+1$,
$d=t-1$, $K=t/8$, and $\Delta=\Delta_+=(2-t)/2$.
All old eigenvalues are held fixed when the new radius $\sigma$ is
continued. A signed label is continued algebraically; it is not reordered
by its numerical magnitude.

\begin{lemma}[Full middle monodromy with the old data fixed]
\label{lem:soodd-r19-monodromy}
For every old rank $n\ge2$, on a nonempty real algebraic open set of old
skew-normal data, the $\sigma$-monodromy of the $m$ roots of
\[
 f(y)=\Delta\sigma,\qquad
 f(y)=y-K\sum_{j=1}^n\frac{q_j}{y-da_j}
\]
is $S_m$. The real constraints $a_{\bar j}=-a_j$ and
$q_{\bar j}=q_j>0$, including the possible zero pole, are retained.
The inherited operators, their eigenvalues and their projectors are
constant in this continuation.
\end{lemma}
\begin{proof}
Choose distinct real poles $p_j=da_j$, paired as required, and write
$Kq_j=\eta^2w_j$ with positive paired $w_j$ and a small real
$\eta\ne0$. Near $p_j$, set $y=p_j+\eta v$. Then
\[
 f(y)=p_j+\eta(v-w_j/v)+O(\eta^2),\qquad
 f'(y)=1+w_j/v^2+O(\eta^2).
\]
There are two simple critical points near every pole, with
$v=\pm i\sqrt{w_j}+O(\eta^2)$ and critical values
\[
 p_j\pm2i\eta\sqrt{w_j}+O(\eta^2).
\]
For sufficiently small $\eta$ all $2n$ critical values are distinct,
also for the zero pole when it occurs. The numerator of $f'$ has degree
$2n$, so these exhaust its critical points. Every pole and infinity is
simple and unramified. The rational map $f:\mathbb P^1\to\mathbb P^1$
has degree $n+1$; its inverse covering is connected. Its monodromy is
therefore transitive and generated by the transpositions at these simple
branch values. A transitive group generated by transpositions is $S_m$
(the transposition graph is connected). Multiplication of the base
coordinate by $\Delta\ne0$ does not change the group.

For completeness, put $P(y)=\prod_j(y-p_j)$ and
\[
 F(y,z)=(y-z)P(y)-K\sum_jq_j\frac{P(y)}{y-p_j}
\]
The numerator and denominator of $f$ are relatively prime since
$F(p_j,z)=-Kq_jP'(p_j)\ne0$. The discriminant $\operatorname{Disc}_y F$
is a polynomial in $z$ of degree $2n$: as $z\to\infty$, one root is
asymptotic to $z$ and the other $n$ tend to the distinct poles, so the
leading coefficient is $\prod_{i<j}(p_i-p_j)^2\ne0$. Its zeros are the
finite branch values. The nonvanishing of its discriminant in $z$ is
therefore an algebraic open condition, and the small-residue
construction above shows that it holds for actual real slice data
(the paired $q_j$ are squares of the real horizontal coordinates,
with the stated factors). This open set can be intersected with the inherited
separation and regularity sets: their complements are proper algebraic
sets. For fixed old data all inherited spectral data are complex
constants, and hence are fixed by the $\sigma$-loops. Extra finitely many values of the base coordinate may be removed without changing the monodromy of the inverse covering.
\end{proof}

The paired poles and residues give $f(-y)=-f(y)$. Moreover
$\Delta_-=-\Delta_+$. Thus the same $m$ roots $y_j$ label the two sectors by
\begin{equation}\label{eq:soodd-r19-reflection}
 \theta_j^+=d\sigma+y_j,\qquad
 \theta_j^-=d\sigma-y_j.
\end{equation}
The same permutation acts on the $y_j$ in both sectors. No independent
permutation of the two sectors is asserted or needed.

\begin{proposition}[Complete boundary collision list]
\label{prop:soodd-r19-boundary}
Assume the inherited adjoint labels, including zero-to-rotation labels,
are pairwise distinct within and across the two sectors. On the
nonempty old-data open set of Lemma~\ref{lem:soodd-r19-monodromy}, the
only nontrivial boundary identities between final-rank signed adjoint
labels, modulo overall sign, are
\[
 \theta_i^+-\theta_j^+
 =-(\theta_i^--\theta_j^-),\qquad i\ne j.
\]
There are exactly $\binom{m}{2}$ such mirror coincidences. This statement
includes the single, doubled, sum, difference and old--new labels; it
is not only a comparison among new differences.
\end{proposition}
\begin{proof}
An equality, up to sign, between two adjoint labels gives a relation with
at most four signed transport occurrences. Using
\eqref{eq:soodd-r19-reflection}, write it as
\[
 \sum_{j=1}^m b_jy_j+a\sigma+B=0,
\]
where $B$ involves only the fixed old roots. Continuing along any middle
transposition and subtracting gives
$(b_i-b_j)(y_i-y_j)=0$. Thus all $b_j$ are equal. At most four of them
have been used and $m\ge5$, so all are zero. This is the precise reason
for starting the two induction chains in ranks four and five; the
trace relation using all $m$ roots cannot occur in a four-term test.

For a single sector, take signed adjoint labels to be the vectors of
coefficients of the old and new signed representatives: one occurrence
with coefficient $\pm1$ (a zero-to-rotation gap), one with coefficient
$\pm2$, or two distinct occurrences with coefficients $\pm1$.
They are considered modulo an overall sign. Vanishing of the new
coefficients forces identical new occurrences in the two labels. If
there are two such occurrences (counting a coefficient $\pm2$ twice),
there are no old ones. If there is just one, the remainder is either a
nonzero old frequency or a difference of two distinct signed old
frequencies. Neither is zero by inherited separation. With no new
occurrences the hypothesis applies directly. In particular a new label
cannot be identically zero or equal to an inherited label.

For a cross-sector comparison write its new coefficients as
$\alpha_j$ on the plus side and $\beta_j$ on the minus side. Each side
uses at most two signed transport occurrences. The preceding argument
gives $\beta_j=-\alpha_j$. The remaining radius coefficient is
$2d\sum_j\alpha_j$, which must vanish since $d\ne0$ and the old roots
are constant in $\sigma$. If a new term is present, the only possibility
with at most two occurrences on each side is one coefficient $+1$
and one coefficient $-1$. Both endpoints have then been used and there
is no old term. This is exactly the displayed mirror difference.
If no new term is present, the inherited cross-sector separation
applies. Coefficients $2$ are included in this occurrence count, so
doubled frequencies are not omitted. Squared-frequency equalities
reduce to one of the two signed equalities in a function field.
\end{proof}

\begin{lemma}[A full quadratic mirror splitter in a fixed invariant core]
\label{lem:soodd-r19-splitter}
There is a rank-independent nonidentity witness for a mirror pair at
every fixed $t>0$, $t\ne1,2$. In the core
\[
 A^\sharp=aJ_2\oplus\sigma J_2,
 \qquad x^\sharp=(0,0,\varepsilon,0)^T,
\]
let $h_e^\delta(\varepsilon)$, $e\in\{+1,-1\}$, denote the simple
signed frequency issuing from $d(\sigma+ea)$. Its complete second
coefficient is
\begin{equation}\label{eq:soodd-r19-second}
 [\varepsilon^2]h_e^\delta
 =\frac{t}{16\{d\sigma+(d-c_\delta)ea\}}.
\end{equation}
Consequently the two oriented mirror differences satisfy
\begin{equation}\label{eq:soodd-r19-split}
 \boxed{
 [\varepsilon^2]
 \bigl(h_+^+-h_-^+-h_+^-+h_-^-\bigr)
 =\frac{ta(t-2)}
 {2\{a^2(t-2)^2-4\sigma^2(t-1)^2\}}.}
\end{equation}
This is nonzero for generic real $a,\sigma$ at every fixed allowed $t$.
\end{lemma}
\begin{proof}
Let $v_e\in\C^2$ and $u_s\in\C^2$ be unit eigenvectors of $J_2$ with
eigenvalues $ie$ and $is$ ($e,s=\pm1$), in the old and transverse
planes respectively. For a fixed $e$, consider the two cross-block
matrices with upper-right block $v_eu_s^T$, together with the old
horizontal vector $v_e$. At $x^\sharp=(0,0,\varepsilon,0)^T$ their
complex span is invariant by \eqref{eq:soodd-transport-blocks}. The
signed frequencies of the uncoupled vectors are
\[
 h_s=d(ea+s\sigma),\qquad h_0=c_\delta ea
\]
If $w=(1,0)^T$ is the real transverse control, then
$|u_s^*w|^2=1/2$. The two off-diagonal maps in $C_X$ are
$y\mapsto y(\varepsilon w)^T/4$ and
$B\mapsto-(t/2)B(\varepsilon w)$, so in $-iC_X$ the product of their
coefficients for each channel equals $t\varepsilon^2/16$. Consequently
the full characteristic polynomial on this invariant three-space is
\[
 (\theta-h_+)(\theta-h_-)(\theta-h_0)
 -\frac{t\varepsilon^2}{16}\bigl((\theta-h_+)+(\theta-h_-)\bigr)
\]
At the simple root $h_+=d(\sigma+ea)$, implicit differentiation in
$\varepsilon^2$ gives
\[
 [\varepsilon^2]h_e^\delta=\frac{t}{16(h_+-h_0)}
\]
This is \eqref{eq:soodd-r19-second}. The coefficient accounts for the
whole second-order variation: the other cross-block vector is in the
same invariant space, not a discarded complementary channel. Taking
the indicated four coefficients and using $c_++c_-=2d$ gives
\eqref{eq:soodd-r19-split}.

The same core is invariant in every larger sector when the other
horizontal coordinates are zero. At the seed $x^\sharp=0$, the full
vertical signed frequencies are $d(a_i+a_j)$, $i<j$, for the signed
radii of $A^\sharp$ (including a possible zero radius); the horizontal
ones are $c_\delta a_i$. The selected frequencies $d(\sigma\pm a)$
involve two independent radii. For generic radii they are nonzero and
occur only once, since $d\ne0$; all other equalities with these values
are proper linear equations in the radii. Thus the selected eigenvalues
are simple in the full sector. No rank-dependent central normalization is involved.
The zero old horizontal vector is used only to prove nonidentity of
the splitter. At a chosen simple seed it persists under small generic
nonzero old horizontal perturbations. It is not used as the regular
old induction datum.

As independent checks, implicit differentiation of the entire
$10\times10$ characteristic determinant gives exactly
\eqref{eq:soodd-r19-second}. The difference of squared gaps has coefficient
\[
 \frac{2ta^2(t-1)(t-2)}
 {a^2(t-2)^2-4\sigma^2(t-1)^2},
\]
so the conclusion is a genuine splitting of adjoint-frequency
magnitudes, not merely an orientation change. All selected-gap and
resolvent denominators are avoided by generic $a,\sigma$. The
endpoints $t=1,2$ are not admitted.
\end{proof}

\begin{theorem}[Uniform additive separation in the rank step]
\label{thm:soodd-r19-separation}
Fix $n\ge4$ and $t>0$, $t\ne1,2$. If the rank-$n$ model has its full
generic separated candidate spectrum, then so does rank $n+2$.
In particular every labelled adjoint frequency is separated
from all other new and inherited frequencies, within each sector and
across sectors, on a nonempty generic real tangent set.
\end{theorem}
\begin{proof}
Choose generic radii and a seed radius $\sigma_0$ as in
Lemma~\ref{lem:soodd-r19-splitter}. The simple selected branches are
analytic in the old horizontal coordinates near zero and in the
transverse control near zero. At zero old horizontal coordinates the
plus roots tending to $d(\sigma_0+a)$ and $d(\sigma_0-a)$ correspond,
under the reflection, to the minus roots tending to
$d(\sigma_0-a)$ and $d(\sigma_0+a)$, respectively. Thus the nonzero
coefficient in \eqref{eq:soodd-r19-split} splits precisely one of the
mirror identities after the old horizontal coordinates have been
made small and nonzero. The analytic nonvanishing condition gives a
Euclidean open neighborhood. Intersect it with the inherited good set
and the algebraic monodromy set, which are both dense. Fix old data in
this intersection. This produces a nonzero mirror coefficient at fixed
old data, with all hypotheses of the monodromy lemma satisfied.

By Proposition~\ref{prop:soodd-r19-boundary}, every nonmirror
comparison is already a nonidentity at $\varepsilon=0$. For mirror
comparisons, the full quadratic coefficient is algebraic on the
simple middle splitting cover. The simultaneous $S_m$ action in
\eqref{eq:soodd-r19-reflection} is transitive on ordered pairs of
 distinct labels. It carries the nonzero coefficient of one pair to
that of every pair, while keeping all old data and the transverse real control
$\varepsilon e_{n+1}$ fixed. Thus none of the mirror splitting coefficients
is identically zero. This uses pair transitivity, not merely the
irreducibility statement needed for the old--new visibility argument.

There are finitely many comparisons. The norm of each nonzero
algebraic comparison or splitting coefficient to $\C(\sigma)$ is a
nonzero rational function; exclude its finitely many zeros and poles,
as well as transport collisions and denominators. Choose a real
$\sigma$ in the remaining open set and then a sufficiently small
nonzero real $\varepsilon$. Every already distinct gap remains
distinct, and every mirror collision is split. Products over algebraic
conjugates give the equivalent nonempty Zariski-open assertion.
The sector kernel lower bound and the inherited transport-root count
exclude additional branches not included in this list. Visibility is
not used to prove the separation.
\end{proof}

\begin{remark}[Exact checks of the separation formulas]
Exact checks of the formulas above include four
square-free covering discriminants, nine exhaustive boundary catalogues,
both sector characteristic polynomials in sixteen regular geometries, and
seventy-two independent integer determinant interpolations.  Curvature
visibility and the two parity bases enter separately in the degree
corollary below.  The normal metric, the symmetric endpoint, and the
special low ranks $n=2,3$ are treated in separate arguments.
\end{remark}

No total order on the spectral roots is used here.  What is needed is a consistent \emph{labeling, including signs}, in a finite splitting extension on a connected simple-spectrum component.  If \(\xi_\alpha,\xi_\beta\) are two signed new transport branches, then the target adjoint branch is the signed difference
\[
 \xi_\alpha-\xi_\beta.
\]
Thus
\[
 (+\eta_\alpha)-(-\eta_\alpha)=2\eta_\alpha,
 \qquad
 (+\eta_\alpha)-(+\eta_\beta)=\eta_\alpha-\eta_\beta,
 \qquad
 (+\eta_\alpha)-(-\eta_\beta)=\eta_\alpha+\eta_\beta,
\]
while pairing \(\pm\eta_\alpha\) with \(\pm\omega_i\) gives the old--new sum and difference branches.  The labeling identifies the adjoint branch, and hence the packet, being discussed; it is not part of the symmetric definition of \(P^{\mathrm{cand}}\).

By Theorem~\ref{thm:soodd-r19-separation}, all final-rank adjoint branches are generically distinct under the separated lower-rank hypothesis. The two blocks in rank \(n+2\) therefore contribute the candidate-polynomial-degree increment
\[
 d_{n+2}^{\mathrm{cand}}-d_n^{\mathrm{cand}}
 =4s(2r+s+1).
\]
Since \(r_{n+2}=r_n+s\), this is exactly the difference of
\[
 1+4r_n(r_n+1)
 \quad\text{and}\quad
 1+4r_{n+2}(r_{n+2}+1).
\]
Thus the separated nonendpoint candidate polynomial has
\[
 \boxed{
 d_n^{\mathrm{cand}}
 =1+4r_n(r_n+1)
 =(2r_n+1)^2
 =\left(\left\lfloor\frac{n^2}{2}\right\rfloor+1\right)^2.}
\]

\subsubsection{Curvature pairings in the enlarged space}
The separation argument determines the candidate spectrum. To identify
its curvature-supported factor, we compare the old spectral subspaces
with the two helicities of the middle space and the enlarged kernel.
The Jacobi operator has to be evaluated in the moving spectral
subspaces, rather than in the fixed coordinates of the boundary.
Indeed the first variation in a new horizontal direction $w$ is
\[
 \dot C_0^\delta[w](B,y)=
 \left(-\frac14 w\wedge y,-\frac t2Bw\right)
\]
For two new signed branches and an old spectral subspace $E_a$, a mixed
variation of the curvature projection contains a term proportional to
\begin{equation}\label{eq:soodd-two-edge-word}
 P_{\xi_\alpha}\dot C_0[w_\alpha]P_a\,
 R_{X_0}\,
 P_a\dot C_0[w_\beta]P_{\xi_\beta}
\end{equation}
with spectral-gap denominators. It is only one contribution to the full
coefficient. Terms with the same control monomial have the same
valuation regardless of the weights of the independent controls. The
following example shows why we compute complete curvature pairings.

\begin{example}[A genuine mixed cancellation in the SO-odd geometry]
\label{ex:soodd-r15-cancel}
The presence of the word~\eqref{eq:soodd-two-edge-word} does not by itself
isolate the full mixed coefficient. In the actual rank-four geometry take
\[
 t=\frac32,\quad A=\frac72J_2\oplus45J_2,\quad x=(8,0,u,v)^T.
\]
In the plus sector choose boundary eigenvectors with bilinear eigenvalues
$-139i/4$ and $81i/4$, in the fixed-coordinate gauge used by the certificate.
The coefficient of $uv$ in their full curvature pairing has nine terms:
\[
 0,\ -\frac{9767i}{49762},\ \frac{9767i}{49762},\
 -\frac{21248i}{45063},\ \frac{21248i}{45063},\
 -\frac{297i}{4780016},\ \frac{297i}{4780016},\ 0,\ 0.
\]
Their sum is zero. The zeroth pairing is $-29895/8$, and both first
variations vanish: this selected target is already visible at the boundary.
Thus the computation diagnoses coefficient collection, not a missing-packet
counterexample. Nevertheless two selected old-core contributions are
\[
 -\frac{1721i(1251-85\sqrt{1209})}{3852692896},\qquad
 -\frac{1721i(1251+85\sqrt{1209})}{3852692896},
\]
and both are nonzero. The nine terms are the direct mixed curvature
variation, four first-variation terms, two products of first eigenvector
variations, and two second-eigenvector terms. Terms sharing the monomial
$uv$ retain the same weight under every choice of valuations for $u,v$.
The complete coefficient is obtained by symbolic expansion of the
Nomizu formula. Thus a nonzero summand of a mixed coefficient is not
sufficient to prove its nonvanishing, even though in this example the
zeroth-order curvature pairing is already nonzero.
\end{example}

\subsubsection{Boundary curvature and the same-helicity pairings}
\label{subsec:soodd-r16}
We first calculate the curvature operator in the two real sectors of
Section~\ref{sec:soodd}. Write $\epsilon_+=1$, $\epsilon_-=-1$, and
$U=\|x\|^2$.

\begin{proposition}[The sector Jacobi operators]\label{prop:soodd-sector-jacobi}
In the coordinates $(B,y)$ on $E_\delta$ used in
\eqref{eq:soodd-transport-blocks}, the vertical and horizontal
components of $R_X(B,y)$, for $X=(x,A)$ in the real sector, are
\begin{align}
 R_X^\delta(B,y)_{\mathfrak v}={}&-BA^2-A^2B+2\epsilon_\delta ABA
 -\frac t8 x\wedge(Bx)\notag\\
 &+\frac{3-t}{4}(Ax)\wedge y
 +\frac{\epsilon_\delta(6-t)}8x\wedge(Ay),\label{eq:soodd-sector-jacobi-v}\\
 R_X^\delta(B,y)_{\mathfrak b}={}&\frac{t(t-3)}2 BAx
 +\frac{\epsilon_\delta t(6-t)}4 ABx-\frac{t^2}4 A^2y\notag\\
 &+\frac{8-3t}8 U y+\frac{3t-4-4\epsilon_\delta}8x(x^Ty)
 \label{eq:soodd-sector-jacobi-b}
\end{align}
\end{proposition}
\begin{proof}
Use ambient real matrices $X=(B,x)$ and $Y=(D,y)$ temporarily, and
write $F(u,v)=-u\wedge v$, with projections $F_{\mathfrak v}$ and
$F_{\mathfrak u(n)}$ onto the vertical and isotropy summands. Since the
Jacobi operator is $R(Y,X)X$, the Nomizu formula in the convention of
\eqref{eq:soodd-koszul} is
\[
 R_XY=\Lambda_Y\Lambda_XX-\Lambda_X\Lambda_YX
 -\Lambda_{[Y,X]_{\m}}X-[[Y,X]_{\mathfrak u(n)},X]
\]
In particular $\Lambda_XX=(0,(1-t)Bx)$ and
$[Y,X]_{\mathfrak u(n)}=[D,B]-F_{\mathfrak u(n)}(x,y)$.
Substitution of \eqref{eq:soodd-koszul}, with the same bracket convention,
gives the ambient components
\begin{align*}
 (R_XY)_{\mathfrak v}={}&-[[D,B],B]+[F_{\mathfrak u(n)}(x,y),B]
 +\frac{1-t}{2}F_{\mathfrak v}(y,Bx)\\
 &+\frac t4F_{\mathfrak v}(x,Dx)-\frac{2-t}{4}F_{\mathfrak v}(x,By),\\
 (R_XY)_{\mathfrak b}={}&\frac{t(t-3)}2 DBx+\frac{t(6-t)}4 BDx
 -\frac{t^2}4 B^2y\\
 &+\left(1-\frac{3t}4\right)F_{\mathfrak v}(x,y)x
 +F_{\mathfrak u(n)}(x,y)x
\end{align*}
Pass to the real-sector coordinates, now writing $A$ for the vertical
component of $X$ and $B$ for that of $Y$. The first term in the vertical
component becomes $-BA^2-A^2B+2\epsilon_\delta ABA$. The projection
$F_{\mathfrak v}(x,y)$ is represented by $-x\wedge y/2$, and the
isotropy commutator is represented by
\[
 \frac12\bigl((Ax)\wedge y+\epsilon_\delta x\wedge(Ay)\bigr)
\]
On the horizontal component the two projected brackets applied to $x$
are $(Uy-x(x^Ty))/2$ and $(Uy-\epsilon_\delta x(x^Ty))/2$, respectively.
These identities follow from the two real block matrices defining the
sectors. Collecting the terms gives
\eqref{eq:soodd-sector-jacobi-v}--\eqref{eq:soodd-sector-jacobi-b}.
\end{proof}

\begin{proposition}[Exact inheritance and transport enlargement]
\label{prop:soodd-r16-enlargement}
Fix $t>0$, $t\notin\{1,2\}$, and use the trace normalization of the
SO-odd matrix model. At
\[
 A^\sharp=A\oplus\sigma J_2,\qquad x^\sharp=(x,0),
\]
the old subspace is invariant under both $C_{X^\sharp}$ and
$R_{X^\sharp}$, and their restrictions are exactly $C_X$ and $R_X$.
In each sector the complementary decomposition consists of a real
middle block of dimension $2(n+1)$ and a line $Z_\delta$ on which
\[
 C_{X^\sharp}Z_\delta=0,\qquad
 R_{X^\sharp}Z_+=0,\qquad
 R_{X^\sharp}Z_-=4\sigma^2Z_-.
\]
If the old nonzero transport spectrum is simple and has its expected
nullity, generic old data and sufficiently large $\sigma$ give precisely
$n+1$ new positive transport frequencies per sector. The old nullity
increases by one. This is a transport assertion, not an assertion that
all adjoint-frequency expressions are different.
\end{proposition}
\begin{proof}
The transport restriction is the block decomposition already used
for the secular equation. For the curvature, use
\eqref{eq:soodd-sector-jacobi-v}--\eqref{eq:soodd-sector-jacobi-b} with
$A=A^\sharp$, $x=x^\sharp$. On old tangent matrices all terms are old
and coincide with the intrinsic formula. This proves inheritance at
nonzero $\sigma$, not only for tangent geodesics of the smaller space.
For the new vertical line, $Bx=0$ and $y=0$; the only remaining term is
$-BA^{\sharp2}-A^{\sharp2}B+2\epsilon_\delta A^\sharp BA^\sharp$.
With $B$ proportional to the new $J_2$ this is
$2(1-\epsilon_\delta)\sigma^2B$. Thus $R$ has the stated zero and
$4\sigma^2$ restrictions. Self-adjointness then makes their orthogonal
complement invariant as well.

Choose a unit complex eigenvector of $J_2$ with eigenvalue $i$ and put
$\widehat A=-iA$, $d=t-1$, $K=t/8$. The positive-helicity middle
block of $-iC$ is the weighted Hermitian arrowhead matrix
\[
 H_\delta=
 \begin{pmatrix}
 d(\widehat A+\sigma I)&ix/4\\
 -itx^*/2&c_\delta\sigma
 \end{pmatrix},\qquad
 G_{\rm mid}=\operatorname{diag}(2tI_n,1).
\]
Writing $\widehat A e_j=a_je_j$, $x=\sum_j\zeta_je_j$ and
$q_j=|\zeta_j|^2$, its secular equation is
\[
 F_\delta(\theta)=\theta-c_\delta\sigma
  -K\sum_j\frac{q_j}{\theta-d(\sigma+a_j)}=0.
\]
For real distinct poles and $q_j>0$, $F'_\delta(\theta)>0$ away
from its poles, and the $n+1$ roots are simple and interlace the poles.
The opposite helicity contributes their negatives.
The expansions \eqref{eq:soodd-theta-j-r4} and
\eqref{eq:soodd-theta-zero-r4} show separation from the bounded old
nonzero roots for sufficiently large $\sigma$. At $t=4/3$ the minus
$H$-root is $-\|x\|^2/(2\sigma)+O(\sigma^{-2})$, not an additional
persistent zero root. The potentially vanishing slopes of $J_j+H$
at $t=2/3$ or $6/5$ leave the constant term $da_j$. If $a_j=0$
in odd dimension, the next coefficient is
$K(\|x\|^2-q_j)/(\Delta_\delta\sigma)\ne0$.
The sums of two $J$-roots have leading term $2d\sigma$.
Thus no new pair is persistently opposite and no new root is
persistently zero. This proves the asserted transport count.
\end{proof}

\begin{proposition}[The complete middle-block curvature matrix]
\label{prop:soodd-r16-middle}
Put $U=\|x\|^2$ and $\epsilon_+=1$, $\epsilon_-=-1$. In the
helicity coordinates of Proposition~\ref{prop:soodd-r16-enlargement},
the full Jacobi operator on the middle block is
\[
 R_{\delta,\rm mid}=
 \begin{pmatrix} D_\delta&i b_\delta\\-2it b_\delta^*&r_0\end{pmatrix},
\]
where
\[
 D_\delta=\sigma^2I+\widehat A^2+2\epsilon_\delta\sigma\widehat A+Kxx^*,
 \qquad r_0=t^2\sigma^2/4+(8-3t)U/8,
\]
\[
 b_\delta=\bigl((3-t)\widehat A/4+
  \epsilon_\delta(6-t)\sigma I/8\bigr)x.
\]
For distinct arrowhead roots $h,k$, normalize their eigenvectors to
have last coordinate one. Their full Hermitian curvature pairing in
the plus sector is
\[
\begin{split}
 \mathcal Q_+(h,k)=\frac{t-2}{8(t-1)^2}
 \bigl[&-(t-2)^2U+8(2-t)(h^2+k^2)+8t hk\\
  &+4t(t-2)\sigma(h+k)\bigr].
\end{split}
\]
The minus pairing satisfies the exact polynomial identity
\[
 \mathcal Q_-(h,k)=
 \mathcal Q_+\bigl(2(t-1)\sigma-h,\,2(t-1)\sigma-k\bigr).
\]
\end{proposition}
\begin{proof}
In the helicity coordinates of the transverse transport calculation,
write the upper-right block of a tangent matrix as $vu^T$ and the
horizontal vector as $bu$, with $J_2u=iu$ and $\|u\|=1$. Put
$\widehat A=-iA$. The first three terms of
\eqref{eq:soodd-sector-jacobi-v} act on $v$ by
$\widehat A^2+\sigma^2 I+2\epsilon_\delta\sigma\widehat A$.
Since $Bx^\sharp$ has transverse component $-uv^Tx$, the fourth term
contributes $Kxx^*v$. The two vertical terms involving $y$ contribute
$i b_\delta b$. The horizontal terms involving $y$ in
\eqref{eq:soodd-sector-jacobi-b} contribute $r_0 b$, since $x^Ty=0$;
the remaining horizontal terms give $-2it b_\delta^*v$. Equivalently,
the latter block is determined by self-adjointness for
$G_{\rm mid}=\diag(2tI_n,1)$. This yields the displayed matrix.

For the pairing put $d=t-1$, $v_j(h)=h-d(\sigma+a_j)$ and
\[
 S(h)=\sum_j\frac{q_j}{v_j(h)},\qquad
 T_l=\sum_j\frac{a_j^lq_j}{v_j(h)v_j(k)}\quad(l=0,1,2),\qquad
 L(h)=\sum_j\frac{a_jq_j}{v_j(h)}
\]
With horizontal coordinate equal to one, the eigenvector is
$v(h)=(i\zeta_j/(4v_j(h)))_{j=1}^n\oplus1$. For distinct real roots,
the secular equation and the identity
$d a_j=h-d\sigma-v_j(h)$ give
\begin{align*}
 KS(h)&=h-c_\delta\sigma, & T_0&=-1/K,\\
 dL(h)&=(h-d\sigma)S(h)-U,&
 dT_1&=(h-d\sigma)T_0-S(k),\\
 d^2T_2&=(h-d\sigma)^2T_0-(h+k-2d\sigma)S(k)+U
\end{align*}
Here the expression for $T_0$ follows by subtracting the secular
equations at $h$ and $k$. The complete Hermitian pairing, including both
off-diagonal curvature terms, is
\begin{align*}
 \mathcal Q_\delta(h,k)={}&
 K\bigl(\sigma^2T_0+T_2+2\epsilon_\delta\sigma T_1+K S(h)S(k)\bigr)\\
 &+\frac t2\left(\frac{3-t}{4}(L(h)+L(k))
 +\frac{\epsilon_\delta(6-t)\sigma}{8}(S(h)+S(k))\right)+r_0
\end{align*}
Eliminating the sums by the preceding identities gives the stated
quadratic polynomial $\mathcal Q_+$. For the minus sector, substitution
of $c_-=2d-c_+$ and $\epsilon_-=-1$ gives the reflected expression.
\end{proof}

\begin{theorem}[Uniform visibility of same-helicity new--new packets]
\label{thm:soodd-r16-samehelicity}
For every $n\ge2$ and each fixed $t>0$, $t\notin\{1,2\}$, all
pairings between distinct same-helicity middle-block eigenlines are
nonzero on a nonempty generic real boundary set. Their nonvanishing
persists under a generic sufficiently small new horizontal perturbation.
This proves visibility of the corresponding difference packets in both
sectors; it does not prove visibility of the opposite-helicity sums,
doubles or all zero-to-rotation packets.
\end{theorem}
\begin{proof}
Use the labels $J_j,H$ from the arrowhead expansions. First evaluate
the plus-sector pairing; the minus-sector formula is obtained by
reflection, which exchanges opposite poles and preserves the arrowhead
label. In either sector,
\[
 \mathcal Q_\delta(J_j,J_k)
 =\frac{(t-2)(3t-4)}{t-1}\sigma^2+O(\sigma),\qquad
 \mathcal Q_\delta(J_j,H)=2(t-2)\sigma^2+O(\sigma).
\]
Thus only the first expression at $t=4/3$ needs a further calculation.
In the plus sector it has leading term
$-8(a_j+a_k)\sigma/9$ when $a_j+a_k\ne0$; the minus sector has the
opposite sign. For an antipodal pair, put $a_k=-a_j$ and $q_k=q_j$. Inserting
$h=d\sigma+da_j-Kq_j/(\Delta_+\sigma)+O(\sigma^{-2})$
and the analogous expression for $k$ in the plus-sector quadratic
pairing, the $\sigma^2$ and $\sigma$ terms vanish at $t=4/3$. The
constant term in both sectors is
\[
 \left(\frac32-\frac53+\frac12\right)U+\frac83 q_j
 =\frac{U+8q_j}{3}>0.
\]
This closes every pair at the special parameter as well. There are
finitely many pairs, so their nonempty open conditions can be satisfied
simultaneously. The middle eigenlines are simple in the full sector for sufficiently
large generic $\sigma$: the secular asymptotics in the proof of
Proposition~\ref{prop:soodd-r16-enlargement} separate them from one
another, from their negatives, and from the fixed old spectrum.
Their spectral projections therefore vary analytically with a small
transverse horizontal control, and a nonzero boundary pairing persists.
The argument does not require separation of the two sectors' difference
labels at the boundary.
\end{proof}

\begin{remark}[Old--new leading terms and remaining targets]
\label{rem:soodd-r16-remaining}
For a nonzero old eigenvector $(B,y)$ and a new pole branch $J_j$,
the leading $U$-coordinate of the direct first curvature variation is
$-i\sigma(3-t)y_j/4$, after factoring the control's helicity projection.
The motion of the old eigenvector contributes $i\sigma y_j/(4(t-1))$.
Their \emph{complete} sum is
\[
 \frac{i(t-2)^2}{4(t-1)}\sigma y_j.
\]
The motion of the new eigenvector has lower order here. This supplies
support when the specified old horizontal component is nonzero, but
neither the induction hypothesis nor graph connectedness alone verifies
that condition for every target. The separate complete calculation and
fixed-old-data irreducibility argument in Section~\ref{subsec:soodd-r18}
discharge the arrowhead-vertex and stationary-to-new targets. Its
unnormalized helicity convention includes the real-control projection factor $1/2$. The opposite-helicity new--new pairings
vanish at the unperturbed boundary by the new-plane circle symmetry;
their visibility is proved separately in Theorem~\ref{thm:soodd-r17-opposite},
not inferred from Theorem~\ref{thm:soodd-r16-samehelicity}.

A supplementary new rank-six certificate proves $k_{\min}=361$ at
$t=11/7$. It checks 180 positive frequency labels, all 16110 pairwise
comparisons, and two independent maximal-minor eliminations. This is a
fixed-metric diagnostic, not the uniform rank step.
\end{remark}

\subsubsection{Opposite-helicity new--new pairings: the complete quadratic term}
\label{subsec:soodd-r17}
The same-helicity calculation detects the differences of middle
frequencies. Opposite helicities give their sums, including the doubled
frequencies. The corresponding curvature pairings vanish at the
circle-symmetric boundary, so we compute their first nonzero transverse
variation. The metric ratio remains fixed.

\begin{lemma}[A complete quadratic support tensor]\label{lem:soodd-r17-tensor}
At a regular boundary point decompose one real sector, after complexification,
as $E\oplus M_+\oplus M_-$. Here $E$ contains the entire old sector and
$Z_\delta$, while $M_\pm$ are the two new-plane helicity spaces.
For $x^\sharp=(x,\varepsilon e_1)$ write
\[
 C=C_0+\varepsilon L,\qquad
 R=R_0+\varepsilon R_1+\varepsilon^2R_2
\]
Suppose the three indicated transport blocks have mutually disjoint spectra
and the middle spectra are simple. Choose the metric-skew matrix $S_1$ with
zero diagonal blocks satisfying $[C_0,S_1]=-L$. Put
\[
 K_2=\tfrac12[L,S_1],\qquad
 [C_0,S_2]_{-+}=-(K_2)_{-+}
\]
where $S_2$ has only its two opposite-helicity blocks and is metric-skew.
The complete quadratic opposite-helicity coefficient is the block of
\[
 \boxed{\mathcal B_2=R_2+[R_1,S_1]
  +\tfrac12[[R_0,S_1],S_1]+[R_0,S_2]}
\]
Choose a frame $W_+$ for $M_+$ and $W_-=\overline{W_+}$ for $M_-$.
Let $G$ be the real metric matrix and let $G_{+-}=W_+^TGW_-$
be the cross Gram matrix for its complex bilinear extension. In these
coordinates, put $Q_2=G_{+-}(\mathcal B_2)_{-+}$. This matrix is symmetric.
If $v_i,v_j$ are coordinate eigenvectors of $C_+=C_0|_{M_+}$, the
coefficient of $\varepsilon^2$ in their complex bilinear curvature
pairing, corresponding to a sum of signed frequencies, is $v_i^TQ_2v_j$.
\end{lemma}
\begin{proof}
At the boundary the rotation group of the new plane acts with weights
$0,1,-1$ on $E,M_+,M_-$, respectively. The operators $C_0,R_0$ have
weight zero. The linear variations $L,R_1$, being linear in a vector of
that plane, can have only blocks between $E$ and the middle spaces.
In particular $L$ has zero diagonal blocks. For a block from $V_b$ to
$V_a$ the equation for $S_1$ is the Sylvester equation
\[
 C_a(S_1)_{ab}-(S_1)_{ab}C_b=-L_{ab}
\]
Disjointness of the spectra makes this map invertible; no simplicity
of the old spectrum is needed. Taking the negative metric transpose
preserves the equation and the off-diagonal block space. Uniqueness
therefore makes $S_1$ metric-skew. The same reasoning gives $S_2$ on the
two opposite-helicity blocks. In fact $K_2$ preserves $E$ and
$M_+\oplus M_-$, so these are its only possibly nonzero off-diagonal
blocks relative to the three summands.

Set $T=\exp(\varepsilon S_1+\varepsilon^2S_2)$. Expanding the conjugation
in the direction $T^{-1}CT$ gives
\begin{align*}
 T^{-1}CT={}&C_0+\varepsilon(L+[C_0,S_1])\\
 &+\varepsilon^2\bigl([C_0,S_2]+[L,S_1]
             +\tfrac12[[C_0,S_1],S_1]\bigr)+O(\varepsilon^3)\\
 ={}&C_0+\varepsilon^2(K_2+[C_0,S_2])+O(\varepsilon^3)
\end{align*}
Thus the three blocks are separated through order two. Similarly
\[
 T^{-1}RT=R_0+\varepsilon(R_1+[R_0,S_1])
            +\varepsilon^2\mathcal B_2+O(\varepsilon^3)
\]
The order-one term has only $E$--middle blocks. The bilinear metric
pairs $M_+$ with $M_-$ and vanishes on $M_+\times M_+$. Consequently the
curvature pairing on two vectors in $M_+$ starts in order two. Changes
of eigenvectors inside $M_+$ in orders one or two cannot contribute to
this coefficient; components in the other two blocks are $O(\varepsilon^3)$
by spectral separation. Since $T$ is metric-orthogonal, the coefficient
in the original moving eigenvectors is $v_i^TQ_2v_j$. Self-adjointness
of $\mathcal B_2$ for the complex bilinear metric gives $Q_2^T=Q_2$.
At a real point this bilinear pairing is the same, after conjugating one
eigenvector, as the Hermitian pairing between opposite helicities.
The bilinear formulation also extends algebraically to complex data.
For a real transverse control $(u,v)$ the rotation action forces the
quadratic coefficient to be a multiple of $(u+iv)^2$ in the convention
$J_2(1,i)^T=i(1,i)^T$. Thus a vanishing quadratic coefficient cannot be
made nonzero at fixed boundary data merely by rotating the transverse
control.
\end{proof}

\begin{lemma}[Permutation of the middle eigenlines at fixed metric]
\label{lem:soodd-r17-monodromy}
For every old rank $n\ge2$ and fixed $t>0$, $t\ne1,2$, analytic continuation
in the complexified boundary variables induces $S_{n+1}$ on the $n+1$
eigenlines in each of the two positive-helicity middle blocks. The conjugate
helicity labels undergo the matching permutation. The action can be performed
on the open set on which the coefficient in Lemma~\ref{lem:soodd-r17-tensor}
is defined.
\end{lemma}
\begin{proof}
The proof of Lemma~\ref{lem:soodd-r19-monodromy} applies for every $n\ge2$:
it constructs a rational covering of degree $n+1$ with $2n$ simple
critical values using precisely the paired real poles and weights. In
particular it includes the zero pole in odd dimension. It gives the full
permutation group even with the old data fixed. The reflection
\eqref{eq:soodd-r19-reflection} and the sign change between opposite
helicities give the matching permutations.

To see that the extra Sylvester denominators do not vanish identically,
use positive weights and large real $\sigma$ in
\eqref{eq:soodd-theta-j-r4}--\eqref{eq:soodd-theta-zero-r4}. The pole
roots have leading term $d\sigma+da_j$ and the vertex root has leading
term $c_\delta\sigma$. If $c_\delta=0$, the vertex root has a nonzero
term of order $\sigma^{-1}$, which separates it from the fixed old
spectrum, including zero. For opposite-helicity comparisons, a sum of
two pole roots has leading coefficient $2d\ne0$. The sum of the vertex
root with itself is likewise nonzero, including when $c_\delta=0$.
A vertex--pole sum can have zero leading coefficient only when
$c_\delta+d=0$, that is, at $t=2/3$ in the plus sector or $t=6/5$ in the
minus sector. The constant term $da_j$ is then nonzero unless the pole
is zero. For a zero pole of weight $q_j$ the inverse-radius coefficient
is $K(\|x\|^2-q_j)/\Delta_\delta\ne0$, since there is at least one pair
of nonzero poles with positive weights. Thus the required block spectra
are disjoint on a nonempty generic real set; the simple roots within
each helicity follow from the secular equation. On the complex
$\sigma$-line the additional forbidden values are finite. Their removal
does not change the monodromy of the rational covering. No reordering
of the real eigenvalues is involved in the permutation argument.
\end{proof}

\begin{lemma}[Two complete support seeds]\label{lem:soodd-r17-seeds}
For each fixed $t>0$, $t\ne1,2$, the quadratic tensor has at least one
nonzero diagonal eigenline coefficient and one nonzero coefficient between
distinct eigenlines in each sector. These seeds are valid in every old rank
$n\ge2$.
\end{lemma}
\begin{proof}
Use two old real coordinates and the new two-plane, with
$A^\sharp=aJ_2\oplus\sigma J_2$ and $x^\sharp=(x,0,u,0)^T$.
The active sector is invariant under both full operators, by
\eqref{eq:soodd-transport-blocks} and
\eqref{eq:soodd-sector-jacobi-v}--\eqref{eq:soodd-sector-jacobi-b},
even in the presence of passive skew blocks. Its metric has the same
trace normalization in every rank. The following calculations use this
ten-dimensional real sector.

Here is an explicit eigenjet recursion for the two seed pairings. Put
$w=(1,i)^T$ and $\bar w=(1,-i)^T$. In the coordinates of skew entries
$B_{ij}$, $i<j$, and horizontal entries $y_i$, the metric matrix is
$\diag(2tI_6,I_4)$. Take the complex basis consisting of the two
vertical zero lines with matrices $J_2\oplus0$ and $0\oplus J_2$, the
two old horizontal vectors $w,\bar w$, and the three positive-helicity
vectors $J,\widetilde J,H$ with upper-right vertical blocks
$ww^T,\bar w w^T$ and horizontal new vector $w$, respectively, followed
by their conjugates. The opposite lower-left block of each vertical
matrix is determined by skew-symmetry. This diagonalizes the transport
at $x=u=0$. Write its diagonal entries as $\lambda_k$, and let
$L_x,L_u$ be the two linear control matrices. For a simple initial
line $j$ normalize its eigenvector $v$ by $v_j\equiv1$, and write
$v=\sum_{p,q\ge0}v_{pq}x^pu^q$, $\lambda=\lambda_j+\sum_{p+q>0}\mu_{pq}x^pu^q$,
$v_{00}=e_j$. In increasing total degree the equation $Cv=\lambda v$ yields
\begin{align*}
 b_{pq}&=L_xv_{p-1,q}+L_uv_{p,q-1},\\
 \mu_{pq}&=(b_{pq})_j,\\
 (v_{pq})_k&=\frac{(b_{pq})_k-
 \displaystyle\sum_{\substack{0<i+l<p+q\\i\le p,\ l\le q}}
             \mu_{il}(v_{p-i,q-l})_k}{\lambda_j-\lambda_k}
              \quad(k\ne j),\\
 (v_{pq})_j&=0\qquad(p+q>0)
\end{align*}
where coefficients with a negative index are zero. The coefficient of
a curvature pairing $v^TGRz$ is obtained by multiplying these finite
series with the quadratic matrix $R$. In the displayed basis $G$ is,
of course, the transformed bilinear metric.

At $x=0$ the order-two coefficient for the double of $H$ is
\[
 [u^2]\mathcal Q_{HH}^+=\frac{t-2}{2},\qquad
 [u^2]\mathcal Q_{HH}^-=
 \frac{t(t-2)(11t-20)}{2(3t-4)^2}
\]
For the distinct lines $J,H$, whose initial signed transport eigenvalues
are $i(t-1)(a+\sigma)$ and $ic_\delta\sigma$, respectively, put
$F_\delta=[xu^2]\mathcal Q_{JH}^\delta$. Apply the same recursion for
$0\le p\le1$, $0\le q\le2$ using the two sector curvature formulas.
Collecting the terms gives
\[
 \lim_{a\to\infty}\frac{F_+(a,t;\sigma)}a
  =-\frac{i(t-2)^2}{8\sigma^2(t-1)},\qquad
 \lim_{a\to\infty}\frac{F_-(a,t;\sigma)}a
  =-\frac{it^2(t-2)^2}{8\sigma^2(t-1)(3t-4)^2}
\]
For clarity, the factored denominators of the rational functions
produced by the recursion are
\begin{align*}
 D_+={}&8\sigma^2d\bigl((t-2)a+2d\sigma\bigr)
       \bigl(2da-(t-2)\sigma\bigr)\bigl(2da+(t-2)\sigma\bigr),\\
 D_-={}&8\sigma^2d(3t-4)^2(a+\sigma)
       \bigl((t-2)a-2d\sigma\bigr)
       \bigl(2da-(t-2)\sigma\bigr)\bigl(2da+(t-2)\sigma\bigr)
\end{align*}
Their leading coefficients in $a$ are $32\sigma^2(t-2)d^3$ and
$32\sigma^2(t-2)d^3(3t-4)^2$, respectively. The leading numerator
coefficients are $-4i(t-2)^3d^2$ and $-4it^2(t-2)^3d^2$, respectively.
This supplies the displayed limits without any specialization of a
vanishing leading denominator at a permitted $t$ (apart from the minus
seed at $4/3$, treated below). The full finite recursion and rational
functions are also supplied in the exact calculation. For each such
$t$ choose real $a$ away from the finitely many poles and zeros, and
then small nonzero $x$. The nonzero $xu^2$ coefficient proves that the
quadratic coefficient in $u$ is not identically zero as a function of $x$.

For the minus sector at $t=4/3$ and $20/11$, take $a=x=1$ and $\sigma=17$.
Use the same basis for $E,M_+,M_-$ as above, now at $u=0$, without
assuming diagonalization of the three blocks. Solve the Sylvester
systems of Lemma~\ref{lem:soodd-r17-tensor} and form $Q_2$. On symmetric
$3\times3$ matrices put $\mathcal L(S)=C_+^TS+SC_+$. Use the coordinates
$(S_{12},S_{13},S_{23},S_{11},S_{22},S_{33})$ and put
$D=\det[Q_2,\mathcal LQ_2,\ldots,\mathcal L^5Q_2]$. Exact arithmetic gives
$D/(-i)\in\mathbb Q$ and the following residues, where the reduced
rational denominator is invertible modulo $1009$:
\[
 \begin{array}{c|rr}
 t & D/(-i)\pmod{1009} & \text{denominator}\pmod{1009}\\\hline
 4/3 &918&780\\
 20/11&616&770
 \end{array}
\]
All Sylvester solves are nonsingular at these points. The nonzero
six-dimensional cyclic determinant implies that every unordered
pair of eigenlines of the semisimple $C_+$ has a nonzero coefficient:
a missing pair would confine the cyclic span to a proper coordinate
subspace in an eigenbasis. This supplies both seeds at the two
exceptional seed parameters.

In higher rank, the passive skew radii may be chosen generically to
avoid coincidences of the active target eigenvalues with passive
nonzero branches. In odd old dimension the additional zero pole has
frequency $d\sigma$; the active secular polynomial at this frequency is
nonzero for $x\ne0$ and $\Delta_\delta\sigma\ne0$. All selected active
branches can therefore be taken simple, and their nonzero pairings
persist on perturbing the passive horizontal coordinates into the
regular set. Equivalently, only the selected eigenlines must be simple
at the active seed: extra coincidences elsewhere in the spectrum do
not obstruct their analytic spectral projections. The general
quadratic tensor then computes the same coefficient on the dense
regular set. This establishes the seeds in every old rank.
\end{proof}

\begin{theorem}[Uniform opposite-helicity new--new support]
\label{thm:soodd-r17-opposite}
Let $n\ge2$ and fix $t>0$, $t\ne1,2$. At a nonempty generic real set of
rank-enlargement boundary data, every opposite-helicity new--new curvature
pairing in either sector has a nonzero complete quadratic coefficient under
$x^\sharp=(x,\varepsilon e_1)$. This includes doubles as well as sums of
distinct signed middle roots. In particular all these pairings are nonzero
for generic sufficiently small nonzero $\varepsilon$.
\end{theorem}
\begin{proof}
The coefficients are algebraic functions on the middle splitting cover.
Lemma~\ref{lem:soodd-r17-monodromy} is transitive on diagonal labels and
separately on unordered distinct label pairs. Lemma~\ref{lem:soodd-r17-seeds}
therefore implies that none of these coefficients is identically zero.
This argument uses full algebraic projector blocks; any change of eigenvector
normalization multiplies the leading coefficient by a nonzero scalar.
There are finitely many coefficients, so their nonvanishing open conditions,
together with the simplicity and Sylvester conditions, hold simultaneously.
Nontrivial algebraic identities cannot vanish on a real open normal-form set;
hence one obtains a nonempty generic real set as asserted. Analytic continuation
in the small real control then proves actual curvature visibility.
\end{proof}

\begin{remark}[Scope of the new--new visibility argument]\label{rem:soodd-r17-scope}
Together with Theorem~\ref{thm:soodd-r16-samehelicity}, this settles all
new--new \emph{visibility} targets of the middle blocks. It does not prove
that their frequency labels remain pairwise distinct from every old or
cross-sector label. Those old--new and stationary-to-new targets are closed subsequently in
Theorem~\ref{thm:soodd-r18-oldnew}, not by the new--new visibility argument alone.  The additive-separation theorem supplies the separate comparison in Theorem~\ref{thm:soodd-r19-separation}.
A separate root-free check forms the cyclic symmetric tensor of dimension
$15$ for $4\to6$ and $21$ for $5\to7$. All 28 sector/metric tests at
$t=1/2,2/3,6/5,4/3,3/2,5/2,3$ have nonzero exact determinants. These are
independent checks of the quadratic tensor, not the source of the uniform
quantifiers. Projector-resolvent calculations independently confirm 36
quadratic and eight mixed seed coefficients; the entire free rank-four
Koszul and Nomizu matrices are checked separately.
\end{remark}

\subsubsection{Uniform old--new visibility with the old data fixed}
\label{subsec:soodd-r18}
To detect the mixed frequencies we hold the old data fixed. The horizontal
component of an old eigenvector and irreducibility in the transverse
radius $\sigma$ will determine its pairings with the middle eigenlines.
The stationary packet requires the same calculation on its full spectral
subspace.

\begin{lemma}[Horizontal observation of every old eigenspace]
\label{lem:soodd-r18-horizontal}
Fix $t>0$, $t\ne1$, and suppose $x$ is cyclic for the real skew matrix
$A$, that is, $\operatorname{span}\{x,Ax,\ldots,A^{n-1}x\}=\mathbb R^n$.
In either old sector, an eigenvector $(B,y)$ of $C_X^\delta$ with $y=0$
is zero. The assertion includes the eigenvalue zero.
\end{lemma}
\begin{proof}
Put $d=t-1$. The two old eigenvalue equations with $y=0$ give
$Bx=0$ and $[A,B]=(\mu/d)B$. Thus
\[
 BA^j x=(A-(\mu/d)I)^jBx=0\quad(j\ge0),
\]
and cyclicity forces $B=0$. This works over the complexification as well.
The cyclicity condition is a nonempty real algebraic open condition on
our slice. More explicitly, for $n=2q+\epsilon$,
$A=\bigoplus_j a_jJ_2\oplus0_\epsilon$ and
$x=(r_1,0,\ldots,r_q,0,r_0)^T$, with the last entry only when $\epsilon=1$,
\[
 \det[x,Ax,\ldots,A^{n-1}x]
 =(-1)^q r_0^\epsilon
 \prod_{j=1}^q a_j^{1+2\epsilon}r_j^2
 \prod_{i<j}(a_i^2-a_j^2)^2.
\]
Here $r_0^0=1$. To obtain the determinant, permute the rows to
put the first coordinates of the two-planes (and the final coordinate
when $\epsilon=1$) before the second coordinates. Permute the columns to
put the even powers before the odd powers. The two permutations have
the same sign. The resulting diagonal blocks are Vandermonde matrices
on the nodes $-a_j^2$, with the extra node zero in the even-power block
when $\epsilon=1$. Their row factors are $r_j$ and $-a_jr_j$,
respectively, together with $r_0$ at the extra node. The extra Vandermonde
factors are $\prod_j a_j^2$ when $\epsilon=1$. This gives the stated sign,
powers and nonvanishing condition.
\end{proof}

\begin{lemma}[Middle irreducibility over the fixed old data]
\label{lem:soodd-r18-irreducible}
Fix old real data with cyclic $x$, and $t>0$, $t\ne1,2$. In either sector
the characteristic polynomial of a positive-helicity middle block is
irreducible over $\mathbb C(\sigma)$. All old matrices and eigenvectors
are constants in this field. The middle spectra of the two helicities
are generically disjoint from each other, from zero, and from the old
spectrum.
\end{lemma}
\begin{proof}
Use $d=t-1$, $K=t/8$, $c=c_\delta$, $\Delta=c-d\ne0$.
Let $a_j$ be the $n$ distinct eigenvalues of $\widehat A=-iA$ and
$q_j=|e_j^*x|^2>0$ their weights. Cyclicity of $x$ ensures both properties,
including the additional zero eigenvalue in odd dimension. Set
\[
 P(y)=\prod_j(y-da_j),\qquad
 N(y)=yP(y)-K\sum_jq_j\frac{P(y)}{y-da_j}.
\]
In the variable $y=\theta-d\sigma$, the middle characteristic polynomial
is $N(y)-\Delta\sigma P(y)$. At each pole,
\[
 N(da_j)=-Kq_jP'(da_j)\ne0,
\]
so $\gcd(N,P)=1$. A factorization in $\mathbb C[y,\sigma]$ would have
one factor independent of $\sigma$, since the degree in $\sigma$ is one.
That factor would divide both $N$ and $P$ and hence be constant. Gauss'
lemma gives irreducibility over $\mathbb C(\sigma)$. The substitution
$y=\theta-d\sigma$ preserves it. Consequently all middle eigenlines are
conjugate while every old eigenvector stays fixed. Only transitivity,
not a full symmetric-group assertion, is needed here.

There is no constant middle eigenvalue, by irreducibility of degree
$n+1>1$; therefore no old or zero eigenvalue persists in the middle block.
If a middle root and its negative coincided as algebraic branches, the
irreducible polynomial would be even (the odd case has a zero root).
Its trace is $(nd+c)\sigma$. If this is zero, $c=-nd$, but the coefficient
of $\sigma^3$ in the cubic trace is
\[
 nd^3+c^3=n(1-n^2)d^3\ne0\qquad(n\ge2).
\]
Thus evenness is impossible. The excluded crossings are proper algebraic
sets. On the real axis the weighted Hermitian arrowhead has simple roots
by strict interlacing. There is consequently a nonempty real set on which
all Sylvester equations used below are defined.
\end{proof}

\begin{lemma}[The complete first old--new coefficient]
\label{lem:soodd-r18-first}
Use the unnormalized helicity vector $w=(1,i)^T$ on the new real two-plane
and the real horizontal variation $x^\sharp=(x,\varepsilon e_1)$.
Let $C_o,R_o$ be the old sector matrices and $C_m,R_m$ the
positive-helicity middle matrices. The full first curvature coefficient,
as an operator from old coordinates to middle coordinates, is
\begin{equation}\label{eq:soodd-oldnew-1}
 \boxed{\mathcal B_1=R_{1,mo}+R_m S-SR_o,\qquad
 C_mS-SC_o=-L_{mo}}
\end{equation}
For an old vector $(B,y)$, the two raw first variations are
\[
 L_{mo}(B,y)=(y/8,0)
\]
\begin{equation}\label{eq:soodd-oldnew-2}
 R_{1,mo}(B,y)=
 \left(\frac{t}{16}Bx+\frac{\delta(t-6)}{16}Ay
  +\frac{i(t-3)}8\sigma y,
  \frac{3t-4(\delta+1)}{16}x^Ty\right)
\end{equation}
Here $\delta=1,-1$ denotes the real sector.
\end{lemma}
\begin{proof}
Let $E$ be the old sector together with the new vertical zero line.
At the boundary the operators $C_0,R_0$ preserve $E,M_+,M_-$ and
restrict to $C_o,R_o$ on the old subspace. As in the proof of
Lemma~\ref{lem:soodd-r17-tensor}, the first variation $L$ has only
$E$--middle blocks, and $[C_0,S_1]=-L$ has a unique metric-skew solution
with zero diagonal blocks. Then $T=\exp(\varepsilon S_1)$ gives
\[
 T^{-1}CT=C_0+O(\varepsilon^2),\qquad
 T^{-1}RT=R_0+\varepsilon(R_1+[R_0,S_1])+O(\varepsilon^2)
\]
In the middle--old block the commutator is $R_mS-SR_o$, where $S$ is
$S_1$ restricted from the old space to the middle space. There is no
contribution from the new vertical zero line in this block because
$R_0$ has no old--zero cross term. This proves
\eqref{eq:soodd-oldnew-1}, including the term $-SR_o$.

For the direct variation, let $e=e_1$ in the new plane. The upper-right
block of the derivative of $-x^\sharp\wedge y/4$ is $ye^T/4$.
Since $e=(w+\bar w)/2$, its positive-helicity coordinate is $y/8$.
In \eqref{eq:soodd-sector-jacobi-v}, the three terms involving $A$ and
$B$ do not vary. The upper-right block of the derivative of the other
three terms is
\[
 \frac t8(Bx)e^T-\frac{3-t}{4}\sigma y(J_2e)^T
             -\frac{\delta(6-t)}8(Ay)e^T
\]
Using $J_2e=i(w-\bar w)/2$ gives the vertical part of
\eqref{eq:soodd-oldnew-2}. In \eqref{eq:soodd-sector-jacobi-b}, only the
last term contributes to the new horizontal coordinate in order one.
Indeed $B$ and $y$ have old support, $A^\sharp$ is block diagonal, and
$\|x^\sharp\|^2=U+\varepsilon^2$. Its derivative is
$(3t-4-4\delta)e(x^Ty)/8$, with positive-helicity coordinate half
that coefficient. This gives the horizontal part and accounts for
all terms of the direct variation.
\end{proof}

\begin{lemma}[Complete pole seed, including the exceptional stationary case]
\label{lem:soodd-r18-seed}
Fix an old eigenvector $v=(B,y)$ of eigenvalue $\mu$, and write $U=x^Tx$.
Let $\ell_j(\sigma)$ be a left middle eigenrow of a pole branch,
normalised so that its first $n$ coordinates tend to $e_j^*$ as
$\sigma\to+\infty$. Except when $\delta=-1$, $t=4/3$ and $\mu=0$,
\begin{equation}\label{eq:soodd-oldnew-3}
 \ell_j\mathcal B_1v
 =\frac{i(t-2)^2}{8(t-1)}\sigma\, e_j^*y+O(1)
\end{equation}
In that exceptional stationary case the correct full expression is
\begin{equation}\label{eq:soodd-oldnew-4}
 \ell_j\mathcal B_1v
 =\frac{i\sigma}{6}e_j^*
 \left(I-3\frac{xx^T}{U}\right)y+O(1)
\end{equation}
Both leading maps on $y$ are invertible for the stated metric range.
\end{lemma}
\begin{proof}
The middle matrices, in the present normalisation, are
\[
 C_m=\begin{pmatrix}dA+id\sigma I&-x/4\\
  tx^T/2&ic\sigma\end{pmatrix},
\]
\[
 R_m=\begin{pmatrix}
 \sigma^2I-A^2-2i\delta\sigma A+txx^T/8 &
 (3-t)Ax/4+i\delta(6-t)\sigma x/8\\
 t(t-3)x^TA/2-i\delta t(6-t)\sigma x^T/4 &
 t^2\sigma^2/4+(8-3t)U/8
 \end{pmatrix}.
\]
Write $Sv=(z,b)$ for an old eigenvector $v=(B,y)$ of eigenvalue $\mu$.
The Sylvester equation gives $Sv=(\mu I-C_m)^{-1}(y/8,0)$, or
\begin{align*}
 (\mu I-id\sigma I-dA)z+xb/4&=y/8,\\
 -tx^Tz/2+(\mu-ic\sigma)b&=0
\end{align*}
If $c\ne0$, the second equation gives $b=O(\sigma^{-2})$ and
$z=iy/(8d\sigma)+O(\sigma^{-2})$. If $c=0$ but $\mu\ne0$, it gives
$b=O(\sigma^{-1})$ with the same top leading term. A left pole row has
top part $e_j^*+O(\sigma^{-1})$ and bottom part $O(\sigma^{-1})$,
by the middle eigenvalue equation and the distinct poles. Thus the
horizontal component of $R_mSv$, of order at most $\sigma$ in these
cases, contributes at most $O(1)$ to the pairing. The leading top term
of $R_{1,mo}v+R_mSv$ is
\[
 \frac{i\sigma}{8}\bigl(t-3+1/d\bigr)y
 =\frac{i(t-2)^2}{8d}\sigma y
\]
This gives the leading term in \eqref{eq:soodd-oldnew-3}.

The third term in \eqref{eq:soodd-oldnew-1} is controlled directly
on the left pole row. If $\lambda_j\sim id\sigma$, the Sylvester
equation implies
\[
 \ell_jS=\ell_jL_{mo}(C_o-\lambda_jI)^{-1}
\]
Since $C_o,R_o$ are fixed and $\ell_j$ stays bounded, this gives
$\ell_jSR_ov=O(\sigma^{-1})$. This bound applies even when another
middle branch tends to zero.

It remains to evaluate $c=\mu=0$, which occurs here only in the minus
sector at $t=4/3$. Put $P_x=xx^T/U$. The second of the two equations
for $(z,b)$ now gives $x^Tz=0$. Projecting the first to $x^\perp$ and
then to $\mathbb Cx$ yields
\[
 z=\frac{i}{8d\sigma}(I-P_x)y+O(\sigma^{-2}),\qquad
 b=\frac{x^Ty}{2U}+O(\sigma^{-1})
\]
The last coordinate of the left pole row is
$ie_j^*x/(4d\sigma)+O(\sigma^{-2})$, since its eigenvalue equation on
the horizontal column is $(\lambda_j-ic\sigma)\ell_{j,b}=-\ell_{j,v}x/4$.
This coordinate multiplies an $O(\sigma^2)$ curvature term and cannot
be omitted. After factoring out $i\sigma e_j^*$, the direct top term,
the vertical--vertical term, the vertical--horizontal term and the
horizontal--horizontal term paired with the last coordinate give,
respectively,
\[
 \frac{t-3}{8}y,
 \qquad \frac{1}{8d}(I-P_x)y,
 \qquad \frac{\delta(6-t)}{16}P_xy,
 \qquad \frac{t^2}{32d}P_xy
\]
At $t=4/3$, $d=1/3$, $\delta=-1$, the sum is
$y/6-P_xy/2$. The other contributions are $O(1)$, including the
term just bounded by the left Sylvester equation. This gives
\eqref{eq:soodd-oldnew-4}. Since $I-3P_x$ has eigenvalues $1$ on
$x^\perp$ and $-2$ on $\mathbb Cx$, the exceptional map is invertible.
The left rows can be chosen algebraically; complex conjugation of
parameter-dependent rows is not required for analytic continuation.
\end{proof}

\begin{theorem}[Uniform old--new visibility]
\label{thm:soodd-r18-oldnew}
Fix $n\ge2$ and $t>0$, $t\ne1,2$, and use regular old boundary data with
cyclic $x$ and simple nonzero old spectrum. For each nonzero old transport
eigenline and each middle
transport eigenline, in either real sector and either new helicity,
the complete first curvature coefficient under
$x^\sharp=(x,\varepsilon e_1)$ is not identically zero.
All such coefficients are simultaneously nonzero on a nonempty generic
real set of the boundary parameters.

If the old kernel has the regular dimension
$\ell_n=\lfloor(n+1)/2\rfloor$, the projection from the enlarged
stationary packet to each middle eigenline also has a nonzero complete
first coefficient. Thus the zero-to-new frequency packets needed by the
rank induction are visible as well.
\end{theorem}
\begin{proof}
Fix old data as above and a nonzero old eigenvector $v$. By
Lemma~\ref{lem:soodd-r18-horizontal}, $y\ne0$. The invertible leading maps
in Lemma~\ref{lem:soodd-r18-seed} imply that at least one pole label has a
nonzero leading coefficient. It is essential that we do not require
$e_j^*y\ne0$ for every $j$.

The whole tensor $\mathcal B_1$ is rational in $\sigma$, with the old
matrices and $v$ constant. Middle spectral projectors are algebraic over
$\mathbb C(\sigma)$. Irreducibility from
Lemma~\ref{lem:soodd-r18-irreducible} carries the nonzero projector block
to every middle label, including the arrowhead-vertex label. This argument
moves no old eigenline. Complex conjugation of the real geometric model
supplies the other helicity; the old signed eigenvalues are all included.

For the old zero eigenspace choose any fixed nonzero vector in it and
apply the same argument, using \eqref{eq:soodd-oldnew-4} where necessary. At the boundary
it and the additional vertical zero line give a kernel of dimension
$\ell_n+1=\ell_{n+2}$. Proposition~\ref{prop:soodd-r15-upper} gives this
kernel dimension as a lower bound at nearby tangents. All nonzero
boundary eigenvalues stay separated from zero, so the kernel dimension
is constant. In the frame of Lemma~\ref{lem:soodd-r18-first},
$T^{-1}CT=C_0+O(\varepsilon^2)$, and the spectral projector onto the
entire kernel is $P_0+O(\varepsilon^2)$ (for instance by its Riesz
integral on a fixed small circle about zero). The same holds for the
projectors onto the isolated middle eigenlines. Consequently the first
curvature coefficient on the full stationary-to-middle block is the
corresponding block of $R_1+[R_0,S_1]$. Its restriction to the old
kernel contains the nonzero coefficient just proved. No individual
zero eigenline is required, and the geodetic tangent can still be
annihilated by curvature.

For fixed old data there are only finitely many algebraic projector
coefficients and excluded denominators. Since none of the required
coefficients is an identity, their simultaneous nonvanishing holds on
an open subset of a real $\sigma$ interval. The resulting coefficients
remain nonzero on a real open set of old data as well. Analytic variation
in small nonzero $\varepsilon$ then gives actual curvature visibility.
\end{proof}

\begin{remark}[Scope of the old--new visibility argument]
\label{rem:soodd-r18-scope}
Together with the boundary-inheritance and same-helicity results and
the opposite-helicity calculation, this supplies the remaining
\emph{visibility} targets in the stated rank induction, including the
stationary-to-new targets. Old zero-to-old frequencies are already
covered by the inherited old support; the additional zero direction does
not create a new frequency label of that form. No assertion is made that
every vector of a repeated kernel has every pairing nonzero.

The old--new calculation does not itself infer the candidate degree from
nonvanishing curvature blocks.  The separate additive-separation theorem in
Theorem~\ref{thm:soodd-r19-separation} now supplies the exhaustive
additive comparison. The separated lower-rank and support hypotheses
remain the induction inputs, and are supplied independently by the parity-base argument.

The finite checks reconstruct twenty-eight rectangular first-order tensors for
the steps $4\to6$ and $5\to7$ at seven fixed positive nonendpoint metrics.
Their cyclic dimensions are respectively $45$ and $78$, including the
old stationary eigenvalue as one spectral label. Fifty-six good-prime
minors are independently regenerated. A polynomial Riesz-projector
calculation, using a Bezout identity rather than a Sylvester solve,
confirms 1120 matrix entries modulo the two primes. The complete free
rank-six Koszul/Nomizu construction checks 74088 connection coefficients.
These are independent checks of the displayed algebra, not a replacement
for the fixed-parameter proof.
\end{remark}

\begin{proposition}[Complete nonendpoint rank-induction step]\label{prop:soodd-stab}
Fix $n\ge4$ and $t>0$, $t\ne1,2$. If the lower rank has its full separated
candidate spectrum and curvature support, then rank $n+2$ does as well.
\end{proposition}
\begin{proof}
The preceding propositions give exact old-block inheritance and the
middle-root count.  Theorem~\ref{thm:soodd-r19-separation} supplies all
additive comparisons.  The complete same-helicity, opposite-helicity,
old--new, and stationary-to-new calculations supply every new curvature
packet. Each condition is a nonempty algebraic open condition on the
same irreducible real normal-form parameter space. Their finite
intersection is nonempty; neither the support proof nor the separation
proof is used as a substitute for the other. The packet-support principle gives pointwise sharpness on their
intersection. Corollary~\ref{cor:curv-factor-descent} then identifies the
resulting product with the restriction of the global minimal polynomial.
\end{proof}

\begin{corollary}[Complete nonendpoint line for both parity chains]
\label{cor:soodd-r19-degree}
For every integer $n\ge4$ and every real $t>0$, $t\ne1,2$,
\[
 k_{\min}(SO(2n+1)/U(n),g_t)
 =1+4r_n(r_n+1)
 =\left(\left\lfloor n^2/2\right\rfloor+1\right)^2,
 \qquad r_n=\left\lfloor n^2/4\right\rfloor.
\]
\end{corollary}
\begin{proof}
Theorem~\ref{thm:soodd-r15-bases} independently starts ranks four and
five. Apply Proposition~\ref{prop:soodd-stab} successively, with the same
fixed $t$, along the two parity chains. The uniform upper bound and the
separated saturated candidate have the same degree. This corollary
uses the preceding parity-base and visibility results; it does not rederive them.
\end{proof}

\subsubsection{Uniform parity bases}
\begin{theorem}[The complete nonendpoint lines in ranks four and five]
\label{thm:soodd-r15-bases}
For every real $t>0$, $t\notin\{1,2\}$,
\[
 \boxed{k_{\min}(SO(9)/U(4),g_t)=81,\qquad
 k_{\min}(SO(11)/U(5),g_t)=169.}
\]
The proof below is an exact computer-assisted proof in the stated ranks;
it does not invoke Proposition~\ref{prop:soodd-stab}.
\end{theorem}
\begin{proof}
Use $Q=-\tfrac12\operatorname{tr}$ and $g_t=tQ|_{\mathfrak v}+Q|_{\mathfrak b}$.
An ambient tangent vector is $(B,x)$ with $B^T=-B$, $BJ=-JB$.
The bracket and connection used to generate all certificate matrices are
\[
 [(B,x),(D,y)]=([B,D]-xy^T+yx^T,By-Dx),
\]
\[
 \Lambda_{(B,x)}(D,y)=
 \left(\tfrac12\operatorname{pr}_{\mathfrak v}(-xy^T+yx^T),
 (1-t/2)By-(t/2)Dx\right).
\]
Here $\operatorname{pr}_{\mathfrak v}H=(H+JHJ)/2$ and the complementary
projection is $(H-JHJ)/2$. The Jacobi matrix is generated from the full
Nomizu formula, not from a prescribed curvature support pattern. The
isotropy correction is $(t-1)\operatorname{diag}(A,A)$ in interleaved
coordinates. The resulting matrices satisfy $C_XX=R_XX=0$, metric
skew-/self-adjointness and both sector identities. All $8000$ and $27000$
connection coefficients, respectively, agree with the metric Koszul formula
with free $t$.

For each rank take three curves, with $A=\rho_1J_2\oplus\rho_2J_2$
(and a final zero coordinate in rank five) and $x$ as follows:
\[
\begin{array}{c|c|c|c}
 \text{chart}&(\rho_1,\rho_2)&x\ (n=4)&x\ (n=5)\\\hline
 A&(1,3)&\varepsilon(1,0,2,0)&\varepsilon(1,0,2,0,4)\\
 B&(2,5)&\varepsilon(2,0,3,0)&\varepsilon(2,0,3,0,5)\\
 C&(17,43)&\varepsilon(3,0,7,0)&\varepsilon(3,0,7,0,11)
\end{array}
\]
Write $C=C_0+\varepsilon L$ and $R=R_0+\varepsilon R_1+\varepsilon^2R_2$.
In a constant boundary eigenbasis, all calculations take place in
$\mathbb Q(i)(t)$. Each nonzero boundary eigenvalue is simple outside the
recorded base-gap factors. The zero cluster is kept intact; its formal
kernel sections are solved with fixed zero coordinates. The involution
bound above guarantees the persistent kernel dimension on the same locus.

For each nonzero eigenline compute its eigenvalue and eigenvector series
through order four, fixing its initial component. At every order the full
eigenvector equation is checked. For a bilinear curvature block the entire
coefficient is
\[
 c_k=\sum_{p=0}^{\min(2,k)}\sum_{r=0}^{k-p}
 v_{i,r}^{T}G R_pv_{j,k-p-r}.
\]
No path word is omitted. Bilinear eigenvalue sums represent the same
signed adjoint packets as Hermitian eigenvalue differences. Including
zero-to-rotation blocks gives $40$ targets in rank four and $84$ in rank
five, across both sectors. In every chart their first nonzero orders are
\[
\begin{array}{c|rrrr}
 &1&2&3&4\\\hline
 n=4&10&16&10&4\\
 n=5&18&34&20&12
\end{array}
\]
All lower coefficients vanish identically. Every pair of squared signed
frequencies is compared: $780$ comparisons per rank-four chart and $3486$
per rank-five chart. All are separated by order at most two. The stationary
factor is visible since, at $\varepsilon=0$,
\[
 \operatorname{tr}R=(\rho_1^2+\rho_2^2)(t^2+12)\quad(n=4),\qquad
 \operatorname{tr}R=(\rho_1^2+\rho_2^2)(t^2+16)\quad(n=5).
\]

For a chart let $E$ be the square-free product of every nonzero numerator
and denominator needed for these leading coefficients, the nonzero branches,
and all boundary eigenvalue gaps. Clearing rational denominators yields a
primitive integral polynomial without changing its characteristic-zero
zero set. The three degrees are $(131,225,267)$
in rank four and $(448,483,658)$ in rank five. Thus for a fixed real $t$
outside the common zero set, one chart works simultaneously for all
packets and all frequency comparisons. Taking a sufficiently small
nonzero real $\varepsilon$ then gives the desired rank.

The common positive nonendpoint exclusions in rank four are precisely
\[
 \frac23,\ \frac45,\ \frac87,\ \frac65,\ \frac43,\ \frac85,
 \ \frac{20}{11},\ 4.
\]
In rank five the rational exclusions are
\[
\begin{gathered}
 \frac25,\ \frac12,\ \frac23,\ \frac45,\ \frac67,\ \frac{10}{9},
 \ \frac87,\ \frac65,\ \frac54,\\
 \frac{14}{11},\ \frac43,\ \frac{34}{25},\ \frac{10}{7},
 \ \frac32,\ \frac85,\ \frac{20}{11},\ 4,
\end{gathered}
\]
and the positive real roots of the two irreducible polynomials
\[
 f_1=8t^3-17t^2+12t-4,\qquad
 f_2=84t^3-341t^2+452t-196.
\]
They have respectively one and three positive real roots. These are
chart exclusions, not geometric exceptional metrics. The chart exclusions are determined by the exact chart polynomials and
the degree-preserving modular gcd calculations. The criterion is as
follows. Take primitive integral representatives $E_A,E_B,E_C$ and let
$H$ be the product of the common factors in the certificate (including
any nonpositive or endpoint factors). Exact divisibility of the three
polynomials by $H$ gives one inclusion. At a prime preserving the degree
of one of the $E$'s, the primitive characteristic-zero gcd retains its
degree: its leading coefficient divides the leading coefficient of that
$E$. Its reduction divides the modular gcd. Thus an upper bound of
$\deg H$ for the modular gcd, together with the exact divisibility,
proves that the characteristic-zero gcd is $H$ up to a scalar.
The recorded chart computations use this degree-preserving criterion;
rational factorization and Sturm computations identify the positive
roots of the cubic factors.

For the remaining parameters it suffices to produce maximal Krylov
minors at fixed real integral normal-form data. The entries of the
transport and Jacobi matrices are polynomial in $t$ with rational
coefficients, with denominators powers of two in the sector formulas.
Hence a nonzero good-prime determinant at a rational parameter proves
that the same rational minor is nonzero in characteristic zero. For an
irreducible cubic $f$, fix the normal-form coordinates independently of
$t$ and write $\Delta(t)\in\mathbb Q[t]$ for the selected maximal minor.
If $\Delta$ vanished at one characteristic-zero root of $f$, Gauss'
lemma would imply $f\mid\Delta$ over $\mathbb Q[t]$. Clear denominators
which are units modulo the selected prime and use a primitive integral
representative of $f$. At a prime at which its leading coefficient is
nonzero, divisibility over $\mathbb Q$ implies divisibility of the
reductions. Evaluation at a modular root of $f$ would then give zero.
A nonzero determinant at such a root excludes vanishing at \emph{any}
characteristic-zero root of $f$, not merely at a chosen real root.

In addition to the original residual minors, the sector formulas
\eqref{eq:soodd-transport-blocks} and
\eqref{eq:soodd-sector-jacobi-v}--\eqref{eq:soodd-sector-jacobi-b}
give a direct calculation of all residual cases. For each rational
exclusion use two primes $1000003,1000033$ and for the cubics use
$1000039,1000081$ and $1000003,1000033$, respectively. Starting with the
two sector matrices of $R_X$, form $D_X^jR_X$ by successive commutators.
Flatten both matrices in skew-entry and horizontal-entry coordinates
and eliminate the first $81$ or $169$ Krylov columns modulo the prime.
The product of the successive pivots is the selected determinant in
pivot-row order. For every one of the $54$ tests a full-length minor is
nonzero. For the cubics the new witnesses are, with $x=(s_1,0,s_2,0,s_0)^T$,
\[
\begin{array}{c|r|r|c|c|r}
 &p&t\bmod p&(\rho_1,\rho_2)&(s_1,s_2,s_0)&\Delta\bmod p\\\hline
 f_1&1000039&765499&(65,103)&(21,31,16)&200459\\
 f_1&1000081&564658&(22,110)&(14,19,14)&624036\\
 f_2&1000003&528036&(74,148)&(11,32,25)&681506\\
 f_2&1000033&595542&(53,118)&(23,2,25)&523908
\end{array}
\]
The full row selections and integer normal-form data for the rational
parameters are recorded with the calculation. These are independent
witnesses, rather than a repeated evaluation of the original minors.

The upper bounds are $81$ and $169$ by
Proposition~\ref{prop:soodd-r15-upper}; thus the lower bounds prove the
claim. Moreover equality forces the entire induction hypothesis, not
just its numerical degree. In fact the two sectors can supply at most
$2r_n(r_n+1)$ positive adjoint frequencies in total. Attainment of
$1+4r_n(r_n+1)$ by the cyclic curvature module requires the stationary
component and every one of those frequencies. Equality in the frequency
count forces exactly $r_n$ distinct simple positive rotation frequencies
in each sector and no coincidences among the counted adjoint labels,
including across sectors. The dimension bound on the kernel is then
attained. Since the maximal Krylov rank is an open polynomial-minor
condition, these properties hold on a nonempty generic real set at each
fixed metric ratio. This establishes the required bases for both parity
chains.
An independent contour-resolvent expansion
checks all $372$ leading curvature coefficients of the six charts at
$t=7/5$, without importing the eigenvector recursion. This last check is
independent corroboration, not a substitute for the rational-parameter proof.
\end{proof}

\begin{remark}
The parity bases use finite exact calculations to cover the whole
nonendpoint metric line in the two specified ranks. The rank-induction
step, and the endpoint and low-rank cases considered below, require
separate arguments.
\end{remark}

\subsection{The endpoint metrics and the low-rank cases}
\subsubsection{The symmetric endpoint with its metric scale}
\label{subsec:soodd-r21-symmetric}

\begin{theorem}[Symmetric endpoint in every rank]
\label{thm:soodd-r21-symmetric}
With $Q=-\tfrac12\tr$ and $g_t=tQ|_{\mathfrak v}+Q|_{\mathfrak b}$,
\[
 k_{\min}(SO(2n+1)/U(n),g_2)=1\qquad(n\ge2)
\]
\end{theorem}
\begin{proof}
Let $J$ be the standard complex structure on $\R^{2n}$ and put
$\widetilde J=J\oplus J_2$ on $\R^{2n+2}$.
Embed $SO(2n+1)$ by fixing the last coordinate. Its intersection with
$U(n+1)=Z_{SO(2n+2)}(\widetilde J)$ is exactly $U(n)$: fixing the last
coordinate and commuting with $\widetilde J$ forces the penultimate
coordinate to be fixed as well. The orbit has the dimension $n(n+1)$
of $SO(2n+2)/U(n+1)$. It is open and, by compactness, closed. The latter
quotient is connected, so this gives the homogeneous identification.

For a tangent matrix $X=(B,x)$, with $BJ=-JB$, the orthogonal projection
of its embedding to the symmetric complement is
\[
 \pi X=\frac12(\iota X+\widetilde J\iota X\widetilde J)
 =\begin{pmatrix}
 B&x/2&Jx/2\\
 -x^T/2&0&0\\
 x^TJ/2&0&0
 \end{pmatrix}.
\]
Consequently, for $Y=(D,y)$,
\[
 Q(\pi X,\pi Y)=Q(B,D)+\frac12x^Ty,
 \qquad 2Q(\pi X,\pi Y)=g_2(X,Y).
\]
Thus the original metric is the symmetric metric induced by $2Q$, not
an unspecified homothetic normalization. On a symmetric quotient
$R(U,V)W=-[[U,V],W]$ on the symmetric complement and $\nabla R=0$.
For example, take horizontal vectors $x=e_1$ and $y=e_2$ in
the real coordinate subspace. Their projections have a nonzero bracket,
whose upper-left block is $-(x\wedge y+Jx\wedge Jy)/4$. Thus the metric
is not flat. The curvature sequence is nonzero and stationary. Its
minimal polynomial is therefore $\lambda$.
\end{proof}

\subsubsection{The normal metric: a direct two-sector proof}
\label{subsec:soodd-r20-normal}

At $t=1$, the two transport spectra agree up to sign and the number
of rotation planes is smaller than at a separated nonendpoint metric.
The union of their curvature components can be determined directly.
Work in the real sector, with a real skew matrix $A$ and a real column $x$. The metric is induced by
$Q(U,V)=-\tfrac12\operatorname{tr}(UV)$ on the ambient compact Lie algebra.
Both sectors are identified with
\[
 E=\mathfrak{so}(n)\oplus\mathbb R^n,
 \qquad
 \langle(B,y),(D,z)\rangle=-\operatorname{tr}(BD)+y^Tz.
\]
Its complexification is used bilinearly in the formulas below. Put
\[
 u=x^Tx,\quad v=(Ax)^T(Ax),\quad
 X=(A,x),\quad H=(0,x),\quad T(B,y)=(-B,y).
\]
For $t=1$ the plus-sector transport is
\begin{equation}\label{eq:soodd-r20-C}
 C(B,y)=\left(-\tfrac14x\wedge y,\;
  \tfrac12Ay-\tfrac12Bx\right),
 \qquad x\wedge y=xy^T-yx^T,
\end{equation}
and $C_-T=-TC$. The two sectors therefore have exactly the same
positive transport frequencies, including multiplicities.
The normal homogeneous connection and curvature formulas give
\begin{equation}\label{eq:soodd-r20-normal-curv}
 C_X=\tfrac12\operatorname{ad}(X)_{\mathfrak m},
 \qquad R_X=\beta_X^*\beta_X-C_X^2,
 \qquad \beta_XY=[X,Y]_{\mathfrak h}.
\end{equation}
These identities also follow directly by substituting
$\Lambda(U)V=\tfrac12[U,V]_{\mathfrak m}$ in Nomizu's formula.

\begin{lemma}[Kernel, cyclicity and observation at the normal metric]
\label{lem:soodd-r20-observation}
For $x\ne0$,
\[
 \ker C=\{(cA+D,cx):Dx=0,\;D^T=-D\},
 \qquad
 \dim\ker C=1+\frac{(n-1)(n-2)}2.
\]
If $x,Ax,\ldots,A^{n-1}x$ span $\mathbb R^n$, every nonzero complex
$C$-eigenvector $V_\lambda=(B_\lambda,y_\lambda)$ satisfies
\[
 b_\lambda:=x^Ty_\lambda\ne0.
\]
The nonzero spectrum of $C$ is then simple and has exactly $n-1$
positive frequencies.
\end{lemma}
\begin{proof}
The first equation of $C(B,y)=0$ forces $y=cx$. The second becomes
$Bx=cAx$, proving the kernel formula. For $\lambda\ne0$ the eigenvalue
problem gives
\begin{equation}\label{eq:soodd-r20-eigen}
 B_\lambda=-\frac{x\wedge y_\lambda}{4\lambda},
 \qquad
 Ay_\lambda=\left(2\lambda+\frac{u}{4\lambda}\right)y_\lambda
  -\frac{x b_\lambda}{4\lambda}.
\end{equation}
If $b_\lambda=0$, the second identity makes $y_\lambda$ an $A$-eigenvector
orthogonal to the cyclic vector $x$. Skew-symmetry then makes it
orthogonal to every $A^jx$, so it vanishes, and the first identity gives
$B_\lambda=0$. Thus the linear functional $b$ is injective on every
nonzero eigenspace. Each such eigenspace has dimension one; skew-adjointness
implies semisimplicity, proving simplicity and the frequency count.
The cyclicity assumption describes a nonempty algebraic open set:
take distinct nonzero rotation frequencies for $A$, a nonzero component
of $x$ in every rotation plane, and, in odd dimension, a nonzero component
on the single zero line.
\end{proof}

\begin{lemma}[Generic additive separation without rank induction]
\label{lem:soodd-r20-separation}
For every $n\ge2$, the $m=n-1$ positive normal-metric transport frequencies
are generically free of nontrivial constant signed relations with at most
four occurrences. Consequently the distinct positive adjoint frequencies
are precisely
\[
 \omega_j,\quad 2\omega_j,\quad
 \omega_i+\omega_j,\quad |\omega_i-\omega_j|\quad(i<j),
\]
and their number is $m(m+1)$.
\end{lemma}
\begin{proof}
To exclude identities, it is enough to use a real boundary slice. Set
$x=re_0$, $r>0$, and
\[
 A=0\oplus\operatorname{diag}(a_1J_2,\ldots,a_qJ_2,0_\epsilon),
 \qquad n-1=2q+\epsilon.
\]
The nonzero part of the characteristic polynomial of $C$ is
\begin{equation}\label{eq:soodd-r20-boundary-char}
 (\lambda^2+r^2/8)^\epsilon
 \prod_{j=1}^q
 \left(\lambda^4+\frac{a_j^2+r^2}{4}\lambda^2+\frac{r^4}{64}\right).
\end{equation}
This follows by separating $x\wedge x^\perp$ and the horizontal directions
in \eqref{eq:soodd-r20-C}. The positive frequencies are
\[
 \omega_j^{\mathrm L}=\frac{\sqrt{a_j^2+2r^2}+a_j}{4},
 \quad
 \omega_j^{\mathrm S}=\frac{\sqrt{a_j^2+2r^2}-a_j}{4},
\]
with $r/(2\sqrt2)$ additionally present when $\epsilon=1$.
Fix $r$ and let the positive $a_j$ vary independently on a separated
chamber. In any constant linear relation, two derivatives with respect
to $a_j$ force the sum of the coefficients of
$\omega_j^{\mathrm L},\omega_j^{\mathrm S}$ to vanish, because their common
second derivative is $r^2/(2(a_j^2+2r^2)^{3/2})$. One derivative then forces
their difference to vanish. All such coefficients are zero, and so is
the coefficient of the additional constant frequency, if present.
Thus no nontrivial linear identity occurs even on this boundary slice.
There are only finitely many relevant four-occurrence comparisons. They
can therefore be avoided simultaneously, and simplicity and separation
persist under a small real perturbation into the cyclic set of
Lemma~\ref{lem:soodd-r20-observation}. Equivalently, the corresponding
algebraic discriminants are nonzero on a nonempty open set. This is an
identity-exclusion argument, not a claim that the cyclicity condition
holds at the unperturbed boundary point.
\end{proof}

\begin{lemma}[A rank-one difference on the nonstationary subspace]
\label{lem:soodd-r20-difference}
Write $R_+$ for the plus-sector Jacobi operator and
$\widetilde R_-=T^{-1}R_-T$. For every $V,W\in\operatorname{im}C$,
\begin{equation}\label{eq:soodd-r20-five}
 \boxed{\langle V,(\widetilde R_--R_+)W\rangle
  =5\langle H,V\rangle\langle H,W\rangle.}
\end{equation}
In particular, for any two nonzero transport eigenvectors,
\[
 \langle TV_\lambda,R_-TV_\mu\rangle
 -\langle V_\lambda,R_+V_\mu\rangle=5b_\lambda b_\mu.
\]
This is a statement on $\operatorname{im}C$, not an identity of the
uncompressed operators on all of $E$.
\end{lemma}
\begin{proof}
The isotropy projections in \eqref{eq:soodd-r20-normal-curv} are represented
by the skew and symmetric matrices
\[
 H_+(B,y)=[A,B]-\tfrac12(xy^T-yx^T),
 \qquad
 H_-(T(B,y))=-\{A,B\}-\tfrac12(xy^T+yx^T).
\]
Their squared forms use $-\operatorname{tr}$ and $\operatorname{tr}$,
respectively. The $-C^2$ terms cancel after pulling the minus sector back
by $T$. For arbitrary $V=(B,y)$ and $W=(D,z)$, expanding the two traces
gives the full difference
\begin{equation}\label{eq:soodd-r20-trace-difference}
 4\operatorname{tr}(ABAD)+2z^TBAx+2y^TDAx+(x^Ty)(x^Tz).
\end{equation}
Now $\operatorname{im}C=(\ker C)^\perp$. Orthogonality to $(D_0,0)$ with
$D_0x=0$ implies $B=x\wedge p$ with $p\perp x$; orthogonality to $X=(A,x)$
gives $x^Ty=\operatorname{tr}(AB)=2p^TAx$.
Similarly $D=x\wedge q$ and $x^Tz=2q^TAx$.
The four terms in \eqref{eq:soodd-r20-trace-difference} are then,
respectively, $2b_Vb_W,b_Vb_W,b_Vb_W,b_Vb_W$. Their sum proves
\eqref{eq:soodd-r20-five}. All contributions have been retained.
\end{proof}

\begin{lemma}[Stationary-to-rotation visibility]
\label{lem:soodd-r20-zero}
For a nonzero $C$-eigenvector $V_\lambda$ one has
\begin{equation}\label{eq:soodd-r20-zero}
 \boxed{
 \langle TX,R_-TV_\lambda\rangle
 =\frac{96\lambda^4+28u\lambda^2+u^2+2v}{4\lambda^2}\,b_\lambda.}
\end{equation}
On a nonempty generic set, this is nonzero simultaneously for every
nonzero transport eigenvalue. Here $TX=(-A,x)$ lies in $\ker C_-$;
it is not the geodesic vector in the plus sector.
\end{lemma}
\begin{proof}
Since $R_+X=0$, use \eqref{eq:soodd-r20-trace-difference} with its first
argument $X$. Formula~\eqref{eq:soodd-r20-eigen} yields
\[
 (Ax)^Ty_\lambda=-2\lambda b_\lambda,
 \qquad (A^2x)^Ty_\lambda=(4\lambda^2+u/2)b_\lambda,
\]
\[
 (A^3x)^Ty_\lambda
 =-\left[(2\lambda+u/(4\lambda))(4\lambda^2+u/2)
  +v/(4\lambda)\right]b_\lambda.
\]
Substitution gives the complete formula \eqref{eq:soodd-r20-zero}.
It remains to exclude a generic zero of its scalar factor; this does not
follow from $b_\lambda\ne0$ alone.

At the boundary in Lemma~\ref{lem:soodd-r20-separation}, $v=0$.
Putting $z=\lambda^2$ and $u=r^2$, the resultant for each quartic block is
\begin{equation}\label{eq:soodd-r20-resultant}
 \operatorname{Res}_z\left(
 z^2+\frac{a^2+u}{4}z+\frac{u^2}{64},\;
 96z^2+28uz+u^2\right)
 =\frac{u^2}{2}(4a^2-u)(3a^2-2u).
\end{equation}
It is nonzero, for example, when $a^2>4u$. On the additional unpaired
rotation, $z=-u/8$ gives $96z^2+28uz+u^2=-u^2\ne0$.
Thus there is a real boundary point at which the scalar factor does not
vanish on any nonzero eigenvalue. The associated resultant stays nonzero
under a small perturbation into the cyclic set. At that point all
$b_\lambda$ are nonzero, and this condition is generically satisfied.
The same perturbation can preserve all separations in
Lemma~\ref{lem:soodd-r20-separation}. No division by an unexamined spectral
gap is used.
\end{proof}

\begin{theorem}[Complete normal-metric classification, direct proof]
\label{thm:soodd-r20-normal}
For every integer $n\ge2$,
\[
 \boxed{k_{\min}(SO(2n+1)/U(n),g_1)=2n(n-1)+1.}
\]
For $m=n-1$ and generically distinct positive transport frequencies
$\omega_1,\ldots,\omega_m$, the generic curvature minimal polynomial is
\[
 \begin{split}
 P_{\min,X}(\lambda)={}&
 \lambda\prod_{j=1}^m(\lambda^2+\omega_j^2)(\lambda^2+4\omega_j^2)\\
 &\times\prod_{i<j}
 \left[\lambda^4+2(\omega_i^2+\omega_j^2)\lambda^2
  +(\omega_i^2-\omega_j^2)^2\right].
 \end{split}
\]
\end{theorem}
\begin{proof}
The involution splits both transport and curvature into the two real
sectors. Lemmas~\ref{lem:soodd-r20-observation} and
\ref{lem:soodd-r20-separation} show that the full candidate spectrum has
$m(m+1)$ distinct positive frequencies and a stationary packet, giving the
upper degree $1+2m(m+1)$.

For each doubled, sum, or difference frequency, take the corresponding
nonzero signed eigenvectors $V_\lambda,V_\mu$, with $\lambda+\mu\ne0$.
Their observed components $b_\lambda,b_\mu$ are nonzero.
Equation~\eqref{eq:soodd-r20-five} implies that the two sector pairings
cannot both vanish. The minus-sector transport eigenvalues are
$-\lambda,-\mu$, so both pairings represent the same real positive
frequency $|\operatorname{Im}(\lambda+\mu)|$. Visibility in one sector
is sufficient; no claim of visibility in both sectors is needed.
For the remaining zero-to-rotation frequencies use
Lemma~\ref{lem:soodd-r20-zero}. Finally,
\eqref{eq:soodd-r20-normal-curv} is positive semidefinite and has positive
trace when $x\ne0$, since $C\ne0$. Every nonstationary commutator packet
has trace zero, so the stationary curvature projection is nonzero.

All finitely many open conditions hold simultaneously. The packet-support
principle now gives the displayed polynomial and the generic cyclic degree
$1+2m(m+1)=2n(n-1)+1$. The normal-form saturation and the general
$C_0$ minimal-polynomial theorem identify this generic degree with the
intrinsic global degree. 
\end{proof}

\subsubsection{The complete low-rank metric lines}
\label{subsec:soodd-r21-lowrank}

\begin{lemma}[Low-rank upper relations and the two rank-three collisions]
\label{lem:soodd-r21-upper}
For $n=2$ write $A=aJ_2$, $x=(b,0)^T$, and set
\[
 w_+=\frac{a^2t^2}{4}+\frac{tb^2}{8},\qquad
 w_-=\frac{a^2(3t-4)^2}{4}+\frac{tb^2}{8}.
\]
The following polynomial annihilates the curvature sequence identically:
\begin{equation}\label{eq:soodd-r21-rank2upper}
 P_7(\lambda)=\lambda(\lambda^2+4w_+)
  (\lambda^2+w_-)(\lambda^2+4w_-).
\end{equation}
For $n=3$ put $A=aJ_2\oplus0$, $x=(b,0,c)^T$, $U=b^2+c^2$,
$d=t-1$ and $h_+=t/2$, $h_-=(3t-4)/2$. Then
\begin{align}
 S_\delta&=a^2(d^2+h_\delta^2)+\frac{tU}{4},\label{eq:soodd-r21-SP}\\
 P_\delta&=a^4d^2h_\delta^2+
 \frac{a^2b^2t(d^2+h_\delta^2)}8
 -\frac{a^2c^2tdh_\delta}{4}+\frac{t^2U^2}{64},\notag\\
 \det(\lambda I-C_\delta)&=\lambda^2
  (\lambda^4+S_\delta\lambda^2+P_\delta),\notag\\
 S_\delta^2-4P_\delta
 &=a^2(d+h_\delta)^2
  \left(a^2(d-h_\delta)^2+\frac{tc^2}{2}\right).\label{eq:soodd-r21-discriminant}
\end{align}
The global upper degree is $25$. It improves to $17$ at $t=2/3$ and
$t=6/5$.
\end{lemma}
\begin{proof}
For rank two, in the coordinates $(q,y_1,y_2)$ with $B=qJ_2$,
formula~\eqref{eq:soodd-transport-blocks} gives the matrix
\[
 C_\delta=\begin{pmatrix}0&0&-b/4\\0&0&ah_\delta\\tb/2&-ah_\delta&0\end{pmatrix},
 \qquad h_+=t/2,\quad h_-=(3t-4)/2
\]
whose characteristic polynomial is $\lambda(\lambda^2+w_\delta)$.
For $n=2$ the plus sector has dimension three and its generic kernel is
$\R X$. Since $R_+X=0$, restrict first to $X^\perp\cap E_+$; only the
doubled frequency is retained there. The minus sector contributes its
ordinary and doubled frequencies. This proves
\eqref{eq:soodd-r21-rank2upper}; it does not divide a specialized
square-free polynomial by a possibly shared frequency factor.
For rank three, let $J_{ij}=e_i e_j^T-e_j e_i^T$. The positive
eigenspace of the involution in Proposition~\ref{prop:soodd-r15-upper}
has basis $(J_{13},0),(0,e_2)$. The restriction of $-C_\delta^2$
to this space, obtained from \eqref{eq:soodd-transport-blocks}, is
\[
 \begin{pmatrix}
 a^2d^2+tU/8&-ac(d+h_\delta)/4\\
 -act(d+h_\delta)/2&a^2h_\delta^2+tU/8
 \end{pmatrix}
\]
Its trace and determinant are $S_\delta$ and $P_\delta$. The other
involution eigenspace has dimension four, so the two additional zero
roots give the stated characteristic polynomial. The discriminant is
the square of the difference of the diagonal entries plus four times
the product of the off-diagonal entries, yielding
\eqref{eq:soodd-r21-discriminant}.

Thus a sector has two rotation-frequency squares with sum $S$ and
product $P$. Its symmetric endomorphism action is annihilated by
$\lambda G_{S,P}(\lambda)$, where
\[
\begin{split}
G_{S,P}(\lambda)={}&(\lambda^4+S\lambda^2+P)
 (\lambda^4+4S\lambda^2+16P)\\
 &\cdot(\lambda^4+2S\lambda^2+S^2-4P).
\end{split}
\]
Thus $\lambda G_{S_+,P_+}G_{S_-,P_-}$ is an upper polynomial of degree
$25$. In \eqref{eq:soodd-r21-discriminant}, the plus discriminant
vanishes identically precisely at $t=2/3$, and the minus one at $t=6/5$,
within the positive metric range. The collapsed sector then has only
one nonzero frequency magnitude $\omega$, with $\omega^2=S/2$.
Skew-adjointness rules out nilpotent blocks. Its symmetric action has
upper polynomial $\lambda(\lambda^2+\omega^2)(\lambda^2+4\omega^2)$,
of degree five. The other sector has upper degree thirteen. Sharing the
stationary factor gives the upper degree $5+13-1=17$.

The coefficients used here are polynomial invariants on the normal
form: $a^2$ is the vertical norm up to a fixed factor,
$a^2b^2=\|Ax\|^2$, and $a^2c^2=a^2\|x\|^2-\|Ax\|^2$.
They descend to the tangent representation. The polynomial curvature identities therefore extend from the dense
isotropy saturation.
\end{proof}

\begin{theorem}[Uniform low-rank classification]
\label{thm:soodd-r21-lowrank}
For every real $t>0$,
\[
 k_{\min}(SO(5)/U(2),g_t)=
 \begin{cases}7,&t\notin\{1,2\},\\5,&t=1,\\1,&t=2,\end{cases}
\]
and
\[
 k_{\min}(SO(7)/U(3),g_t)=
 \begin{cases}
 25,&t\notin\{2/3,1,6/5,2\},\\
 17,&t\in\{2/3,6/5\},\\
 13,&t=1,\\1,&t=2.
 \end{cases}
\]
\end{theorem}
\begin{proof}
In rank two the three possible nonstationary frequencies in
\eqref{eq:soodd-r21-rank2upper} can be tested without taking determinants
of Krylov matrices. Put $G=\diag(2t,1,1)$, the metric matrix in the
coordinates of the preceding proof, and $e=(0,0,1)^T$. For either sector,
write
\[
 v_\delta=C_\delta e=(-b/4,ah_\delta,0)^T,\qquad
 k_\delta=(2ah_\delta,tb,0)^T
\]
Then $C_\delta k_\delta=0$, $C_\delta v_\delta=-w_\delta e$ and
$\|v_\delta\|^2=w_\delta$. For $b\ne0$, the vectors $v_\delta,e$ span
the rotation plane and $k_\delta$ spans its orthogonal complement.
The sector curvature formulas
\eqref{eq:soodd-sector-jacobi-v}--\eqref{eq:soodd-sector-jacobi-b}
give
\[
 R_+=\begin{pmatrix}
 tb^2/8&-tab/8&0\\
 -t^2ab/4&t^2a^2/4&0\\
 0&0&r
 \end{pmatrix},\qquad
 R_-=\begin{pmatrix}
 4a^2+tb^2/8&3ab(4-t)/8&0\\
 3tab(4-t)/4&t^2a^2/4+b^2&0\\
 0&0&r
 \end{pmatrix}
\]
where $r=t^2a^2/4+(8-3t)b^2/8$. In particular, the pairings of $e$
with $R_\delta v_\delta$ and $R_\delta k_\delta$ vanish. In the rotation
plane the curvature compression is diagonal in the orthonormal basis
$v_\delta/\sqrt{w_\delta},e$. Its traceless part, corresponding to the
doubled frequency, is nonzero precisely when
\[
 L_\delta=\langle v_\delta,R_\delta v_\delta\rangle
              -w_\delta\langle e,R_\delta e\rangle
\]
is nonzero. Direct substitution gives
\begin{align*}
 L_+&=\frac{b^2t(t-2)}{16}(2a^2t+b^2)\\
 L_-&=\frac{b^2t(t-2)}{16}(22a^2t-40a^2+b^2)
\end{align*}
The ordinary frequency in the minus sector is determined by the
kernel-to-plane pairing
\[
 \langle k_-,R_-v_-\rangle
 =-abt(t-2)\bigl(a^2(3t^2-16t+16)-b^2\bigr)
\]
All three displayed polynomials in $a,b$ are nonzero for every fixed
$t>0$ with $t\ne2$. The three positive frequencies
$2\sqrt{w_+},\sqrt{w_-},2\sqrt{w_-}$ are generically distinct unless
$t=1$ or $2$: indeed $w_+-w_-=-2a^2(t-1)(t-2)$, whereas comparisons
of $4w_+$ with $w_-$ have different coefficients of $b^2$.
Finally $\tr R_+=t^2a^2/2+(4-t)b^2/4$ is not identically zero at any
positive $t$, so the stationary component is present. For $t\ne1,2$
this proves that \eqref{eq:soodd-r21-rank2upper} is the generic curvature
minimal polynomial. At $t=1$ the two doubled frequencies coincide and
the ordinary minus frequency remains present, giving degree five, in
agreement with Theorem~\ref{thm:soodd-r20-normal}. The case $t=2$ follows
from Theorem~\ref{thm:soodd-r21-symmetric}.

In rank three we use exact lower bounds for an indeterminate metric
parameter. For integer slice data form
\[
 \widehat C=4C,\quad \widehat R=8R,\qquad
 \widehat B_j=(\ad\widehat C)^j\widehat R
  =8\cdot4^j(\ad C)^jR.
\]
Their entries are in $\Z[t]$. The indicated constant column rescalings
preserve rank at every metric parameter.

In rank three, use $(a,b,c)=(2,3,5)$ and $(3,5,7)$.
The two recorded $25\times25$ minors have degrees $291$ and $293$, and
\begin{equation}\label{eq:soodd-r21-gcd3}
 \gcd(\Delta_{3,1},\Delta_{3,2})
 =t^{37}(t-2)^{50}(t-1)^{13}(3t-2)^{11}(5t-6)^{11}
\end{equation}
up to a nonzero rational constant. These are exact gcd computations in
$\Q[t]$, not reconstructions of a gcd inferred from a sample of primes.
At every positive parameter outside $\{2/3,1,6/5,2\}$ at least
one of these minors is nonzero. This conclusion includes all irrational
parameters.

At $t=2/3$ and $6/5$, the independent ambient Koszul construction at
$(a,b,c)=(2,3,5)$ gives nonzero $17\times17$ minors over $\Q$.
Their integer-scaled determinants have respectively $194$ and $238$
decimal digits. Their residues, after the explicitly stored independent
basis and scaling, are
\[
\begin{array}{c|rr}
 t&\bmod\,1000003&\bmod\,1000033\\\hline
 2/3&654701&183698\\
 6/5&596321&976711
\end{array}
\]
and separate integer elimination agrees with the exact determinants.
The upper relations in Lemma~\ref{lem:soodd-r21-upper} now prove all
nonendpoint assertions. At $t=1$ use Theorem~\ref{thm:soodd-r20-normal}. At $t=2$ use Theorem~\ref{thm:soodd-r21-symmetric}.
The general $C_0$ theorem identifies these generic cyclic degrees with
the global minimal-polynomial degrees.

The rank-three determinant computation uses fraction-free elimination
with exact divisions. The determinant polynomials are also checked by
integer modular elimination at $351$ field points per witness and prime,
exceeding the degree bound $350$; two modular gcd checks agree with
\eqref{eq:soodd-r21-gcd3}. The sector matrix model agrees with the full
ambient Koszul--Nomizu construction in an independent orthogonal basis
for free $t,a,b,c$.
\end{proof}

\begin{remark}
The direct rank-two argument can also be compared with exact Krylov
minors. At $(a,b)=(2,3)$ and $(3,5)$, two recorded $7\times7$ minors
in the above integral scaling have degree $26$ and gcd, up to a nonzero constant, equal to
\begin{equation}\label{eq:soodd-r21-gcd2}
 t^4(t-1)^2(t-2)^8
\end{equation}
The separate modular calculation uses $36$ field points, exceeding the
degree bound $35$. Neither this gcd nor a finite set of metric values is
needed in the rank-two proof.
\end{remark}

\begin{theorem}[Complete SO-odd classification]\label{thm:soodd-full}
The following classification combines Corollary~\ref{cor:soodd-r19-degree}
for the high-rank nonendpoint line, Theorem~\ref{thm:soodd-r20-normal}
for the normal metric, and Theorems~\ref{thm:soodd-r21-symmetric}
and~\ref{thm:soodd-r21-lowrank} for the endpoint and low-rank cases.

For \(n\ge4\),
\[
 k_{\min}(g_t)=
 \begin{cases}
 \left(\left\lfloor n^2/2\right\rfloor+1\right)^2,&t\notin\{1,2\},\\[1mm]
 2n(n-1)+1,&t=1,\\[1mm]
 1,&t=2.
 \end{cases}
\]
For \(n=3\),
\[
 k_{\min}(g_t)=
 \begin{cases}
 25,&t\notin\{2/3,1,6/5,2\},\\
 17,&t\in\{2/3,6/5\},\\
 13,&t=1,\\
 1,&t=2.
 \end{cases}
\]
For \(n=2\), the nonexceptional value of \(k_{\min}\) is \(7\), with values \(5\) and \(1\) at \(t=1\) and \(t=2\), respectively.
\end{theorem}

\begin{remark}[The case \(SO(5)/U(2)\)]
Theorem~\ref{thm:soodd-r21-lowrank} proves the degrees $7,5,1$ directly in the present normalization. The comparison with \cite[Theorem~1]{AriasArvanitoyeorgosNaveira2011} is not used as a premise.
\end{remark}

\begin{remark}
The ratios \(2/3\) and \(6/5\) in rank three arise from the four-dimensional Hodge coincidences in the restrictions \(C_X^\pm\).  At those ratios the intrinsic rank-three candidate polynomial has smaller degree, whereas the rank-five witness has the full transverse rank.  The independent rank-five basis and the now complete Proposition~\ref{prop:soodd-stab} propagate the nonendpoint formula through all higher odd ranks; the exceptional rank-three statements are now independently proved by Theorem~\ref{thm:soodd-r21-lowrank}, not by that induction.
\end{remark}

\section{\texorpdfstring{The family \(SU(2n+1)/(U(1)\times Sp(n))\)}{The family SU(2n+1)/(U(1) x Sp(n))}}\label{sec:su-sp}
The circle quotient has a real trace-free transport sector and a
complex exterior-square sector. Their different symmetry types determine
the possible adjoint frequencies. At rank three an additional coincidence
within the exterior-square sector changes the candidate polynomial.

\subsection{Transport blocks and the adapted subspace}
In the ambient special unitary Lie algebra use
\[
 Q(U,V)=-\tfrac12\tr(UV),\qquad
 g_t=tQ|_{\p}+Q|_{\q}
\]
where $\p=\mathfrak{su}(2n)\ominus\mathfrak{sp}(n)$ and
$\q\cong\C^{2n}$. With $A\in\mathfrak{su}(n)$ and $B^T=-B$, the
vertical and horizontal coordinates are given by
\[
 p(A,B)=\begin{pmatrix}A&B&0\\\bar B&A^T&0\\0&0&0\end{pmatrix},\qquad
 q(w,\eta)=\begin{pmatrix}0&0&w\\0&0&\bar\eta\\-w^*&-\eta^T&0\end{pmatrix}
\]
Here $w,\eta\in\C^n$. The vertical embedding follows from the
$(-1)$-eigenspace of the involution $Y\mapsto J\bar YJ^{-1}$ on
$\mathfrak{su}(2n)$, with
$J=\left(\begin{smallmatrix}0&I\\-I&0\end{smallmatrix}\right)$.
In particular, multiplication by $-i$ identifies this space with the
trace-free quaternionic Hermitian matrices. The quaternionic spectral
theorem diagonalizes the vertical component by $Sp(n)$; each
quaternionic diagonal entry has real multiplicity four, or complex
multiplicity two. The residual $Sp(1)$ in each quaternionic coordinate
acts transitively on its unit sphere and puts the horizontal component
in real form. Hence the isotropy saturation of the real slice
\[
 X=x+v=p(D,0)+q(r,0),\qquad
 D=i\diag(d_1,\ldots,d_n),\quad \sum_i d_i=0,\quad r\in\R^n
\]
is the whole tangent space. Denote the slice by $\Sigma$.

Let $\mathfrak k=\mathfrak u(1)\oplus\mathfrak{sp}(n)$. The reductive
brackets satisfy
\[
 [\p,\p]\subset\mathfrak k,\qquad
 [\p,\q]\subset\q,\qquad
 [\q,\q]\subset\mathfrak k\oplus\p
\]
For $z=\diag(D,-D,0)$, one has $[z,x]=0$ and $[z,v]=[x,v]$.
The homogeneous Koszul formula gives
\[
 \Lambda_{x+v}(y+w')=
 \frac12[v,w']_{\p}+\frac{2-t}{2}[x,w']+\frac t2[v,y]
\]
for $y\in\p$, $w'\in\q$. In particular
$\Lambda_XX=(1-t)[x,v]$, so $Z_t(X)=(t-1)z$ is a geodesic
correction. Write $C_X=\Lambda_X+\ad(Z_t(X))|_{\m}$.

The two real subspaces
\[
 S_+\simeq\mathfrak{su}(n)\oplus\C^n,\qquad
 S_-\simeq\Lambda^2\C^n\oplus\C^n
\]
are invariant under $C_X$. In the coordinates $(A,w)$ and $(B,\eta)$,
respectively, the restrictions are
\begin{align*}
 C_+^{(t)}(A,w)&=\left(
 (t-1)[D,A]+\tfrac14(wr^*-rw^*)_0,\
 \tfrac t2(Dw-Ar)\right)\\
 C_-^{(t)}(B,\eta)&=\left(
 (t-1)(DB+BD)+\tfrac14(\eta r^T-r\eta^T),\
 \tfrac{3t-4}{2}D\eta-\tfrac t2Br\right)
\end{align*}
where the subscript $0$ means trace-free part. Indeed the projection of
$[v,q(w,\eta)]$ to $\p$ has coordinates
$((wr^*-rw^*)_0/2,(\eta r^T-r\eta^T)/2)$, by the involution above
and removal of the scalar diagonal part. The brackets with $z$ act on
the vertical coordinates by $[D,A]$ and $DB+BD$, respectively, and on
both horizontal coordinates by multiplication by $D$. In contrast, the
bracket with $x$ acts on the latter by $D$ and $-D$, since the lower
horizontal coordinate was conjugated. Finally $[v,p(A,B)]$ has
horizontal coordinates $(-Ar,-Br)$. Substituting these expressions in
the Koszul formula and adding the correction gives the two restrictions.

\begin{proposition}[Order-four symmetry and the adapted subspace]\label{prop:circle-order4-symmetry}
Let $\Xi=\diag(I_n,-iI_n,1)$, with a central scalar if needed to make
its determinant one. Conjugation by $\Xi$ defines an isometry fixing the
origin and every $X\in\Sigma$. Its tangent action $T$ is the identity on
$S_+$ and the complex structure $J_-$ on $S_-$. Thus
\[
 \mathcal W=\{S\in\Sym(\m):TS=ST\}
 =\Sym(S_+)\oplus\operatorname{Herm}(S_-)
\]
is an adapted subspace over $\Sigma$.
\end{proposition}
\begin{proof}
On the first $2n$ coordinates the symplectic form is multiplied by
$-i$ under $\Xi$, so conjugation normalizes $Sp(n)$ and the central
circle. It preserves $Q$ and the two metric summands. The displayed
coordinates show that $\Xi$ fixes $(A,w)$ and multiplies $(B,\eta)$ by
$i$. In particular it fixes $X$ and its chosen correction $Z_t(X)$.
Naturality of the connection and the curvature gives
$TC_X=C_XT$ and $TR_X=R_XT$. An off-diagonal map from $S_+$ to $S_-$
commuting with $T$ would have image in the real $1$-eigenspace of
$J_-$, which is zero; self-adjointness removes the reverse map as well.
The symmetric endomorphisms of $S_-$ commuting with $J_-$ are the
Hermitian endomorphisms of that complex block. The commutator action of
$C_X$ preserves the resulting subspace, which contains $R_X$ and hence
its entire Krylov sequence.
\end{proof}

\begin{figure}[t]
\centering
\begin{tikzpicture}[
 scale=.9,transform shape,
 >=Latex,
 block/.style={rectangle,draw,rounded corners,minimum width=35mm,minimum height=11mm,align=center,font=\small},
 branch/.style={rectangle,draw,rounded corners,minimum width=28mm,minimum height=9mm,align=center,font=\scriptsize},
 arr/.style={->,line width=.9pt},
 every node/.style={font=\small}
]
\node[block] (sym) at (0,2.0) {fixed order-four symmetry $T$\\$T|_{S_+}=1,\quad T|_{S_-}=J_-$};
\node[block] (plus) at (-3.2,.55) {$\Sym(S_+)$\\real symmetric block};
\node[block] (minus) at (3.2,.55) {$\operatorname{Herm}(S_-)$\\complex Hermitian block};
\draw[arr] (sym)--(plus);
\draw[arr] (sym)--(minus);
\node[branch] (pbr) at (-3.2,-1.15) {$\omega_i^+,\ 2\omega_i^+$\\$|\omega_i^+\!\pm\!\omega_j^+|$};
\node[branch] (mbr) at (3.2,-1.15) {$|\nu_i^-\! -\!\nu_j^-|$};
\draw[arr] (plus)--(pbr);
\draw[arr] (minus)--(mbr);
\node[draw,rounded corners,align=center,font=\scriptsize,minimum width=74mm,minimum height=9mm] (sep) at (0,-2.75)
{distinct spectral values of $D_X|_{\mathcal W}$};
\draw[arr] (pbr)--(sep);
\draw[arr] (mbr)--(sep);
\end{tikzpicture}
\caption{The adjoint-frequency types allowed by the fixed order-four symmetry.}
\label{fig:circle-transport-branches}
\end{figure}
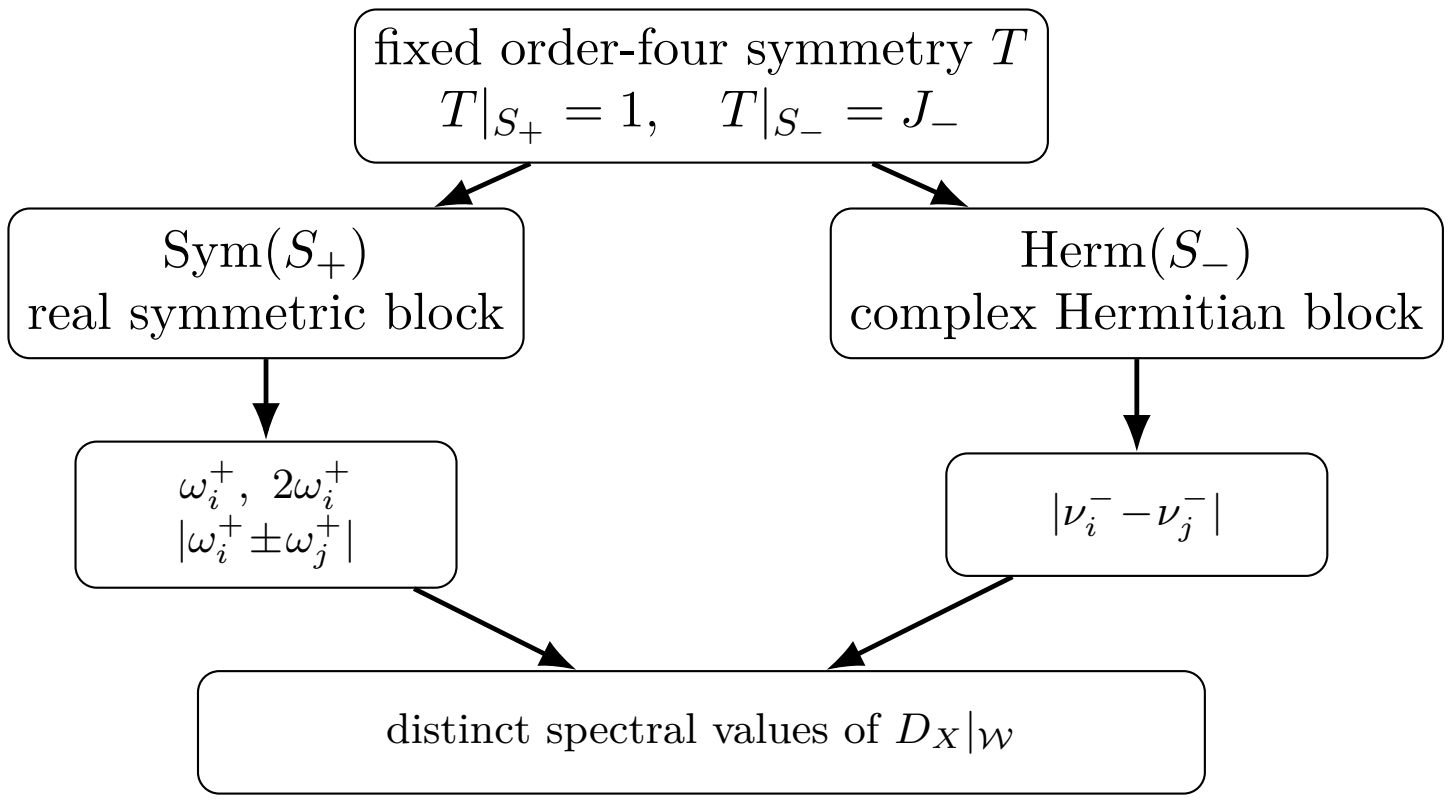

\subsection{Generic operator spectrum and candidate polynomial}\label{subsec:su-sp-partA-spectrum}
Put $m=\binom{n+1}{2}$. The plus transport interchanges the real
subspaces with coordinates
\[
 (K,v)\in\mathfrak{so}(n)\oplus\R^n,\qquad
 (H,u)\in\operatorname{Sym}_0(n,\R)\oplus\R^n
\]
where $A=K+iH$ and $w=u+iv$. This follows term by term from the formula
for $C_+^{(t)}$. Their dimensions are $m$ and $m+n-1$, so
$C_+^{(t)}$ has at most $m$ rotation frequencies, counting multiplicities,
and nullity at least $n-1$. For $n\ge2$ the zero eigenspace is therefore
nontrivial. If $\omega_i^+$ are its distinct positive rotation
frequencies, the possible positive adjoint frequencies on $\Sym(S_+)$
are
\[
 \omega_i^+,\qquad 2\omega_i^+,\qquad
 |\omega_i^+\pm\omega_j^+|\quad(i<j)
\]
Their number is at most $m(m+1)$. The minus block has complex dimension
$m$ and its transport is complex-linear and skew-adjoint. If $\nu_i^-$
are the real eigenvalue parameters of $-iC_-^{(t)}$, the Hermitian
endomorphisms have only the positive adjoint frequencies
\[
 |\nu_i^--\nu_j^-|\quad(i<j)
\]
with at most $\binom m2$ distinct values.

For a fixed $t$, let $\mathcal F_{t,X}$ be the distinct positive
adjoint-frequency branches of these two types, taken in a normal
splitting field and without repetitions. The generic operator minimal
polynomial on $\mathcal W$ is
\begin{equation}\label{eq:circle-transport}
 P^{\mathrm{cand}}_{t,X}(\lambda)
 =\lambda\prod_{\mu\in\mathcal F_{t,X}}(\lambda^2+\mu^2)
\end{equation}
The transport matrices are polynomial on $\Sigma$. The eigenvalues of
the induced commutator on $\mathcal W$ are integral over $\R[\Sigma]$,
and their distinct set is Galois stable, so the integral-descent
argument of Section~\ref{sec:formalism} gives
$P^{\mathrm{cand}}_t\in\R[\Sigma][\lambda]$. Its specialization
annihilates $R_X$ on the whole slice by the polynomial curvature-jet
identity. Monic division on $\Sigma\cap U(o)$ and
Lemma~\ref{lem:slice-genericity} then give
\[
 P_{\min}(M,g_t,o)|_\Sigma\mid P^{\mathrm{cand}}_t
 \qquad\text{in }\R[\Sigma][\lambda]
\]
This argument does not require a global invariant polynomial extension
of the operator product. In particular
\[
 k_{\min}(M,g_t)\le\deg P^{\mathrm{cand}}_t
 \le 1+2\left(m(m+1)+\binom m2\right)=3m^2+m+1
\]
The upper bound is attained only if the transport frequency expressions
are generically distinct and each resulting adjoint eigenspace has a
nonzero curvature projection. We first determine the frequency
coincidences.

\subsection{Spectral separation and the rank-three resonance}\label{subsec:su-sp-partA-separation}
Fix $n\ge3$ and a metric parameter $t>0$, $t\notin\{1,2\}$.
We use the signed continuations of the simple nonzero boundary eigenvalues
of $-iC_+$, choosing one label from each opposite pair,
\[
 A_{ij}(0)=\alpha(d_i-d_j)\quad(i<j),\qquad
 H_i(0)=c d_i
\]
and the complex minus labels
\[
 B_{ij}(0)=\alpha(d_i+d_j),\qquad Q_i(0)=\gamma d_i
\]
where
\[
 \alpha=t-1,\quad c=t/2,\quad
 \beta=(2-t)/2=c-\alpha=\alpha-\gamma,\quad
 \gamma=(3t-4)/2
\]
The plus labels are chosen modulo sign. Away from the Cartan zero
cluster the plus boundary spectrum is simple
for generic trace-zero $d$. Indeed the signed pair differences are distinct
linear forms, and none is proportional to a single coordinate modulo the
trace relation. In rank three the latter assertion follows by comparing the
three coefficients after subtracting a common constant. In the minus sector,
two distinct pair sums are unequal as linear forms, including complementary
pairs in rank four. A pair sum can be proportional to a single coordinate
on the trace hyperplane only in rank three, where $d_i+d_j=-d_k$ for the
remaining index. Thus the minus spectrum is simple except when $\gamma=0$
or when $n=3$ and $\gamma=-\alpha$, that is, at $t=4/3$ and at
$(n,t)=(3,6/5)$, respectively.

Differentiating the transport blocks in a horizontal direction gives
\begin{equation}\label{eq:circle-dotC}
 \boxed{
 \dot C_vy=\frac t2[v,y],
 \qquad
 \dot C_vw=\frac12[v,w]_{\p}}
\end{equation}
for \(y\in\p^{\C}\), \(v,w\in\q^{\C}\).  On the decoupled slice \(r=0\), let \(A_{ij}\) and \(B_{ij}\) also denote their root-type eigenlines, and let \(p_i\) and \(q_i\) denote the eigenlines for \(H_i\) and \(Q_i\), represented by \(\C(0,e_i)\), and let \(\mathfrak t\) denote the structural Cartan zero cluster in \(S_+\).  The same labels denote their algebraic continuations in the chosen splitting extension.  Thus the marked transport-incidence graphs contain
\[
 A_{ij}\longleftrightarrow p_i,p_j,
 \qquad
 \mathfrak t\longleftrightarrow p_i
\]
in \(S_+\), and
\[
 B_{ij}\longleftrightarrow q_i,q_j
\]
in \(S_-\).

\begin{lemma}[Complete one-control eigenvalue coefficients]\label{lem:r23-control}
Put $L_{ki}=\alpha d_k+\beta d_i$. When the relevant boundary eigenvalue
is simple, the coefficient of second total horizontal degree is
\begin{align*}
 [A_{ij}]_2&=\frac t8\left(\frac{r_i^2}{L_{ij}}-
  \frac{r_j^2}{L_{ji}}\right),\\
 [H_i]_2&=\frac{n-1}{4n}\frac{r_i^2}{d_i}
  +\frac t8\sum_{k\ne i}\frac{r_k^2}{L_{ki}},\\
 [B_{ij}]_2&=\frac t8\left(\frac{r_i^2}{L_{ij}}+
  \frac{r_j^2}{L_{ji}}\right),\\
 [Q_i]_2&=-\frac t8\sum_{k\ne i}\frac{r_k^2}{L_{ki}}
\end{align*}
Here $[\cdot]_2$ denotes the quadratic term under $r\mapsto\varepsilon r$.
These are complete coefficients, including the Cartan contribution in
$[H_i]_2$.
\end{lemma}
\begin{proof}
Complexify the real plus block using independent variables $w,z=\bar w$
and arbitrary trace-free $A$. Its action is
\[
 (A,w,z)\longmapsto
 \left(i\alpha[d,A]+\frac14(wr^T-rz^T)_0,
  icdw-cAr,-icdz+cA^Tr\right),
 \qquad d=\diag(d_i)
\]
At $r=0$ all off-diagonal and vector coordinates are diagonal eigenvectors;
the diagonal trace-free matrices form the zero cluster. Along $r_k=u$,
the two coefficients of every off-diagonal/vector edge have product
$-t/8$. The ordinary second-order formula
$\sum_b L_{ab}L_{ba}/(\lambda_a-\lambda_b)$ gives the displayed fractions.
For $H_k$ the whole Cartan excursion is
\[
 w_k\longmapsto\tfrac14(E_{kk}-I/n)
  \longmapsto-\tfrac c4(1-1/n)w_k
\]
Division by $icd_k$, followed by division by $i$ to recover the real
frequency parameter, gives $(n-1)/(4nd_k)$. For a fixed simple label,
only the indicated individual controls enter a two-edge return; there
are no other quadratic terms. The minus calculation follows directly
from its displayed complex-linear block.
\end{proof}

\begin{lemma}[Uniform separation within the complex minus block]\label{lem:circle-marked-separation}
Let $n\ge3$ and fix $t>0$ outside $\{1,2,4/3\}$; when $n=3$, also
exclude $t=6/5$. Every constant-coefficient linear identity among the labeled
complex eigenvalue parameters of $C_-$ is a multiple of their trace.
In particular their distinct adjoint differences are generically
pairwise distinct, up to the unavoidable reversal of orientation.

\end{lemma}
\begin{proof}
Put $\alpha=t-1$, $\gamma=(3t-4)/2$, and $\beta=\alpha-\gamma=(2-t)/2$.
At $r=0$ the simple labels are
$\nu_{ij}=\alpha(d_i+d_j)$ and $\nu_i=\gamma d_i$.
By Lemma~\ref{lem:r23-control}, the control $r_k$ acts on every edge
$B_{ik}\leftrightarrow q_i$, $i\ne k$. For an alleged relation
$\sum_{i<j}c_{ij}\nu_{ij}(r)+\sum_i e_i\nu_i(r)=0$,
the complete coefficient of $r_k^2$ is
\begin{equation}\label{eq:r22-complete-minus-control}
 \frac t8\sum_{i\ne k}
 \frac{c_{ik}-e_i}{\alpha d_k+\beta d_i}
\end{equation}
Here $c_{ki}=c_{ik}$, and the displayed rational function vanishes.

For $n\ge4$, two pole forms in this sum are nonproportional on
$\sum d_i=0$: a coordinate outside $\{i,j,k\}$ first forces the
multiple of the trace relation to vanish, and then $\alpha\beta\ne0$
excludes proportionality. For $n=3$, after eliminating $d_j$, their
coefficient determinant is
\[
 \beta(2\alpha-\beta)=\frac{(2-t)(5t-6)}4
\]
which is nonzero under the hypotheses. Taking the residue at each
individual pole of \eqref{eq:r22-complete-minus-control} now forces
$c_{ik}=e_i$. Varying the control and interchanging its ends forces
$c_{ik}=e_i=e_k$ for every pair. All coefficients are therefore equal,
and the only possible relation is the trace identity. There are
$m\ge6$ labels, so a nontrivial relation with at most four occurrences
cannot be such a trace relation. The assertion about adjoint
frequency differences follows.
\end{proof}

\begin{proposition}[Uniform real plus separation]\label{prop:r23-plus}
For $n\ge3$ and each fixed $t>0$, $t\notin\{1,2\}$, the $m$ signed
plus labels $A_{ij},H_i$ have no nonzero constant-coefficient linear
identity. In particular all $m(m+1)$ positive adjoint-frequency labels
on $\Sym(S_+)$ are generically distinct.
\end{proposition}
\begin{proof}
Write the alleged identity as $\sum_{i<j}a_{ij}A_{ij}+\sum e_iH_i=0$
and extend $a_{ki}=-a_{ik}$. The complete coefficient of $r_k^2$ is
\[
 \frac{n-1}{4n}\frac{e_k}{d_k}
 +\frac t8\sum_{i\ne k}\frac{a_{ki}+e_i}{L_{ki}}
\]
The divisor $d_k=0$ is distinct from all the other divisors in this sum
on the trace-zero diagonal hyperplane. Thus $e_k=0$ for every $k$.
For $n\ge4$ the $L_{ki}$ are pairwise nonproportional. For $n=3$ their
proportionality determinant is $(2-t)(5t-6)/4$. Except at $6/5$, the
individual residues give every $a_{ki}=0$. At $n=3,t=6/5$, the two
forms for a fixed $k$ are opposite, so the residue says
$a_{ki}=a_{kj}$ for the other two indices. Antisymmetry on three
indices forces all three coefficients to vanish. The structural zero
cluster persists by the bipartition and has generic dimension $n-1$;
therefore zero-to-rotation labels really occur on $\Sym(S_+)$. Any
coincidence of the listed positive adjoint frequencies would give a
nontrivial identity involving at most four signed plus occurrences.
\end{proof}

\begin{proposition}[Joint separation at regular boundary parameters]\label{prop:r23-joint}
Let $n\ge3$, $t>0$, $t\notin\{1,2,4/3\}$, excluding $(n,t)=(3,6/5)$.
The only constant-coefficient identities among all the signed plus
labels and complex minus labels are multiples of the minus trace.
Consequently no positive plus adjoint-frequency branch equals a
positive minus adjoint-frequency branch identically.
\end{proposition}
\begin{proof}
Write a joint identity using coefficients $a_{ij},e_i,b_{ij},f_i$ for
$A_{ij},H_i,B_{ij},Q_i$, respectively, and set $b_{ki}=b_{ik}$.
Lemma~\ref{lem:r23-control} gives
\begin{equation}\label{eq:r23-joint-control}
 \frac{n-1}{4n}\frac{e_k}{d_k}
 +\frac t8\sum_{i\ne k}
 \frac{a_{ki}+e_i+b_{ki}-f_i}{L_{ki}}=0
\end{equation}
The Cartan pole first gives $e_k=0$. The remaining distinct divisors give
$a_{ki}+b_{ki}=f_i$. Interchanging $i,k$ yields
\[
 a_{ki}=\frac{f_i-f_k}{2},\qquad
 b_{ki}=\frac{f_i+f_k}{2}
\]
The original identity at $r=0$ now reduces, using $\sum d_i=0$, to
\[
 (\gamma-\alpha)\sum_i f_i d_i=-\beta\sum_i f_i d_i=0
\]
Since $\beta\ne0$, all $f_i$ are equal. Thus $a=e=0$ and all minus
coefficients are equal: exactly the trace identity. A comparison of
adjoint differences has total coefficient zero on the minus labels,
so it cannot be a nonzero multiple of that trace. A mixed comparison
also has a nonzero plus coefficient and is therefore impossible.
\end{proof}

\subsubsection*{The rank-three duality ratio}
The exceptional boundary parameter $n=3$, $t=6/5$ is explained by the duality
\[
 \Lambda^2\C^3\simeq(\C^3)^*
\]
Identify \(B\in\Lambda^2\C^3\) with a vector \(b\in\C^3\) by the cross product.  Since \(\operatorname{tr}D=0\),
\[
 DB+BD=-[Db]_\times
\]
Thus
\[
 C_-^{(t)}=
 \begin{pmatrix}
 -(t-1)D&\frac14R_r\\[1mm]
 \frac t2R_r&\frac{3t-4}{2}D
 \end{pmatrix}
\]
on \(\C^3\oplus\C^3\), where \(R_ru=r\times u\).  At
\[
 -(t-1)=\frac{3t-4}{2}
\]
i.e. at
\[
 \boxed{t=\frac65}
\]
the diagonal coefficients agree.  The block becomes similar to
\[
 A_+\oplus A_-,
 \qquad
 A_\pm=-\frac15D\pm\sqrt{\frac3{20}}R_r
\]
Since \(D^T=D\) and \(R_r^T=-R_r\), one has \(A_-=A_+^T\), and therefore
\[
 \chi_{C_-^{(6/5)}}(\lambda)=\chi_{A_+}(\lambda)^2
\]
The three complex eigenvalues occur twice.  Writing
\[
 S=\frac1{25}\sum_i d_i^2+\frac3{10}\|r\|^2,
 \qquad
 Q=\frac{d_1d_2d_3}{125}-\frac3{100}\sum_i d_ir_i^2
\]
one obtains
\[
 \chi_{A_+}(\lambda)=\lambda^3+\frac S2\lambda-iQ
\]
and the adjoint annihilator for the Hermitian \(S_-\)-block
\[
 p_-(\lambda)=\lambda\left[
 \lambda^6+3S\lambda^4+\frac94S^2\lambda^2
 +\left(\frac12S^3-27Q^2\right)
 \right]
\]
To see the latter formula, write the three eigenvalues as $iV_j$.
The $V_j$ are the roots of $v^3-Sv/2+Q$ and have sum zero.
The elementary symmetric functions of their three squared differences are
$3S$, $9S^2/4$ and $S^3/2-27Q^2$, the last being the cubic discriminant.
At $r=0$ and generic trace-zero $d$ the three roots are distinct,
and their squared differences are distinct and nonzero; hence the
annihilator is generically of degree seven. It remains to compare these
three gaps with the plus frequencies.

\begin{lemma}[Mixed separation at the rank-three duality ratio]\label{lem:r23-t65}
At $n=3,t=6/5$, no positive plus adjoint-frequency branch is identically
a positive minus adjoint-frequency branch. The generic operator
candidate on $\mathcal W$ has degree $91$.
\end{lemma}
\begin{proof}
Use the three roots $V_i$ of the real frequency cubic just derived. At $r=0$,
$V_i=-d_i/5$. For distinct $i,j,k$, implicit differentiation of that
cubic gives
\[
 [r_k^2]V_i=\frac{3}{4(d_j-d_i)},\qquad [r_i^2]V_i=0
\]
The Cartan residue in any joint identity still forces $e_i=0$.
The remaining $r_k^2$ residue is
\[
 a_{ki}-a_{kj}=f_i-f_j\qquad(\{i,j,k\}=\{1,2,3\})
\]
These equations and antisymmetry imply $a_{ki}=f_i-f_k$.
Indeed write $a_{ki}=f_i+h_k$; the three pairwise antisymmetry
conditions imply $h_k=-f_k$. Put $F=\sum f_i$.
Then $\sum_{i\ne k}a_{ki}=F-3f_k$. The boundary relation requires
$F-4f_k$ to be independent of $k$, hence all $f_k$ are equal and $a=0$.
Only the three-root trace remains. Its coefficients cannot describe
a nontrivial equality of adjoint differences. Proposition~\ref{prop:r23-plus}
gives 42 positive plus branches, and the cubic gives three distinct
positive minus differences, without overlap. Thus the candidate degree
is $1+2(42+3)=91$.
\end{proof}

\subsubsection*{The persistent-kernel ratio \texorpdfstring{$t=4/3$}{t=4/3}}
\begin{lemma}[The persistent minus kernel at $t=4/3$]\label{lem:r22-persistent-kernel}
At $t=4/3$, $C_-(0,r)=0$ identically. For every $n\ge2$, its complex
kernel is generically exactly one-dimensional and the remaining
complex transport eigenvalues are simple.
\end{lemma}
\begin{proof}
The first assertion follows immediately from
$r r^T-r r^T=0$ and $(3t-4)/2=0$.
For $n\ge3$ choose trace-zero diagonal data with all pair sums nonzero
and distinct and put $r=\varepsilon e_1$. Apart from the exact zero
line, the uncoupled roots are $i(d_i+d_j)/3$, $1<i<j$, and for each
$j>1$ there is a two-dimensional block with polynomial
\[
 \lambda^2-\frac{i(d_1+d_j)}3\lambda+\frac{\varepsilon^2}{6}
\]
For small nonzero $\varepsilon$, its roots consist of one root near
$i(d_1+d_j)/3$ and a small root
$-i\varepsilon^2/(2(d_1+d_j))+O(\varepsilon^4)$.
All these roots are distinct for generic diagonal data. For $n=2$ the
polynomial is $\lambda(\lambda^2+\varepsilon^2/6)$ and gives the same
conclusion directly. Small perturbations of the other horizontal
coordinates preserve simplicity; the exact zero line remains.
\end{proof}
The minus zero line belongs to the complex block rather than the geodetic
line in $S_+$, and must be included when forming adjoint differences.

\begin{proposition}[Mixed separation at the persistent-kernel ratio]\label{prop:r23-t43}
For every $n\ge3$ at $t=4/3$, a constant-coefficient identity among
plus labels and minus eigenvalue branches has zero coefficients on
all plus labels. In particular the two sectors have no generically
common positive adjoint-frequency branch.
\end{proposition}
\begin{proof}
Set $r=\varepsilon\rho$. The nonzero minus boundary labels are
$(d_i+d_j)/3$. The $n$ zero labels have leading coefficients equal to
the eigenvalues of the real symmetric matrix
\begin{equation}\label{eq:r23-null-schur}
 E(d,\rho)=-\frac12\sum_{i<j}
 \frac{(\rho_j e_i-\rho_i e_j)(\rho_j e_i-\rho_i e_j)^T}{d_i+d_j}
\end{equation}
It satisfies $E\rho=0$. This follows by eliminating the nonzero root
block; the coefficient is the full Schur complement, not a selected
path. On a generic set its other eigenvalues are simple, as seen
first at $\rho=e_1$ and then by a small perturbation.

Consider the coefficient of $\varepsilon^2$ in a joint identity.
For $n\ge4$, at $d_k=0$ the entries of $E$ and all other terms are
regular generically, except the plus Cartan term
$(n-1)e_k\rho_k^2/(4nd_k)$. Hence $e_k=0$.
For $n=3$, $d_k=0$ is also the divisor $d_i+d_j=0$ for the other two
indices. The Schur residue, the large minus corrections, and the
other plus corrections involve only $\rho_i^2,\rho_j^2$, whereas the
Cartan contribution contains $e_k\rho_k^2/(6d_k)$. Comparing the
coefficient of $\rho_k^2$ again gives $e_k=0$.

Now fix a divisor $d_i+d_j=0$. Outside $n=4$, its Schur residue has
rank one, with only nonzero eigenvalue
$-(\rho_i^2+\rho_j^2)/2$. Eigenvalues of $E$ have at most a simple
pole there, since $(d_i+d_j)E$ is regular and integral eigenvalue
branches have no negative valuation. Each leading residue is thus
one of the eigenvalues of this residue matrix. A constant linear
combination of the small minus eigenvalues therefore has residue
proportional to $\rho_i^2+\rho_j^2$, never to their difference.
The large minus label has the same sum type. The plus root term has
residue
\[
 \frac12a_{ij}(\rho_i^2-\rho_j^2)
\]
Comparing the coefficients of $\rho_i^2$ and $\rho_j^2$ forces
$a_{ij}=0$.

For $n=4$ the complementary pair $\{k,\ell\}$ shares this divisor,
with opposite sign. Its Schur residue has two nonzero eigenvalues
$-(\rho_i^2+\rho_j^2)/2$ and
$+(\rho_k^2+\rho_\ell^2)/2$, generically distinct. The four independent
squared controls force both $a_{ij}=0$ and $a_{k\ell}=0$ by the same
comparison. This accounts for the complementary-pair coincidence
rather than treating the two divisors as distinct.

All calculations take Laurent coefficients of the identities in a
splitting field. They do not apply simple-eigenvalue perturbation at
the singular divisor itself. We have proved that every plus
coefficient vanishes. A proposed plus/minus frequency equality would
have a nonzero plus coefficient, contradicting this conclusion.
The internal minus differences are considered next.
\end{proof}

\subsubsection*{Internal minus separation at \texorpdfstring{$t=4/3$}{t=4/3}}

To separate all the minus frequencies, put
$N=\binom n2$ and $m=N+n=\binom{n+1}{2}$.
For an edge $e=\{i,j\}$, $i<j$, define
\[
 S(r)_{e,i}=r_j,\qquad S(r)_{e,j}=-r_i,
 \qquad A(d)_{e,e}=\frac{d_i+d_j}{3}
\]
The change of complex coordinates $T=\diag(-iI_N,I_n)$ gives
\begin{equation}\label{eq:r24-real-minus}
 H=T^{-1}(-iC_-)T=
 \begin{pmatrix}A(d)&S(r)/4\\[1mm]2S(r)^T/3&0\end{pmatrix}
\end{equation}
It is self-adjoint for the positive diagonal form
$G=\diag(8I_N/3,I_n)$, has trace zero, and annihilates $(0,r)$.
At $r=\varepsilon\rho$, on the open set where the pair sums are
nonzero and distinct, its large eigenvalues and small eigenvalues have
expansions
\begin{align}
 \nu_{ij}&=\frac{d_i+d_j}{3}
 +\varepsilon^2\frac{\rho_i^2+\rho_j^2}{2(d_i+d_j)}
 +O(\varepsilon^4),\label{eq:r24-large-expansion}\\
 \mu_a&=\varepsilon^2 e_a+O(\varepsilon^4),\qquad 1\le a\le n-1,
 \qquad \mu_0=0,\label{eq:r24-small-expansion}
\end{align}
where $e_a$ are the nonzero eigenvalues of the full symmetric Schur
matrix \eqref{eq:r23-null-schur}. In particular
\[
 \tr E=-\sum_{i<j}\frac{\rho_i^2+\rho_j^2}{2(d_i+d_j)}
\]
These formulas follow by direct block elimination in
\eqref{eq:r24-real-minus}; the exact zero root is not treated as a
simple nonzero perturbation branch.

\begin{lemma}[Complete permutation of the small Schur roots]\label{lem:r24-schur-monodromy}
For every $n\ge3$, on the trace-zero diagonal parameter space,
the nonzero eigenvalues of $E(d,\rho)$ have monodromy $S_{n-1}$.
The exact zero eigenvalue remains fixed. The transpositions can be
realized while all pair sums $d_i+d_j$ stay nonzero and distinct.
\end{lemma}
\begin{proof}
At $\rho=e_1$ the nonzero roots are the rationally labeled values
$-1/(2(d_1+d_j))$, $j>1$. To interchange any chosen two of them,
relabel their indices as $2,3$ and turn on only the first three controls.
For
\[
(d_1,d_2,d_3)=(a,b,c),\qquad \rho=(1,v,w,0,\ldots,0)
\]
the matrix splits exactly into its three-dimensional active part and
scalar inactive coordinates. At $w=0$, its two active nonzero roots are
\[
 \tau=-\frac{1+v^2}{2(a+b)},\qquad
 \mu(c)=-\frac1{2(a+c)}-\frac{v^2}{2(b+c)}
\]
with
\begin{equation}\label{eq:r24-collision-equation}
 \tau-\mu(c)=
 \frac{a^2v^2+b^2-(1+v^2)c^2}
 {2(a+b)(a+c)(b+c)}
\end{equation}
The coefficient of $w$ between the normalized active eigenvector
$(v,-1,0)/\sqrt{1+v^2}$ and $e_3$ is
\[
 \frac{v(b-a)}{2\sqrt{1+v^2}(a+c)(b+c)}
\]
which is nonzero for the data used below.

For $n\ge4$ take $a=1$, $b=7$, $v=1$. After division by the exact zero
root, the characteristic polynomial of the active part is quadratic.
Its discriminant is exactly
\begin{equation}\label{eq:r24-active-discriminant}
 \mathcal D(c,w)=
 \frac{(c^2-25)^2+576w^2(w^2+2)}
 {64(c+1)^2(c+7)^2}
\end{equation}
Near $c=5$, at each sufficiently small fixed nonzero $w$, there are two
simple complex discriminant zeros. A loop about one of them interchanges
exactly the two active roots. The other coordinates can be chosen to
satisfy $\sum d_i=0$ and avoid every other collision: at $n=4$ use
$d_4=-13$, whose scalar Schur root is $1/8$, whereas the active double
root is $-1/8$. For $n>4$, choose successively large distinct positive
inactive diagonal values and use the last value to enforce the trace.
Their scalar roots are distinct, nonzero, and different from $-1/8$;
the same remains true under a small variation of $c$, compensated in
the last diagonal coordinate. All large pair sums can simultaneously
be chosen nonzero and distinct. For example the extra positive values
$20,200,2000,\ldots$, followed by the negative trace compensator,
satisfy these conditions at $c=5$.

When $n=3$ there is no inactive trace compensator. Instead take
$d=(-1-c,1,c)$ and $\rho=(1,1,w)$. The actual trace-zero quadratic
has discriminant
\begin{equation}\label{eq:r24-rank3-discriminant}
 \frac{(c^2-2c-2)^2+c^2(c+2)^2w^2(w^2+2)}
 {4c^2(c+1)^2}
\end{equation}
At $c=1+\sqrt3$, $w=0$, the double root is
$(\sqrt3-1)/2\ne0$. The same simple-branch argument works for small
nonzero $w$; all three large pair sums remain distinct and nonzero.
Thus this case gives $S_2$ without violating the trace constraint.

For $n\ge4$ the two roots in the construction are precisely the roots
labeled $2,3$ at $\rho=e_1$: along $\rho=(1,v,0,\ldots)$ they remain
explicitly $\tau$ and $\mu(c)$ until their collision at $v=1,c=5$.
Paths to that neighborhood can avoid the finitely many other collision
hypersurfaces. At $\rho=e_1$ the labels are rational functions of the
diagonal data, so those data can first be varied without permuting them.
The identical construction applies to any chosen pair of labels
$j,k>1$. Hence the resulting group contains every transposition and
is $S_{n-1}$. The loops are made in the actual $\rho$ coordinates,
not merely after replacing them by independent squares. Inactive
roots and the zero root are analytic and fixed on each small loop.
\end{proof}

\begin{proposition}[Only the total trace and the exact zero are linear identities]
\label{prop:r24-only-trace}
Let $n\ge3$ at $t=4/3$. Among the generically labeled eigenvalue
branches of $H$, every constant-complex-coefficient linear identity
is a combination of the total trace identity and the exact zero root.
In particular all coefficients of the $m-1$ nonzero branches in such
an identity are equal.
\end{proposition}
\begin{proof}
Suppose an identity has coefficients $b_{ij}$ on the large roots,
$c_a$ on the nonzero small roots, and an arbitrary coefficient on
$\mu_0=0$. Substitute $r=\varepsilon\rho$ and take its full second
coefficient using \eqref{eq:r24-large-expansion}--\eqref{eq:r24-small-expansion}:
\[
 \sum_{i<j}b_{ij}\frac{\rho_i^2+\rho_j^2}{2(d_i+d_j)}
 +\sum_{a=1}^{n-1}c_a e_a=0
\]
The large-root terms are rational in $d,\rho$. Continuing this identity
around each transposition from Lemma~\ref{lem:r24-schur-monodromy}
therefore changes only two $e_a$ labels. Subtracting the two identities
forces their coefficients to agree. Thus $c_a=\kappa$ for every $a$.
Only monodromy of the effective matrix is required here; no permutation
claim for the full transport spectrum is being assumed.

Taking the trace of $E$ now reduces the identity to
\begin{equation}\label{eq:r24-residue-identity}
 \sum_{i<j}(b_{ij}-\kappa)
 \frac{\rho_i^2+\rho_j^2}{2(d_i+d_j)}=0
\end{equation}
For $n=3$ these divisors are the distinct coordinate divisors
$-d_k=0$. For $n\ge5$, two proportional pair-sum forms modulo
$\sum d_i$ have an unused coordinate, forcing the coefficient of
$\sum d_i$ to be zero; the pairs must then be identical. Thus the
divisors are distinct in these ranks. Their residues force
$b_{ij}=\kappa$. At $n=4$ the complementary pair has the same divisor
with opposite sign. Its combined residue is
\[
 \frac12\bigl[(b_{ij}-\kappa)(\rho_i^2+\rho_j^2)
 -(b_{k\ell}-\kappa)(\rho_k^2+\rho_\ell^2)\bigr]
\]
The four independent controls force both coefficients to vanish.
This handles all divisor identifications, including the rank-three
trace divisors. Every nonzero-branch coefficient is consequently
$\kappa$. Conversely their sum is identically zero because $\tr H=0$
and the remaining branch is exactly zero. This proves the assertion.
\end{proof}

\begin{theorem}[Uniform internal minus separation at $t=4/3$]
\label{thm:r24-minus-t43}
For every $n\ge3$, the $m$ complex minus transport eigenvalues are
generically simple, one is exactly zero, and all positive adjoint
frequency branches on $\operatorname{Herm}(S_-)$ are pairwise distinct.
There are exactly $\binom m2$ such branches. Hence
\[
 \boxed{\deg m_{\operatorname{ad}(C_-)|_{\operatorname{Herm}(S_-)}}
  =1+m(m-1).}
\]
\end{theorem}
\begin{proof}
Generic simplicity follows directly by taking $\rho=e_1$ in
\eqref{eq:r24-small-expansion}, choosing generic trace-zero $d$, and
then taking small nonzero $\varepsilon$; the small roots are
$-\varepsilon^2/(2(d_1+d_j))+O(\varepsilon^4)$, $j>1$.
A nontrivial equality, up to sign, between two ordered eigenvalue
differences would give a constant-coefficient identity with at most
four nonzero labels. Proposition~\ref{prop:r24-only-trace} forces
all $m-1\ge5$ nonzero-label coefficients to be equal, so they must
all be zero. The coefficient of the exact zero label is then also
zero, because a difference comparison has coefficient sum zero.
Only identical formal pairs or their reversals remain. Simplicity
also excludes zero differences between distinct eigenvalues.

These finitely many failures of algebraic identities imply a nonzero
symmetric discriminant after clearing denominators. Its nonvanishing
locus meets the real normal-form slice, including the regular
horizontal locus. Thus the conclusion is generic over the positive
metric, not a claim that a singular complex collision is itself a
real witness. The Hermitian commutator has one stationary root and
one real quadratic factor for each of the $\binom m2$ positive gaps.

\end{proof}

\begin{remark}[The rank-two exception]\label{rem:r24-evidence}
At $n=2$ the minus spectrum is $0,\omega,-\omega$, so the gap
$|\omega|$ occurs twice. The conclusion of Theorem~\ref{thm:r24-minus-t43}
is specific to $n\ge3$.
\end{remark}

\begin{theorem}[Complete nonendpoint operator spectrum]\label{thm:r23-spectrum}
For $n\ge3$ and every fixed $t>0$, $t\notin\{1,2\}$, the real plus
adjoint-frequency labels are generically pairwise distinct, and none
coincides identically with a positive minus adjoint frequency.
For all these parameters, the generic candidate degree on
$\mathcal W=\Sym(S_+)\oplus\operatorname{Herm}(S_-)$ is
\[
 \deg P_{\mathcal W}^{\mathrm{cand}}=
 \begin{cases}
 91,&(n,t)=(3,6/5),\\
 3m^2+m+1,&\text{otherwise},\qquad m=\binom{n+1}{2}.
 \end{cases}
\]

\end{theorem}
\begin{proof}
Combine Propositions~\ref{prop:r23-plus}, \ref{prop:r23-joint} and
\ref{prop:r23-t43}, Lemma~\ref{lem:r23-t65},
Lemma~\ref{lem:circle-marked-separation}, and
Theorem~\ref{thm:r24-minus-t43} at $4/3$. Each forbidden equality is
an algebraic identity with constant integer coefficients. Its failure
in the splitting field gives a nonzero norm after clearing the
finite denominators. Intersecting the finitely many nonvanishing
loci with the real normal-form slice produces a nonempty generic
real set at the fixed metric parameter. The degree count follows
from the two symmetry types already established above.
\end{proof}

\begin{remark}[The operator bound]\label{rem:r22-separation-boundary}
The curvature minimal polynomial equals the operator candidate only if
its stationary and nonzero frequency spaces have nonzero projections of
the Jacobi operator. This is proved for the nonendpoint metrics in
Theorem~\ref{thm:r25-saturation}; the endpoints require separate arguments.
\end{remark}

In particular, outside the rank-three exception $(n,t)=(3,6/5)$,
for $n\ge3$ and $t>0$, $t\notin\{1,2\}$,
\begin{equation}\label{eq:circle-generic-candidate-polynomial-degree}
 \deg P^{\mathrm{cand}}_t=3m^2+m+1
\end{equation}

\begin{proposition}[Curvature degrees at three fixed metrics]\label{lem:su-sp-rank3-generic}
At rank three the generic curvature degree is $115$ at each of
$t=4/3$ and $t=7/5$. At rank four it is $311$ at $t=6/5$.
\end{proposition}
\begin{proof}
The symmetry and bipartite dimension bounds give the respective upper
bounds $115$ and $311$. The rational witnesses are
\[
\begin{array}{c|c|c|c}
n&t&d&r\\\hline
3&4/3&(2,5,-7)&(1,4,6)\\
3&7/5&(1,4,-5)&(2,3,7)\\
4&6/5&(1,3,7,-11)&(2,4,5,9).
\end{array}
\]
Their maximal Krylov minors are nonzero over both good primes
$1000003$ and $1000033$, with residues respectively
$(879626,622560)$, $(916031,682690)$, and $(172498,358742)$.
All denominators are invertible. Hence these are characteristic-zero
lower bounds matching the upper bounds. They are fixed-metric
statements, not an exhaustion of the other rank-three parameters.
\end{proof}

\subsection{Uniform nonendpoint curvature saturation}\label{subsec:su-sp-partB}
To identify the candidate with the curvature minimal polynomial, we
use the permutations of the transport eigenvalues obtained by continuing
the normal-form tangent variables over $\C$ at fixed metric parameter.
They act on the algebraic blocks $P_\lambda R_XP_\mu$ and hence on the
identities asserting the vanishing of those blocks. In this subsection
$n\ge3$, $t>0$ and $t\ne1,2$. Write
\[
 \alpha=t-1,\qquad \beta=(2-t)/2,\qquad
 c=t/2,\qquad \gamma=(3t-4)/2,\qquad m=n(n+1)/2
\]

\begin{lemma}[Single-control transport blocks and their isolated collisions]
\label{lem:r25-collisions}
On the slice $r=u e_j$, the real plus block has one central rotation
with squared frequency
\begin{equation}\label{eq:r25-central-square}
 c^2d_j^2+\frac{t(n-1)}{4n}u^2
\end{equation}
Its other moving blocks are the complex two-dimensional blocks
\[
 H^+_{ij}=\begin{pmatrix}\alpha(d_i-d_j)&u/4\\tu/2&cd_i\end{pmatrix},
 \qquad i\ne j
\]
and their negatives; the remaining roots and structural zero space
are retained. The complex minus block has blocks
\[
 H^-_{ij}=\begin{pmatrix}\alpha(d_i+d_j)&u/4\\tu/2&\gamma d_i\end{pmatrix}
\]
the line $\gamma d_j$, and the unused edge lines
$\alpha(d_i+d_k)$ for $i,k\ne j$.
Both displayed quadratic discriminants are
\begin{equation}\label{eq:r25-discriminant}
 (\beta d_i+\alpha d_j)^2+tu^2/2
\end{equation}
Except at $(n,t)=(3,6/5)$, every plus root--horizontal edge gives an
isolated paired transposition of nonzero eigenvalues, and the central
block gives an isolated sign change of one nonzero pair. For the minus block the
edge transpositions are isolated if $t\ne4/3$ and, in rank three,
$t\ne6/5$.
\end{lemma}
\begin{proof}
Insert $r=u e_j$ in the two transport formulas. In the plus block the
central three-space is generated by
$i(E_{jj}-I/n)$ and the real and imaginary $j$th horizontal vectors.
Its matrix is
\[
 \begin{pmatrix}0&0&u/2\\0&0&-cd_j\\
 -tu(n-1)/(2n)&cd_j&0\end{pmatrix}
\]
The other complex blocks are obtained by the fixed phase change on the
root coordinate. Thus the factorizations and their discriminants are
identities, not deductions from a finite list of ranks.

For the permutation assertions we exclude $(n,t)=(3,6/5)$.
At that parameter the two quadratic discriminants for a fixed control
in rank three coincide, since the two forms $L_{ji}$ are opposite.
We will instead use the separate curvature witness for that metric.
For the remaining parameters the other moving blocks have discriminants
not identically zero on the chosen discriminant divisor: by the pole-form
comparison in Proposition~\ref{prop:r23-plus}, the squares of
those linear forms are distinct. Choose $u\ne0$ and approach one simple zero of
\eqref{eq:r25-discriminant}. With $x=d_i,z=d_j$, the double roots are
\[
 \ell_+=((\alpha+c)x-\alpha z)/2,
 \qquad \ell_-=((\alpha+\gamma)x+\alpha z)/2
\]
They can be chosen nonzero. Other collisions are proper algebraic
conditions. The following explicit tests account for the small-rank
trace constraint. In rank three substitute $d_k=-x-z$ and
$u^2=-2(\beta x+\alpha z)^2/t$. The other minus block evaluated at
$\ell_-$ equals
\[
 \frac{(5t-6)(2x+z)((5t-6)x+2(t-1)z)}8
\]
The other plus block at $\ell_+$ equals
\[
 \frac{(2x+z)((3t-2)^2x+2(t+2)(t-1)z)}8
\]
at $-\ell_+$ it equals
\[
 -\frac z8\bigl((5t-6)(t-2)x-2(11t-6)(t-1)z\bigr)
\]
These are nonzero polynomials for the parameters asserted. In larger
ranks the unused diagonal variable is free; the corresponding
quadratic coefficient is $\alpha c$ or $\alpha\gamma$, respectively.
Unused root lines are excluded by the same linear parameter test.
For the plus central block the collision test is
\[
 \ell_+^2-c^2z^2+\frac{n-1}{2n}(\beta x+\alpha z)^2
\]
It is not identically zero: if its $xz$ coefficient vanishes with
$t\ne1$, then $t=(6n-4)/(5n-2)$, where its $x^2$ coefficient is
$2(n-1)(3n-2)/(5n-2)^2>0$.
Hence all unwanted coincidences can be avoided simultaneously.

For a sign change use a simple zero of \eqref{eq:r25-central-square}
with $u\ne0$. The two nonzero central roots are a square-root pair;
the structural zero factors remain exact. Every other moving block
at zero has a quadratic term $\alpha c d_i^2$, so its determinant is
not identically zero. Its discriminant also has nonzero quadratic
coefficient $\beta^2$ in the free variable $d_i$. Generic unused diagonal parameters exclude the
remaining coincidences. A small complex loop therefore exchanges only
the central opposite pair. These loops avoid the singular point itself.
\end{proof}

\begin{proposition}[Transport permutation actions at fixed metric]
\label{prop:r25-groups}
Except at $(n,t)=(3,6/5)$, the plus nonzero eigenvalue pairs have
the full signed permutation action $(\mathbb Z/2)^m\rtimes S_m$. Away from $t=4/3$ and the
rank-three $6/5$ resonance, the complex minus eigenvalues have action
$S_m$. At $t=4/3$, the exact minus zero line is fixed and the other
$m-1$ eigenvalues have action $S_{m-1}$.
\end{proposition}
\begin{proof}
The plus edge collisions connect each root pair $A_{ij}$ to the
horizontal pairs $H_i,H_j$; their underlying graph is connected.
The paired transpositions therefore give all permutations of the
pairs up to signs. Conjugating the one central sign change gives
independent sign changes on all pairs, and removes those signs from
the edge permutations. This generates the claimed signed group.
The minus incidence graph $B_{ij}$--$Q_i,Q_j$ is connected, so the
isolated edge transpositions similarly generate $S_m$.

At $4/3$ use separately the small-root transpositions of
Lemma~\ref{lem:r24-schur-monodromy}. Their discriminant zeros are
simple after taking the secondary control nonzero. Analytic
block reduction gives the full small transport matrix as
$\varepsilon^2(E+O(\varepsilon^2))$. The implicit function theorem
preserves each simple discriminant zero for fixed sufficiently small
nonzero $\varepsilon$. A small circle around it swaps just the two
selected small roots; the large roots stay separated and the exact
zero stays fixed. Thus $S_{n-1}$ acts on the actual small nonzero
roots, not merely on the limiting Schur matrix.

To attach each large edge root, use $r=u e_j$. Its incident block is
\[
 \lambda^2-h\lambda-u^2/6,
 \qquad h=(d_i+d_j)/3
\]
At $h^2+2u^2/3=0$ its double root $h/2$ is nonzero. Another moving
block with diagonal value $b$ evaluates there to $h(h-b)/2$, which
is generically nonzero; the unused lines can also be separated on
the trace hyperplane, including in rank three. The resulting
transposition connects this large root with one small root.
Before approaching the collision, deform the small control direction
from a generic one to $e_j$ while preserving the separation of large
and small roots. Every large edge can therefore be attached to the
same transitive small-root set. The transpositions generate
$S_{m-1}$ and fix the exact zero.
\end{proof}

\begin{lemma}[Complete minus curvature matrix and two support seeds]
\label{lem:r25-minus-curvature}
Let $D=\diag(d_i)$, $S=\diag_{i<j}(d_i+d_j)$,
$\Delta=\diag_{i<j}(d_i-d_j)^2$, and let the row $(i,j)$ of $W$ be
$r_j e_i^T-r_i e_j^T$. In the real phase convention for $-iC_-$,
put
\[
 V=\frac{3(t-4)}8WD+\frac{3-t}4SW,\qquad U=r^Tr
\]
The full minus Jacobi operator and metric are
\begin{equation}\label{eq:r25-full-minus-R}
 R_-=
 \begin{pmatrix}
 \Delta+\frac t8WW^T&V\\
 2tV^T&\frac{t^2}{4}D^2+(1-\frac{3t}{8})UI+\frac{3t}{8}rr^T
 \end{pmatrix},
 \qquad G_-=\diag(2tI,I)
\end{equation}
For $d_i=a,d_j=b$ and the control $r_j=u$, the full first pairing
between $B_{ij}$ and $Q_i$ equals
\begin{equation}\label{eq:r25-minus-seed}
 [u]\langle v_{B_{ij}},R_-v_{Q_i}\rangle
 =\frac{t(t-2)(a-b)(2a+(t-2)b)}
 {2(\beta a+\alpha b)}
\end{equation}
It is a nonzero rational function for each fixed $t>0$, $t\ne2$,
whenever the selected lines are simple.
At $t=4/3$, put $r=\varepsilon\rho$ and keep the exact kernel
representative $v_0=(0,\rho)$. For a large root $B_{ij}$,
\begin{equation}\label{eq:r25-minus-zero-seed}
 [\varepsilon]\langle v_0,R_-v_{B_{ij}}\rangle
 =-\frac{16}{9}(d_i-d_j)\rho_i\rho_j
\end{equation}
\end{lemma}
\begin{proof}
Expand the two-summand Nomizu formula using the skew-matrix action on
$\Lambda^2\C^n$ and $W r=0$. The root-root term is
$\Delta+tWW^T/8$, the mixed term is $V$, and the vector-vector term
is the lower-right block in \eqref{eq:r25-full-minus-R}; metric
symmetry supplies the other mixed block. The trace correction vanishes in this exterior-square sector.
For \eqref{eq:r25-minus-seed}, differentiate the full commutator at
$u=0$ and divide its selected entry by the nonzero eigenvalue gap;
since the boundary commutator is zero, this incorporates both moving
spectral ends and the direct variation. Indeed the selected two-dimensional block of $-iC_-$ has diagonal
gap $L=\beta a+\alpha b$, and the first eigenvector corrections in
coordinates normalized at the boundary are $tu/(2L)$ and $-u/(4L)$.
Writing $V_1=((t-6)a+(6-2t)b)/8$ for the mixed entry divided by $u$,
the full derivative of the metric pairing is
\[
 2tV_1+\frac{t}{2L}\left(\frac{t^2a^2}{4}-(a-b)^2\right)
\]
which factors as \eqref{eq:r25-minus-seed}. At $4/3$ the same two
analytic branches are selected in the invariant two-dimensional block
for $r=u e_j$. For generic $d$ and small nonzero $u$ the small branch
is simple in the whole complex minus block by
Lemma~\ref{lem:r22-persistent-kernel}.
For \eqref{eq:r25-minus-zero-seed}, the large eigenvector has vector
component $2\varepsilon(\rho_j e_i-\rho_i e_j)/(d_i+d_j)$ to first
order. Substitution in the complete matrix gives the stated sum.

\end{proof}

\begin{lemma}[Three plus curvature support blocks]
\label{lem:r25-plus-seeds}
For every $n\ge3$ and fixed $t>0$, $t\ne1,2$, the plus curvature has
(i) a nonzero block between two distinct, nonopposite eigenvalues,
(ii) a nonzero block between opposite eigenvalues, and
(iii) a nonzero block between the structural kernel and a nonzero
eigenvalue.
\end{lemma}
\begin{proof}
We record the active-space curvature calculation used in (ii) and (iii).
Take two active indices, with all other horizontal coordinates zero.
For an arbitrary active $A\in\mathfrak u(2)$ the passive diagonal is
$-\tr(A)I_{n-2}/(n-2)$, and the active horizontal component is $w\in\C^2$.
The inactive diagonal entries of $X$ can have arbitrary values with the
prescribed trace; they commute with all these matrices. Suppress their
rows and columns, writing the remaining ambient matrix as
\[
 F(A,w)=\begin{pmatrix}A&0&w\\0&A^T&0\\-w^*&0&0\end{pmatrix}
\]
For a bracket matrix $M$ with two leading $2\times2$ diagonal blocks
$M_{11},M_{22}$, put
\[
 U(M)=\tfrac12(M_{11}+M_{22}^T),\qquad
 p(M)=U(M)-\frac{\tr U(M)}n I_2,\qquad q(M)=M_{13}
\]
where $M_{13}$ is the upper horizontal column. The trace correction
uses the full rank $n$ because the suppressed diagonal entries of a
bracket are zero. Write $Y_{X}=[F(Y),F(X)]$ and
$Y_{X,\m}=(p(Y_X),q(Y_X))$, and set
$Y_{X,\mathfrak k}=Y_X-F(Y_{X,\m})$ in the retained rows and columns.
For $X=(D,r)$ and $Y=(A,w)$, the connection and Jacobi operator are
\begin{align*}
 \Lambda_XY&=\left(\tfrac12p([F(0,r),F(0,w)]),
 \tfrac12((2-t)Dw-tAr)\right)\\
 R_XY&=\Lambda_Y\Lambda_XX-\Lambda_X\Lambda_YX
 -\Lambda_{Y_{X,\m}}X-[Y_{X,\mathfrak k},F(X)]_{\m}
\end{align*}
In the last bracket the isotropy action already belongs to the tangent
space, so its active vertical and horizontal entries are the upper
block and column. These formulas retain the passive trace correction
in the intermediate projection. They also prove invariance of the
active subspace under $R_X$ and $C_X$. In the real coordinates
\[
 (H_{11},H_{22},K_{12},H_{12},u_1,v_1,u_2,v_2)
\]
with $A=K+iH$ and $w=u+iv$, the metric matrix is
\[
 G=\diag\left(t\left(I_2+\frac{\mathbf 1\mathbf 1^T}{n-2}\right),
                 2tI_2,I_4\right),\qquad \mathbf 1=(1,1)^T
\]
These expressions determine all entries used below without a rank
specialization.

For (i), with $d_i=a,d_j=b$ and control $r_j=u$, choose boundary
vectors $A_{ij}=K_{ij}-iH_{ij}$ and $w_i=e_i-i(ie_i)$ in the real
complexification. Their complete first pairing is
\begin{equation}\label{eq:r25-plus-first}
 \frac{it(t-2)(a-b)(2a+(t-2)b)}{\beta a+\alpha b}
\end{equation}
Indeed let $L=\beta a+\alpha b$ and use the Hermitian pairing on the
complexification of the real metric. In the chosen normalizations the
first eigenvector corrections are $-itw_i/(2L)$ for $A_{ij}$ and
$-iA_{ij}/(4L)$ for $w_i$. The direct curvature derivative in this
pairing, from the active formula, is
\[
 \frac{it}{2}\bigl((t-6)a+(6-2t)b\bigr)
\]
Using $\|A_{ij}\|^2=4t$, $\|w_i\|^2=2$ and the boundary curvature
values $(a-b)^2$, $t^2a^2/4$ gives the expression in
\eqref{eq:r25-plus-first}. It is nonzero as a rational function for
each allowed metric parameter.

For (ii), retain one active horizontal coordinate $u$ and diagonal
value $a$. The invariant central three-space has metric
$\diag(nt/(n-1),1,1)$ and squared rotation frequency
\[
 \Omega^2=\frac{t}{4n}\bigl(na^2t+(n-1)u^2\bigr)
\]
Normalize the central vertical generator to have diagonal entry $1$
at the active index (and $-1/(n-1)$ at all others). The preceding
curvature formula on this central three-space becomes
\[
 R_{\rm cen}=\begin{pmatrix}
 \frac{t(n-1)}{4n}u^2&-\frac{t(n-1)}{4n}au&0\\
 -\frac{t^2}4au&\frac{t^2}4a^2&0\\
 0&0&\frac{t^2}4a^2+\left(4-\frac{3t(n-1)}{4n}\right)u^2
 \end{pmatrix}
\]
For the unit imaginary horizontal vector $f$ the second rotation axis
is $C_Xf/\Omega$. Evaluating the quadratic form on these two unit
axes gives the difference
\begin{equation}\label{eq:r25-double-anisotropy}
 \left(4-\frac{n-1}{n}t\right)u^2
\end{equation}
This establishes the opposite-eigenvalue block except at
$t_*=4n/(n-1)$.
To handle it, keep two active coordinates with
$d_1=1,d_2=3$, $r=\varepsilon(1,2,0,\ldots,0)$ and a scalar passive
diagonal chosen to keep the trace zero. In the coordinate order
\[
 (H_{11},H_{22},K_{12},H_{12},u_1,v_1,u_2,v_2)
\]
continue the eigenvector starting at
$v_0=(0,0,0,0,1,-i,0,0)^T$, with its left boundary functional fixed
as normalization. Here is the coefficient calculation. Put $C=C_0+\varepsilon C_1$,
$R=R_0+\varepsilon R_1+\varepsilon^2R_2$ using the active formulas above,
and set $\lambda_0=it/2$, $\ell=(0,0,0,0,1/2,i/2,0,0)$.
Then $\ell v_0=1$ and $\ell C_0=\lambda_0\ell$. The matrix
$L=C_0-\lambda_0 I+v_0\ell$ is invertible, since $\lambda_0$ is simple
in the active block. For $j=1,\ldots,4$ use
\begin{align*}
 \lambda_j&=\ell C_1v_{j-1}\\
 v_j&=L^{-1}\left(-C_1v_{j-1}+\sum_{k=1}^j\lambda_kv_{j-k}\right)
\end{align*}
which follows by equating coefficients in the eigenvector equation
with $\ell v_j=0$ for $j>0$. Substitution of $t=4n/(n-1)$, $d_1=1$,
$d_2=3$, $r=\varepsilon(1,2)^T$ in the active formulas gives
\[
 \sum_{a+b+c=j,\ b\le2} v_a^TGR_bv_c=
 \begin{cases}
 0,&j=0,1,2,3,\\
 -\dfrac{(n+1)^3}{2n^2(4n+1)},&j=4
 \end{cases}
\]
In particular
\begin{equation}\label{eq:r25-quartic-seed}
 v(\varepsilon)^TG Rv(\varepsilon)
 =-\frac{(n+1)^3}{2n^2(4n+1)}\varepsilon^4+O(\varepsilon^5)
\end{equation}
The coefficient is nonzero for all $n\ge3$. Equivalently the
fourth-order off-diagonal entry from the contour-resolvent projectors
in the boundary eigenbasis is $-(n+1)^3/(4n^2(4n+1))$. Since the
bilinear metric pairs opposite transport eigenspaces, a nonzero
$v^TGRv$ establishes the required opposite-eigenvalue block.

For (iii), the same two-active-coordinate space is invariant for
transport and curvature, with the actual passive scalar tail
$-\operatorname{tr}(H)/(n-2)$. Put $d_1=a,d_2=b$,
$r=(u,v,0,\ldots,0)$ and
\[
 k=\bigl(-v^2,-4(t-1)b(a-b)-u^2,0,uv,
  0,0,-4(t-1)(a-b)v,0\bigr)^T
\]
Substitution gives $Ck=0$ and
\[
 Rk=(t-2)^2
 (0,0,0,uv(a-b)^2,-uv^2(a-b),0,u^2v(a-b),0)^T
\]
At $a=1,b=3,u=v=1$, the $v_1$ coordinate of $CRk$ is
\begin{equation}\label{eq:r25-zero-seed}
 -t(t-2)^2\ne0
\end{equation}
Consequently the full stationary-to-nonstationary projector block is
not identically zero. The vector $k$ is not asserted to be the
geodetic null vector; the latter still annihilates curvature.

All active-space assertions follow by literal block brackets. Extra
passive traceless diagonal data commute with the active algebra and
may be chosen generically without changing these formulas. Thus the
selected nonzero eigenlines can be made simple in the complete
ambient transport; the formulas are not transfers from a separately
normalized lower-rank metric.
\end{proof}

\begin{theorem}[Rank-three resonance]\label{thm:r22-resonance}
For $SU(7)/(U(1)\times Sp(3))$ at $t=6/5$, one has
$k_{\min}=91$.
\end{theorem}
\begin{proof}
The cubic identity in the rank-three duality argument gives the
degree-seven Hermitian-block relation and hence
$p_-(\operatorname{ad}C_-)R_-=0$. The real block has at most six positive
rotations by its $(6,8)$ bipartition, hence at most degree $85$ on
symmetric endomorphisms. Sharing the stationary factor gives a full
upper bound $85+7-1=91$.
For $d=(1,4,-5)$ and $r=(2,3,7)$, maximal minors have residues
$304842$ and $158313$ modulo $1000003$ and $1000033$, respectively.
The matrix entries have denominators prime to these primes. The lower bound is therefore valid in characteristic
zero and agrees with the uniform upper bound.
\end{proof}

\begin{theorem}[Uniform higher-rank nonendpoint curvature saturation]
\label{thm:r25-saturation}
For every $n\ge3$ and every fixed real $t>0$, $t\ne1,2$, the candidate
polynomial of Theorem~\ref{thm:r23-spectrum} is generically
curvature-saturated. Hence
\[
 \boxed{
 k_{\min}(g_t)=
 \begin{cases}
 91,&n=3,\ t=6/5,\\
 3m^2+m+1,&\text{otherwise},\quad m=\binom{n+1}{2}.
 \end{cases}}
\]
This result concerns only the nonendpoint range; the cases $t=1$ and $t=2$ are treated separately.
\end{theorem}
\begin{proof}
Theorem~\ref{thm:r22-resonance} settles $(n,t)=(3,6/5)$, so we may
assume that this pair is excluded. The plus signed permutation action
has exactly two orbits on
nonstationary pairs with nonzero ends: opposite and nonopposite.
The first two blocks of Lemma~\ref{lem:r25-plus-seeds} cover both.
For the zero-to-nonzero targets use the invariant full zero projector
$P_0$, not individual kernel lines. Its nonzero block $P_\lambda RP_0\ne0$
is transferred to every nonzero label by the same action. This does
not claim that every vector in the kernel is visible.

In the ordinary minus case, $S_m$ is transitive on distinct ordered
pairs; \eqref{eq:r25-minus-seed} supplies one full nonzero block.
At $4/3$, $S_{m-1}$ is transitive on nonzero distinct pairs and on
zero-to-nonzero pairs separately. Equations
\eqref{eq:r25-minus-seed} and \eqref{eq:r25-minus-zero-seed} cover
both orbits.

Transfer means analytic continuation of the algebraic tensor block
$P_\lambda R P_\mu$. An identically zero block remains zero along
every such continuation, so a nonzero block rules this out throughout
its orbit. No antiholomorphic operation on varying parameters is
used. Norms over the finite splitting extension, after clearing
regular denominators, show that finitely many nonvanishing conditions
hold simultaneously on a nonempty generic real set. For the stationary factor, a nonzero generic vertical vector has
positive Jacobi trace: on the vertical summand the operator is
$-\ad_x^2$, and on the horizontal summand it is
$-t^2\ad_x^2/4$. Thus the trace is not the zero polynomial.
The distinct frequency count of Theorem~\ref{thm:r23-spectrum},
together with these nonvanishing projections, now gives equality with
the candidate. The general $C_0$ theorem identifies its degree with
the global minimal-polynomial degree.
\end{proof}

\begin{remark}[Scope of the nonendpoint argument]\label{rem:r25-evidence}
The permutation and curvature-support arguments hold for each fixed
allowed metric parameter. They make no assertion at the two endpoints,
where the transport eigenvalue multiplicities change.
\end{remark}

\paragraph{The root--vector curvature incidence.}
The same local two-summand calculation also gives an explicit curvature incidence.  Let \(y\in\p^{\C}\) and \(v\in\q^{\C}\) satisfy
\[
 [x,y]=iu\,y,
 \qquad
 [x,v]=i\nu\,v,
 \qquad
 \zeta:=[v,y]\ne0
\]
Then \([x,\zeta]=i(u+\nu)\zeta\).  At \(r=0\), Nomizu's formula gives
\[
 R_0y=-[[y,x],x],
 \qquad
 R_0w=-\frac{t^2}{4}\ad_x^2w
\]
and differentiation in the horizontal direction \(v\) gives
\[
 \dot R_vy
 =\frac{t(t-3)}2[[y,x],v]
 +\frac{t^2}{4}[x,[y,v]]
\]
With \(K=[C,R]\) and \(K_0=0\), substitution of this identity and \eqref{eq:circle-dotC} into
\(\dot K=[\dot C,R_0]+[C_0,\dot R]\) yields
\begin{equation}\label{eq:circle-curvature-incidence}
 \boxed{
 P_{\zeta}\dot K_vP_y
 =-\frac t2(t-2)u(2u+t\nu)\,\mathcal I_{\zeta yv}}
\end{equation}
where \(\mathcal I_{\zeta yv}\ne0\) is the elementary bracket map determined by \([v,y]=\zeta\).  The derivation uses only the bracket pattern displayed above and the common Levi--Civita formula; the trace-zero condition restricts the allowed diagonal weights but does not change the coefficient.  Thus, for every fixed \(t>0\), \(t\ne2\), the root--vector incidence coefficient is not identically zero.

\subsection{The normal and rank-one endpoint metrics}\label{subsec:circle-r26-endpoints}
The two endpoint metrics exhibit different reductions of the curvature
Krylov space. At $t=1$ the transport kernels enlarge, but all the
adjoint frequencies of the resulting adapted space remain visible. At
$t=2$ the curvature differs from a stationary operator by a single
rank-one term. We determine both cyclic degrees directly on the normal
form of Proposition~\ref{prop:circle-order4-symmetry}. Throughout this
subsection the plus metric is
\[
 \langle(A,w),(A',w')\rangle_t
 =-t\tr(AA')+\operatorname{Re}(w^*w')
\]
induced by $Q=-\tfrac12\tr$ on the original ambient Lie algebra.

\subsubsection{The normal metric: the active transport subspaces}
At $t=1$ the geodesic correction vanishes and the two transport formulas
have no vertical--vertical term. To describe their kernels and the
orthogonal complements, use the $U(n)$ subgroup of the isotropy to put
$r=R e_0$, $R>0$. The stabilizer of $e_0$ diagonalizes the compression of
$-iD$ to $e_0^\perp$; diagonal phases make its couplings to $e_0$ real.
We thus write $D=iH$ with
\begin{equation}\label{eq:r26-normal-arrow}
 H=\begin{pmatrix}a&v^T\\v&\diag(b_1,\ldots,b_{n-1})\end{pmatrix},
 \qquad a+\sum_jb_j=0,\qquad v_j\in\mathbb R.
\end{equation}
All projections in this normal form are taken in the ambient rank $n$;
the trace-free Cartan factor is $\gamma=(n-1)/n$.

\begin{lemma}[Normal kernels and active transport]\label{lem:r26-normal-kernels}
For $r\ne0$, the plus kernel has real dimension $(n-1)^2$.
On $r^TDr\ne0$ the complex minus kernel has dimension
$(n-1)(n-2)/2$. On the orthogonal complements of the kernels the two
sectors have respectively $2n-1$ positive rotation frequencies and
$2n-1$ nonzero signed frequency parameters. Each frequency pair in
the real sector and each eigenvalue in the complex sector is
generically simple.
\end{lemma}
\begin{proof}
The first plus kernel equation makes $wr^*-rw^*$ scalar. Its restriction
to $r^\perp$ is zero, so that scalar is zero and $w=c r$ with $c$ real.
The second equation is $Ar=cDr$. Its solutions are $A=cD+A_0$ with
$A_0r=0$, where $A_0$ ranges over $\mathfrak{su}(n-1)$.
For the minus kernel, $\eta\wedge r=0$ gives $\eta=cr$ and
$Br=-cDr$; contraction with $r^T$ gives $c=0$ on the stated open set.
The remaining condition $Br=0$ has the asserted dimension.

For the spectral calculation it is convenient first to remove only the
kernel subspace $\{(A_0,0):A_0r=0\}$. Its orthogonal complement has real
dimension $4n-1$ and still contains the remaining zero line. In this
complement use coordinates $(z,p_0,q_0,z_j,w_j)$ with $z$ real,
$z_j,w_j$ complex, where $A_{00}=iRz$, $A_{j0}=Rz_j$ and
$w_0=p_0+iq_0$. The unused diagonal entries of $A$ are
$-iRz/(n-1)$. The transport is
\begin{align*}
 \dot z&=\gamma q_0/2,\\
 \dot w_0&=\tfrac i2(aw_0+\sum_jv_jw_j-R^2z),\\
 \dot z_j&=w_j/4,\qquad
 \dot w_j=\tfrac i2(v_jw_0+b_jw_j)-R^2z_j/2.
\end{align*}
It has one exact zero line. At $v=0$ its central frequency squared is
$(a^2+\gamma R^2)/4$ and each complex pair has signed parameters
\[
 h_j^\pm=\frac{b_j\pm\sqrt{b_j^2+2R^2}}4.
\]
The minus kernel is exactly the exterior square of $r^\perp$ in the
vertical sector. On its orthogonal complement the Hermitian operator
$-iC_-$, with a fixed phase on the exterior coordinates, has coordinates
$(\eta_0,B_j,\eta_j)$ and pair blocks
\[
 \begin{pmatrix}0&R/4\\R/2&-b_j/2\end{pmatrix},
 \quad H_{00}=-a/2,\quad H_{0,\eta_j}=H_{\eta_j,0}=-v_j/2.
\]
At $v=0$ these eigenvalues and the plus absolute values are individually
separated by generic real trace-zero $a,b_j$ and $R$. This proves
nonemptiness of the required simple-spectrum sets.
\end{proof}

\begin{lemma}[Independent normal spectral actions]\label{lem:r26-normal-actions}
For every $n\ge3$, the plus nonzero frequency pairs admit the full
signed permutation action on $s=2n-1$ pairs, with every minus eigenline
fixed. The nonzero minus eigenlines admit $S_s$, with every plus
nonzero eigenline fixed. The structural zero clusters are retained.
Consequently all plus adjoint labels are generically distinct, all
minus difference labels (including the zero label) are generically
distinct, and the two positive adjoint spectra do not overlap.
\end{lemma}
\begin{proof}
Here are explicit isolated collisions, including the trace constraint.
Write $q=R^2$ and $\gamma=(n-1)/n$. Retain one moving control $v_j=v$.
The full plus central-and-$j$ matrix is seven dimensional. At
\[
 a=1,\qquad q=3/\gamma,\qquad b_j=2-3/(4\gamma)
\]
its characteristic polynomial at $v=0$ is
\[
 z(z^2+1)^2\frac{64(n-1)^2z^2+9n^2}{64(n-1)^2}.
\]
The coefficient of $v^2$ in the full characteristic polynomial,
evaluated at $z=i$, is
\begin{equation}\label{eq:r26-plus-collision}
 \frac{9i(5n-8)}{128(n-1)}\ne0.
\end{equation}
Detuning $b_j$ moves the selected root with nonzero derivative while
the central root stays fixed. Thus for small fixed nonzero $v$ there
are simple complex branch points in the detuning plane, exchanging
these two frequency pairs. Global sign reversal of $a,b$ supplies
the other signed root of the same pair block.

Isolation is important. For three active coordinates put
$b_\ell=-1-b_j$. The remaining plus pair is distinct from the
selected pair and its partner, since $b_\ell\ne\pm b_j$ and
$3n/(8(n-1))<1$. The minus central value $-1/2$ is distinct from
both target roots $-1,3n/(8(n-1))$ and from the spectator pair:
the last test has numerator $(7n-16)/(2(n-1))>0$.
Additional $b$'s may be chosen small, distinct and generic, with
$b_\ell$ adjusted to retain the trace. The finite exceptional
equalities are thereby avoided; small other controls preserve the
isolated simple branch points. Hence these loops fix the minus lines.

The central plus squared frequency has a simple zero at
$a^2+\gamma q=0$, with $q\ne0$. The other plus pair blocks and the active minus spectrum can be chosen
simple and nonzero there. The structural minus kernel persists. In three
coordinates choose $b_j$ large and $b_\ell=-a-b_j$; the large and
small paired roots are separated since $a\ne0$. Additional generic
spectators cause no identity. The zero of the nonzero squared root
persists after small other controls. Its loop reverses one plus
frequency, while the exact geodetic zero and the minus lines remain
fixed. Together with the preceding star transpositions this generates
the full signed group.

For the minus action use $a=q=1$, $b_j=1/2$. The active cubic is
\[
 p(z)=\det\left(zI-
 \begin{pmatrix}-a/2&0&-v/2\\0&0&1/4\\-v/2&q/2&-b_j/2\end{pmatrix}\right).
\]
At $v=0$ it is $(2z+1)^2(4z-1)/16$, and
$[v^2]p(-1/2)=1/8$. This gives an isolated transposition between
the central root and one pair root. Sign reversal gives the other.
For the spectator $b_\ell=-3/2$, the plus pair magnitudes are
$1/2,1/4$ and $(\sqrt{17}\pm3)/8$, while the plus central magnitude
lies in $[\sqrt{5/12},1/\sqrt2)$. All are different. Extra generic
spectators and small other controls again preserve isolation.
Thus the star transpositions generate $S_s$ and fix the plus lines.

These are local simple-discriminant loops in the complexified
parameters; they rule out algebraic identities and do not serve as
singular real witnesses. A constant linear identity involving plus
branches loses each coefficient under an individual signed flip.
For a minus-only identity $\sum_j c_j\nu_j=0$, subtraction of its
continuation by a transposition gives
$(c_i-c_j)(\nu_i-\nu_j)=0$. Thus all $c_j$ are equal, and the only
possible relation is a multiple of the trace relation
$\sum_j\nu_j=0$. A comparison of two signed differences, allowing a
zero endpoint, involves at most four nonzero eigenvalue labels. Since
$s\ge5$, its coefficient vector cannot be a nonzero multiple of the
all-ones vector. It therefore vanishes, giving precisely the trivial
identifications of differences and their negatives. The independent
plus action also excludes mixed labels. Intersecting the finitely
many nonzero conditions gives a nonempty generic real set.
\end{proof}

\begin{lemma}[Complete normal curvature seeds]\label{lem:r26-normal-seeds}
For $n\ge3$, the normal Jacobi operator has a nonzero seed of every
required plus and minus spectral-pair type.
\end{lemma}
\begin{proof}
It suffices to exhibit a nonzero curvature block for each orbit of
admissible unordered spectral pairs under the actions of the preceding
lemma. The complete Jacobi blocks furnish these pairings. With a single
horizontal control $r=u e_0$, and two diagonal entries $a,b$, a plus
root--horizontal complex block has
\[
 H_+=\begin{pmatrix}0&u/4\\u/2&b/2\end{pmatrix},\quad
 R_+=\begin{pmatrix}
 (a-b)^2+u^2/8&u(5b-4a)/8\\
 u(5b-4a)/4&b^2/4+5u^2/8
 \end{pmatrix}.
\]
Its metric is $\diag(2,1)$. The minus block has the signs of $b/2$
and the two off-diagonal curvature entries reversed. In both cases
\[
 [H,R]_{12}=\frac u8\{u^2-2(a-b)(a-2b)\}.
\]
At $a=1,b=3,u=1$ this is nonzero. Both block roots are nonzero
and not opposite, supplying the ordinary two-line seed in each sector.
The central plus rotation plane has complete curvature anisotropy
\[
 \frac{3n+1}{n}u^2>0,
\]
which supplies the opposite-line, or doubled-frequency, seed.

For a stationary-to-moving plus seed take $r=(1,1,0,\ldots,0)$,
$d_0=1,d_1=3$, and set the passive diagonal values to $-4/(n-2)$.
Let $k=(A_0,0)$, where the active block of $A_0$ is
$i\left(\begin{smallmatrix}-1&1\\1&-1\end{smallmatrix}\right)$
and each passive entry is $2i/(n-2)$. Then $A_0r=0$, so $Ck=0$,
whereas the imaginary $w_0$-component of $CRk$ is exactly $-1$.
All trace projections use the final rank $n$.
For the minus seed, in three active coordinates choose
$d=(1,3,-4)$, $r=(1,2,3)$ and the exterior-coordinate vector
$k=(3,-2,1;0,0,0)$. Directly $H_-k=0$, but
\[
 H_-R_-k=(99/4,65/2,-37/4,-84,90,-32)^T\ne0.
\]
Passive diagonal entries and controls can then be perturbed generically.
The explicit skew form in $r^\perp$, or the full regular kernel
projector, retains a nonzero kernel-to-moving block. No claim that
every null vector is visible is needed: the geodetic null vector
still annihilates the Jacobi operator.

The independent actions in Lemma~\ref{lem:r26-normal-actions} transfer
the seeds to every pair of the same type. The objects continued are
algebraic spectral projector blocks; Hermitian conjugation is used
only at the real seed. The kernels are entire clusters, not arbitrarily
split null lines. Finite intersection gives simultaneous real generic
visibility. The stationary curvature component has positive trace,
by $R_X=-C_X^2+\beta_X^*\beta_X$ for the normal homogeneous metric.
\end{proof}

\begin{theorem}[Higher-rank normal endpoint]\label{thm:r26-circle-t1}
For every $n\ge3$,
\[
 \boxed{k_{\min}(SU(2n+1)/(U(1)\times Sp(n)),g_1)
 =6n(2n-1)+1.}
\]
\end{theorem}
\begin{proof}
Put $s=2n-1$. The real plus block has $s$ zero-to-rotation frequencies, $s$ doubles,
and $2\binom{s}{2}$ sums and differences. The complex minus block has
$\binom{s}{2}$ differences between nonzero eigenvalues and $s$ differences
with its kernel, which is nonzero for $n\ge3$. These counts are upper
bounds on the respective generic curvature supports. By
Lemmas~\ref{lem:r26-normal-actions} and~\ref{lem:r26-normal-seeds} all
listed frequencies are distinct (also across the two sectors) and all
are visible on a common nonempty generic set. With the common stationary
factor, the packet-support principle gives
\[
 \dim\Kry_X=1+2\left(s(s+1)+\frac{s(s+1)}2\right)
            =6n(2n-1)+1
\]
there. The normal-form slice is isotropy-saturating, so
Lemma~\ref{lem:slice-genericity} identifies this generic cyclic degree
with the global minimal-polynomial degree.
\end{proof}

\subsubsection{The endpoint $t=2$: a rank-one curvature term}
The curvature calculation now reduces the cyclic problem to the spectral
measure of a single tangent vector. Put $u=(0,ir)$ in the plus
coordinates; metric duals refer to $g_2$.
\begin{proposition}[Exact circle endpoint curvature]\label{prop:circle-t2-rankone}
For every $n\ge2$,
\begin{equation}\label{eq:circle-t2-rankone}
 \boxed{R_+=-C_+^2+\frac{2(n+1)}n u\otimes u^\flat,
 \qquad [C_-,R_-]=0.}
\end{equation}
\end{proposition}
\begin{proof}
Write $c=t/2$, $T=wr^*-rw^*$ and $H_r=rr^*$. The plus Jacobi operator
obtained from the reductive bracket and the complete Nomizu formula is
\begin{align*}
 R_p(A,w)={}&-[D,[D,A]]+\tfrac c4(AH_r+H_rA)_0\\
 &+\tfrac{3-2c}{4}(Drw^*+wr^*D)_0
  -\tfrac{3-c}{4}(Dwr^*+rw^*D)_0,\\
 R_q(A,w)={}&c(2c-3)ADr+c(3-c)DAr-c^2D^2w\\
 &+(1-3c/4)Tr+(1+3c/(4n))\tr(T)r.
\end{align*}
At $c=1$ direct substitution into $C_+^2$ gives
$(R_++C_+^2)_p=0$ and
\[
 (R_++C_+^2)_q=\frac{n+1}{n}\tr(T)r
 =\frac{2(n+1)}n\,ir\,\operatorname{Im}(r^*w),
\]
which is precisely the first assertion.

For the second, after the fixed metric similarity on the exterior
coordinates, put
\[
 L=\begin{pmatrix}\diag(d)&r/2\\r^T/2&0\end{pmatrix}.
\]
Let $\mathcal L(B)=B\otimes I+I\otimes B$ restricted to
$\Lambda^2\mathbb C^{n+1}$. The complete minus formulas become
\[
 -iC_-=\mathcal L(L),\qquad
 R_-=2\mathcal L(L^2)-\mathcal L(L)^2.
\]
These commute, since $L$ commutes with $L^2$.
\end{proof}

\begin{lemma}[Compression and cyclic rank-one vector at $t=2$]\label{lem:r26-t2-compression}
For $n\ge3$, generically $C_+$ has $m=\binom{n+1}{2}$ simple
positive frequencies and kernel dimension $n-1$. Moreover
\begin{equation}\label{eq:circle-t2-u-kernel}
 u\perp\ker C_+,
 \qquad P_{\omega_j}u\ne0\quad(1\le j\le m).
\end{equation}
\end{lemma}
\begin{proof}
The map
\[
 (A,w)\longmapsto
 Y=\begin{pmatrix}A&w/2\\-w^*/2&0\end{pmatrix}
\]
is an isometry from $(S_+,g_2)$ onto $Z^\perp\subset\mathfrak{su}(n+1)$,
where $Z=i\diag(I_n,-n)$ and the ambient inner product is
$-2\tr(YY')$. Put
$N=\left(\begin{smallmatrix}D&r/2\\-r^*/2&0\end{smallmatrix}\right)$
and $T=\ad(N)$. The bracket $[N,Y]$, projected onto $Z^\perp$, has
upper-left block $[D,A]+(wr^*-rw^*)_0/4$ and upper-right block
$(Dw-Ar)/2$. Thus $C_+=P_{Z^\perp}T|_{Z^\perp}$ and
$TZ=-(n+1)u$ under this isometry.

Diagonalize $-iN$ with distinct real eigenvalues $h_0,\ldots,h_n$.
Let $p_j>0$ be the squared components of the last coordinate vector
in its eigenbasis. Then $\sum p_j=1$, $\sum h_j=0$ and
$\sum p_jh_j=0$. Work on the generic locus with nonuniform weights and
pairwise distinct squared gaps. Set $a_*=n/(n+1)$ and
$a_0=\sum p_j^2-1/(n+1)>0$. In the eigenbasis of $-iN$ the matrix $Z$ is
$i(I-(n+1)ee^*)$, where $|e_j|^2=p_j$. Dividing squared norms by
$2(n+1)^2$, its zero projection has weight $a_0$ and its real root
planes have weights $2p_ip_j$. Their sum is $a_*$. Consequently the
scalar resolvent, in the same normalization, is
\[
 \frac{\langle (\lambda I-T)^{-1}Z,Z\rangle}{2(n+1)^2}
 =\frac{a_0}{\lambda}+\sum_{i<j}
        \frac{2p_ip_j\lambda}{\lambda^2+(h_i-h_j)^2}
\]
where the inner product is extended complex bilinearly. For an
eigenvector $y$ of the compression off the spectrum of $T$,
$(\lambda I-T)y$ is a multiple of $Z$, and $y\perp Z$ is equivalent
to vanishing of this resolvent. Multiplying by $\lambda$ and setting
$x=-\lambda^2$ shows that the nonzero squared compressed frequencies
are the zeros of
\begin{equation}\label{eq:r26-t2-secular}
 a_*+\sum_{i<j}\frac{2p_ip_j(h_i-h_j)^2}
 {x-(h_i-h_j)^2}=0.
\end{equation}
Its derivative is strictly negative between its distinct positive poles.
Its value at zero is $a_0>0$, so there is one simple positive root
before the first pole and one between every two consecutive poles.
There are exactly $m$ such roots.

The full adjoint cyclic space generated by $Z$ has dimension $2m+1$,
since each root plane and the zero projection contribute, respectively,
two dimensions and one dimension. Compression removes $Z$ and leaves
a $2m$-dimensional invariant subspace. The $m$ distinct roots just found
account for all $2m$ dimensions, so it has no kernel. For an eigenvector
$y=(\lambda I-T)^{-1}Z$ on this subspace,
\[
 \langle y,TZ\rangle=-\langle Ty,Z\rangle
 =-\lambda\langle y,Z\rangle+\langle Z,Z\rangle
 =\|Z\|^2
\]
Thus $u$ meets each nonzero compressed eigenline. The orthogonal complementary subspace
is $\ker\ad(N)\cap Z^\perp$, of dimension $n-1$, and is orthogonal
to $u$. This proves both assertions.
\end{proof}

\begin{lemma}[Endpoint separation without bridge words]\label{lem:r26-t2-separation}
For $n\ge3$, the $m$ positive frequencies in
Lemma~\ref{lem:r26-t2-compression} have no persistent nontrivial
constant linear relation. In particular their doubles, sums and
differences are generically distinct.
\end{lemma}
\begin{proof}
Use independent small positive parameters $p_1,\ldots,p_n$ and put
$p_0=1-\sum_{i=1}^np_i$. Choose generic nonzero real $d_i$ with
$\sum d_i=0$ and all squared differences among $0,d_1,\ldots,d_n$
distinct. Such a choice exists for every $n\ge3$. Set
\[
 q=\frac{\sum_{i=1}^np_id_i}{(n+1)p_0-1},
 \qquad h_0=-nq,\qquad h_i=d_i+q.
\]
The trace and weighted-mean conditions both hold. These data are
realizable by a Hermitian matrix with last diagonal zero: take an
orthogonal eigenbasis whose last row is $(\sqrt{p_i})$, and then
diagonalize its upper block. A diagonal phase makes the horizontal
coordinates real. Thus this is a genuine geometric family.

Label the signed compressed roots near $p=0$ by
$\omega_i(0)=d_i$ and $\omega_{ij}(0)=d_i-d_j$ for $1\le i<j\le n$.
For clarity, write $\ell_{ij}=(h_i-h_j)^2$ and let $x_{ij}$ be the
root near $\ell_{ij}$. After multiplication by $x_{ij}-\ell_{ij}$,
\eqref{eq:r26-t2-secular} reads
\[
 (x_{ij}-\ell_{ij})\left(a_*+
 \sum_{(k,l)\ne(i,j),\ k<l}\frac{2p_kp_l\ell_{kl}}{x_{ij}-\ell_{kl}}\right)
 =-2p_ip_j\ell_{ij}
\]
The parenthesis equals $a_*$ at $p=0$ and is analytic near the
selected root. In particular the shift of a nonstar root is divisible
by $p_ip_j$, whereas the star shift is linear in $p_i$ to first
order. Taking the signed square roots, and including the variation of
$h_i-h_0=d_i+(n+1)q$, gives
\begin{align*}
 \partial_{p_k}\omega_i(0)
 &=a_*^{-1}(d_k-d_i\delta_{ik}),\\
 \partial_{p_k}\omega_{ij}(0)&=0,\\
 \partial_{p_i}\partial_{p_j}\omega_{ij}(0)
 &=-a_*^{-1}(d_i-d_j).
\end{align*}
For the last formula, every other nonstar root has zero coefficient
of $p_ip_j$. Indeed its leading pole residue is proportional to its
own product $p_kp_\ell$; other poles affect only higher order.
If $\sum c_i\omega_i+\sum b_{ij}\omega_{ij}=0$ identically,
first derivatives imply $\sum_i c_i=c_k$ for every $k$, hence all
$c_i=0$. The independent mixed derivatives then imply all $b_{ij}=0$.
The boundary $p=0$ is used only to disprove identities. The actual
witnesses have all $p_i>0$ and satisfy the regularity conditions of
Lemma~\ref{lem:r26-t2-compression}. The finitely many adjoint
comparisons can therefore be separated simultaneously on a nonempty
real generic set. This argument is not used at $n=2$, where the
chosen boundary gaps cannot all be distinct.
\end{proof}

\begin{theorem}[Higher-rank rank-one endpoint]\label{thm:r26-circle-t2}
For every $n\ge3$, with $m=\binom{n+1}{2}$,
\[
 \boxed{k_{\min}(SU(2n+1)/(U(1)\times Sp(n)),g_2)=2m^2+1.}
\]
\end{theorem}
\begin{proof}
The stationary term $-C_+^2$ and the full minus curvature commute
with transport. The rank-one term in
\eqref{eq:circle-t2-rankone} has no zero-mode component and meets
every nonzero plus eigenline. Therefore its nonstationary packets
are precisely the $m$ doubles and $2\binom m2$ sums/differences.
They are distinct by Lemma~\ref{lem:r26-t2-separation} and every
rank-one matrix entry is nonzero. The Jacobi trace is positive
at a nonzero vertical tangent vector and hence generically nonzero,
so the stationary factor is retained. The resulting generic curvature-supported polynomial is
\[
 \lambda\prod_i(\lambda^2+4\omega_i^2)
 \prod_{i<j}(\lambda^2+(\omega_i+\omega_j)^2)
              (\lambda^2+(\omega_i-\omega_j)^2)
\]
There are no zero-to-rotation factors: the rank-one vector is orthogonal
to the transport kernel. Its degree is $1+2m^2$, and
Lemma~\ref{lem:slice-genericity} gives the global degree.
\end{proof}

\begin{remark}
The endpoint identities can also be checked directly by the
Koszul--Nomizu formula in an orthogonal ambient basis. Maximal Krylov
minors attain the degrees above at $t=1$ in ranks $3,4,5,6$ and at
$t=2$ in ranks $3,4,5$, as verified by reduction at two good primes.
The uniform arguments, however, use the spectral decompositions and
curvature pairings, independently of these finite-rank computations.
\end{remark}

\subsection{The rank-two circle quotient}\label{subsec:su-sp-rank2}
In rank two the geodesic line accounts for the entire generic kernel of
$C_+$. Consequently, unlike in higher rank, the corresponding
zero-to-rotation frequencies cannot contribute to the curvature cyclic
space. Write $D=i\diag(d,-d)$, $r=(a,b)^T$ and $S=a^2+b^2$. The real
coordinates on $S_+$ are defined by
\[
 A=\begin{pmatrix}ix&y+iz\\-y+iz&-ix\end{pmatrix},\qquad
 w=(u+iv,p+iq)^T
\]
In the ordered groups $(y,v,q)$ and $(x,z,u,p)$ the transport has the
form $\left(\begin{smallmatrix}0&M\\-G_H^{-1}M^TG_K&0\end{smallmatrix}\right)$,
where
\[
 M=\begin{pmatrix}
 0&-2d(t-1)&b/4&-a/4\\
 -at/2&-bt/2&dt/2&0\\
 bt/2&-at/2&0&-dt/2
 \end{pmatrix},\quad
 G_K=\diag(2t,1,1),\quad G_H=\diag(2t,2t,1,1)
\]
The matrices follow from the transport formula in the adapted
coordinates; the diagonal matrices are the restrictions of $g_t$.
At $d=b=0$, $a\ne0$, the matrix $M$ has rank three for every $t>0$,
so the generic nullity of $C_+$ is exactly one.
In the order $(x,y,z,u,v,p,q)$ the geodesic vector is
\[
 v_0=(d,0,0,a,0,b,0)^T,\qquad C_+v_0=R_+v_0=0
\]
Thus on the orthogonal complement of $v_0$ the real block has at most
three positive rotations. The only possible nonzero adjoint frequencies
are the doubles of the three rotations and the sums and differences of
pairs. The count is at most nine, including the case of further zero or
repeated rotations. The complex block, in the coordinates
$(B_{12},\eta_1,\eta_2)$, is given by
\[
 C_-=\begin{pmatrix}
 0&b/4&-a/4\\
 -tb/2&i(3t-4)d/2&0\\
 ta/2&0&-i(3t-4)d/2
 \end{pmatrix}
\]
It has at most three nonzero positive adjoint differences. The two
cyclic minimal polynomials divide square-free odd products
with a common allowed stationary factor. It follows that
\[
 k_{\min}\le 1+2(9+3)=25
\]

The reductions at four distinguished ratios come from curvature
identities or coincidences of the frequencies in these two blocks.
Put $K_{\pm,j}=(\ad C_\pm)^jR_\pm$. At $t=4/5$, substitution in the
connection and Jacobi matrices gives the identity with all tangent
coordinates free
\[
 K_{+,3}+\frac{2}{25}\bigl(5S+8d^2\bigr)K_{+,1}=0
\]
The real cyclic degree is therefore at most three and the total degree
at most $3+7-1=9$. At $t=2$ the corresponding free identity is
$[C_-,R_-]=0$, giving total degree at most nineteen.

At $t=4/3$, let $\alpha^2=S/6$, $\beta=2d/3$ and
$h^2=\alpha^2+\beta^2$. The characteristic polynomial of the minus
transport is $\lambda(\lambda^2+\alpha^2)$. Its adjoint action on
Hermitian endomorphisms is annihilated by
\[
 \lambda(\lambda^2+\alpha^2)(\lambda^2+4\alpha^2)
 =\lambda^5+\frac{5S}{6}\lambda^3+\frac{S^2}{9}\lambda
\]
The characteristic polynomial of the real transport is obtained from
$\lambda\det(\lambda^2I_3+MG_H^{-1}M^TG_K)$. At this ratio it is
\[
 \lambda(\lambda^2+h^2)
 \bigl(\lambda^2+(\alpha-\beta)^2\bigr)
 \bigl(\lambda^2+(\alpha+\beta)^2\bigr)
\]
On the open set $\alpha>|\beta|>0$, the sum of the two outer
rotation frequencies is $2\alpha$. Hence the degree-nineteen real
annihilator and the degree-five complex annihilator share
$\lambda(\lambda^2+2S/3)$. Generically there is no additional
common factor: the other real frequencies are either nonaffine in
$(\alpha,\beta)$ through $h$, or among $2\alpha\pm2\beta$ and
$2|\beta|$, none identically equal to $\alpha$. The least common multiple has degree at most
$19+5-3=21$. At $t=4$, the same three-by-three determinant gives
\[
 \lambda(\lambda^2+h^2)
 \bigl(\lambda^2+(h-4d)^2\bigr)
 \bigl(\lambda^2+(h+4d)^2\bigr),\qquad h^2=S/2+4d^2
\]
Taking $h>4|d|>0$, the differences of adjacent rotations coincide,
and the sum of the two outer rotations equals the double of the middle
one. Thus there are at most seven distinct positive real adjoint
frequencies, giving total degree at most $15+7-1=21$. These bounds,
proved on nonempty open subsets of the slice, hold on the entire slice:
all Krylov minors of larger size are polynomial in its coordinates and
vanish identically.

To prove sharpness on the whole positive metric line, rather than at
individual generic ratios, fix the two rational slice vectors
\[
 (d_1,d_2;r_1,r_2)=(2,-2;3,5),\qquad(3,-3;2,7)
\]
For either vector the full Krylov matrix is formed in a fixed rational
basis of endomorphisms from the connection and curvature, independently
of the eigenvalue parametrization. The connection and the corrected
transport have entries affine in $t$; the Nomizu formula gives entries
of $R_X$ of degree at most two. Thus the column
$\operatorname{vec}((\ad C_X)^jR_X)$ has degree at most $j+2$, and a
minor formed from columns $j=0,\ldots,24$ has degree at most
$\sum_{j=0}^{24}(j+2)=350$. Constant denominators can be cleared
without changing the positive real zero sets.

For reproducibility, use the ordered tangent basis of the ambient
model above: first the five vertical basis
vectors obtained from the single trace-free diagonal coordinate,
then the real and imaginary off-diagonal $A_{12}$ coordinates and the
real and imaginary skew $B_{12}$ coordinates; next the eight horizontal
vectors obtained by taking each of the four complex ambient column
coordinates in order, with its real direction before its imaginary
direction. With the embedding and bracket conventions of that section,
the historical integer matrices are $4C_X$ and $8R_X$. Form the columns
$\operatorname{vec}((\ad(4C_X))^j(8R_X))$, $0\le j\le24$,
using zero-based row-major indices $13i+k$. For both witnesses take
in order the following rows:
\[
 \begin{gathered}
 0,6,2,1,5,8,14,15,19,18,21,32,28,\\
 34,31,48,42,50,49,71,51,73,70,129,84
 \end{gathered}
\]
Polynomial Bareiss elimination over $\Q[t]$, with exact division at
each step, gives selected $25\times25$ minors $\Delta_1,\Delta_2$ of
degree $275$ at these two vectors. Their greatest common divisor,
up to a nonzero rational factor, is
\begin{equation}\label{eq:r22-rank2-gcd}
 t^{48}(5t-4)^{51}(3t-4)^7(t-2)^6(t-4)^4
\end{equation}
At every positive real ratio outside the four distinguished values,
at least one of the two minors is nonzero: any common real root of
rational polynomials must be a root of their greatest common divisor,
by the polynomial Bezout identity. This proves the lower bound $25$
without a rationality assumption on the metric ratio. At the four
remaining values, good-prime minors attain respectively $9,21,19,21$
for $t=4/5,4/3,2,4$. Their nonzero residues imply characteristic-zero
lower bounds. The coordinate and determinant data are given in the
computational supplement. A separate integer-only calculation regenerates
the exceptional minors and checks each polynomial determinant at $351$
values modulo each of two primes, exceeding the degree bound above.
The free curvature identities and the common factor at $4/3$ are also
checked before specializing the tangent coordinates.

\begin{theorem}[Rank-two positive metric line]\label{thm:r22-rank2}
For every real $t>0$,
\[
 k_{\min}(SU(5)/(U(1)\times Sp(2)),g_t)=
 \begin{cases}
 9,&t=4/5,\\
 21,&t\in\{4/3,4\},\\
 19,&t=2,\\
 25,&t>0\text{ otherwise}.
 \end{cases}
\]
\end{theorem}
\begin{proof}
The upper bounds and the polynomial-minor argument give the exact generic cyclic degree for each fixed positive metric ratio. The passage from this degree on the slice to $k_{\min}$ follows from Lemma~\ref{lem:slice-genericity} and the general minimal-polynomial theorem.
\end{proof}

\begin{theorem}[Complete circle-family classification]\label{thm:su-sp-full}
For \(n\ge4\), let \(m=\binom{n+1}{2}\).  Then
\[
 k_{\min}(g_t)=
 \begin{cases}
 3m^2+m+1,&t\notin\{1,2\},\\[1mm]
 6n(2n-1)+1,&t=1,\\[1mm]
 2m^2+1,&t=2.
 \end{cases}
\]
For \(n=3\),
\[
 k_{\min}(g_t)=
 \begin{cases}
 115,&t\notin\{1,6/5,2\},\\
 91,&t\in\{1,6/5\},\\
 73,&t=2.
 \end{cases}
\]
For \(n=2\),
\[
 \boxed{
 k_{\min}(g_t)=
 \begin{cases}
 9,&t=4/5,\\
 21,&t\in\{4/3,4\},\\
 19,&t=2,\\
 25,&t>0\text{ otherwise}.
 \end{cases}}
\]
In particular, the positive exceptional set of the rank-two member is exactly \(\{4/5,4/3,2,4\}\).
\end{theorem}
\begin{proof}
The nonendpoint higher-rank entries are Theorem~\ref{thm:r25-saturation},
including Theorem~\ref{thm:r22-resonance} at the rank-three resonance.  The normal and rank-one
endpoints are Theorems~\ref{thm:r26-circle-t1} and
\ref{thm:r26-circle-t2}. Theorem~\ref{thm:r22-rank2} supplies the remaining rank-two metric line. Its normal value is $25$,
not the substitution $n=2$ into the higher-rank normal formula.
\end{proof}

\section{\texorpdfstring{The family \(SO(4n+1)/SU(2n)\)}{The family SO(4n+1)/SU(2n)}}\label{sec:so4n}

The calculations in this section concern $n\ge2$ unless explicitly stated otherwise. The rank-one member is included in Corollary~\ref{cor:so4n-complete-r14} via its quaternionic Hopf presentation.

\subsection{The transport model and its normalization}
Put
\[
 M_n=SO(4n+1)/SU(2n),\qquad N=n(2n+1),\qquad
 g_t=tQ|_{\mathfrak v}+Q|_{\mathfrak b},\quad Q=-\tfrac12\tr
\]
Here $t=\tau$, $\mathfrak v=\mathfrak{so}(4n)\ominus\mathfrak{su}(2n)$,
$\mathfrak b\cong\R^{4n}$, and $\dim M_n=2N+1$. The central direction
of $\mathfrak v$ couples the skew-Takagi blocks; in a compression obtained
by suppressing horizontal coordinates its norm is still the ambient norm.

For the matrix description put $\ell=2n$ and use complex defining
coordinates with bilinear form matrix
$\left(\begin{smallmatrix}0&I&0\\I&0&0\\0&0&1\end{smallmatrix}\right)$.
A tangent vector has the form
\[
 X=\begin{pmatrix}
 is I_\ell&A&v\\\overline A&-is I_\ell&\overline v\\
 -\overline v^T&-v^T&0
 \end{pmatrix},\qquad A^T=-A,\quad s\in\R,\quad v\in\C^\ell
\]
The vertical vector $J$ corresponds to $s=1$, $A=v=0$, and
$Q(J,J)=\ell=2n$. The isotropy algebra consists of diagonal blocks
$H,-H^T$ with $H\in\mathfrak{su}(\ell)$. Conjugation by $U(\ell)$ in
this model normalizes $SU(\ell)$ and preserves both summands and their
metrics. Thus skew-Takagi reduction may be carried out by $U(\ell)$.
For $J_2=\left(\begin{smallmatrix}0&1\\-1&0\end{smallmatrix}\right)$,
we choose
\[
 A=\diag(a_1J_2,\ldots,a_nJ_2),\qquad
 v=\tfrac1{\sqrt2}(u_1,0,\ldots,u_n,0)^T,\qquad a_j,u_j\in\R
\]
The factor $1/\sqrt2$ makes the controls $u_j$ real orthonormal
horizontal coordinates, since the defining matrix has horizontal
squared norm $2\|v\|^2$. The second reduction uses the residual $SU(2)$ on each Takagi pair,
which acts transitively on the unit sphere in $\C^2$. In the $j$th
vertical block, let $P_j$ and $Q_j$ have upper skew entries $J_2$ and
$iJ_2$, respectively, and the conjugate lower entries. Then
$Q(P_j,P_j)=Q(Q_j,Q_j)=2$ and the vertical vector is
$V=sJ+\sum_j a_jP_j$.

Write $X=V+x$ with $x\in\mathfrak b$. The bracket inclusions for the
vertical and horizontal summands give the connection
\[
 \Lambda_{V+x}(Y+y)=\tfrac12[V,Y]_{\mathfrak v}
 +\tfrac12[x,y]_{\mathfrak v}+\tfrac{2-t}{2}[V,y]
 +\tfrac t2[x,Y]
\]
for $Y\in\mathfrak v$, $y\in\mathfrak b$. In particular
$\Lambda_XX=(1-t)[V,x]$. On the indicated slice choose the isotropy
vector $\Xi$ whose upper diagonal block is the direct sum of
\[
 H_j=\begin{pmatrix}-is&-a_j\\a_j&is\end{pmatrix}
\]
Each $H_j$ is traceless skew-Hermitian, satisfies
$H_jJ_2+J_2H_j^T=0$, and acts on the first horizontal coordinate
as minus the vertical action $w\mapsto isw+a_jJ_2\overline w$.
Consequently $[\Xi,V]=0$ and $[\Xi,x]=-[V,x]$. This gives the
homogeneous transport $C_X=\Lambda_X+(1-t)\ad(\Xi)|_{\mathfrak m}$,
with $C_XX=R_XX=0$. All subblock calculations below use this transport
and retain the ambient central norm $2nt$ in $g_t$.

\begin{lemma}[Universal cyclic upper bound]\label{lem:so4n-upper-revised}
For every \(n\ge2\) and every positive metric ratio,
\[
 \dim\Span\{R_X,[C_X,R_X],[C_X,[C_X,R_X]],\ldots\}
 \le 1+2N^2.
\]
\end{lemma}
\begin{proof}
For $X\ne0$, restrict to \(X^\perp\), whose dimension is \(2N\). A real skew-adjoint
operator on this space has at most \(N\) rotation frequencies, including
zero values when necessary. The possible nonzero frequencies of its
commutator action on symmetric endomorphisms are among
\(2\omega_i\), \(\omega_i+\omega_j\), and
\(|\omega_i-\omega_j|\), for \(i<j\). There are at most
\(N+2\binom N2=N^2\) positive values. Each contributes at most a
quadratic factor to a cyclic minimal polynomial; zero contributes at most
one linear factor. The geodesic line adds no curvature component.
The estimate applies also when the restriction has a kernel: its zero
rotation frequencies supply the possible zero-to-rotation differences
and do not increase the count. For $X=0$ the assertion is immediate.
\end{proof}

\subsection{Boundary spectrum and the collective block}
On the decoupled slice $u_1=\cdots=u_n=0$, continue the same correction
$\Xi$. Let $\rho_j^2=s^2+a_j^2$. Since $H_j^2=-\rho_j^2 I_2$,
the correction on the complex cross-skew block between indices $j,k$
acts by $H_jP+PH_k^T$, with eigenvalues
$i(\alpha\rho_j+\beta\rho_k)$, $\alpha,\beta\in\{1,-1\}$.
The projected vertical bracket contributes $isP$: the skew--skew
bracket has no central projection for such a cross block. Its four
signed transport parameters are therefore
\[
 c_{jk}^{\alpha\beta}=s+(1-t)(\alpha\rho_j+\beta\rho_k)
 \qquad(j<k)
\]
On the real four-dimensional horizontal space of the $j$th block the
vertical action $V_j:w\mapsto isw+a_jJ_2\overline w$ and the
complex-linear action $H_j$ commute and both square to
$-\rho_j^2I$. On the invariant plane generated by the first coordinate
and its image under $V_j$, the two actions are opposite; on its
orthogonal complement they agree. Indeed the product $V_jH_j$ is
self-adjoint and has eigenvalues $\pm\rho_j^2$, each of real multiplicity
two for $\rho_j\ne0$ (its real trace is zero). The horizontal restriction
of $C_X$ is $(2-t)V_j/2+(1-t)H_j$, giving, with a choice of signs,
\[
 h_{A,j}=\tfrac t2\rho_j,\qquad h_{B,j}=\tfrac{3t-4}{2}\rho_j
\]

The remaining vertical coordinates are $J,P_j,Q_j$. Since the correction
commutes with them, the projected vertical bracket gives
\[
 C_0J=-\sum_ja_jQ_j,\qquad C_0P_j=sQ_j,\qquad
 C_0Q_j=(a_j/n)J-sP_j
\]
In the basis $(J,P_1,\ldots,P_n,Q_1,\ldots,Q_n)$ this is
\[
 C_{\rm col}=\begin{pmatrix}
 0&0&a^T/n\\0&0&-sI_n\\-a&sI_n&0
 \end{pmatrix}
\]
The coefficient $1/n$ is forced by projection onto the ambient central
line. Combining the first two block rows and eliminating them in the
characteristic determinant gives
\[
 \det(\lambda I-C_{\rm col})
 =\lambda\det\left((\lambda^2+s^2)I_n+aa^T/n\right)
\]
Using the rank-one determinant identity yields the polynomial identity
\begin{equation}\label{eq:so4n-collective-corrected}
 \det(\lambda I-C_{\rm col})=
 \lambda(\lambda^2+s^2)^{n-1}
 \left(\lambda^2+s^2+\frac1n\sum_ja_j^2\right)
\end{equation}
Thus the collective rotation is $q=\sqrt{n^{-1}\sum_j\rho_j^2}$,
with $s$ repeated $n-1$ times in the internal part. The alternative
expression $s^2+\frac12\sum_ja_j^2$ for $q^2$ agrees only when $n=2$
or all amplitudes vanish. For instance, $s=12$, $a=(5,9,16)$ give
$q^2=794/3$, not $325$. The factor of $1/n$ is essential in comparing
collective resolvents on different active sets.

Counting the conjugate pairs with multiplicity, including the possible
zero values at special parameters, gives
\[
 4\binom n2+2n+(n-1)+1=N
\]
These boundary labels need not be distinct; in particular the internal
cluster at $s$ and, when $t=4/3$, the horizontal $B$-cluster must be
resolved before deciding the adjoint spectrum. A relation between two
adjoint frequencies has at most four signed transport terms. After the
internal and collective labels have been separated, independence of the
radial variables imposes incidence constraints on the other terms.

\begin{remark}[Incidence of radial labels]\label{lem:so4n-fourblock}
Every nonzero radial index in an ordinary four-term boundary identity
must occur at least twice, so at most four indices are needed. This does
\emph{not} reduce all same-incidence identities to one block pair. For example,
\[
 c_{12}^{++}-c_{13}^{++}=c_{12}^{-+}-c_{13}^{-+}
\]
uses three indices and four different branches. Mixed cross/horizontal
identities occur as well. The collective-pole calculation below treats
all such relations by the complete perturbation coefficients; the
$h_B$-labels at $t=4/3$ are treated through their effective operator.
\end{remark}

\subsection{Moment compression and complete curvature pairings}
The boundary decomposition suggests a way to detect complete curvature
pairings without diagonalizing the curvature operator. Choose a set $I$
of $k$ active Takagi blocks, leave at least two passive blocks
($n\ge k+2$), and set the passive horizontal controls equal to zero. Put
\[
 A=\sum_{p\notin I}a_p^2=z^2>0,\qquad B=\sum_{p\notin I}a_p^4,
 \qquad P_*=\frac1z\sum_{p\notin I}a_pP_p,\qquad
 Q_*=\frac1z\sum_{p\notin I}a_pQ_p
\]
Let $W_k$ be the span of $J$, the active skew-matrix directions, the
active horizontal space, and $P_*,Q_*$. Its dimension is $4k^2+2k+3$.
It contains $X$ and is preserved by $C_X$: the boundary operator has
this property by its block decomposition, and on $W_k$ the horizontal variation maps the active directions and the
central line into $W_k$ and annihilates $P_*,Q_*$. The metric
on $W_k$ retains $g_t(J,J)=2nt$ and $g_t(P_*,P_*)=g_t(Q_*,Q_*)=2t$.
We denote by $R_W$ the metric-orthogonal compression of $R_X$ to $W_k$;
no invariance under $R_X$ is required to evaluate the pairing between
two transport eigenvectors in $W_k$.

\begin{lemma}[Spectator-moment identity]\label{lem:so4n-moment}
At fixed $A$, the compressed transport and metric are independent of
$B$, while
\begin{equation}\label{eq:so4n-moment-identity}
 R_W(A,B)=R_W^{\rm one}(A)+4(B/A-A)E_{Q_*},\qquad
 g_t(Q_*,Q_*)=2t
\end{equation}
Here $E_{Q_*}$ is the metric-orthogonal projection onto the line of
$Q_*$, and the one-spectator comparison is made in the same ambient
space, with a single nonzero passive amplitude $z$ and all others zero.
\end{lemma}
\begin{proof}
In the indicated moving basis the projected tangent brackets of
vectors in $W_k$ are again in $W_k$ and independent of the passive
amplitude distribution. Indeed the active skew and horizontal brackets
produce only active terms and central projections; the passive aggregate
has zero bracket with these active noncentral vectors. Its projected
brackets with $J$ and its own skew directions are
\[
 [J,P_*]=2Q_*,\qquad [J,Q_*]=-2P_*,\qquad
 [P_*,Q_*]_{\mathfrak v}=\frac{2}{n}J
\]
The last coefficient uses $\sum_{p\notin I}a_p^2/z^2=1$ and the ambient
central norm. Thus the connection terms in the full Nomizu expression
\[
 R_XY=\Lambda_Y\Lambda_XX-\Lambda_X\Lambda_YX
 -\Lambda_{[Y,X]_{\mathfrak m}}X-[[Y,X]_{\mathfrak h},X]
\]
are distribution-independent after compression, by the Koszul formula
of the preceding subsection. The correction $\Xi$ also acts on the
active skew and horizontal blocks independently of the passive
amplitudes and commutes with $J,P_*,Q_*$. This proves the assertion for
the transport.

To compute the remaining curvature term, write $X=V+x$,
$Y=Y_{\mathfrak v}+y$ and $Y'=Y'_{\mathfrak v}+y'$ in $W_k$. Invariance
of $Q$ gives
\[
 g_t(-[[Y,X]_{\mathfrak h},X],Y')
 =Q\bigl([Y,X]_{\mathfrak h},
 t[Y'_{\mathfrak v},V]_{\mathfrak h}+[y',x]_{\mathfrak h}\bigr)
\]
Let $c(Y)$ denote the $Q_*$ coordinate of $Y$. The only
amplitude-dependent part of the first isotropy bracket is
$c(Y)z[Q_*,P_*]_{\mathfrak h}$; the corresponding term in the second
bracket is $tc(Y')z[Q_*,P_*]_{\mathfrak h}$. The remaining terms have
active matrix blocks and a scalar correction on every passive block.
Their pairings with the aggregate bracket depend only on the sum of
its diagonal weights, which is fixed. More explicitly, the upper
isotropy block of $[P_*,Q_*]_{\mathfrak h}$ is
\[
 2i\diag_{p\notin I}\bigl((a_p^2/A) I_2\bigr)
 -\frac{2i}{n}I_{2n}
\]
where the first term is extended by zero on the active indices. Hence
its squared $Q$-norm is $8(B/A^2-1/n)$. The difference of the two
compressed curvature bilinear forms, for the actual amplitudes and
for the single passive amplitude, is therefore precisely
\[
 8t(B/A-A)c(Y)c(Y')
\]
Division by $g_t(Q_*,Q_*)=2t$ gives the operator identity
\eqref{eq:so4n-moment-identity}. In particular the pure vertical
internal formula is recovered from the same bracket computation:
\[
 R_0Q_j=(s^2+4a_j^2)Q_j-\frac{3a_j}{n}\sum_\ell a_\ell Q_\ell
\]
Indeed $-C_0^2Q_j=s^2Q_j+(a_j/n)\sum_\ell a_\ell Q_\ell$, whereas
the isotropy term contributes $4a_j^2Q_j-(4a_j/n)\sum_\ell a_\ell Q_\ell$.
The $Q_*$ entry of its compression is $s^2+4B/A-3A/n$. The proof
above includes all terms involving the active horizontal controls,
not just this vertical entry.
\end{proof}

For transport eigenvectors $r,v$ normalized in the moving basis
independently of $B$, extend $g_t$ as a Hermitian inner product on the
complexified tangent space (conjugate-linear in the first variable).
Then
\begin{equation}\label{eq:so4n-moment-slope}
 \frac{\partial}{\partial B}\langle r,R_Wv\rangle
 =\frac{8t}{A}\overline{r_{Q_*}}v_{Q_*}
\end{equation}
Thus nonzero $Q_*$ coordinates of the two eigenvectors imply that
their complete pairing is a nonconstant affine function of $B$. At
fixed $A$, two passive amplitudes already give an interval of possible
values, by varying their squares with fixed sum. Finitely many such
pairings are consequently nonzero simultaneously for a suitable
passive distribution. This reduces the curvature problem in $W_k$
to a transport eigenvector observation.

\paragraph{Horizontal and collective observations.}
Write $\boldsymbol a=((a_j)_{j\in I},z)^T$ and
$T=\boldsymbol a^T\boldsymbol a=\sum_{j\in I}a_j^2+z^2$. The collective
block in $W_k$ has the same formula as $C_{\rm col}$, with $\boldsymbol a$
in place of $a$ and the unchanged denominator $n$. If
$(\lambda-C_0)y=w$ on this block and $d_h=\lambda^2+s^2$, its equations
reduce to
\[
 d_h y_Q+\lambda\boldsymbol a y_J=\lambda w_Q+s w_P,
 \qquad \lambda y_J-\boldsymbol a^Ty_Q/n=w_J
\]
When $w_P,w_Q$ have zero passive aggregate coordinate, elimination gives
\[
 y_{Q_*}=-\frac{z\bigl(nd_h w_J+\boldsymbol a^T(\lambda w_Q+s w_P)\bigr)}
 {d_h(nd_h+T)}
\]
This formula exhibits the entire collective resolvent contribution,
including the forcing through the central coordinate. For the collective
rotation itself, $\lambda_q^2=-(s^2+T/n)$, the homogeneous equations
with $y_J=1$ yield $(v_q)_{Q_*}=nz\lambda_q/T\ne0$.

For a horizontal block $j$, denote the intrinsic complex structure on
its real four-dimensional space by $I_0$, and reserve $i$ for scalar
multiplication in the complexified real space. With $e_1,e_2$ the real
unit coordinate vectors in this block (so the corresponding entries
in the complex defining matrix are $1/\sqrt2$), take the eigenvectors
\[
 v_A=i\rho_j e_1+sI_0e_1-a_je_2,\qquad
 v_B=\rho_j I_0e_2-i(a_jI_0e_1+se_2)
\]
Their boundary eigenvalues are $\lambda_A=it\rho_j/2$ and
$\lambda_B=i(3t-4)\rho_j/2$. Put $C(\varepsilon)=C_0+\varepsilon L$
by replacing the active controls by $\varepsilon u_j$. The vertical
part of the first eigenvector correction solves the forced equation
above with $w=Lv_h=\tfrac12[x,v_h]_{\mathfrak v}$. In the real unit
coordinates the three projected brackets with $e_1$ are
\[
 [e_1,I_0e_1]_{\mathfrak v}=J/(2n),\quad
 [e_1,e_2]_{\mathfrak v}=-P_j/2,\quad
 [e_1,I_0e_2]_{\mathfrak v}=-Q_j/2
\]
Consequently its nonzero collective source coordinates are
\[
 \begin{array}{c|ccc}
 &w_J&w_{P_j}&w_{Q_j}\\ \hline
 A&su_j/(4n)&a_ju_j/4&0\\
 B&-ia_ju_j/(4n)&isu_j/4&-\rho_ju_j/4
 \end{array}
\]
Substitution with $d_A=\lambda_A^2+s^2$ and $d_B=\lambda_B^2+s^2$
gives the complete first $Q_*$ coefficients
\[
 \kappa_A=\frac{zu_js\rho_j^2(t^2-4)}{16d_A(nd_A+T)},\qquad
 \kappa_B=\frac{-3iu_ja_jz\rho_j^2(3t-4)(t-2)}{16d_B(nd_B+T)}
\]
The calculation applies on the simple boundary charts where the
resolvent denominators are nonzero. For $t>0$, $t\notin\{1,4/3,2\}$,
these coefficients are nonzero rational functions; the vanishing
of the second one at $4/3$ requires the separate null-cluster analysis
below. In particular $s=0$ is not used as an actual simple horizontal
witness.

\paragraph{Cross-block observations.}
The horizontal variation sends a cross-skew eigenvector first to the
horizontal space of its two blocks. Its first collective observation
vanishes. If $\lambda$ is the cross eigenvalue, the second collective
source is the collective projection of
$L(\lambda-C_H)^{-1}Lv$, with $C_H$ the horizontal boundary restriction.
Thus the complete second observation is obtained by applying the
collective resolvent to this source. We compute its rational limit at
$s=0$, retaining the eigenvector on the upper skew-matrix sector.

For the two blocks write $a=a_j$, $b=a_k$, $u=u_j$, $v=u_k$, with
$a,b>0$. In complexified real coordinates the upper and lower skew
entries, denoted by $+$ and $-$, are independent. With
$p_\alpha=(1,i\alpha)^T$ and $\alpha,\beta\in\{1,-1\}$, choose the
upper cross matrix $p_\alpha p_\beta^T$ and zero lower cross matrix.
Since $J_2p_\alpha=i\alpha p_\alpha$, this is the limit of the upper
branch $c_{jk}^{-\alpha,-\beta}$, with eigenvalue $i\omega$, where
\[
 \omega=(t-1)(\alpha a+\beta b),\qquad \eta=(3t-4)/2,\qquad
 E_j=\omega-\eta\alpha a,\quad E_k=\omega-\eta\beta b
\]
The squared Hermitian norm of this cross vector is $4t$: in independent
upper and lower cross coordinates the metric is $t$ times the sum of
the two squared Frobenius norms. We use this normalization throughout
the calculation.

For a horizontal block of amplitude $a$, the restriction of $C_H$ to
the $p_\alpha$ directions in the upper and lower coordinates is
\[
 i\alpha a\begin{pmatrix}t-1&(2-t)/2\\(2-t)/2&t-1\end{pmatrix}
\]
Its symmetric and antisymmetric coordinate combinations have signed
frequencies $\alpha at/2$ and $\alpha a\eta$, respectively. By the
formula $L Y=\tfrac t2[x,Y]$ for a vertical vector $Y$, the first
horizontal source in block $j$ has coefficients $(-tv/2,0)$ in the
$p_\alpha$ directions, and that in block $k$ has coefficients
$(tu/2,0)$ in the $p_\beta$ directions. If $(d_j^+,d_j^-)$ and
$(d_k^+,d_k^-)$ denote the corresponding coefficients after applying
the horizontal resolvent, only their differences enter the central and
$Q$ coordinates of the next vertical source. They are
\[
 d_j^+-d_j^-=\frac{itv}{2E_j},\qquad
 d_k^+-d_k^-=-\frac{itu}{2E_k}
\]
Indeed the antisymmetric coordinate combination is an eigenvector of
the displayed two-by-two matrix. For $w$ the collective component of
$L(i\omega-C_H)^{-1}Lv$, the projected horizontal brackets yield
\[
 w_J=\frac{tuv}{16n}(E_j^{-1}-E_k^{-1}),\qquad
 w_{Q_j}=-\frac{i\alpha tuv}{16E_j},\qquad
 w_{Q_k}=\frac{i\beta tuv}{16E_k}
\]
The central coefficient is obtained by projecting the diagonal
commutator onto $J$, with its ambient norm $2n$; the $Q$ coefficients
are the differences of the upper and lower skew coefficients divided
by $2i$. Consequently the collective forcing combination at $s=0$ is
\[
 -n\omega^2w_J+i\omega(aw_{Q_j}+bw_{Q_k})
 =-\frac{3t(t-2)uv\omega^2(\alpha a-\beta b)}{32E_jE_k}
\]
Substitution into the collective resolvent gives the limiting second
$Q_*$ coefficient
\[
 \kappa_{jk}^{\alpha\beta}
 =-\frac{3t(t-2)uvz(\alpha a-\beta b)}{32E_jE_k(T-n\omega^2)}
\]
For each fixed $t>0$, $t\ne1,2$, this is not the zero rational function:
$E_j,E_k$ are nonzero linear polynomials in $a,b$ (the other block has
coefficient $\pm(t-1)$), and the collective denominator varies with
$z^2$. The formula is a limit of the full two-step collective source
on the signed upper branch, not a simple-eigenline argument at the
chiral collision $s=0$. The horizontal resolvent and the collective
forcing combination are regular there away from their displayed
denominators and the other horizontal denominators. Hence the
nonidentity holds on simple charts at small nonzero $s$.

\subsection{Internal clusters and passage to the full tangent space}
The remaining internal eigenvectors cannot be obtained by simple-line
perturbation at the boundary: the collective block has a repeated
rotation parameter $s$. Its $+is$ eigenspace $E$ consists of vectors
with $J=0$, $P=p$, $Q=-ip$, and $a^Tp=0$. Assume $s\ne0$ and choose
the amplitudes away from the other boundary eigenvalues at $is$.
The variation $L$ interchanges the vertical and horizontal summands,
so the first-order compression to $E$ vanishes. Eliminating the
horizontal component in the eigenvector equation gives the second-order
operator
\[
 P_E L(is-C_H)^{-1}L|_E
\]
where $P_E$ denotes the Hermitian orthogonal projection and $C_H$ is
the horizontal boundary restriction. This operator is skew-adjoint.

To compute it, use $b_j=P_j-iQ_j$, with squared norm $4t$. These
vectors identify $E$ with $a^\perp$ in the ordinary Hermitian metric
on $\C^n$. The source in the $j$th horizontal block is
\[
 Lb_j=\frac{tu_j}{2}(e_2-iI_0e_2)
\]
with the real unit coordinates of the preceding subsection. The
sources for different indices are orthogonal and their horizontal
resolvents stay in their respective blocks. Hence the effective
matrix on $a^\perp$ is obtained by projecting a diagonal matrix
whose $j$th entry is
\[
 -\frac{\langle Lb_j,(is-C_H)^{-1}Lb_j\rangle}{4t}
\]
For this computation set $\rho=\rho_j$, $a=a_j$, and use the real
orthonormal basis
\[
 e_1,\quad (sI_0e_1-ae_2)/\rho,\quad
 (aI_0e_1+se_2)/\rho,\quad I_0e_2
\]
The two oriented plane matrices are $c_AJ_0$ and $c_BJ_0$, where
$J_0$ sends the first vector of its plane to the second,
$c_A=t\rho/2$, and $c_B=(4-3t)\rho/2$. On either plane the resolvent
is $(is+C_H)/(c^2-s^2)$. In the displayed basis the source direction
has coordinates $(0,-a/\rho,s/\rho,-i)$. Its two Hermitian pairings
with the resolvent give the diagonal entry $i\delta_j$, with
\[
 \delta_j=-\frac{st u_j^2}{16}
 \left(\frac{a_j^2}{\rho_j^2(c_A^2-s^2)}+
 \frac{s^2/\rho_j^2+5-3t}{c_B^2-s^2}\right)
\]
Combining the fractions yields the full effective operator
\begin{equation}\label{eq:so4n-internal-schur-corrected}
 i\Pi_a\diag(\delta_1,\ldots,\delta_n)\Pi_a|_{a^\perp},
 \quad
 \delta_j=\frac{st u_j^2(t-2)
  [(3t^2-8t+8)a_j^2+(3t^2-12)s^2]}
 {4[t^2(a_j^2+s^2)-4s^2][(3t-4)^2(a_j^2+s^2)-4s^2]}
\end{equation}
In particular the orthogonality weights in the compression are the
amplitudes $a_j$, not the radii $\rho_j$. For fixed $t>0$,
$t\ne1,2$, the coefficients of $u_j^2$ are nonzero for generic
amplitudes: $3t^2-8t+8$ is strictly positive and neither denominator
vanishes identically. The controls can therefore be chosen to make the
$\delta_j$ nonzero and distinct on the active set.

In $W_k$, put $D=\diag(\delta_j)_{j\in I}$ and append the passive
diagonal value zero and the amplitude $z$. Writing the eigenvector
of the compressed diagonal as $(p,p_*)$, its equations have the form
\[
 (\delta_j-\theta)p_j=ca_j,\qquad
 -\theta p_*=cz,\qquad \sum_{j\in I}a_jp_j+zp_*=0
\]
Here $c$ is a scalar. If the amplitudes and $z$ are all nonzero, no
eigenvalue can equal a diagonal pole: the corresponding coordinate
equation would imply $c=0$, and the orthogonality constraint would
then rule out the remaining single-coordinate vector. Eliminating
the coordinates gives the secular equation
\[
 \sum_{j\in I}\frac{a_j^2}{\delta_j-\theta}-\frac{z^2}{\theta}=0
\]
Its derivative is strictly positive between the distinct real poles,
and there is one root in each consecutive interval. All $k$ roots
are simple and nonzero. Moreover $p_*=-cz/\theta\ne0$, since
$c=0$ would force the eigenvector to vanish. Thus the corresponding
internal eigenlines have nonzero passive $Q_*$ coordinates already
at leading order.

The same observation has a polynomial determinant formulation. In
the active coordinates write $a=(a_j)_{j\in I}$,
$T=a^Ta+z^2$, $H=(I-aa^T/T)D$, and $o=-a^T/z$. The map $H$ is the
compressed diagonal in the coordinates $(p,op)$. Since
$oH=(z^2/T)oD$ and, for any row $w$,
$wH=wD+(z/T)(wa)oD$, the rows $oH^j$ for $j\ge1$ have leading
coefficient $z^2/T$ on $oD^j$ in the power-row basis. Consequently
\[
 \det[o;oH;\ldots;oH^{k-1}]
 =\frac{(-1)^kz^{k-2}\prod_ja_j\prod_{i<j}(\delta_j-\delta_i)}
 {T^{k-1}},\qquad
 \det H=\frac{z^2}{T}\prod_j\delta_j
\]
The first determinant follows by triangular row operations and the
Vandermonde formula; the second follows from the rank-one determinant
identity. Together with the collective, horizontal and cross-block
observations, this proves that every nongeodesic eigenline in $W_k$
has nonzero $Q_*$ observation on a nonempty simple-spectrum chart for
$t>0$, $t\notin\{1,4/3,2\}$. The affine curvature identity
\eqref{eq:so4n-moment-identity}--\eqref{eq:so4n-moment-slope} now gives
local saturation on a suitable passive distribution. This argument
concerns the local compression; the passage to the full tangent
space requires the further steps below.

\paragraph{The additional null cluster at \(t=4/3\).}
At this metric the horizontal $B$-planes join the vertical geodesic
line in the kernel of $C_0$. Work first in $W_k$, on a boundary chart
with no other zero eigenvalues. Let $P_0$ be the metric projector onto
this entire kernel, $K$ the inclusion of the active horizontal
$B$-planes, and $K^\ell$ its metric left inverse (zero on the orthogonal
complement). Since $C(\varepsilon)(V+\varepsilon x)=0$, we have
$LV=-C_0x$. The horizontal controls $x$ lie in the $A$-planes, so
$P_0x=0$. These identities and the vertical--horizontal form of $L$
imply $P_0LP_0=0$. The reduced inverse is
\[
 R=(-C_0+P_0)^{-1}-P_0
\]
It satisfies $RLV=x$ and $Lx=0$. Thus the second-order compression
$P_0LRL|_{\ker C_0}$ vanishes on $V$ and restricts to a skew-adjoint
operator on the horizontal kernel, represented by $E=K^\ell LRLK$.

For a nonzero simple eigenvalue $\mu$ of $E$, let $h$ denote its
leading eigenvector coordinate, with $Eh=\mu h$. The corresponding
transport eigenvalue has leading term $\varepsilon^2\mu$. Eliminating
the orthogonal complement of the full boundary kernel gives
\[
 q_1=RLK,\qquad q_2=RLq_1,\qquad
 F=e_{Q_*}^TR(Lq_2-q_1E)
\]
Indeed, writing $w=P_0v$ and $y=(1-P_0)v$, the complementary equation
is $y=R(\varepsilon L(w+y)-\lambda y)$. Its first three powers of
$\varepsilon$ have operators $RL$, $RLRL$, and
$RLRLRL-\mu R^2L$ on the leading kernel coordinate. The $Q_*$
observation of $RLK$ vanishes: in the two $B$-directions
$(a_jI_0e_1+se_2)/\rho_j,I_0e_2$ the source coordinates of the first
one satisfy $nsw_J+a_jw_{P_j}=0$, while the second has only a
$Q_j$ source in the collective block. The forced collective formula at
$\lambda=0$, interpreted on the complement of the geodesic line,
therefore gives zero $Q_*$ coordinate in either case. Equivalently the
$P_*$ equation directly gives that coordinate as zero. The second
correction $RLq_1$ is horizontal. Both lower observations also vanish
on the geodesic kernel direction, since $RLV=x$ and $Lx=0$.
Consequently variations of the leading kernel coordinates do not
contribute to the first nonzero observation, and the cubic coefficient
is $Fh$.

The cubic observation admits a useful reduction to the effective
operator $E$. Indeed, $g(V,Lq_2)=g(C_0x,q_2)=g(x,Lq_1)=0$, where the
last equality follows from $Lx=0$. The source $Lq_2$ has no passive
$P_*$ coordinate, since both horizontal inputs are supported on the
active set. It is also orthogonal to $V$, so subtracting its kernel
projection does not change that coordinate. The $P_*$ equation for
$-C_0y=(1-P_0)Lq_2$ gives $e_{Q_*}^TRLq_2=0$. For $q_1$, which is
already orthogonal to the kernel, this equation gives
$e_{Q_*}^TRq_1=(q_1)_{P_*}/s$.

In the orthonormal basis $h_{j,3}=(a_jI_0e_1+se_2)/\rho_j$,
$h_{j,4}=I_0e_2$ of the $j$th horizontal kernel plane, the collective
$Q_j$ source of $LK$ is $-u_jh_{j,4}^T/4$, where the transpose here
denotes the corresponding coordinate row. For the reduced solution
$y=RLK$, the $Q$ equations and orthogonality to $V$ give
\[
 y_{P_j}=\frac{a_jy_J-w_{Q_j}}s,\qquad
 y_{P_*}=\frac{zy_J}s,\qquad (ns^2+T)y_J=\sum_{j\in I}a_jw_{Q_j}
\]
Therefore the entire cubic observation row is
\[
 F=\frac{z}{4s^2(ns^2+T)}\left(\sum_{j\in I}a_ju_jh_{j,4}^T\right)E
\]
In particular the observation on a simple effective eigenline is
$z\mu\sum_j a_ju_jh_{j,4}^Th/(4s^2(ns^2+T))$. This expression includes
all collective and cross-skew contributions to the third-order
correction without requiring their separate evaluation.

With just one active control $u=u_1$, amplitude $a=a_1$, and
$\rho^2=s^2+a^2$, the reduced first correction of $h_3$ is
$-uQ_1/(4\rho)$. For $h_4$ it is $y_JJ+y_PP_1+y_*P_*$ with
\[
 y_J=-\frac{au}{4(ns^2+T)},\qquad
 y_P=\frac{ay_J+u/4}{s},\qquad y_*=\frac{zy_J}{s}
\]
Substitution into $K^\ell Lq_1$ gives $Eh_3=-u^2h_4/(6\rho)$ and
$Eh_4=u^2h_3/(6\rho)$. The observation identity hence yields
\[
 Fh_3=-\frac{azu^3}{24\rho s^2(ns^2+T)},\qquad Fh_4=0
\]
Both complex eigenlines of this rotation are detected when $azu s\ne0$.

Take now $s=12$, $a_1=5$, $u_1=1$, and all other controls initially zero.
The first effective frequency is $d=1/78$, with matrix $dJ_2$ in the
indicated basis. A remote $B$-plane of amplitude $b$ and radius
$r=\sqrt{144+b^2}$ is invariant under $E$: the two-step variation goes
through its cross-skew block with index $1$ and back. In the complex
matrix coordinates, a remote unit horizontal vector $h$ has first
cross-skew correction $Y$ given by
\[
 -isY+(H_1Y+YH_j^T)/3=-eh^T/4,\qquad e=(1,0)^T
\]
Its return to the remote horizontal block is $tY^Te/2$. Its return to
the anchor block, upon varying the remote control, is $-tYe/2$.
Projecting these vectors onto the two respective $B$-planes gives
$E_j=f(r)J_2$ and the anchor-from-remote derivative block $M$, where
\begin{align*}
 D(r)&=(r^2-2401)(r^2-529),\\
 f(r)&=-\frac{r^4-25r^2-324576}{2rD(r)},\\
 M&=\begin{pmatrix}0&m_{12}\\m_{21}&0\end{pmatrix},\qquad
 m_{12}=\frac{5b(r^2-1465)}{26D(r)},\qquad
 m_{21}=\frac{5b(r^2+1127)}{2rD(r)}
\end{align*}
These identities follow by solving the four entries of the displayed
cross-skew equation, using $b^2=r^2-144$ and $\rho_1=13$. There is
no additional collective contribution to $M$. In fact the remote
source under its own control has collective coordinates in the $j$th
block and the central line. For $h_{j,3}$ its reduced solution is
proportional to $Q_j$; for $h_{j,4}$ its reduced solution differs from
a multiple of $P_j$ by a multiple of $V$. Applying the anchor variation
kills the local $j$th coordinates, and its value on $V$ is in the
horizontal $A$-plane. Thus the $B_1$ projection vanishes. The first
variation also has no component on the other remote $B$-planes.

For the eigenvector $h=(1,i)^T$ in the remote plane with eigenvalue
$\mu=if(r)$, the anchor component of the differentiated eigenvector is
$(\mu I-dJ_2)^{-1}Mh$. Its second coordinate is
\[
 \frac{i(f(r)m_{21}-dm_{12})}{d^2-f(r)^2}
\]
The observation is zero on the remote plane at the initial control.
Differentiating the observation identity, both the explicit control
and the anchor component of the differentiated eigenvector contribute.
Their sum gives
\[
 \frac{d}{du_j}(Fh)\bigg|_{u_j=0}
 =-\frac{zf(r)}{4s^2(ns^2+T)}
 \left(b+5\frac{f(r)m_{21}-dm_{12}}{d^2-f(r)^2}\right)
\]
The conjugate line has conjugate derivative. For $r\ge1000$,
$0.99r^4<D(r)<r^4$ and the numerator of $-2rf(r)D(r)$ lies between
$0.99r^4$ and $r^4$. In particular
\[
 \frac1{3r}<|f(r)|<\frac1r,\qquad
 |m_{12}|<\frac1{5r},\qquad |m_{21}|<\frac3{r^2}
\]
Indeed $b<r$ gives $|m_{12}|<5/(26\cdot0.99r)<1/(5r)$.
Since $d^2-f(r)^2>1/7000$, the absolute value of the second term in
parentheses is bounded by
\[
 5\cdot7000\left(\frac3{r^3}+\frac{d}{5r}\right)<\frac{90}{r}<\frac r2<b
\]
Thus the
derivative is nonzero throughout this range whenever $z\ne0$.

Choose successively growing rational radii with ratios exceeding
$12$. The remote frequency magnitudes then satisfy
$\nu_{j+1}<\nu_j/4$ and are all distinct from the anchor frequency.
Every remote line has a nonzero first variation of its observation,
while the anchor observation is already nonzero. Small simultaneous
variations of the remote controls preserve simplicity and avoid the
finitely many proper analytic zero sets of these observations.
Together with the ordinary horizontal, cross and internal observations,
this gives local saturation at $4/3$ by the affine curvature identity.

\paragraph{Full transport sectors.}
If $m=n-k$ blocks are passive, the local compression is part of the
metric-orthogonal transport splitting
\[
 T_oM_n=W_k\oplus U_{\rm pass}\oplus\bigoplus_pM_p
  \oplus\bigoplus_{p<q}V_{pq}
\]
Here $U_{\rm pass}$ is the span of the passive internal $P,Q$
combinations orthogonal to the amplitude vector; its dimension is
$2(m-1)$ and $C_X$ acts on it with rotation parameter $s$.
The sector $M_p$ consists of the horizontal space of passive index
$p$ and all its cross-skew blocks with active indices. Its dimension
is $8k+4$. The sector $V_{pq}$ is the cross-skew block between two
passive indices and has dimension $8$. The boundary operator preserves
all these spaces. So does the variation $L$: a cross-skew direction
with one passive index can only couple to the horizontal space of
that passive index, whereas two passive indices have zero variation.
Passive horizontal directions can only couple to the corresponding
active--passive cross-skew blocks. The passive internal complement
has no horizontal source. With $\dim W_k=4k^2+2k+3$, the dimensions
sum to $2N+1$.

A single $W_k$ therefore does not contain all global eigenlines.
For a pair of noninternal labels with simple nonzero boundary
frequencies, choose its block indices to be active; at most four
are needed. At $4/3$ a pair containing a null-cluster label requires
its horizontal block and the star anchor, which still leaves at most
four active indices. Two passive indices remain available for $n\ge6$.
At the star, the remote null-cluster frequencies also separate from
the passive ones by choosing distinct, successively growing radii
for all remote blocks, including those left passive. Local curvature
pairings of simple lines persist upon turning on the remaining
controls. The internal cluster instead requires the permutation
argument below, since its labels are not tied to individual blocks.

\begin{lemma}[Internal monodromy]\label{lem:so4n-internal-monodromy}
For fixed $t>0$, $t\ne1,2$, the full transport family has monodromy
$S_{n-1}$ on the positive internal labels, fixing every noninternal
label. The negative labels are permuted coherently.
\end{lemma}
\begin{proof}
The secular polynomial of the full internal compression is
\[
 p(\theta)=\frac{1}{\sum_ja_j^2}
 \sum_ja_j^2\prod_{\ell\ne j}(\theta-\delta_\ell)
\]
This follows either by taking the determinant of the compression to
$a^\perp$ or by clearing the denominators in the secular equation.
For distinct real diagonal values and nonzero real amplitudes the
roots interlace the diagonal values strictly. At a triple coincidence
$\delta_1=\delta_2=\delta_3=d$, with all other diagonal values distinct
and different from $d$, precisely the two roots in the adjoining
intervals coalesce at $d$. Write the three values as $d+x,d+y,d$, put
$\theta=d+\zeta$, and set $A=a_1^2$, $B=a_2^2$, $C=a_3^2$ and
$T_0=A+B+C$. The homogeneous term of order two in the numerator of
$p(d+\zeta)$, divided by $\prod_{j>3}(d-\delta_j)$, is
\[
 A\zeta(\zeta-y)+B\zeta(\zeta-x)+C(\zeta-x)(\zeta-y)
\]
All other summands contain the three small factors. Thus the analytic
monic quadratic factor belonging to the coalescing pair has leading
weighted terms (with $x,y,\zeta$ all of weight one)
\[
 \zeta^2-\frac{(B+C)x+(A+C)y}{T_0}\zeta+\frac{Cxy}{T_0}
\]
Its discriminant, after multiplication by $T_0^2$, starts with
\[
 \Delta(x,y)=((B+C)x+(A+C)y)^2-4T_0Cxy
\]
As a quadratic in $x$, the discriminant of $\Delta(x,y)$ is
$-16ABCT_0y^2$. Set $y=\eta$, $x=\eta\xi$ with $\eta\ne0$. The
rescaled exact discriminant converges analytically to $\Delta(\xi,1)$,
which has two simple complex zeros. Each therefore persists for
sufficiently small $\eta$, and a small loop about either exchanges just
the two adjoining roots. The other internal roots are simple on a
neighborhood of the triple coincidence and are fixed.

The coefficients of $u_j^2$ in
\eqref{eq:so4n-internal-schur-corrected} are nonzero rational functions.
We may vary the $\delta_j$ independently as complex parameters and,
near any point with all $\delta_j\ne0$, lift the variation to the $u_j$
by a local square root. The real amplitudes can be chosen sufficiently
large that these coefficients have the same sign. The real chamber
of ordered diagonal values of that sign then labels the internal
roots by their intervals. The triple can be chosen anywhere in this
order. Along each path from the chamber to a small triple-collision
neighborhood the internal roots retain their interval labels; small
complex detours around any other excluded divisors preserve this
identification. It remains to check that the noninternal eigenvalues
can be kept simple during the local exchanges.

For $t\ne4/3$, choose the amplitudes so that the noninternal boundary
values and their negatives are nonzero and mutually distinct, and
avoid $\pm is$ in the corresponding complex spectrum. These conditions
exclude only proper algebraic subsets by the boundary formulas. At
$t=4/3$ the additional horizontal kernel must also be resolved on the
triple locus itself. We give the calculation, including the effect of
arbitrarily many remaining blocks.

In the notation of the null-cluster calculation, use the gauge
$y_J=0$ for the collective inverse on the source $LK$. The compatibility
condition is $nsw_J+\sum a_jw_{P_j}=0$, and the gauge solution has
$y_{P_j}=-w_{Q_j}/s$, $y_{Q_j}=w_{P_j}/s$. Its difference from the
orthogonal reduced inverse is a multiple of $V$, whose image under
$L$ lies in the orthogonal complement of the horizontal kernel.
Consequently the projected operator $E$ is independent of the ambient
central norm in this calculation.

For the exact three-block core, take $s=12$, $(a_1,a_2,a_3)=(5,9,35)$
and
\[
 (u_1^2,u_2^2,u_3^2)=(4464/67,1584/31,30096/173)
\]
The radii are $13,15,37$ and
\eqref{eq:so4n-internal-schur-corrected} gives $\delta_1=\delta_2=\delta_3=1$.
The following small matrix calculation checks simplicity of $E$ at
these data. In each horizontal $B$-plane use the ordered real unit
basis $h_{j,3},h_{j,4}$ from above. Let $e=(1,0)^T$ in complex
horizontal coordinates, and represent a unit-control source from
$h\in B_j$ to the $(i,j)$ cross block by $-eh^T/4$. The reduced
cross inverse $Y$ is determined by
\[
 -isY+\tfrac13(H_iY+YH_j^T)=-eh^T/4
\]
The return maps before projection to the respective $B$-planes are
$tY^Te/2$ in block $j$ and $-tYe/2$ in block $i$. With basis vectors
scaled by $u_j$ in the $j$th plane, these contributions are multiplied
by $u_i^2$ and $u_j^2$, respectively. The same-block contribution is
$u_j^2J_2/(6\rho_j)$ by the collective inverse calculation. All these
entries are rational at the indicated data. Reducing the resulting
matrix in the scaled basis modulo $1000003$ gives
\[
 \begin{pmatrix}
 0&929927&0&24537&0&437674\\
 70076&0&261976&0&785587&0\\
 0&359895&0&513272&0&776936\\
 858103&0&486731&0&292360&0\\
 0&926155&0&44859&0&683516\\
 942998&0&257370&0&316487&0
 \end{pmatrix}
\]
The denominators are units modulo this prime. The characteristic
polynomial is $z^6-42532z^4-58898z^2-354148$ modulo the prime; its
constant term is nonzero and its gcd with its derivative is $1$.
Thus the rational core has six distinct nonzero complex eigenvalues.

Leave every other control zero for the moment. The $B$-plane of a
passive block $p$ is invariant under $E$: its first variation enters
only cross blocks joining $p$ to an active block, and the second
variation returns to $p$. The contributions add over the active
indices. There is no mixing with the core, and the core matrix is
unchanged. As $a_p\to+\infty$ with $s$ and the active data fixed,
$H_p^T=a_pJ_2+O(1)$. The cross inverse equation above gives, in the
unit-control normalization,
\[
 Y=\frac{3}{4a_p}eh^TJ_2+O(a_p^{-2})
\]
Its return to block $p$ is $-J_2h/(2a_p)+O(a_p^{-2})$. On the limiting
$B$-plane, with basis $ie, i(0,1)^T$, this is a nonzero rotation.
Hence the two passive eigenvalues of $E$ are
\[
 \pm i\left(\frac{\sum_{i=1}^3u_i^2}{2a_p}+O(a_p^{-2})\right)
\]
The positive leading coefficient proves that arbitrarily large
successive amplitudes separate all these frequencies from zero,
from the core, and from each other. Unlike a single-active star
calculation, this asymptotic also applies at the triple coincidence.
Now perturb the passive controls to give distinct nonzero diagonal
values different from $1$, leaving the three active diagonal values
equal. The horizontal effective eigenvalues stay simple and nonzero.
Any accidental collision of other boundary values is avoided by a
small generic variation of the amplitudes on the same triple locus,
using the independent $u_j^2$ to maintain its defining equations.

This proves that the additional effective discriminant and constant
term do not vanish identically on the triple locus, for any rank.
The assertion applies to every triple by permutation of the blocks.
In fact the effective matrix, expressed in unnormalized $B$-plane
coordinates scaled by $u_j$, is rational in the amplitudes and the
control squares. For each of the finitely many triples we can therefore
exclude a proper algebraic subset of the amplitudes on which the
corresponding nonvanishing would fail identically as a function of
the remaining diagonal parameters. Fix amplitudes outside the union
of these subsets, also satisfying the boundary separation conditions.
For any three consecutive values in the chosen real ordering, we
can then choose their common value and the other values in their
prescribed order so that the additional effective spectrum is simple
and nonzero. Nonvanishing on this relatively open real set follows
from polynomial nonidentity. Thus the local quadratic exchanges can
all be performed in neighborhoods where the additional effective
labels are fixed, with paths from a common chamber avoiding the
effective discriminants and zero sets. Such detours can be made
arbitrarily close to paths in the strict real ordering chamber, where
the internal roots are simple.

Finally use the analytic joint spectral subspaces at the two
boundary clusters. After subtraction of the internal boundary value
and division by the square of the horizontal scale, the internal
cluster matrix tends to its effective compression. At $4/3$ the
same rescaling of the full zero cluster gives the geodesic zero and
the effective $B$-operator. On the finitely many compact paths and
loops just chosen, the effective roots are separated. Their exact
transport counterparts are uniformly close for sufficiently small
fixed nonzero horizontal scale. Disjoint root neighborhoods along
these paths identify their permutations; the ordinary noninternal
boundary roots remain in their own separated neighborhoods. The
local exchanges therefore lift to the actual transport family with
exactly the prescribed permutations. Conjugating by the paths from
the common base point leaves the noninternal labels fixed. The
adjacent internal transpositions generate $S_{n-1}$, and negation
induces the coherent action on the negative labels. For $n=2$ the
internal permutation group is trivial.
\end{proof}

\begin{proposition}[Global curvature saturation]\label{prop:so4n-saturation-revised}
For $n\ge6$ and each fixed $t>0$, $t\ne1,2$, generically $C_X$
has only the geodesic zero line and otherwise simple spectrum, and
$P_\alpha R_XP_\beta\ne0$ for all nongeodesic eigenlines.
\end{proposition}
\begin{proof}
We first specify how the local eigenline observations determine
pairings on the full tangent space. Choose a small-control chart
with the ordinary boundary values separated, and label their two
signed eigenlines by the corresponding boundary formulas. The
internal labels are identified by the strictly interlacing roots
of the full effective compression. At $4/3$ we may take the chart
near the one-active star, with its additional effective eigenlines
labeled by the anchor and the remote blocks. The preceding lemma,
including its simplicity argument for the $B$-cluster, and the
star calculation ensure that there are such simple-spectrum charts.

For two ordinary noninternal labels choose their block indices to
be active; at most four indices occur. The collective pair, if
present, belongs to every $W_k$. At $4/3$, for a pairing involving
a $B$-label choose the star anchor and the indices of the prescribed
labels to be active. There are again at most four indices. The
active horizontal $B$-planes at the star are precisely the corresponding
planes of the full effective null operator, so their eigenlines in
$W_k$ agree with the full labels after a small perturbation. The
ordinary boundary branches remain separated in the full space, and
the passive $B$-frequencies at the star are distinct from the active
ones. When no $B$-label is prescribed, the star anchor may instead
be chosen in the given active set. All these choices leave at least
two passive amplitudes. Their squares can be varied at fixed sum
$A$ in a neighborhood with unequal nonzero amplitudes. The transport
in $W_k$ is unchanged by this variation, and the corresponding
full eigenlines remain simple. By the nonzero observations and
\eqref{eq:so4n-moment-slope}, the pairing is a nonconstant affine
function of the fourth moment $B$, hence is nonzero at some point
of this neighborhood. This argument applies to either sign of each
transport frequency, including opposite lines in a single pair.

The same construction with at least one active index gives an
internal line against any prescribed noninternal label. To obtain
seeds involving internal labels only, take two active indices for
two distinct internal roots and one for both signs of a single
internal root. The local effective roots are simple and nonzero,
whereas the remaining passive internal complement has effective
value zero. Thus the selected lines are simple in the full operator
at small nonzero horizontal scale even when the passive internal
complement is repeated. The local observation of each selected
internal line is nonzero by the secular equation. The moment
identity gives the required full curvature pairings for all their
sign choices, also for a line paired with itself. Finally turn on
small complementary controls. The selected lines remain simple
and their nonzero curvature pairings persist. The formerly passive
internal labels separate by the full interlacing calculation.

These local charts can be compared on one splitting cover of the
transport characteristic polynomial. Indeed, the ordinary labels
are continued along paths of separated boundary parameters, using
the explicit signed radial formulas. If a $B$-label has been
prescribed, use the common star anchor and paths near the same
simple effective star spectrum, so that the correspondence of its
block label is preserved. The amplitudes and controls can be chosen
arbitrarily close to that chart: the nonzero observation conditions
are complements of proper analytic zero sets, and the spectator
variation can be arbitrarily small. For charts with no prescribed
$B$-label there is no restriction on the permutation of the
$B$-cluster along the connecting path. Small complex detours avoid
the effective discriminants; the horizontal scale can be chosen
sufficiently small along the finitely many compact connecting paths.
Thus the local noninternal pairings give a seed for every
noninternal label pair at a common base point, and the internal
pairings give the three types of seeds just described.

By Lemma~\ref{lem:so4n-internal-monodromy}, the symmetric group on
internal indices acts while fixing every noninternal label. It
is transitive on the internal indices and on ordered pairs of
distinct internal indices, and the two signs are transported
coherently. The internal seeds therefore reach all required
projector blocks. This is an algebraic continuation of the blocks,
not of a Hermitian pairing: on the simple locus the spectral
projectors are
\[
 P_\alpha=\prod_{\gamma\ne\alpha}
 \frac{C_X-\lambda_\gamma\Id}{\lambda_\alpha-\lambda_\gamma}
\]
They and $R_X$ have entries in a finite splitting field of the
parameter function field. For every ordered pair of nongeodesic
labels, at least one entry of $P_\alpha R_XP_\beta$ is not identically
zero. Taking its field norm and excluding the zeros and poles for
the finitely many pairs gives a nonempty algebraic open set of
simultaneous nonvanishing. It meets the real parameter domain,
which is Zariski dense. The argument uses invariance of $W_k$
under transport only, not invariance under curvature.
\end{proof}

\subsection{Additive separation by complete collective-pole residues}
Fix the metric throughout. A persistent collision of two doubled,
summed, or differenced positive transport values (or the vanishing
of such a value) would give a nontrivial relation between signed
frequency representatives with integral coefficients of total
absolute value at most four. Cancel opposite occurrences of the
same label. Applying an internal transposition and subtracting the
original relation shows that its two internal coefficients are equal,
since the corresponding frequencies are distinct on the simple
locus. As $n-1\ge5$, at least one internal label is absent; hence all
internal coefficients vanish. At the boundary, a collective term
would express $q$ as a linear form in $s,\rho_1,\ldots,\rho_n$, by the
ordinary boundary formulas (the $B$-labels at $4/3$ have zero boundary
value). This is impossible, since $q^2=n^{-1}\sum_j\rho_j^2$ has rank
$n$ as a quadratic form in the independent radii. The collective
coefficient is therefore zero as well.

Consider the remaining ordinary radial terms, retaining the signed
representatives from the boundary formulas. Each radial index
occurring must occur at least twice, counted with multiplicity, if
the boundary relation is to vanish. Away from $4/3$ at most four
indices are involved. At $4/3$, a mixed relation involving $B$-terms
must contain at least three ordinary terms: a single nonzero boundary
term cannot vanish, and two distinct ordinary signed values cannot
cancel identically. There is then just one $B$-term and at most three
ordinary terms. The coefficient of $s$ forces the number of cross
terms to be even, so the ordinary terms have at most five radial
occurrences and use at most two indices. With the block of the
$B$-label and the star anchor, there are again at most four active
indices. These choices capture the prescribed labels in $W_k$ on
the simple charts used in the saturation proof. For a relation
involving only $B$-labels we use the full star directly.

Leave the unused vertical amplitudes free. The collective pole
variable is their squared aggregate $z^2$. Put
\[
 T=\sum_{\rm active}a_j^2+z^2,\qquad D_h=T+n(s^2-h^2)
\]
The ordinary horizontal and cross boundary operators are independent
of $z^2$; the collective resolvent is not. If the relation held
identically, so would each coefficient of its small-control expansion
on these charts. We test those identities at complex poles of the
coefficients, not at singular real geometric points. In particular,
nonvanishing of a rational residue excludes an identity on the real
open parameter domain.

\paragraph{Horizontal second-order pole.}
For a simple branch $\lambda=ih$ at the boundary, let $w$ be a source
in the collective space, put $d_h=\lambda^2+s^2$, and write
\[
 K_h(w)=nd_hw_J+\boldsymbol a^T(\lambda w_Q+sw_P),\qquad
 D_h=nd_h+T
\]
The three collective resolvent equations used above give
\[
 y_J=\frac{K_h(w)}{\lambda D_h},\qquad
 y_Q=\frac{\lambda w_Q+sw_P}{d_h}
      -\frac{\boldsymbol a K_h(w)}{d_hD_h},\qquad
 y_P=\frac{w_P-sy_Q}{\lambda}
\]
Thus the coefficient of $D_h^{-1}$ in the Hermitian pairing
$\langle w,(\lambda-C_{\rm col})^{-1}w\rangle$ is
\[
 \frac{2t\,\overline{K_h(w)}K_h(w)}{\lambda d_h}
\]
Here the expression is first calculated for real parameters and then
continued algebraically: the bar conjugates the coefficient $i$ and
the source coordinates on the real chart, before continuation in
$z^2$. In particular it does not conjugate the complex pole variable.
This convention gives the entire collective pole, including both the
central forcing and the internal $P,Q$ forcing.

For the horizontal eigenvectors $v_A,v_B$ used above the squared norm
is $2\rho^2$. Skew-adjointness of $L$ gives the second coefficient as
$-\langle w,(ih-C_0)^{-1}w\rangle/(2\rho^2)$ for $w=Lv_h$. Their
collective sources give, respectively,
\[
 K_A=\frac{us\rho^2(4-t^2)}{16},\qquad
 K_B=\frac{3iua\rho^2(3t-4)(t-2)}{16}
\]
where $u$ is the horizontal control of the block. Using
$\rho^2=a^2+s^2$ gives the residues
\begin{align*}
 \operatorname{Res}_{D_A=0}\lambda_{A,2}
 &=-\frac{iu^2\rho s^2(t-2)^2(t+2)^2}{32(t^2\rho^2-4s^2)},\\
 \operatorname{Res}_{D_B=0}\lambda_{B,2}
 &=-\frac{9iu^2\rho t(\rho^2-s^2)(t-2)^2(3t-4)}
 {32((3t-4)^2\rho^2-4s^2)}
\end{align*}
They are nonzero rational functions for each fixed positive
$t\ne1,2,4/3$; the $A$ expression is nonzero also at $4/3$.
Distinct ordinary horizontal labels have distinct squared boundary
frequencies on generic charts. A cross branch reaches no collective
sector in one variation, so its second correction has no moving
collective pole. Thus a relation containing an ordinary horizontal
term has a unique nonzero residue, unless the same label has already
been canceled. The extra $B$-labels at $4/3$ will be addressed below.

\paragraph{Cross fourth-order pole.}
Write $R$ for the reduced boundary resolvent on the complement of the
simple eigenline and $\ell$ for its normalized left eigenvector. The
horizontal parity of $L$ gives zero odd eigenvalue coefficients.
Solving the normalized eigenvector recursion gives the entire fourth
coefficient
\[
 \lambda_4=\ell LRLRLRLv-\lambda_2\ell LR^2Lv
\]
Only the middle resolvent in the first term can have a moving
collective pole; the two outer resolvents and the normalization
subtraction are horizontal. The two-step operator $L(ih-C_H)^{-1}L$
is skew-adjoint in the Hermitian metric for real parameters and
imaginary $ih$. Therefore, for its collective source $w$ on the cross
vector, the contribution to the pole is precisely the negative of
the collective pairing above, divided by the squared norm of that
vector. This is the product of both couplings, not just a single
matrix entry connecting the two sectors.

In the upper cross normalization used in the observation calculation,
$\|v\|^2=4t$. In the limit $s=0$, $d_h=-\omega^2$ and the forcing
combination is
\[
 K_h(w)=-\frac{3t(t-2)uv\omega^2(\alpha a-\beta b)}{32E_jE_k}
\]
The limiting residue for all four sign choices is consequently
\[
 -\frac{9it^2u^2v^2(t-2)^2\omega(\alpha a-\beta b)^2}
 {2048E_j^2E_k^2}
\]
For $\alpha=\beta=1$, the branch denoted $(-,-)$ in the boundary
catalogue, this is
\begin{equation}\label{eq:so4n-cross-residue-revised}
 -\frac{9it^2u^2v^2(a-b)^2(a+b)(t-2)^2(t-1)}
 {128[a(t-2)-2b(t-1)]^2[2a(t-1)-b(t-2)]^2}
\end{equation}
For every fixed positive $t\ne1,2$, none of these four rational
functions vanishes identically. The limit $s=0$ establishes only the
nonidentity of the paired residue; the actual isolated pole is chosen
at generic $s\ne0$, where different cross labels have distinct
squared values. At this pole the fourth corrections of the other cross
labels are regular. This excludes cross-only relations, including the
genuine two-block parallelogram, by the complete fourth coefficient.

\paragraph{The special metric $t=4/3$.}
Here the extra $B$-labels are eigenvalues of the rescaled zero cluster.
Their effective operator is independent of the spectator aggregate:
for a source $w=LK$ the gauge
\[
 y_J=0,\qquad y_{P_j}=-w_{Q_j}/s,\qquad y_{Q_j}=w_{P_j}/s
\]
solves the collective equation by the compatibility condition
$nsw_J+\sum_ja_jw_{P_j}=0$. Its difference from the orthogonal
reduced inverse is a multiple of the geodesic direction, annihilated
by the horizontal kernel projection of $L$. The cross resolvents
are independent of the aggregate as well. Hence the nonzero simple
eigenvalues of $E$ and their multiplicities in the active null cluster
are independent of $z^2$.

In fact the higher $B$-coefficients are regular at each moving
collective pole of a nonzero ordinary branch. To see this, choose
the active data on the simple effective chart, and let $z^2$ vary
near $D_h=0$ for a fixed nonzero boundary frequency $h$, choosing
a local square root with $z\ne0$. At this point the collective
frequency satisfies $q^2=h^2\ne0$. Thus the whole boundary zero
space, consisting of the geodesic line and the active $B$-planes,
is still semisimple and separated from the rest of the spectrum,
even though two nonzero eigenvalues have collided. Its joint
spectral projection depends analytically on $z$ and the horizontal
scale $\varepsilon$. In an analytic basis of this spectral space,
the restricted transport vanishes at $\varepsilon=0$ and has zero
first-order compression. Dividing by $\varepsilon^2$ gives an
analytic matrix with limiting spectrum consisting of zero and the
simple nonzero eigenvalues of $E$. These eigenvalues are independent
of $z^2$, so the rescaled $B$-branches are analytic across $D_h=0$.
Every coefficient of their small-control expansions is therefore
regular there. This argument does not require separation of the
nonzero ordinary eigenvalues from one another at the pole.

Consequently an $A$-term in a mixed relation has the same isolated
nonzero second-order residue as before; no $B$-coefficient can
cancel it. After excluding all $A$-terms, a cross term has the
nonzero fourth-order residue \eqref{eq:so4n-cross-residue-revised}
on its sign chart, again with all $B$-coefficients regular. A
persistent relation must therefore involve only $B$-labels. At
the full star their effective frequency magnitudes can be chosen
with $\nu_{j+1}<\nu_j/4$. In a reduced relation of total absolute
coefficient at most four, the largest participating frequency
exceeds the sum of all remaining occurrences. Its leading
$\varepsilon^2$ coefficient is nonzero. This excludes the last
possibility at $4/3$.

\begin{proposition}[Fixed-metric additive separation]\label{prop:so4n-fixedtau-G1}
For \(n\ge6\) and every fixed positive \(t\ne1,2\), the \(N^2\) labels
\(2\omega_i\), \(\omega_i+\omega_j\), and
\(|\omega_i-\omega_j|\), \(i<j\), are generically nonzero and distinct.
\end{proposition}
\begin{proof}
Every persistent equality reduces to the finite-term cases just
excluded. Each difference is thus a nonzero algebraic function; excluding
the norms of its numerator, together with all denominator and simplicity
conditions, gives the simultaneous generic conclusion. The metric is
fixed throughout the argument.
\end{proof}

\subsection{The nonendpoint theorem in higher rank}
\begin{theorem}[High-rank nonendpoint classification]\label{thm:so4n-generic}
For every \(n\ge6\) and every real \(t>0\), \(t\ne1,2\),
\[
 \boxed{k_{\min}(SO(4n+1)/SU(2n),g_t)=1+2n^2(2n+1)^2.}
\]
\end{theorem}
\begin{proof}
The additive-separation proposition gives \(N^2\) different positive
adjoint frequencies. Global saturation makes them all visible. The
stationary component is nonzero by Lemma~\ref{lem:stationary}. The packet
principle therefore gives cyclic degree \(1+2N^2\), equal to the universal
upper bound. The \(C_0\) minimal-polynomial theorem identifies this generic
cyclic degree with \(k_{\min}\). The preceding lemmas provide the exact identities needed for this
conclusion.
\end{proof}

\begin{remark}[Scope of the high-rank proof]\label{rem:so4n-lowrank-scope}
The preceding proof alone does not cover $2\le n\le5$: two passive
parameters and the five-label monodromy argument may be unavailable.
The independent low-rank argument below closes those lines.  
\end{remark}

\paragraph{Exact independent checks.}
The free-variable horizontal residues, all four cross residues, full
nonzero-centre eigenjet checks, and an independent boundary catalogue
provide separate checks.  Exact witnesses have degrees \(12169\) at
\(n=6,t=8/7\) and \(22051\) at \(n=7,t=4/3\). Their even moments were
regenerated by integer-only C++ code over two good primes; finite Pad\'e
congruences and coprimality were checked separately. These witnesses
corroborate, rather than replace, the uniform theorem.

\subsection{Nonendpoint separation and saturation in low rank}
\label{subsec:so4n-lowrank-r14}
The metric parameter is fixed throughout the following argument. We use
three inputs established above: the genuine active--passive transport compression with central
norm $2nt$; the full moment identity
\eqref{eq:so4n-moment-identity}; and the internal monodromy lemma together
with the paired fourth-order residue
\eqref{eq:so4n-cross-residue-revised}. None of these inputs assumes the
low-rank classification proved here.  The low-rank analysis adds the isolated-collision
argument, the one-active characteristic coefficients, a complete rank-two
certificate, and new direct witnesses at $t=4/3$.

\begin{lemma}[An isolated collision creates a transposition]
\label{lem:r14-isolated-collision}
Consider an analytic matrix family, complexified in its tangent parameters,
and a two-root cluster separated from the other spectral values. Suppose
its boundary characteristic factor is
$\mu(\mu-dx)$, $d\ne0$.
If the characteristic factor is even in a control $u$ and its coefficient
of $u^2$ at $x=\mu=0$ is nonzero, its two roots have a simple branch divisor
at small fixed $u\ne0$. A local loop exchanges precisely these two roots.
The same conclusion holds for a semisimple boundary collision whose first
nonzero off-diagonal effective coupling has order $u^2$, provided that the
product of the two effective coupling entries is nonzero.
\end{lemma}
\begin{proof}
Use the analytic degree-two Weierstrass factor. In the first case its
discriminant, after the scaling $x=u\xi$, divided by $u^2$, tends to
$d^2\xi^2-4c$, where $c\ne0$. Its two zeros are simple. The implicit
function theorem therefore gives two simple discriminant zeros for small
fixed $u$. A loop around either zero exchanges the roots.
In the second case, restrict first to the joint two-dimensional spectral
space; this is analytic even when the individual eigenlines collide.
After removing the scalar part and shifting the diagonal difference, its
matrix has off-diagonal terms $u^2A+O(u^3)$ and $u^2B+O(u^3)$, with
$AB\ne0$. Scale the shifted diagonal difference by $u^2$. The limiting
discriminant is $\xi^2+4AB$ and again has two simple zeros. Equivalently,
the complete fourth eigenvalue correction away from the collision has
residue proportional to $AB$. The normalization subtraction must be
included before making this identification. Separated complementary
roots are fixed by sufficiently small loops. Simple branch points and
their isolated two-root neighborhoods persist under sufficiently small
additional tangent controls.
\end{proof}

\paragraph{The one-active characteristic calculation.}
With one active amplitude $a$, passive aggregate $z$, active control
$u$, and central coordinate $s$, the compression $W_1$ has dimension
nine. In the ordered groups of coordinates
$(J,P_1,P_*,e_1,I_0e_2)$ and $(Q_1,Q_*,I_0e_1,e_2)$, the transport and
metric are
\[
 C=\begin{pmatrix}0&A\\-G_2^{-1}A^TG_1&0\end{pmatrix},\qquad
 G_1=\diag(2nt,2t,2t,1,1),\quad G_2=\diag(2t,2t,1,1)
\]
where, with $\eta=(3t-4)/2$,
\[
 A=\begin{pmatrix}
 a/n&z/n&u/(4n)&0\\
 -s&0&0&-u/4\\
 0&-s&0&0\\
 0&0&-ts/2&ta/2\\
 tu/2&0&-\eta a&-\eta s
 \end{pmatrix}
\]
The collective entries are those of $C_{\rm col}$, the horizontal
entries follow from $(2-t)V_1/2+(1-t)H_1$, and the remaining entries
are the projected brackets with $ue_1$. The ambient central norm is
retained for every $n$. Eliminating the first group gives
\[
 \chi(\lambda,u)=\lambda\det(\lambda^2I_4+G_2^{-1}A^TG_1A)
\]
Put $\rho^2=s^2+a^2$, $q^2=s^2+(a^2+z^2)/n$,
$h_A=t\rho/2$, and $h_B=\eta\rho$. The specialization at $u=0$ is
\[
 \chi(\lambda,0)=\lambda(\lambda^2+s^2)(\lambda^2+q^2)
  (\lambda^2+h_A^2)(\lambda^2+h_B^2)
\]
Conjugation by the sign change on the horizontal coordinates gives
$\chi(\lambda,u)=\chi(\lambda,-u)$. For the quadratic coefficient,
write $\lambda^2I_4+G_2^{-1}A^TG_1A=B_0+uB_1+u^2B_2$.
If $B_0[j:B_\ell]$ denotes replacement of its $j$th column by that of
$B_\ell$, expansion in the columns gives
\[
 [u^2]\chi=\lambda\left(\sum_j\det B_0[j:B_2]
 +\sum_{j<k}\det B_0[j:B_1,k:B_1]\right)
\]
At $\lambda=ih$ and $z^2=n(h^2-s^2)-a^2$, substitution in this four-column
formula and collection of the powers of $\rho^2$ give
\begin{align}
 c_I={}&-\frac{is^3t(\rho^2-s^2)(t-2)}{32n}
 \left[(3t^2-8t+8)\rho^2+(8t-20)s^2\right],\label{eq:r14-cI}\\
 c_A={}&\frac{i\rho^5s^2t^2(t-2)^3(t-1)(t+2)^2}{128n},\label{eq:r14-cA}\\
 c_B={}&-\frac{9i\rho^5t(\rho^2-s^2)(t-2)^3(t-1)(3t-4)^3}{128n}.
 \label{eq:r14-cB}
\end{align}
The three cases are $h=s,h_A,h_B$, respectively. For every fixed positive
$t\notin\{1,4/3,2\}$ all three are nonzero rational functions of the
remaining parameters. In particular $3t^2-8t+8>0$ for real $t$; the
internal numerator does not introduce an unexamined exceptional metric.

\begin{lemma}[Collective exchanges and an independent sign change]
\label{lem:r14-collective-exchanges}
For $n\ge3$ and every fixed real $t>0$, $t\notin\{1,4/3,2\}$, the
complexified full transport family has the following local monodromies:
exchanges of the collective eigenvalue pair with either horizontal pair
on any chosen block, with one internal pair, and with every chosen cross
pair. It also has a monodromy changing the sign of the collective pair
alone. Complementary noninternal labels can be held fixed in each local
exchange. These statements concern the actual tangent parameters, not
an artificial cover obtained by adjoining the transport roots.
\end{lemma}
\begin{proof}
For the horizontal exchanges, choose the active index and solve
$q^2=h_A^2$ or $q^2=h_B^2$ by the passive squared amplitude. The other
boundary frequencies are generically different from the chosen value.
The coefficients \eqref{eq:r14-cA}--\eqref{eq:r14-cB} and
Lemma~\ref{lem:r14-isolated-collision} supply the exchanges.
For the internal exchange, work at a smooth generic point of
$q^2=s^2$ with $s\ne0$ and $a,z\ne0$. This equation has rank $n+1$ as a
quadric in $(s,\rho_1,\ldots,\rho_n)$, so no additional affine boundary
coincidence is forced. The two positive signed roots in the one-active
compression have boundary values $is,iq$. Use $x=i(q-s)$ as a transverse
coordinate, with $s$ fixed. After shifting $\lambda$ by $is$, their
Weierstrass factor has boundary form $\mu(\mu-x)$; its constant term at
$x=0$ has a nonzero coefficient of $u^2$ by \eqref{eq:r14-cI}, since the
complementary determinant is a unit. This argument does not require
the boundary collective block at $q^2=s^2$ to be semisimple. The two
simple discriminant zeros have $x/u\to\xi_\pm\ne0$. At either of them
the center of the two-root cluster is $is+x/2+O(u^2)$, whereas the
remaining passive internal roots are exactly $is$ in the one-active
family. A sufficiently small branch neighborhood at fixed $u\ne0$
therefore excludes those roots and the other boundary sectors. Turning
on smaller complementary controls separates the passive roots by the
internal Schur formula and preserves the isolated branch point. This
gives an exchange with one genuine full internal label.

Here are the required collision-isolation checks. On the signed-radius
cover use independent variables $(s,\rho_1,\ldots,\rho_n)$. A cross
boundary value is $h=s+(1-t)(\alpha\rho_j+\beta\rho_k)$.
The quadratic equation $q^2=h^2$ has matrix
\[
 \operatorname{diag}(0,1,\ldots,1)-nvv^T,
 \qquad v=(1,(1-t)\alpha,(1-t)\beta,0,\ldots,0)^T,
\]
after reindexing. Its determinant is $-n$. For $n\ge3$ this quadric
is irreducible. It is not the collision divisor for a different affine
boundary value: comparison of the $s^2$ and $s\rho_j$ coefficients would
force the same value up to its paired sign. Nor is it contained in any
other affine boundary-coincidence hyperplane.
For a horizontal value $h=c\rho_j$ the equation is
$(1-nc^2)\rho_j^2+\sum_{\ell\ne j}\rho_\ell^2=0$.
This has rank at least three except when $n=3$ and $nc^2=1$.
In that case its two components are the complex hyperplanes
$\rho_k\pm i\rho_\ell=0$ for the two remaining indices. Neither is
contained in a hyperplane given by a nonzero real linear form in the
signed radii and $s$. In particular neither forces another affine
boundary coincidence, including one with $h$ up to sign. On the same index,
$h_A^2-h_B^2=-2(t-1)(t-2)\rho_j^2\ne0$.
Consequently a smooth point avoiding all additional coincidences,
vanishing amplitudes, and denominator divisors exists in every case.
The changes from amplitudes to signed radii, and from a passive amplitude
to its square, are locally unramified at such points.

For a cross exchange activate only its two indices and keep one passive
amplitude available. The first cross--collective coupling vanishes, but
its second coupling has nonzero paired product. This is precisely the
general fourth-order residue formula immediately preceding
\eqref{eq:so4n-cross-residue-revised}, valid on all four sign charts. It is nonzero for each fixed $t>0$, $t\ne1,2$. The $s=0$ expression
there establishes rational nonidentity only; choose a generic $s\ne0$
point on the isolated quadric just described. The cross and collective
boundary sectors are distinct and semisimple there, so the second part
of Lemma~\ref{lem:r14-isolated-collision} applies. Twelve new nonzero-center
full $23\times23$ jet calculations confirm the paired residue, including
the normalization term; they are checks of the inherited free-variable
identity, not a substitute for it.

Finally, the coefficient of $\lambda$ in the compressed characteristic
polynomial is the determinant of $G_2^{-1}A^TG_1A$. By Cauchy--Binet it
is a sum of the squared maximal minors of $A$, with weights given by the
corresponding products of diagonal entries of $G_1$ divided by $\det G_2$.
In the row order above, the five maximal minors, with the indicated row
omitted, are $s[4(3t-4)\rho^2+tu^2]/(16n)$ times
\[
 (nst,-at,zt,-u/2,0)
\]
Consequently
\begin{equation}\label{eq:r14-sign-flip}
 [\lambda]\chi=
 \frac{s^2t\,[2t(a^2+ns^2+z^2)+u^2]
  [4(3t-4)(a^2+s^2)+tu^2]^2}{512n}
\end{equation}
At $u=0$, choose a generic smooth point of $q^2=0$ with $s\ne0$ and
$\rho\ne0$. The quadric $\sum_j\rho_j^2=0$ has rank $n\ge3$; no other
nongeodesic boundary frequency vanishes identically on it. The
coefficient of $\lambda^3$ in the compressed polynomial at this point is
$s^2h_A^2h_B^2\ne0$. The first bracket in \eqref{eq:r14-sign-flip}
has a simple transverse zero, and the remaining factors are units.
The complementary characteristic factor is a unit at zero as well.
In the full family the characteristic polynomial is odd, since $C$
is skew-adjoint for a fixed nondegenerate metric; the geodesic factor
$\lambda$ persists. Regarding $\chi/\lambda$ as a polynomial in
$\lambda^2$, its single root near zero is therefore analytic and has a
simple transverse zero. This remains true under small generic
complementary controls, which separate the other spectral pairs.
A loop about its simple zero changes precisely its square-root sign.
The collision lies in the complexified tangent family, not at a real
geometric witness.
\end{proof}

\begin{proposition}[Full signed transport action away from $4/3$]
\label{prop:r14-signed-action}
For every $n\ge3$ and fixed positive $t\notin\{1,4/3,2\}$, the generic
nonzero transport pairs admit the full signed permutation action
$(\mathbb Z/2)^N\rtimes S_N$, where $N=n(2n+1)$.
In particular there is no persistent nonzero integral linear relation
among their signed frequency representatives.
\end{proposition}
\begin{proof}
At a generic small-control base point the pair labels consist of the
collective pair, $2n$ horizontal pairs, $2n(n-1)$ cross pairs, and $n-1$
internal pairs. These add to $N$. Carry the loops of the preceding lemma
to this common base point along paths avoiding the discriminant. The
noninternal labels are identified by their distinct boundary values.
Changing the active set only changes the chart in the same tangent family.
The isolated collective exchanges give a star on all noninternal labels
and one internal label. Lemma~\ref{lem:so4n-internal-monodromy} joins the
remaining internal labels while fixing the noninternal ones. The
projection of the generated group to the pair permutations therefore
contains the transpositions of a connected graph, and hence is $S_N$.
A pure collective sign change was constructed in
\eqref{eq:r14-sign-flip}. Conjugating it by lifts of the pair permutations
gives the individual sign changes of every pair, regardless of any signs
carried by those lifts. These generate the full sign subgroup.

If $\sum m_j\omega_j=0$ were an algebraic identity on a splitting cover,
continue it around the individual sign change of $\omega_j$ and subtract.
It gives $2m_j\omega_j=0$. The frequency is generically nonzero, so each
$m_j$ is zero. In particular all doubled, summed and differenced positive
frequencies are distinct on a nonempty generic real set. This argument
does not use a five-label counting assumption and applies in ranks three,
four and five.
\end{proof}

\begin{proposition}[Two curvature seeds suffice]
\label{prop:r14-curvature-seeds}
Under the hypotheses of Proposition~\ref{prop:r14-signed-action}, every
nonstationary adjoint-frequency packet is generically curvature-visible.
\end{proposition}
\begin{proof}
Choose one active block and two passive amplitudes. The one-active
moment identity has the same true central norm $2nt$ as the ambient
space. The collective eigenlines already have nonzero $Q_*$ component
at the boundary; the horizontal $A$ lines have a nonzero first observation
for a generic nonzero active control, as computed in the local-observation
argument above. Hence the entire moment derivative
\eqref{eq:so4n-moment-slope} is nonzero for a pair of opposite collective
lines, and for a collective--horizontal pair. These are one seed for the
doubled-frequency type and one for the distinct-index type. A full
$43$-dimensional calculation with free $t,z,u$ independently checks the
moment identity for two different passive distributions with equal square
sum. It is the complete curvature compression, not a selected bridge word.

At a generic small nonzero control the selected lines are simple and
separated from the ambient complement. Turning on the other controls
preserves their nonzero pairings. The signed permutation group is
transitive on opposite ordered pairs and on ordered pairs of distinct
nonopposite eigenvalues. Algebraically continue the projector blocks
$P_\alpha R_XP_\beta$; their being identically zero or not is preserved
under the group action. No antiholomorphic continuation of a Hermitian
scalar product is used. Thus both seeds propagate to every required
block. In a common finite splitting field, the finitely many numerator
norms exclude only proper algebraic subsets. Their complement meets the
real normal-form domain, since that domain is Zariski dense. The stationary
factor follows from Lemma~\ref{lem:stationary}.
\end{proof}

\paragraph{Rank two: a complete two-chart certificate.}
Rank two has no room for the preceding passive-parameter argument. It is
closed directly over $\mathbb Q(t)$, not by a falsely normalized embedding.
Use the two geometric paths
\[
 (s;a_1,a_2;u_1,u_2)=
 (105;56,208;\varepsilon,2\varepsilon),\qquad
 (476;357,14157;\varepsilon,2\varepsilon).
\]
The transport is affine and the Jacobi matrix quadratic in
$\varepsilon$. For each path all 100 nonstationary conjugate classes
have a nonzero full curvature coefficient by order four; their first
orders have counts $(6,32,36,16,10)$. The complete coefficient is
\[
 \sum_{j=0}^{\min(2,k)}\sum_{r=0}^{k-j}
 v_{a,r}^{T}G R_jv_{b,k-j-r},
\]
including every eigenvector and direct-curvature contribution.
All 4950 comparisons of squared frequency classes are nonzero by order
four. Every boundary eigenvalue gap, every required denominator, and the
nonzero leading numerators enter the two exclusion inventories.
Their exact common square-free factors have roots
\[
 -2,0,1,2,\quad
 \frac23,\frac45,\frac{22}{25},\frac87,\frac{52}{45},
 \frac65,\frac43,\frac32,\frac{28}{5}.
\]
At each of the nine positive residual values outside $\{1,2\}$, the new
rational tangent vector with $s=1$, amplitudes $(3/4,4/3)$ and controls
$(1,2)$ has a nonzero $201\times201$ curvature-Krylov minor modulo each
of $1000003$ and $1000033$. All denominators are invertible. The selected
minors are checked by a second integer elimination.
Thus, for every fixed real positive nonendpoint parameter, either a
valid analytic path has 100 distinct visible classes, or a direct maximal
minor supplies the lower bound. The general upper bound gives degree 201.
The two-path argument includes irrational metric parameters. Its 800
additional projector checks use commutation and idempotency recursions,
not the eigenvector recursion used to produce the coefficients.

\paragraph{The remaining metric $t=4/3$ in ranks three to five.}
New rational witnesses use $s=2$,
$a_j=((j+1)^2-1)/(j+1)$, and the corresponding prefix of controls
$(1,3,4,7,11)$. For $n=3,4,5$ their exact degrees are respectively
$883,2593,6051$. For each rank two good-prime finite Pad\'e certificates
have length $L=N^2+1$ and relatively prime numerator and denominator.
A separate integer-only implementation regenerates every moment from
the full matrices, and a second integer polynomial implementation verifies the
congruence and coprimality. Such a certificate forces at least $L$
eigenvalues of $D^2$ on the curvature cyclic space, and therefore at
least $2L-1$ eigenvalues of $D$. The universal upper bound is $2L-1$,
so equality holds in characteristic zero. The witnesses use the stated
rational data and provide direct fixed-metric certificates.

\begin{theorem}[Uniform low-rank nonendpoint classification]
\label{thm:so4n-lowrank-r14}
For $n=2,3,4,5$ and every real $t>0$, $t\ne1,2$,
\[
 \boxed{k_{\min}(SO(4n+1)/SU(2n),g_t)=1+2n^2(2n+1)^2.}
\]
\end{theorem}
\begin{proof}
The complete two-chart certificate proves $n=2$. For $n=3,4,5$ and
$t\ne1,4/3,2$, Propositions~\ref{prop:r14-signed-action}
and~\ref{prop:r14-curvature-seeds} give $N^2$ distinct visible positive
frequencies and the stationary factor. Three exact witnesses
close $t=4/3$. The upper bound of Lemma~\ref{lem:so4n-upper-revised}
and the general $C_0$ identification complete the argument. Internal
monodromy, the moment identity and the free cross-residue are explicitly
inherited inputs; the analytic collision proof and computations are
the low-rank argument.  The finite reconstruction verifies the explicit calculations but is not
used in place of the analytic continuation argument.
\end{proof}

\begin{corollary}[Complete row (1.2)]
\label{cor:so4n-complete-r14}
For $n\ge2$ the nonendpoint degree is $1+2n^2(2n+1)^2$. At $t=2$ it
is $9$. At $t=1$ it is $161$ for $n=2$, and $32n^2+16n+3$ for $n\ge3$.
The positive exceptional set for these ranks is exactly $\{1,2\}$.
For $n=1$, in the same metric normalization,
\[
 k_{\min}(SO(5)/SU(2),g_t)=
 \begin{cases}5,&t>0,\ t\notin\{2/5,2\},\\
 3,&t=2/5,\\1,&t=2.\end{cases}
\]
\end{corollary}
\begin{proof}
For $n\ge2$, combine Theorems~\ref{thm:so4n-generic} and
\ref{thm:so4n-lowrank-r14} with the separately proved endpoint theorems
\ref{thm:so4n-t2-r8} and~\ref{thm:normal-so4n}.

For $n=1$, let $W$ be the real five-dimensional space of trace-zero
quaternionic Hermitian $2\times2$ matrices, with inner product
$\operatorname{Re}\tr_{\mathbb H}(YZ)/2$. The infinitesimal conjugation
representation $\phi(A)Y=[A,Y]$ is a nontrivial homomorphism from
$\mathfrak{sp}(2)$ to $\mathfrak{so}(W)$. Simplicity and equality of
dimensions make it an isomorphism. The two diagonal $\mathfrak{sp}(1)$
factors fix the line through $\operatorname{diag}(1,-1)$ and together map
onto its stabilizer $\mathfrak{so}(4)$. On the orthogonal complement,
identified with the quaternions by the lower off-diagonal entry, the
image of $\operatorname{diag}(i,0)$ acts as right multiplication by
$-i$. Its centralizer in $\mathfrak{so}(4)$ is $\mathfrak u(2)$; the
lower diagonal $\mathfrak{sp}(1)$ acts by left multiplication and maps
onto the $\mathfrak{su}(2)$ ideal of that centralizer. Thus the nested
Lie algebras of the two homogeneous presentations correspond.

The invariant forms $-2\operatorname{Re}\tr_{\mathbb H}(AB)$ and
$-\tr_W(\phi(A)\phi(B))/2$ are proportional by simplicity, and both give
squared norm $2$ to $A=\operatorname{diag}(i,0)$: its image has square
$-I$ on the four-dimensional complement and vanishes on the fixed
line. Hence the forms agree exactly. The nested decompositions therefore
identify the two-summand metrics at the identical parameter $t$, with
no rescaling. The resulting local homogeneous isometry identifies all
intrinsic curvature jets, irrespective of the global covering quotients.
The rank-one member is consequently governed by the quaternionic Hopf
sphere theorem, Theorem~\ref{thm:r30-sphere} with $n=1$.
\end{proof}

\subsection{A fixed-metric check at $t=5/3$}
At this metric the following witnesses independently verify the formula in ranks two through five. The higher-rank statement follows from the high-rank nonendpoint theorem.

\begin{theorem}[The metric ratio \(t=5/3\), ranks \(n\ge2\)]\label{thm:so4n-t53-all-ranks}
For every integer \(n\ge2\),
\[
 \boxed{k_{\min}(SO(4n+1)/SU(2n),g_{5/3})
  =1+2n^2(2n+1)^2.}
\]
\end{theorem}
\begin{proof}
For \(n\ge6\), apply Theorem~\ref{thm:so4n-generic}. For the four
remaining ranks the geometric model uses
\[
 s=1,\qquad a_j=\frac{(j+1)^2-1}{2(j+1)},\qquad
 u_j=1+\frac{(j-1)j}{2},\qquad 1\le j\le n.
\]
From the matrix bracket, the metric connection, the isotropy-corrected
transport and the Jacobi operator are constructed over \(\Q\).
The identities \(C_XX=R_XX=0\), \(C_X^TG+GC_X=0\), and
\(R_X^TG-GR_X=0\) hold exactly.

Set \(D=\ad(C_X)\), \(K_j=D^jR_X\) and
\[
 m_j=(-1)^j\tr(K_j^2)=\tr\bigl(R_XD^{2j}R_X\bigr).
\]
For each of the primes \(1000003\), \(1000033\), all denominators of the
rational model are invertible. The new certificates are:
\begin{center}
\begin{tabular}{rrrr}
\toprule
\(n\)&\(\dim M_n\)&\(L=N^2+1\)&\(2L-1\)\\
\midrule
2&21&101&201\\
3&43&442&883\\
4&73&1297&2593\\
5&111&3026&6051\\
\bottomrule
\end{tabular}
\end{center}
Each case stores \(2L+2\) moments and polynomials \(P,Q\) with
\[
 Q(0)=1,\quad \gcd(P,Q)=1,\quad
 \max(\deg Q,\deg P+1)=L,\quad
 Q(z)\sum_{j=0}^{2L+1}m_jz^j-P(z)\equiv0\pmod {z^{2L+2}}.
\]
Suppose a linear realization of order \(\ell<L\) existed. Its rational
series would have a numerator \(p\) and denominator \(q\) with
\(\deg p<\ell\), \(\deg q\le\ell\). The cross-difference
\(Pq-pQ\) vanishes to order at least \(2L+2\) but has degree less than
\(2L\), hence is zero. Coprimality then contradicts
\(\max(\deg Q,\deg P+1)=L\). Thus the modular \(D^2\)-cyclic dimension
is at least \(L\). Equivalently, an appropriate rational Hankel minor
has a nonzero good-prime reduction, so the same lower bound holds in
characteristic zero.

The real skew-adjoint spectrum of \(D\) occurs in opposite pairs. A
\(D^2\)-cyclic degree at least \(L\) therefore implies a \(D\)-cyclic
degree at least \(2L-1\). Lemma~\ref{lem:so4n-upper-revised} gives the
reverse bound. This proves the four missing ranks at this metric and,
together with the high-rank theorem, the statement for every \(n\ge2\).
\end{proof}

\begin{remark}[Independent arithmetic and remaining scope]
Every stored moment was regenerated by an integer-only C++ algorithm
using sparse left multiplication and metric adjunction, rather than the
dense commutator update of the first implementation. A separate integer implementation verifies every
finite Pad\'e congruence, degree, primality and polynomial gcd without
importing the recurrence search. All eight rank/prime pairs pass. The
geometric construction and the two arithmetic implementations are independent;
the witnesses at \(t=5/3\) provide an additional direct check. The low-rank theorem closes the uniform low-rank lines; the endpoint proofs are given separately below.
\end{remark}

\paragraph{Endpoint status.}
The Sasakian endpoint is proved below in the actual trace normalization.
The normal-homogeneous case is treated by a separate all-rank argument.

\subsection[The Sasakian ratio tau=2]{The Sasakian ratio \(\tau=2\)}\label{subsec:so4n-t2-r8}
At $t=2$ the homogeneous presentation enlarges to a Hermitian circle
bundle. We retain the normalization \(Q=-\tfrac12\tr\) and
\(g_2=2Q|_{\mathfrak v}+Q|_{\mathfrak b}\) fixed at the beginning of this
section. Put \(q=2n\), \(m=q+1\), and let \(J_r\) denote the standard
complex structure on \(\R^{2r}\).

\begin{lemma}[The endpoint metric in the larger circle presentation]\label{lem:so4n-t2-metric-map}
The inclusion of the stabilizer of a real unit vector induces a diffeomorphism
\[
 \Phi:SO(2q+1)/SU(q)\longrightarrow SO(2m)/SU(m).
\]
On the latter quotient write
\[
 \mathfrak m'=\R J_m\oplus\mathfrak p_m,\qquad
 \mathfrak p_m=\{A\in\mathfrak{so}(2m):AJ_m=-J_mA\},
\]
and set \(h_u=uQ|_{\R J_m}+Q|_{\mathfrak p_m}\). Then
\[
 \boxed{g_2=2\Phi^*h_{m/q}.}
\]
\end{lemma}
\begin{proof}
The group \(SU(m)\) acts transitively on the real unit sphere in \(\C^m\).
Consequently \(SO(2m)=SO(2m-1)SU(m)\); the intersection of the two groups
is \(SU(m-1)=SU(q)\). This proves the asserted homogeneous identification.
The tangent projection is
\[
 \operatorname{pr}_{\mathfrak m'}K
 =\frac{Q(K,J_m)}mJ_m+\frac12(K+J_mKJ_m).
\]
In the old tangent representation write \(X=sJ_q+A_0+B_x\), with
\(A_0J_q=-J_qA_0\) and \(B_x\) the horizontal block represented by
\(x\in\R^{2q}\). The three images are orthogonal and satisfy
\[
 \operatorname{pr}_{\mathfrak m'}(sJ_q)=\frac qm sJ_m,
 \qquad \operatorname{pr}_{\mathfrak m'}A_0=A_0,
 \qquad Q(\operatorname{pr}_{\mathfrak p_m}B_x,
  \operatorname{pr}_{\mathfrak p_m}B_x)=\frac12\|x\|^2.
\]
Thus
\[
 \Phi^*h_u(X,X)=\frac{uq^2}{m}s^2+Q(A_0,A_0)+\frac12\|x\|^2.
\]
Taking \(u=m/q\) and multiplying by two gives
\(2qs^2+2Q(A_0,A_0)+\|x\|^2=g_2(X,X)\).
\end{proof}

\begin{lemma}[A two-frequency transport generator]\label{lem:so4n-t2-circle-transport}
For \(X=bJ_m+A\in\mathfrak m'\), the enlarged isometric action generated
by left translations and right multiplication by \(\exp(\R J_m)\)
provides the homogeneous transport generator
\begin{equation}\label{eq:so4n-t2-circle-C}
 \widehat C_X(vJ_m+B)
 =\frac{Q(J_mA,B)}mJ_m+ubJ_mB-uvJ_mA.
\end{equation}
Its generic nonzero frequencies are
\[
 \alpha^2=u^2b^2,\qquad
 \beta^2=u^2b^2+\frac um Q(A,A).
\]
Its generic kernel is \(\R X\).
\end{lemma}
\begin{proof}
The Koszul formula on \(SO(2m)/SU(m)\) gives
\[
 \Lambda_X(vJ_m+B)
 =\frac{Q(J_mA,B)}mJ_m+(2-u)bJ_mB-uvJ_mA.
\]
The curve
\[
 \gamma(\sigma)=\exp\!\bigl(\sigma(ubJ_m+A)\bigr)
  \exp\!\bigl(\sigma(1-u)bJ_m\bigr)SU(m)
\]
is an orbit of the enlarged isometry group, has initial vector \(X\), and
has moving-frame connection \(\widehat C_X=\Lambda_X-(1-u)b\ad(J_m)\).
Since \(\widehat C_XX=0\), it is a geodesic. The homogeneous transport
identity therefore computes the actual curvature jets with
\(\ad(\widehat C_X)\).
On \(\operatorname{Span}\{J_m,A,J_mA\}\) the frequencies are zero and
\(\beta\); on the orthogonal horizontal complement the operator is
\(ubJ_m\), with frequency \(\alpha\). Its skew-adjointness follows either
from the metric connection or directly from \eqref{eq:so4n-t2-circle-C}.
\end{proof}

\begin{theorem}[The minimal polynomial at the Sasakian ratio]\label{thm:so4n-t2-r8}
Let \(n\ge2\). For the stated metric \(g_2\), let \(\xi\) be the unit
vertical field and \(\eta=g_2(\xi,\cdot)\). Put
\[
 h=\eta(X)^2,\qquad e=g_2(X,X).
\]
The global symmetrized-curvature minimal polynomial is
\begin{equation}\label{eq:so4n-t2-poly-normalized}
\boxed{\begin{aligned}
 P_{\min}(M_n,g_2)(X,\lambda)
 ={}&\lambda\left(\lambda^2+\frac h n\right)
  \left(\lambda^2+\frac e n\right)\\
 &\times\left[\lambda^4+\frac{e+h}{2n}\lambda^2
  +\frac{(e-h)^2}{16n^2}\right].
\end{aligned}}
\end{equation}
In particular, \(k_{\min}(M_n,g_2)=9\) for every \(n\ge2\).
\end{theorem}
\begin{proof}
First use Lemmas~\ref{lem:so4n-t2-metric-map} and
\ref{lem:so4n-t2-circle-transport}. A constant homothety leaves the
Levi--Civita connection and the Jacobi endomorphism unchanged. For the
metric \(g_2\), the two squared frequencies become
\[
 \alpha^2=\frac{h}{2q}=\frac h{4n},\qquad
 \beta^2=\frac{e}{2q}=\frac e{4n}.
\]
On the generic set, \(R_XX=0\) and self-adjointness remove the single
geodesic kernel line by restriction to \(X^\perp\). The only possible
positive commutator frequencies on this space are
\(2\alpha,2\beta,\alpha+\beta,|\alpha-\beta|\).
Their product, with the stationary factor, is
\[
 \lambda(\lambda^2+4\alpha^2)(\lambda^2+4\beta^2)
 [\lambda^4+2(\alpha^2+\beta^2)\lambda^2+(\beta^2-\alpha^2)^2],
\]
which is exactly \eqref{eq:so4n-t2-poly-normalized}. Its coefficients are
polynomial in \(X\), so the curvature-jet identity extends to every
\(X\). This is restriction followed by a frequency count, not division
by a potentially colliding specialized factor.

For sharpness we give one exact witness valid in every rank, without
an independently normalized lower-rank inclusion. Direct substitution
of the displayed Koszul formula in Nomizu's curvature identity gives
\begin{equation}\label{eq:so4n-t2-circle-R}
\begin{aligned}
 R_X(vJ_m+B)={}&\frac um\bigl(Q(A,A)v-bQ(A,B)\bigr)J_m\\
 &+u^2(b^2B-bvA)-[A,[A,B]]
  -\frac{3u}{m}Q(J_mA,B)J_mA.
\end{aligned}
\end{equation}
Choose two disjoint standard Takagi blocks \(A_1,A_2\in\mathfrak p_m\),
with \(Q(A_i,A_i)=2\), and set \(e_0=J_m/u\), \(u=m/q\).
For \(X=ae_0+xA_1+yA_2\), the space
\(L=\operatorname{Span}\{e_0,A_1,A_2,J_mA_1,J_mA_2\}\)
is invariant under both \(\widehat C_X\) and \(R_X\). Their matrices are
\[
 C_L=\begin{pmatrix}
 0&0&0&2x/q&2y/q\\
 0&0&0&-a&0\\
 0&0&0&0&-a\\
 -x&a&0&0&0\\
 -y&0&a&0&0
 \end{pmatrix},
\]
\[
 R_L=\begin{pmatrix}
 2(x^2+y^2)/q&-2ax/q&-2ay/q&0&0\\
 -ax&a^2&0&0&0\\
 -ay&0&a^2&0&0\\
 0&0&0&a^2+4x^2-6x^2/q&-6xy/q\\
 0&0&0&-6xy/q&a^2+4y^2-6y^2/q
 \end{pmatrix}.
\]
The Gram matrix for \(h_u\) on this basis is
\(\diag(q,2,2,2,2)\); for \(g_2\) it is twice this matrix.
Write $D=x^2+y^2$, $c=\sqrt{2D/q}$, and use the $h_u$-orthonormal
vectors
\[
 E_0=e_0/\sqrt q,\qquad U=\frac{xA_1+yA_2}{\sqrt{2D}},\qquad
 W=\frac{-yA_1+xA_2}{\sqrt{2D}}
\]
The other two unit vectors are $J_mU,J_mW$. The geodesic direction
is proportional to $aE_0+cU$, and the two orthogonal rotation planes are
\[
 L_\alpha=\Span\{W,J_mW\},\qquad
 L_\beta=\Span\{B_0,J_mU\},\qquad B_0=(cE_0-aU)/\beta,
 \quad \beta=\sqrt{a^2+c^2}
\]
The signed rotation parameters have absolute values $|a|$ and $\beta$.
In these bases the curvature block on each plane is diagonal. By the
matrix of $R_L$ its difference of diagonal entries, in the indicated
order, and the only possibly nonzero cross entry between the planes
are
\begin{align*}
 R_{J_mW,J_mW}-R_{W,W}&=\frac{8x^2y^2}{D},\\
 R_{J_mU,J_mU}-R_{B_0,B_0}&=\frac{4(x^4+y^4)}{D}-\frac{8D}{q},\\
 R_{J_mW,J_mU}&=\frac{4xy(y^2-x^2)}{D}
\end{align*}
Here $R_{Y,Z}=h_u(R_XY,Z)$. The first two differences detect the
packets with frequencies $2|a|$ and $2\beta$: a diagonal symmetric
operator on a rotation plane has a nonzero traceless part precisely
when its two diagonal entries differ. The cross block is a nonzero
multiple of the rank-one map between $J_mU$ and $J_mW$ when $xy\ne0$
and $x^2\ne y^2$. Both complex eigenlines in each plane have a nonzero
component along that vector. Thus this block detects both cross
frequencies $\beta+|a|$ and $\beta-|a|$.

Now set $a=x=1$, $y=2$. The three displayed curvature entries are
respectively $32/5$, $68/5-40/q$, and $24/5$, all nonzero for $q\ge4$.
Since $1<\beta=\sqrt{1+10/q}<2$, the four positive frequencies are
nonzero and distinct. The stationary component is also nonzero, for
example the curvature on $L_\alpha$ has positive trace. All nine
cyclic dimensions occur on the invariant subspace $L$, hence also in
the ambient tangent space. The admissible polynomial of degree nine
is therefore the global minimal polynomial. Its specialization at a
nongeneric vector need not be pointwise minimal.

For comparison, in the original ordered basis of $L$, at $a=x=1$, $y=2$,
flatten the nine
matrices $R_L,\ad(C_L)R_L,\ldots,\ad(C_L)^8R_L$ in row-major order and
select the zero-based rows $0,1,3,4,6,8,9,18,19$. Their determinant is
\begin{equation}\label{eq:so4n-t2-minor}
 \Delta(q)=-\frac{2^{57}3^4(4q-5)^2(4q+45)^2(9q+10)(17q-50)^2}{q^{20}}
\end{equation}
This supplies the same lower bound for every $q\ge4$ directly in the
original coordinates. \end{proof}

\begin{remark}[Metric scale]\label{rem:so4n-t2-normalization-r8}
The scale in
\eqref{eq:so4n-t2-poly-normalized} is $\kappa^2=1/(4n)$; the standard
Sasakian homothety is $\widehat g=g_2/(4n)$. For example, in the original
$n=2$ matrix model, central coordinate $s=1$, vertical amplitudes
$(2,3)$ and horizontal controls $(1,2)$ give $e=65$, $h=8$.
It is essential to use the stated normalization when evaluating the
polynomial on this tangent vector.
\end{remark}

\subsection[The normal-homogeneous ratio tau=1]{The normal-homogeneous ratio \(\tau=1\)}\label{sec:normal-so4n}

At the normal metric the transport is one half of the projected
adjoint action. A large structural eigenspace then persists in every
rank, so the nonendpoint frequency count no longer applies. We first
separate the structural frequencies from the remaining secular
spectrum and then analyze the curvature components between the
corresponding spectral spaces.

\subsubsection{Normal curvature and the cyclic degree}
Put \(q=2n\), \(\g=\mathfrak{so}(2q+1)\),
\(\h=\mathfrak{su}(q)\), and use
\(Q(U,V)=-\tfrac12\operatorname{tr}(UV)\).
The tangent dimension is \(d=q^2+q+1\).
For the normal metric, the homogeneous geodesic correction is zero, and
\[
 C_XY=\tfrac12[X,Y]_{\m},\qquad
 \beta_XY=[X,Y]_{\h}.
\]
The Koszul and Nomizu formulas give
\begin{equation}\label{eq:normal-curvature-beta}
 \boxed{R_X=\beta_X^*\beta_X-C_X^2.}
\end{equation}
Indeed, invariance of \(Q\) gives
\(\beta_X^*H=[H,X]_{\m}\), and the normal Jacobi operator is
\(-[X,[X,Y]_{\h}]_{\m}-\tfrac14[X,[X,Y]_{\m}]_{\m}\).
Thus \(C_XX=R_XX=0\), and
\(\langle R_XY,Y\rangle=\|\beta_XY\|^2+\|C_XY\|^2\).
The term \(-C_X^2\) is stationary under \(D_X=\ad(C_X)\).
The general $C_0$ identification makes the generic cyclic degree of
$R_X$ under $D_X$ the minimal-polynomial degree.

\subsubsection{A structural eigenspace without a separation hypothesis}
A convenient complex model uses the symmetric bilinear form with matrix
\(\left(\begin{smallmatrix}0&I&0\\I&0&0\\0&0&1\end{smallmatrix}\right)\).
Write an arbitrary tangent element as
\[
 X=\begin{pmatrix}
 \alpha I&A&v\\ B&-\alpha I&w\\-w^T&-v^T&0
 \end{pmatrix},\qquad A^T=-A,\quad B^T=-B.
\]
The isotropy is the traceless part of the diagonal \(q\times q\) block.
For the compact real form one may take
\(\alpha=is\), \(B=\overline A\), and \(w=\overline v\).
Let \(Y_P\) denote the tangent matrix whose only nonzero block is the
upper-right skew block \(P\), in positions \((1,2)\).
Direct multiplication gives
\begin{equation}\label{eq:r9-structural-eigenline}
 C_XY_P=\alpha Y_P\quad\text{if}\quad
 Pw=0,\qquad \operatorname{tr}(PB)=0,
\end{equation}
and, under the same constraints,
\[
 \beta_XY_P=\operatorname{diag}(-PB,(PB)^T,0).
\]
For \(w\ne0\), skew matrices with \(Pw=0\) have dimension
\(\binom{q-1}{2}\). The trace equation imposes at most one further
condition. Therefore both structural eigenspaces at \(\pm is\) have
complex dimension at least
\[
 r_q=\binom{q-1}{2}-1=\frac{q(q-3)}2=n(2n-3).
\]
This is a lower multiplicity bound; neither equality of multiplicities
nor additive general position is assumed here.

\begin{proposition}[Uniform normal upper bound]\label{prop:r9-normal-upper}
For every \(n\ge2\),
\[
 k_{\min}(SO(4n+1)/SU(2n),g_1)
 \le 1+2(4n+1)^2.
\]
\end{proposition}
\begin{proof}
At the pure central vector \(X=sJ\), \(s\ne0\), the central line is the
only kernel direction of \(C_X\); the other frequencies are \(|s|\) and
\(|s|/2\). Thus \(\ker C_X=\R X\) on a nonempty algebraic open set.
Intersect it with \(s\ne0\) and \(v\ne0\).
Removing the two structural eigenspaces leaves at most
\[
 d-2r_q=4q+1=8n+1
\]
real dimensions, one of which is the geodetic kernel. Consequently the
number of distinct positive transport frequencies is at most
\(1+2q=4n+1=:M\).
On \(X^\perp\) there is no zero transport line. The distinct positive
frequencies of the commutator on symmetric endomorphisms are drawn from
\(2\omega_i\) and \(\omega_i+\omega_j,|\omega_i-\omega_j|\), hence number
at most \(M^2\). Each contributes at most two cyclic dimensions, and the
stationary component contributes at most one. This proves the bound on
a nonempty open set. Every larger Krylov minor is a polynomial in \(X\),
so the same bound holds everywhere. No specialized polynomial division
and no noncancellation or separation assertion is involved.
\end{proof}

\subsubsection{A polynomial secular reduction with the ambient rank retained}
The structural eigenspaces can be separated algebraically before
analyzing their curvature support. In the complex block model above let
\[
 U=w^Tv,\qquad h=\lambda^2-\alpha^2,\qquad
 r_q=\frac{q(q-3)}2,
\]
and form the polynomial matrix of size \(2q+1\)
\begin{equation}\label{eq:r10-pencil}
 \mathcal K_X(\lambda)=
 \begin{pmatrix}
 2\lambda(qh-\tr(AB))&r_u&r_z\\
 2((\lambda-\alpha)v-Aw)&L_u&-2(\lambda-\alpha)A\\
 2(-(\lambda+\alpha)w+Bv)&-2(\lambda+\alpha)B&L_z
 \end{pmatrix},
\end{equation}
where the row blocks and diagonal blocks are
\[
 \begin{aligned}
 r_u&=-(\lambda+\alpha)(Bv)^T-hw^T,\\
 r_z&=(\lambda-\alpha)(Aw)^T+hv^T,\\
 L_u&=\bigl(2(\lambda-\alpha)(2\lambda-\alpha)+U\bigr)I-vw^T,\\
 L_z&=\bigl(2(\lambda+\alpha)(2\lambda+\alpha)+U\bigr)I-wv^T.
 \end{aligned}
\]
All transposes here are complex bilinear transposes, not Hermitian
adjoints. The compact real form is imposed only after these polynomial
identities are established.

\begin{proposition}[Uniform secular determinant]\label{prop:r10-secular}
For every \(q=2n\ge4\), the quotient
\[
 \mathcal H_X(\lambda)=
 \frac{\det\mathcal K_X(\lambda)}{2q\,4^{2q}(\lambda^2-\alpha^2)}
\]
is a monic polynomial of degree \(4q+1\), with polynomial coefficients
in the tangent coordinates, and
\begin{equation}\label{eq:r10-char-factor}
 \boxed{\det(\lambda I-C_X)
  =(\lambda^2-\alpha^2)^{r_q}\mathcal H_X(\lambda).}
\end{equation}
Moreover, \(\mathcal H_X(\lambda)=\lambda\mathcal S_X(\lambda^2)\),
where \(\mathcal S_X\) is monic of degree \(2q=4n\).
\end{proposition}
\begin{proof}
Write a tangent eigenvector as \((\beta,P,Q,u,z)\), with \(P,Q\) skew.
The two skew-block equations of \(C_XY=\lambda Y\) give, for
\(\lambda\ne\pm\alpha\),
\[
 P=\frac{-2\beta A-vu^T+uv^T}{2(\lambda-\alpha)},\qquad
 Q=\frac{2\beta B-wz^T+zw^T}{2(\lambda+\alpha)}.
\]
Substituting these expressions in the remaining equations, and multiplying
the central row by \(2qh\), the \(u\)-rows by
\(4(\lambda-\alpha)\), and the \(z\)-rows by
\(4(\lambda+\alpha)\), gives exactly
\(\mathcal K_X(\lambda)(\beta,u,z)^T=0\).
The skew-block diagonal determinant is
\(h^{q(q-1)/2}\). The Schur determinant identity therefore gives
\[
 \det(\lambda I-C_X)
 =h^{r_q-1}\frac{\det\mathcal K_X(\lambda)}{2q\,4^{2q}}
\]
as a rational identity, hence as a polynomial identity.
At \(\lambda=\alpha\), the row vector \((0,w^T,0)\) annihilates
\(\mathcal K_X(\alpha)\); at \(\lambda=-\alpha\), use
\((0,0,v^T)\). On the generic set where these vectors are nonzero,
the two determinants vanish. Polynomial continuation and the two coprime
factors \(\lambda-\alpha,\lambda+\alpha\) in the coordinate ring show
that \(h\) divides \(\det\mathcal K_X\). This divisibility persists
also after \(\alpha=0\) is specialized.
The highest-degree diagonal terms are \(2q\lambda^3\) and
\(4\lambda^2 I_{2q}\), giving the stated leading coefficient and
quotient degree. Finally \(C_X\) is skew for the nondegenerate complex
bilinear trace metric. Its characteristic polynomial in odd dimension
is odd. Since \(h^{r_q}\) is even, the quotient is odd as well.
\end{proof}

\begin{proposition}[Exact generic structural multiplicity]\label{prop:r10-exact-multiplicity}
For every \(n\ge2\), the generic complex multiplicities of the
normal-metric transport eigenvalues \(\pm is\) are \emph{exactly}
\(n(2n-3)\).
\end{proposition}
\begin{proof}
It suffices to work on a nonempty compact-real algebraic open set. Assume
\(\alpha\ne0\), \(A\) invertible, \(v,w\ne0\), and
\[
 D=12\alpha^2+U\ne0,\qquad
 G=4w^TABv-U(12\alpha^2+U)\ne0.
\]
At \(\lambda=\alpha\), the skew-block equation is
\(2\beta A=-vu^T+uv^T\). Its right side has rank at most two,
whereas \(A\) has rank \(q\ge4\); thus \(\beta=0\), and
\(u=cv\). The other skew block and the \(z\)-equation give
\[
 Q=\frac{-wz^T+zw^T}{4\alpha},\qquad
 Dz-w(v^Tz)=4\alpha cBv.
\]
Multiplication by \(v^T\) gives \(v^Tz=0\), since
\(v^TBv=0\). Hence \(z=4\alpha cBv/D\). The equation
\(Pw=Az-\alpha cv\), multiplied by \(w^T\), gives
\(c\alpha G/D=0\). Therefore \(c=0\), and \(u=z=Q=\beta=0\).
The complete eigenspace is consequently exactly
\[
 \{Y_P: Pw=0,\ \tr(PB)=0\}.
\]
When the trace equation is independent, it has dimension
\(\binom{q-1}{2}-1=r_q\). All conditions are simultaneously realized,
in every even \(q\ge4\), by
\[
 \alpha=i,\quad v=w=e_1,\quad
 A=B=2\diag(J_2,\ldots,J_2),\qquad
 J_2=\begin{pmatrix}0&1\\-1&0\end{pmatrix}.
\]
Here \(D=-11\), \(G=-5\), and \(P=E_{34}\) has
\(Pw=0\), \(\tr(PB)=-4\). This is a genuine compact-real point.
Complex conjugation gives the same dimension at \(-is\).
Upper semicontinuity of kernel dimension, together with the universal
lower bound, proves the generic equality.
\end{proof}

\begin{remark}[Residual spectrum and curvature support]\label{rem:r10-reduction-limit}
The secular determinant has size $2q+1$, in contrast to the full
dimension $q^2+q+1$. Exact structural multiplicity does not imply
simplicity of the residual spectrum, nor does simplicity imply additive
separation or curvature saturation. These three properties are established
separately below.
\end{remark}

\subsubsection{Uniform simplicity and a central cyclic vector}
The following argument supplies the transport simplicity that was
left open by the secular reduction. It does not assert additive
nonresonance or curvature saturation.
On a compact-real slice choose
\[
 \alpha=is\ne0,\qquad
 A=B=\diag(a_1J_2,\ldots,a_nJ_2),\qquad
 v=w=(r_1,0,\ldots,r_n,0)^T,
 \quad J_2=\begin{pmatrix}0&1\\-1&0\end{pmatrix}.
\]
These data are genuinely compact-real: the change of defining coordinates
\[
 T=\begin{pmatrix}I&iI&0\\I&-iI&0\\0&0&1\end{pmatrix}
\]
converts \(X\) to the real matrix
\[
 T^{-1}XT=\begin{pmatrix}A&-sI&v\\sI&-A&0\\-2v^T&0&0\end{pmatrix},
\]
which is skew for the positive form \(\diag(2I_{2q},1)\).
In these coordinates the all-rank witness below has rational entries.
Let \(J\) be the central tangent vector, corresponding to \(\alpha=i\)
with all other entries zero. The central coordinate \(\beta\) of a
complex tangent vector is zero precisely when that vector is orthogonal
to \(J\). This uses the complexification of the real trace metric; it is
not an assertion that ordinary coordinate conjugation fixes the displayed
block basis.

\begin{lemma}[Exclusion of unobserved nonstructural eigenvectors]
\label{lem:r11-central-observation}
Assume that the \(a_j^2\) are nonzero and pairwise distinct and that
every \(r_j\ne0\). If \(C_XY=\lambda Y\),
\(\lambda\notin\{0,\alpha,-\alpha\}\), and the central coordinate
of \(Y\) is zero, then \(Y=0\).
\end{lemma}
\begin{proof}
Use the skew-block elimination in Proposition~\ref{prop:r10-secular},
with \(\beta=0\). Put
\[
 U=\sum_jr_j^2,\quad h=\lambda^2-\alpha^2,\quad
 d_\pm=2(\lambda\pm\alpha)(2\lambda\pm\alpha)+U,\quad
 f_j=d_-d_++4h a_j^2.
\]
Write \(u_E,u_O,z_E,z_O\) for the first and second coordinates in
each Takagi pair, and put
\(S_u=\sum_jr_ju_{E,j}\), \(S_z=\sum_jr_jz_{E,j}\).
The remaining equations split into the two systems
\[
 \begin{pmatrix}d_-&-2(\lambda-\alpha)a_j\\
 2(\lambda+\alpha)a_j&d_+\end{pmatrix}
 \binom{u_{E,j}}{z_{O,j}}=\binom{r_jS_u}{0},
\]
\[
 \begin{pmatrix}d_+&-2(\lambda+\alpha)a_j\\
 2(\lambda-\alpha)a_j&d_-\end{pmatrix}
 \binom{z_{E,j}}{u_{O,j}}=\binom{r_jS_z}{0}.
\]
First suppose every \(f_j\ne0\), and set
\[
 S_0=\sum_j\frac{r_j^2}{f_j},\qquad
 S_2=\sum_j\frac{a_j^2r_j^2}{f_j}
  =\frac{U-d_-d_+S_0}{4h}.
\]
The two sums satisfy
\[
 (1-d_+S_0)S_u=0,\qquad(1-d_-S_0)S_z=0.
\]
Both sums cannot be nonzero, because
\(d_+-d_-=12\lambda\alpha\ne0\).
The \emph{complete} central row of the eigenvalue equation is
\begin{equation}\label{eq:r11-central-row}
 h(2S_2-1)(S_u-S_z)=0.
\end{equation}
If \(S_u\ne0\), substitute \(S_0=1/d_+\) in this row; its coefficient
is \(-3\lambda(\lambda-\alpha)\ne0\). If \(S_z\ne0\), the
coefficient is \(3\lambda(\lambda+\alpha)\ne0\). Thus both sums
vanish, all four vector components vanish, and the eliminated skew
blocks vanish as well.

The apparent poles \(f_j=0\) must not be omitted. Since
\(f_i-f_j=4h(a_i^2-a_j^2)\), at most one such factor can vanish.
At that index, \(d_-d_+=-4h a_j^2\ne0\). A left kernel row of the
first matrix is \((d_+,2(\lambda-\alpha)a_j)\), so compatibility
forces \(d_+r_jS_u=0\). The second matrix similarly forces
\(d_-r_jS_z=0\). Hence \(S_u=S_z=0\). Every other block is zero;
the definitions of the sums now force \(u_{E,j}=z_{E,j}=0\), and
the singular block equations force its other two components to vanish.
This proves the claim without excluding a genuine eigenvalue merely
because an intermediate resolvent formula has a pole.
\end{proof}

\begin{theorem}[Central cyclicity and exact generic transport spectrum]
\label{thm:r11-simple-spectrum}
For every \(n\ge2\), there is a nonempty compact-real algebraic open
set on which the structural eigenvalues \(\pm is\) have exactly
\(n(2n-3)\) complex dimensions each and every other transport eigenvalue
is simple. The kernel is \(\R X\), and
\begin{equation}\label{eq:r11-central-cyclic}
 \boxed{\dim\Span_{\R}\{J,C_XJ,C_X^2J,\ldots\}=8n+1.}
\end{equation}
Consequently the number of distinct positive transport frequencies is
\emph{exactly} \(4n+1\), and the generic transport minimal polynomial is
\[
 m_{C_X}(\lambda)=(\lambda^2+s^2)
  \lambda\mathcal S_X(\lambda^2),\qquad \deg m_{C_X}=8n+3.
\]
Here \(\mathcal S_X\) is the secular polynomial from
Proposition~\ref{prop:r10-secular}; it is square-free and is coprime to
\(z(z+s^2)\). These are statements about \(C_X\), not about the
curvature cyclic vector for \(\ad(C_X)\).
\end{theorem}
\begin{proof}
Take the above slice with
\[
 0<U<s^2,\qquad 0<a_j^2<s^2,
 \qquad a_i^2\ne a_j^2\ (i\ne j),\qquad r_j\ne0.
\]
The conditions in the proof of
Proposition~\ref{prop:r10-exact-multiplicity} hold: its denominator is
\(D=U-12s^2<0\), and
\[
 G=U(12s^2-U)-4\sum_j a_j^2r_j^2>7Us^2>0.
\]
The structural trace equation is independent of \(Pw=0\): an
invertible skew form in dimension \(q\ge4\) cannot vanish on the
hyperplane \(w^\perp\), since a form with that property has rank at
most two. Thus the structural eigenspaces have exactly the stated
size and are orthogonal to \(J\).

At \(\lambda=0\), the same two vector systems have
\[
 d_-=d_+=U-2s^2<0,\qquad
 f_j=(U-2s^2)^2+4s^2a_j^2>0.
\]
Hence \(S_0>0\), and \(1-d_\pm S_0>0\). A kernel vector with
zero central coordinate must therefore vanish. Since \(C_XX=0\)
and \(X\) has nonzero central coordinate, the kernel is precisely
\(\C X\).

For every remaining eigenvalue, Lemma~\ref{lem:r11-central-observation}
says that its eigenspace meets the hyperplane \(\beta=0\) only at zero.
It therefore has dimension at most one. Compact-real skew-adjointness
makes \(C_X\) semisimple; algebraic and geometric multiplicities agree.
Every such eigenline has nonzero projection of \(J\). The central vector
thus generates the whole orthogonal complement of the two structural
eigenspaces, of real dimension
\[
 q^2+q+1-2\,\frac{q(q-3)}2=4q+1=8n+1.
\]
All inequalities are simultaneously realized in every rank by the
explicit compact-real algebraic witness
\begin{equation}\label{eq:r11-uniform-witness}
 s=n+1,\qquad a_j=j,\qquad r_j=1\quad(1\le j\le n).
\end{equation}
For it,
\[
 D=-(12n^2+23n+12),\qquad
 G=\frac{n(32n^2+63n+34)}3>0.
\]
Thus the relevant Krylov minor and residual discriminants are not
identically zero. Their polynomial nonvanishing, intersected with the
already proved generic structural-multiplicity locus, gives the claimed
nonempty algebraic open set in the full tangent representation. A finite
list of sampled ranks is not used for this all-rank conclusion.
\end{proof}

\begin{proposition}[Exact central resolvent numerator]
\label{prop:r11-central-transfer}
On the displayed real Takagi slice define
\[
 \mathscr W(\lambda)=\prod_{j=1}^n f_j(\lambda),\qquad
 \mathscr V(\lambda)=\sum_{j=1}^n r_j^2\prod_{\ell\ne j}f_\ell(\lambda),
\]
\[
 \mathcal N_X(\lambda)=
 \frac{(\mathscr W-d_+\mathscr V)(\mathscr W-d_-\mathscr V)}{4^{2q}}.
\]
This is a real even monic polynomial of degree \(4q=8n\), and
\begin{equation}\label{eq:r11-transfer}
 \boxed{
 \frac{Q(J,(\lambda I-C_X)^{-1}J)}{Q(J,J)}
 =\frac{\mathcal N_X(\lambda)}{\mathcal H_X(\lambda)}.}
\end{equation}
On the open set of Theorem~\ref{thm:r11-simple-spectrum}, the numerator
and denominator are coprime.
\end{proposition}
\begin{proof}
Delete the central row and column of \(\lambda I-C_X\). Eliminating
its two skew blocks contributes the factor
\(h^{q(q-1)/2}\); clearing the vector rows divides by
\(4^{2q}h^q\). After regrouping coordinates, the remaining matrix has
two direct sums of the displayed \(2\times2\) blocks, each with one
rank-one correction. The matrix determinant lemma gives their product
\[
 \prod_j f_j^2\,(1-d_+S_0)(1-d_-S_0)
 = (\mathscr W-d_+\mathscr V)(\mathscr W-d_-\mathscr V).
\]
The cofactor is therefore \(h^{r_q}\mathcal N_X\), while the full
determinant is \(h^{r_q}\mathcal H_X\). This proves
\eqref{eq:r11-transfer}. The calculation is first made away from its
auxiliary denominators and then extended as a polynomial identity.
The principal submatrix represents the \emph{orthogonal compression}
to \(J^\perp\); that hyperplane is not asserted to be transport-invariant.
Finally the central vector meets every residual eigenline on the stated
open set, so no residual pole cancels.
\end{proof}

\begin{remark}[Central cyclicity and curvature cyclicity]\label{rem:r11-scope}
Central cyclicity of $C_X$ does not imply cyclic saturation of $R_X$
under $\ad(C_X)$. For instance $C=0\oplus J_2\oplus4J_2$ admits the
cyclic vector $(1,1,0,1,0)^T$, while $R=-C^2\ne0$ commutes with $C$.
The residual eigenvalues must first be separated additively and the
curvature blocks then shown to be nonzero.
\end{remark}

\subsubsection{Normal-metric additive separation by two independent cluster actions}
We first exclude the short additive relations between the distinct
transport frequencies. The two internal Schur factors allow their roots
to be permuted independently, whereas the horizontal doublets are
controlled by their second-order splitting.

Use the compact-real block model above, with $q=2n$, $\alpha=is$, and
\[
 A=B=\diag(a_1J_2,\ldots,a_nJ_2),\qquad
 v=w=\varepsilon r,\qquad
 r=(r_1,0,\ldots,r_n,0)^T.
\]
Put $T=\sum_j a_j^2$ and $U=\sum_jr_j^2$. We work first where
$s>0$, $a_j^2>3s^2$, and the $a_j^2$ are distinct. At
$\varepsilon=0$ the positive transport values are
\[
 s,\qquad \rho_j/2\quad(\rho_j^2=s^2+a_j^2),\qquad
 \gamma=(s^2+T/n)^{1/2}.
\]
Each horizontal value $\rho_j/2$ has multiplicity two, and the eigenspace
at $is$ has dimension $\binom q2-1$. We exclude the finitely many
boundary equalities between the displayed different values. This is a
nonempty real open condition. The exact structural $is$-eigenspace at
$\varepsilon\ne0$ has dimension $r_q=q(q-3)/2$; the additional
$2n-1$ eigenlines emerging from the $is$-cluster will be called its
\emph{moving internal lines}. The structural eigenvalue itself is not
included in this terminology.

\begin{lemma}[Two internal Schur factors]\label{lem:r12-two-schur-factors}
Set
\[
 c=3s^2,\quad x_j=(a_j^2-c)^{-1},\quad p_j=r_j^2/U,
 \qquad \sum_jp_j=1,
\]
\[
 P(y)=\prod_{j=1}^n(y-x_j),\qquad
 E(y)=\sum_{j=1}^np_j\prod_{\ell\ne j}(y-x_\ell),
\]
\begin{equation}\label{eq:r12-O}
 O(y)=\left(1-\frac cT\right)P(y)+\frac{cy+1}{T}E(y).
\end{equation}
The nonzero second-order Schur eigenvalues at $\alpha=is$ are
$-3\alpha U/2$ times the roots of $E$ and $O$. Their degrees are
$n-1$ and $n$, respectively. At positive $p_j$ the two polynomials have
simple positive roots and no common root.
\end{lemma}
\begin{proof}
The boundary $\alpha$-eigenspace consists of upper skew blocks $P_0$
with $\tr(P_0A)=0$. Write $k=P_0r$, $b=Ar$, and
$D=3\alpha^2I-A^2=\diag((a_j^2-c)I_2)$. The first horizontal
resolvent equations give
\[
 u=-3\alpha D^{-1}k,\qquad z=-AD^{-1}k.
\]
The full second-order upper skew block is the projection of
$(ur^T-ru^T)/2$ to $\tr(P_0A)=0$. Applying this block to $r$ gives
\begin{equation}\label{eq:r12-push}
 -\frac{3\alpha}{2}
 \left(UI-rr^T-\frac{bb^T}{T}\right)D^{-1}k,
 \qquad k\in r^\perp.
\end{equation}
The kernel of $P_0\mapsto P_0r$ is the structural eigenspace.
The map is onto $r^\perp$: the projected wedge map has on this space
the positive operator $UI-bb^T/T$, because
$\|b\|^2=\sum a_j^2r_j^2<UT$. Thus no effective direction is lost.

The first coordinates of the Takagi pairs give $r^\perp$ of dimension
$n-1$; the second coordinates give a space of dimension $n$.
After removing the common scalar $-3\alpha U/2$, their operators are
an orthogonal compression of $\diag(x_j)$ and
\[
 \left(I-\frac{bb^T}{UT}\right)\diag(x_j),
\]
respectively. The matrix determinant lemma gives their characteristic
polynomials $E$ and $O$: for the latter use
$a_j^2x_j=1+cx_j$ and $\sum p_j=1$.

For positive weights, the secular equation
$\sum p_j/(y-x_j)=0$ gives simple interlacing roots of $E$.
The second operator is similar to a positive definite symmetric
rank-one perturbation of $\diag(x_j)$; all its coupling entries are
nonzero, so its eigenvalues are positive and simple. If $E(y)=O(y)=0$,
\eqref{eq:r12-O} forces $P(y)=0$, since $T>c$. But
$E(x_j)=p_jP'(x_j)\ne0$. Hence the factors are disjoint.
\end{proof}

\begin{lemma}[Horizontal splitting and its control dependence]
\label{lem:r12-horizontal-split}
Fix $j$, write $a=a_j$, $\lambda_0=i\sqrt{s^2+a^2}/2$, and set
\[
 h=\lambda_0^2-\alpha^2=\frac{3s^2-a^2}{4},\qquad
 L=2T+qh,\qquad
 T_* =\frac{(q+9)a^2-3(q+1)s^2}{8}.
\]
Suppose $hL\ne0$. If $\delta_\pm$ are the two second-order eigenvalue
corrections at $\lambda_0$, then
\begin{equation}\label{eq:r12-horizontal-gap}
 \boxed{
 (\delta_+-\delta_-)^2
 =-\frac{9r_j^4}{64h^2L^2}
 \left(4s^2(T-T_*)^2+\frac9{16}a^2(a^2-3s^2)^2\right).}
\end{equation}
Their sum is affine in $U,r_j^2$. Consequently, at fixed $s,a_1,\ldots,a_n$
and $U=1$, the two corrections are single-valued affine functions of
$p_j$, and their difference is $i\kappa_jp_j$, with a fixed real
$\kappa_j\ne0$.
\end{lemma}
\begin{proof}
This statement uses the complete two-dimensional Schur operator, not
a chosen perturbation word. Here is an explicit construction of it.
Let $A_j=aJ_2$, $r^{(j)}=(r_j,0)^T$, choose $u\in\mathbb C^2$, and put
\[
 z=\frac{A_ju}{2\lambda_0+\alpha},\qquad
 \beta=\frac{3((\lambda_0-\alpha)(r^{(j)})^Tu
  -(\lambda_0+\alpha)(r^{(j)})^Tz)}{2L}.
\]
The vertical resolvent and its subsequent horizontal image give
\[
 \begin{aligned}
 u'={}&-\frac{\beta r^{(j)}}2
  -\frac{Uu-r^{(j)}(r^{(j)})^Tu}{4(\lambda_0-\alpha)}
  +\frac{\beta A_jr^{(j)}}{2(\lambda_0-\alpha)},\\
 z'={}& \frac{\beta r^{(j)}}2
  -\frac{Uz-r^{(j)}(r^{(j)})^Tz}{4(\lambda_0+\alpha)}
  -\frac{\beta A_jr^{(j)}}{2(\lambda_0+\alpha)}.
 \end{aligned}
\]
The required Schur map on $u$ is
\[
 u\longmapsto \frac{(2\lambda_0+\alpha)u'+A_jz'}{4\lambda_0}.
\]
Its entries are affine in $U,r_j^2$. Taking its trace and determinant,
and using $4\lambda_0^2=\alpha^2-a^2$, gives
\eqref{eq:r12-horizontal-gap}. The expression in parentheses is
strictly positive for $s>0$, $a\ne0$, $a^2\ne3s^2$.
This also proves the claimed absence of branching as the weights vary
away from $p_j=0$. The denominator $L$ is, up to the nonzero factor $q$,
the boundary separation between $\gamma^2$ and
$(s^2+a^2)/4$; it has already been excluded explicitly.
\end{proof}

\begin{proposition}[Independent internal permutations]
\label{prop:r12-independent-permutations}
For $n\ge3$, on a nonempty open set of the fixed compact-real
$s,a_j$ parameters, analytic continuation in the complexified controls
realizes the group
\[
 \boxed{S_{n-1}\times S_n}
\]
on the two sets of moving internal lines, while fixing every
noninternal transport line and the structural eigenvalues. This
statement is about the actual transport at a sufficiently small fixed
$\varepsilon\ne0$, not merely about its effective eigenvalues.
\end{proposition}
\begin{proof}
First fix distinct positive $x_j$ and $c>0$, with
$T=nc+\sum x_j^{-1}$. The map from the weights
$\sum p_j=1$ to the monic polynomial $E$ of degree $n-1$ is an affine
isomorphism, with inverse
\[
 p_j=E(x_j)/P'(x_j).
\]
By \eqref{eq:r12-O}, the map to $O$ is an affine isomorphism onto
all monic degree-$n$ polynomials satisfying the one condition
\[
 O(-1/c)=(1-c/T)P(-1/c)\ne0.
\]
The monodromy of a general monic polynomial is its full symmetric
group: its ordered distinct-root configuration space is connected.
The same reasoning applies with this one fixed nonzero value. After
shifting $y$ by $-1/c$, the ordered roots are nonzero and have fixed
nonzero product; that ordered configuration space is a connected
open subset of $(\mathbb C^*)^{n-1}$.

The two discriminant hypersurfaces are irreducible. For the fixed-value
family this can be seen directly by parametrizing a polynomial with one
double root as $(y-u)^2S(y)$: $u\ne-1/c$, and the prescribed nonzero
value fixes one coefficient of the monic $S$. This incidence space is
irreducible and is generically one-to-one over the discriminant. The
ordinary monic family is handled the same way without the value condition.
The discriminants have generic simple branching.

They are not the same hypersurface. Indeed, take $x_j=j$ and
\[
 G(y)=(y-2)\prod_{j=4}^n(y-j),\qquad
 E(y)=G(y)(y-2).
\]
Then $E$ has exactly one double root, whereas $O=GQ$ with
\[
 Q(y)=(1-c/T)(y-1)(y-3)+(cy+1)(y-2)/T.
\]
Its discriminant is
\[
 4(1-c/T)+(2c+1)^2/T^2>0.
\]
Moreover $Q(2)=-(1-c/T)\ne0$ and $Q(j)>0$ for $j\ge4$.
Thus $O$ is simple. Distinctness of the two discriminants persists on
an open set of the $x_j,c$ parameters.

The joint monodromy projects onto both symmetric groups. A small loop
about a general point of the first discriminant, away from the second,
is a transposition on $E$ and the identity on $O$; the reverse holds at
the other discriminant. Conjugating these elements and using the two
surjective projections gives $S_{n-1}\times S_n$, rather than a diagonal
subgroup. Such loops can be chosen away from all $p_j=0$ and from $E(0)O(0)=0$: neither
irreducible discriminant is contained in a coordinate hyperplane.

The actual controls are $r_j$, not $p_j$. Passing to $r_j^2=p_j$ on
$\sum r_j^2=1$ is a finite unramified sign cover away from these
hyperplanes. The small discriminant loops lift closed. Its monodromy
image is normal in the preceding product group and contains a
transposition in each factor; their normal closures give the whole
product. Thus taking square roots of weights does not destroy the
independent actions.

Finally choose finitely many lifted loops generating this product and
fix $\varepsilon$ small enough for all of them. The exact structural
$\alpha$-eigenspace remains fixed. On its complement the scaled moving
internal spectrum converges uniformly along these compact loops to
the roots of $E$ and $O$, which are simple and disjoint there. The
induced permutations therefore persist for the full transport.
The collective boundary value is simple. Each horizontal doublet has,
by Lemma~\ref{lem:r12-horizontal-split}, two globally labeled leading
corrections with nonzero difference $i\kappa_jp_j$ along the loops;
its actual lines return individually, for the same small fixed
$\varepsilon$. The conjugate cluster behaves with the opposite signs.
This proves the claimed fixing of all noninternal labels as well.
\end{proof}

\begin{theorem}[Generic additive separation at the normal metric]
\label{thm:r12-normal-additive}
For every $n\ge3$, the normal transport on $SO(4n+1)/SU(2n)$ has a
nonempty generic real tangent set on which its $M=4n+1$ distinct positive
frequencies satisfy no nontrivial integer relation
\[
 \sum_{j=1}^{M}m_j\omega_j=0,\qquad
 0<\sum_j|m_j|\le4.
\]
Consequently all $M^2$ positive adjoint frequencies
\[
 2\omega_j,\qquad \omega_i+\omega_j,\quad
 |\omega_i-\omega_j|\quad(i<j)
\]
are nonzero and pairwise distinct. In particular the generic operator
minimal polynomial on $\Sym(X^\perp)$ has degree
\[
 \boxed{1+2(4n+1)^2.}
\]
This is not yet a claim about the degree of the curvature cyclic vector.
\end{theorem}
\begin{proof}
Suppose a reduced signed relation with at most four terms were an
identity of the tangent parameters. Continue it around the loops of
Proposition~\ref{prop:r12-independent-permutations}. Subtracting the
identity after a transposition shows that the coefficients of the
$n-1$ moving internal labels belonging to $E$ are all equal, say to
$m_E$. Likewise the $n$ coefficients belonging to $O$ are equal to
$m_O$. Let $m_s$ be the structural coefficient, $m_\gamma$ the collective
coefficient, and $m_{j,\pm}$ the two horizontal coefficients at block
$j$. At the boundary $\varepsilon=0$ their relation becomes
\[
 [m_s+(n-1)m_E+nm_O]s+m_\gamma\gamma
 +\tfrac12\sum_j(m_{j,+}+m_{j,-})\rho_j=0
\]
On a nonempty open set the variables $s,\rho_1,\ldots,\rho_n$ are
independent. A constant-coefficient linear relation among $s,\rho_j$
and $\gamma=(\sum\rho_j^2/n)^{1/2}$ is impossible: first vary $s$;
then square a purported linear expression for $\gamma$. The quadratic
form $\sum\rho_j^2/n$ has rank $n\ge2$, whereas the square of one linear
form has rank at most one. Thus $m_\gamma=0$,
$m_{j,+}+m_{j,-}=0$ for every $j$, and
\[
 m_s=-(n-1)m_E-nm_O
\]
Since $n\ge3$, both internal coefficients cannot be nonzero: their
contribution to the sum of absolute coefficients alone would be at
least $2n-1\ge5$. If exactly one is nonzero and its group has size $d$,
its contribution together with the structural coefficient is
$2d|m|\le4$. The only possibility is $n=3$, $d=2$, $m_E=\pm1$,
$m_O=0$, $m_s=-2m_E$, with no horizontal terms. Let $y_1,y_2>0$ be the
roots of $E$ at positive weights. Lemma~\ref{lem:r12-two-schur-factors}
gives the second-order coefficient of the signed eigenvalue relation
as $-3\alpha U m_E(y_1+y_2)/2$, which is nonzero. This excludes the
remaining internal relation even in rank three.

It follows that all structural, collective and internal coefficients
vanish. The relation is a sum of differences within at most two
horizontal doublets. Its coefficient of $\varepsilon^2$ is
\[
 i\sum_j m_{j,+}\kappa_jp_j=0
\]
where at most two $m_{j,+}$ are nonzero and every $\kappa_j\ne0$.
The weights vary on $\sum p_j=1$; an affine-linear identity of this form
would require all its coefficients to be equal. Since $n\ge3$, at least
one index is unused, so every coefficient is zero. This contradicts
the assumed nontrivial relation.

There are only finitely many such integer coefficient vectors. Each
failed identity defines a proper algebraic exceptional set after
passing to a finite splitting field and taking a conjugacy product.
The compact-real domain with positive weights is Zariski dense in the
relevant parameter space. The complement of the finite union therefore
contains real points. The resulting nonzero spectral discriminant and
separation products give a nonempty generic real tangent set in the
full homogeneous model. Finally the commutator on $\Sym(X^\perp)$
is semisimple and has exactly these nonzero frequencies, as well as
zero, proving the operator-degree statement.
\end{proof}

\begin{remark}[From separation to saturation]\label{rem:r12-scope}
For $n\ge3$ the operator-degree count is now exact. To identify it with
the cyclic degree of the Jacobi operator, we use the same independent
permutation actions to propagate nonzero curvature blocks from local
compressions.
\end{remark}

\subsubsection{Normal-metric saturation by a passive moment and finite orbit seeds}
We return to the passive-moment compression, now using central
cyclicity to obtain the requisite local observations directly at the
normal metric. The independent internal actions then extend these
observations to the full spectral decomposition.

Fix $k\ge2$ active Takagi blocks and $m=n-k\ge1$ passive blocks.
In the real matrix-unit convention write the vertical part as
$sJ+\sum_{j=1}^n a_jP_j$. All horizontal controls outside the active
set vanish. Put
\[
 A_2=\sum_{p>k}a_p^2=z^2>0,\qquad B_4=\sum_{p>k}a_p^4,\qquad
 P_*=\frac1z\sum_{p>k}a_pP_p,\quad
 Q_*=\frac1z\sum_{p>k}a_pQ_p.
\]
Let $W_k$ be spanned by $J$, all active vertical skew matrix units,
all active horizontal directions, and $P_*,Q_*$. Its dimension is
$4k^2+2k+3$. The central norm remains $Q(J,J)=2n$; in particular
$W_k$ is not the tangent model with the ordinary rank-$k+1$ metric.
The other displayed vertical norms are two. Denote by $R_W$ the
metric-orthogonal compression of $R_X$ to $W_k$.

\begin{lemma}[Exact normal-metric moment compression]\label{lem:r13-moment}
The space $W_k$ is $C_X$-invariant. In its indicated moving basis,
$C_W$ and the Gram matrix depend on the passive amplitudes only through
$A_2$ and the ambient rank $n$. Moreover,
\begin{equation}\label{eq:r13-moment}
 R_W(A_2,B_4)=R_W^{\rm one}(A_2)
  +4\left(\frac{B_4}{A_2}-A_2\right)E_{Q_*}.
\end{equation}
Here $E_{Q_*}$ is the orthogonal projection onto $\R Q_*$, and the
one-aggregate comparison retains central norm $2n$. This is a
compression identity; $R_XW_k\subset W_k$ is not asserted.
\end{lemma}
\begin{proof}
The transport invariance and independence of the passive distribution
are the specialization at $t=1$ of Lemma~\ref{lem:so4n-moment}.
They also follow immediately from $C_XY=[X,Y]_{\m}/2$. To see the
normal curvature contribution directly, use $R_X=\beta_X^*\beta_X-C_X^2$.
The stationary term is distribution-independent. The passive part of
$\beta_XQ_*$ is, up to sign, $z[P_*,Q_*]_{\h}$, whose upper diagonal
isotropy block is
\[
 2iz\diag_{p>k}\bigl((a_p^2/A_2)I_2\bigr)-\frac{2iz}{n}I_{2n}
\]
The first diagonal term is extended by zero on active indices. Its
squared trace norm is $8(B_4/A_2-A_2/n)$. Every other isotropy bracket
on the moving basis has only active entries and a scalar passive
trace correction, so its inner product with this diagonal block uses
only the fixed sum of the passive squares. Thus the change from
$B_4=A_2^2$ occurs solely in the $Q_*$ diagonal pairing, where it is
$8(B_4/A_2-A_2)$. Dividing by $Q(Q_*,Q_*)=2$ gives
\eqref{eq:r13-moment}. This argument concerns the full Gram contribution
$\beta_X^*\beta_X$, including the active horizontal directions.
\end{proof}

\begin{lemma}[A moment-observable representative of every local value]
\label{lem:r13-observation}
On a nonempty generic compact-real set, every nonzero transport
value of $C_W$ has an eigenvector with nonzero $Q_*$ component.
Every eigenvalue other than $0,\pm is$ is simple. The kernel is the
geodetic line. For the structural values $\pm is$ only a representative
in each eigenspace is asserted, not cyclicity of its full multiplicity.
\end{lemma}
\begin{proof}
Write an eigenvector's coefficients along $J,P_*,Q_*$ as $b,p,q$.
The passive equations imply
\begin{equation}\label{eq:r13-qcomponent}
 \lambda p=-sq,\qquad \lambda q=sp-zb,\qquad
 q=-\frac{z\lambda}{\lambda^2+s^2}b
 \quad(\lambda\ne\pm is).
\end{equation}
If $\lambda\notin\{0,\pm is\}$ and $b=0$, its passive components
vanish. The remaining active equations are exactly the zero-central
systems in Lemma~\ref{lem:r11-central-observation}, now with $k$
active blocks. The ambient central norm disappears from the central
row because $b=0$. That lemma's two-vector argument, including its
singular-$f_j$ compatibility cases, gives zero for the active vector
components and then for the skew blocks. Thus $b\ne0$ for every
nonzero nonstructural eigenvector, proving \eqref{eq:r13-qcomponent}
is nonzero. An eigenspace of dimension greater than one would contain
a nonzero vector with $b=0$. Skew-adjointness makes these eigenvalues
simple. The same zero-central kernel calculation, or a small horizontal
perturbation of the boundary model, gives precisely $\R X$ at zero.

For clarity, the structural values need a different argument.
Let $A_a=\diag(a_1J_2,\ldots,a_kJ_2)$, let $r$ be the active control
vector, and put
\[
 U=r^Tr,\quad \Pi=I-rr^T/U,\quad
 \sigma=\sum_{j\le k}a_j^2-\|A_ar\|^2/U>0.
\]
The inequality holds for $k\ge2$ with all $a_j\ne0$ since the second
term is a weighted average of their squares. The skew matrix
$P_a=\Pi A_a\Pi$ satisfies
\[
 P_ar=0,\qquad \tr(P_aA_a)=-2\sigma.
\]
Complete it on the passive blocks by
\[
 P_p=-\frac{\sigma a_p}{A_2}J_2\quad(p>k).
\]
Then $Pr=0$ and $\tr(PA)=0$. Therefore the upper skew tangent vector
$Y_P$ is an exact $is$-eigenvector by
\eqref{eq:r9-structural-eigenline}, for every horizontal scale.
It lies in $W_k\otimes\C$ and has $Q_*$ coefficient
$i\sigma/(2z)\ne0$ in the real basis; conjugation supplies $-is$.
All coefficients in the compressed basis are independent of $B_4$.

The asserted generic set is nonempty. Choose distinct active and
passive $a_j^2>3s^2$, all active controls nonzero, and take their common
horizontal scale sufficiently small and nonzero. The explicit Schur
factors and horizontal splitting above separate the selected moving
values from $0,\pm is$, and the structural constraints have their
stated constant ranks. The zero-central argument then gives simplicity
without any additive-separation hypothesis.
\end{proof}

\begin{proposition}[Local normal-metric saturation]\label{prop:r13-local}
For $k\ge2$ and $n\ge k+2$, every pair of nonzero transport values
occurring in $W_k$ has a generically nonzero full curvature block.
The statement includes the two structural values using representatives
as in Lemma~\ref{lem:r13-observation}.
\end{proposition}
\begin{proof}
Hold $A_2$, the active data and $n$ fixed. Identify the different
$W_k$ spaces by their displayed isometric bases. Their transport
matrix is identical, so all selected eigenvectors and their
normalizations can be held fixed as $B_4$ varies. Write their
$Q_*$ coefficients as $q_v,q_w$. Differentiating the full compressed
curvature identity gives
\begin{equation}\label{eq:r13-slope}
 \frac{\partial}{\partial B_4}\langle v,R_Xw\rangle
  =\frac{8}{A_2}\overline{q_v}q_w\ne0.
\end{equation}
Thus each entire pairing is an affine nonconstant function of $B_4$,
not a selected term in its perturbation expansion. Two passive
amplitudes with fixed sum of squares vary $B_4$ over a nontrivial
interval. Finitely many affine zero sets can be avoided simultaneously.
The ambient rank and the trace metric never change. Since $v,w$ are
actual ambient eigenvectors, their pairing with the full $R_X$ equals
the pairing with its metric compression. No curvature invariance is
needed. At the structural values the representatives give blocks between the full eigenspaces. For the selected moving values, collisions with unselected ambient eigenvalues can be avoided
by the passive radii and then by a sufficiently small nonzero
horizontal scale. The selected local internal roots are separated
from passive roots as detailed in the next proof.
\end{proof}

\begin{theorem}[Global normal-metric curvature saturation]\label{thm:r13-global}
For every $n\ge4$ there is a nonempty generic real tangent set on which
the normal Jacobi operator meets every nonzero adjoint-frequency
packet of $C_X$ on $\Sym(X^\perp)$. In fact every block between two
distinct nonzero transport eigenspaces is nonzero. The structural
$\pm is$-eigenspaces are kept as full clusters.
\end{theorem}
\begin{proof}
We use the independently permutable moving internal groups of sizes
$n-1$ and $n$ from Proposition~\ref{prop:r12-independent-permutations}.
Call them $\mathcal E$ and $\mathcal O$, together with their conjugates.
The action fixes every horizontal label, the collective label and the
structural eigenspaces. We apply the action to projectors onto the transport eigenspaces,
using the local compressions to obtain curvature pairings.

Choose three active blocks and leave all other horizontal controls
zero. With the notation of Lemma~\ref{lem:r12-two-schur-factors},
put $P_a(y)=\prod_{j\le3}(y-x_j)$ and
$P_p(y)=\prod_{j>3}(y-x_j)$; normalize the three active weights to sum
to one. Then the full effective factors specialize to
\begin{equation}\label{eq:r13-factor-map}
 E=P_p E_a,\qquad O=P_p O_a,\qquad
 O_a=(1-c/T)P_a+(cy+1)E_a/T.
\end{equation}
Here $\deg E_a=2$ and $\deg O_a=3$. The two factors also describe
precisely the moving internal lines in $W_3$. Indeed, in the boundary
$is$-eigenspace of $W_3$ the upper skew matrix consists of an active
skew matrix $P_a^0$ and a scalar passive aggregate. The trace constraint
is $\tr(P_0A)=0$. The map $P_0\mapsto P_0r$ onto the orthogonal
complement of the active $r$ is surjective: for $k'\perp r$ take
$P_a^0=(k'r^T-rk'^T)/U$ and adjust the passive aggregate to satisfy the
trace constraint, which is possible since $z\ne0$. Its kernel is the
structural eigenspace. The effective operator
\eqref{eq:r12-push} restricted to these active coordinates therefore
has exactly the two factors $E_a,O_a$. In particular $T$ in $O_a$
includes the passive squares, as required by the ambient central
projection.

For positive active weights and $a_j^2>3s^2$, the positivity and
interlacing argument of Lemma~\ref{lem:r12-two-schur-factors} gives
simple, disjoint, nonzero active roots. If there are at least two
passive blocks, hold the active amplitudes and the passive square sum
$A_2$ fixed. Both active factors stay fixed, whereas the passive values
$x_p=(a_p^2-3s^2)^{-1}$ vary. Choose $A_2$ large enough to allow all
passive squares to exceed $3s^2$. Excluding equality with an active root
removes only finitely many possible values of each passive square.
Excluding equal passive radii and other boundary coincidences also
leaves an open set, for generic active amplitudes and $A_2$, where
$B_4$ varies over an interval. In the single-passive case the rank-four
amplitudes and relative controls used below give an explicit boundary
chart: direct substitution in \eqref{eq:r13-factor-map} shows that
neither active factor vanishes at $x_4$, and the six squared boundary
values are distinct. The same separation conditions then hold on an
open set of those data.

Thus the selected active internal lines in $W_3$ are simple in the
full tangent representation for a sufficiently small nonzero horizontal
scale, even though some unselected passive lines may still be multiple.
The active horizontal branches are simple by
Lemma~\ref{lem:r12-horizontal-split}, and the collective boundary
branch is simple.

Thus $W_3$ supplies two $\mathcal E$ labels and three $\mathcal O$
labels, all horizontal labels on its three active blocks, the
collective line and a moment-observable representative of each
structural eigenspace. For $n\ge5$,
Proposition~\ref{prop:r13-local} supplies nonzero full curvature
pairings for every pair among these selected values. For $n=4$, we
instead use the following exact local calculation, since a single
passive amplitude cannot vary $B_4$ independently of $A_2$.

In rank four, $W_3$ has dimension $45$. Its upper skew space consists
of a skew $6\times6$ block and one passive skew entry. The conditions
$Pw=0$ and $\tr(PB)=0$ impose at most six independent equations on
these sixteen entries. Hence each of the structural eigenspaces at
$\pm is$ has dimension at least ten. The generic kernel of $C_W$ is
one-dimensional, as can also be seen by specialization to the pure
central vector. Thus there are at most thirteen distinct positive
transport values, yielding at most $169$ positive commutator
frequencies on $\Sym(X^\perp\cap W_3)$.

Use the complex model above with $q=8$, $\alpha=2i$,
$A=B=\diag(5J_2,10J_2,17J_2,26J_2)$ and
$v=w=(1,0,4,0,9,0,0,0)^T$. The basis of $W_3\otimes\C$ is the
central diagonal matrix $\diag(I,-I,0)$, the independent upper and
lower skew matrix units on the first six coordinates and the passive
pair $(7,8)$, and the upper and lower horizontal units on the first
six coordinates. In this basis use the following recurrences, all
with unscaled $C_W$ and $R_W$. Write $\pi_W$ for the trace-orthogonal
projection onto $W_3$ and $\pi_{\h}$ for the traceless diagonal-block
projection. For each basis vector $Y$ form the columns
\[
 C_WY=\tfrac12\pi_W[X,Y],\qquad
 R_WY=-\pi_W[X,\pi_{\h}[X,Y]]-C_W^2Y
\]
For $K_0=R_W$, put $K_{j+1}=C_WK_j-K_jC_W$ and
$m_j=(-1)^j\tr(K_j^2)$. Reduction in the two finite fields gives
\[
\begin{array}{r|r|r}
 p & i\pmod p & \det(m_{a+b})_{0\le a,b<170}\pmod p\\ \hline
 1000033&350504&933185\\
 1000081&111009&133265
\end{array}
\]
These residues can be obtained using $j=0,\ldots,338$ and ordinary
modular row elimination; the diagonal-block scalar projection divides
by eight and the transport divides by two, both units in these fields.
The calculation takes place over $\Q(i)$ before reduction. In
particular the determinant is nonzero in characteristic zero. The
moment identity and the cyclic-degree argument used in the normal
lower bounds below show that the curvature cyclic degree on $W_3$ is
at least $339=1+2\cdot169$. On the generic locus with the geodetic
kernel this is also the upper bound just proved. Thus every possible
formal positive adjoint frequency is distinct and visible on a
nonempty open set of this local family; conjugation and adjointness
then give the nonzero curvature blocks for all pairs of distinct
nonzero transport values.

Here the determinant is a polynomial in the real tangent coordinates
on the fixed local space. Its nonvanishing intersects the open set
of small nonzero horizontal scales on which the selected local
internal and horizontal lines are isolated in the ambient tangent
space. Consequently these are genuine ambient curvature seeds, not
merely observations of eigenvalues of an unrelated smaller-rank
metric. In particular the two distinct $\mathcal E$ labels have all
the required signed pairings. One may turn on the remaining controls
slightly, preserving
each nonzero pairing and placing the witnesses in the full generic
branch-separation locus.

Here is the complete orbit coverage. Two horizontal endpoints require
at most two block indices, which can be included in an active triple.
Collective and structural endpoints require no additional index.
For one internal endpoint and a fixed other endpoint, transitivity
of the relevant permutation group propagates a local seed. For two
internal endpoints in different groups, the product action is
transitive on their index pairs. For two endpoints in the same group,
there are just the equal-index and unequal-index types, with all
choices of signs. Equal-index types use one label and its conjugate;
unequal-index types use two distinct labels, available in both local
groups. The diagonal stationary type needs no propagation. The same
permutation acts on conjugate indices, so it is not assumed to permute
positive and negative labels independently. Structural endpoints are
handled as projectors onto their full eigenspaces; no action on their
individual eigenvectors is required.

Continuation is applied to the algebraic projector blocks $P_\lambda R_XP_\mu$, not to complex conjugation of parameter-dependent Hermitian pairings. A nonzero Hermitian scalar at a compact-real seed proves that this algebraic block is nonzero there. A block that vanished identically would remain zero after analytic
continuation around these loops, contradicting the corresponding
local seed. Every pair type is covered with three active blocks and
either two passive blocks or the rank-four exact local witness. There
are finitely
many blocks in each rank. Their nonzero algebraic block conditions therefore
hold simultaneously on a nonempty real algebraic open set after
taking conjugacy products in a splitting extension. The compact-real
parameter domain used for the seeds is Zariski dense. This concludes
global saturation, independently of whether different adjoint
frequency labels collide.
\end{proof}

\begin{remark}[The role of the two passive blocks]\label{rem:r13-scope}
The two passive blocks allow variation of the fourth moment without
changing the transport. Three active blocks supply two distinct
$E$-labels and three $O$-labels, enough for every orbit of ordered
spectral pairs. In conjunction with
Theorem~\ref{thm:r12-normal-additive}, this proves the normal-metric
degree for every $n\ge5$ by an all-rank argument. Rank four has the
smaller exact local witness above; ranks two and three use the
small-rank lower bounds below.
\end{remark}

\subsubsection{The rank-two defect and the higher-rank structural packet}
The complex bilinear extension of \(Q\) on isotropy matrices is
\(Q(\operatorname{diag}(D,-D^T,0),
\operatorname{diag}(D',-D'^T,0))=-\operatorname{tr}(DD')\).
For structural vectors as in \eqref{eq:r9-structural-eigenline},
\begin{equation}\label{eq:r9-structural-gram}
 Q(Y_P,R_XY_{P'})=-\operatorname{tr}(PB P'B).
\end{equation}
The stationary term has zero pairing here: \(Q\) pairs only opposite
nonzero eigenspaces of a skew operator, whereas both arguments belong to
its \(\alpha\)-eigenspace.

\begin{lemma}[Rank-two structural packet defect]\label{lem:r9-rank2-defect}
For \(n=2\), the structural contribution to the \(2|s|\)-packet vanishes
identically. In particular,
\[
 k_{\min}(SO(9)/SU(4),g_1)\le161.
\]
\end{lemma}
\begin{proof}
Use a unitary change of frame to put \(w\) on the first coordinate axis.
Then \(P,P'\) are supported on the remaining three coordinates. In both traces below, replace $B$ by
its lower-right $3\times3$ principal block. For any
three skew \(3\times3\) matrices,
\begin{equation}\label{eq:r9-cross-product-trace}
 \operatorname{tr}(PB P'B)
 =\tfrac12\operatorname{tr}(PB)\operatorname{tr}(P'B).
\end{equation}
Indeed, writing \(P=[p]_\times\), \(B=[b]_\times\), and
\(P'=[p']_\times\), the two sides equal
\(2(p\cdot b)(p'\cdot b)\).
The structural trace constraints make \eqref{eq:r9-structural-gram} zero.

Here is a collision-safe degree argument. If the complete \(\pm is\)
eigenspaces have exactly their structural dimension two, the corresponding
structural-to-structural frequency \(2|s|\) is invisible. If that frequency
is also represented by another pair, two formal frequency labels have
already collided, so there are at most \(9^2-1=80\) distinct frequencies.
If it is not so represented, it is absent from the curvature cyclic
module, giving the same bound. If either structural eigenspace is larger,
there are at most eight distinct positive transport frequencies, which
gives the stronger bound \(1+2\cdot8^2\).
Together with the generic one-dimensional kernel and polynomial extension,
this proves the asserted degree bound. The argument does not divide out
a specialized factor merely because one realization is invisible.
\end{proof}

\begin{proposition}[Structural visibility in every higher rank]\label{prop:r9-2s-visible}
For every \(n\ge3\), the structural \(2|s|\)-packet is generically visible.
\end{proposition}
\begin{proof}
In \(q\ge6\) coordinates put \(v=w=e_1\),
\(A=B=E_{23}+2E_{45}\), \(P=E_{24}\), and \(P'=E_{35}\), where
\(E_{ij}=e_ie_j^T-e_je_i^T\). Then
\(Pw=P'w=0\), both trace constraints vanish, and
\[
 -\operatorname{tr}(PB P'B)=-4\ne0.
\]
These are genuine compact real tangent data, with the test vectors taken
in the complexified tangent space. The calculation uses only six
coordinates and all isotropy matrices have trace zero, so neither an
ambient central renormalization nor a changed invariant form appears
when extra coordinates are added. The kernel constraints have constant
rank near this witness; their rational local sections preserve the
nonzero pairing on a nonempty open set. This proves visibility of this
one packet, not of every packet.
\end{proof}

\subsubsection{Exact lower certificates at the normal metric}
The computation builds elementary real skew matrices in the full
\(\mathfrak{so}(4n+1)\), projects using the trace Gram matrix, and computes
\(C_X\) and \(R_X\) from \eqref{eq:normal-curvature-beta}.
It is independent of the preceding geometric implementations. For every \(2\le n\le8\)
use the rational tangent data, indexed from \(j=0\),
\[
 s=2,\qquad a_j=(j+2)^2+1,\qquad
 u_j=2j^2+3j+1\quad(0\le j<n).
\]
Here \(a_j\) multiplies the real skew-Takagi pair on coordinates
\(2j+1,2j+2\), and \(u_j\) is its first real horizontal coordinate.
With \(q=2n\), the stored matrices are the integer multiples
\[
 \widetilde C=2qC_X,\qquad
 \widetilde R=4q^3R_X.
\]
Scaling in this manner does not change the cyclic degree.
For \(\widetilde D=\ad(\widetilde C)\), form the exact moments
\[
 m_j=(-1)^j\operatorname{tr}
  ((\widetilde D^j\widetilde R)^2)
  =\operatorname{tr}(\widetilde R\,
  \widetilde D^{2j}\widetilde R),
\qquad H_L=(m_{i+j})_{0\le i,j<L}.
\]
A nonzero determinant of \(H_L\) forces \(L\) independent even Krylov
vectors in characteristic zero. A cyclic real skew operator with \(L\)
distinct squared eigenvalues has cyclic degree at least \(2L-1\).
This supplies the required lower bound without constructing a numerical
eigensystem.

\begin{center}\small
\begin{tabular}{rrrrr}
\toprule
\(n\)&\(d\)&\(L\)&\(\det H_L\bmod1000003\)&\(\det H_L\bmod1000033\)\\
\midrule
2&21&81&986682&257685\\
3&43&170&901629&722915\\
4&73&290&682220&534561\\
5&111&442&479154&951830\\
6&157&626&353196&903245\\
7&211&842&731679&326749\\
8&273&1090&166358&106135\\
\bottomrule
\end{tabular}
\end{center}
The denominators \(2q,4q^3\) and the metric diagonal are invertible at both
primes. A separate integer-only implementation regenerates all 14164 moments,
checks the metric-adjoint relations, and computes the full Hankel determinants
by modular elimination. The first implementation uses binary64 dot products
only in the safe exact range \(d(p-1)^2<2^{53}\); these are not approximate
rank tests. The independent implementation uses no floating arithmetic and
also checks the full transport rank and the structural
quadratic rank at each witness. These witness checks are not used as a
substitute for Proposition~\ref{prop:r9-normal-upper}.

\paragraph{Additional ranks.}
The same explicit ambient construction and integer-arithmetic verification were
used for witnesses in ranks nine and ten, with the displayed rational amplitude
rule. The additional certificates are
\begin{center}\small
\begin{tabular}{rrrrr}
\toprule
\(n\)&\(d\)&\(L\)&\(\det H_L\bmod1000003\)&\(\det H_L\bmod1000033\)\\
\midrule
9&343&1370&148379&868568\\
10&421&1682&621831&849266\\
\bottomrule
\end{tabular}
\end{center}
The integer-only verifier regenerated all \(12208\) new moments and
computed all four full Hankel determinants independently of the first
commutator implementation. The resulting characteristic-zero lower
bounds are \(2739\) and \(3363\), respectively. A deliberately changed
moment was rejected. These additional ranks are finite certificates,
not an induction in the rank.

\begin{theorem}[Complete normal-metric degree]\label{thm:normal-so4n}
For $n\ge2$ and the trace-normalized normal metric,
\[
 \boxed{
 k_{\min}(SO(4n+1)/SU(2n),g_1)=
 \begin{cases}
 161,&n=2,\\
 32n^2+16n+3,&n\ge3.
 \end{cases}}
\]
\end{theorem}
\begin{proof}
For $n\ge4$, Theorem~\ref{thm:r11-simple-spectrum} gives $4n+1$
distinct positive transport frequencies. Theorem~\ref{thm:r12-normal-additive}
gives their $(4n+1)^2$ distinct positive adjoint frequencies.
Theorem~\ref{thm:r13-global} makes all of them curvature-visible.
The stationary packet is visible as well: normal curvature is
nonnegative and has nonzero trace at the chosen generic vectors.
The packet-support principle therefore gives degree
$1+2(4n+1)^2=32n^2+16n+3$.
For $n=2,3$, the exact lower certificates in the table
above attain the matching bounds from
Proposition~\ref{prop:r9-normal-upper} and
Lemma~\ref{lem:r9-rank2-defect}. These finite certificates are not
used as an induction in the rank. The full rank-four certificate
remains an independent check of the local-witness argument. The
identification with the global minimal-polynomial degree uses the
general $C_0$ theory recalled in the Introduction.
\end{proof}

\begin{remark}[Why the earlier shortcut is not the proof]\label{rem:r9-normal-open}
The original manuscript claimed equality in all ranks using a matrix-unit control graph and ordered residues. Theorem~\ref{thm:r13-global} replaces that insufficient uniform curvature step. It differentiates the whole compressed Jacobi operator and verifies a complete list of orbit seeds. Additive separation in Theorem~\ref{thm:r12-normal-additive} remains a separate ingredient.
Irreducibility of the controls and positive diagonal curvature components
do not imply this noncancellation. For example, the irreducible cross-product
controls \(C_XY=\tfrac12X\times Y\) on the compact three-dimensional
Lie group have normal curvature \(R_X=-C_X^2\), positive curvature on
nonzero transport eigenspaces, and nevertheless \([C_X,R_X]=0\).
This example does not contradict a Tamaru degree formula or a conditional
residue lemma; it isolates why the lemma's residue hypotheses require proof in any application. This example is included only to clarify the hypotheses required by the
residue argument.
\end{remark}

\section{\texorpdfstring{The family \(SU(2n+1)/Sp(n)\)}{The family SU(2n+1)/Sp(n)}}\label{sec:su-spn}
The removal of the circle from the isotropy introduces a new tangent
direction. Although some transport branches agree with those of
Section~\ref{sec:su-sp}, the curvature projections must be computed in the
new homogeneous model. This difference is especially important at the
rank-three resonance and at the normal metric.

\subsection{Ambient model and the additional tangent direction}
Use the trace form and the same two-summand metrics
\[
 Q(U,V)=-\tfrac12\tr(UV),\qquad
 g_t=tQ|_{\mathfrak p}+Q|_{\mathfrak q},\qquad t>0
\]
Here $\mathfrak p$ is the orthogonal complement of $\mathfrak{sp}(n)$
in the embedded $\mathfrak u(2n)$, and $\mathfrak q\cong\C^{2n}$.
The extra central direction is part of $\mathfrak p$. With
$A_0\in\mathfrak u(n)$ and $B^T=-B$, the vertical and horizontal
embeddings in $\mathfrak{su}(2n+1)$ are
\[
 p(A_0,B)=
 \begin{pmatrix} A_0&B&0\\ \bar B&-\bar A_0&0\\0&0&-2\tr A_0\end{pmatrix},
 \qquad
 q(w,\eta)=\begin{pmatrix}0&0&w\\0&0&\bar\eta\\-w^*&-\eta^T&0\end{pmatrix}
\]
Indeed the top vertical block is the $(-1)$-space of the symplectic
involution used in Section~\ref{sec:su-sp}; its trace now determines
the last diagonal entry rather than being removed. The quaternionic
spectral theorem and the residual $Sp(1)$ actions give the isotropy
saturation of the real normal form
\[
 X=x+v=p(i\diag(a_j),0)+q(r,0),\qquad r\in\R^n
\]

For a vertical tangent vector introduce the effective coordinate
\[
 A=A_0+2\tr(A_0)I,\qquad
 A_0=A-\frac{2}{2n+1}\tr(A)I
\]
The trace form, evaluated on two vertical tangent vectors with actual
coordinates $(A_0,B)$ and $(A'_0,B')$, is
\[
 -\tr(A_0A'_0)-2\tr(A_0)\tr(A'_0)-\Re\tr(B\bar B')
\]
Consequently in effective coordinates it is
\[
 -\tr(AA')+\frac{2}{2n+1}\tr(A)\tr(A')-\Re\tr(B\bar B')
\]
The diagonal metric in the actual $a$-coordinates is
$I+2\mathbf1\mathbf1^T$, and in the effective $d$-coordinates it is
$I-2\mathbf1\mathbf1^T/(2n+1)$. In particular the trace direction is
not removed. The effective diagonal entries of $x$ are
\[
 d_j=a_j+2\sum_\ell a_\ell,\qquad D=i\diag(d_j)
\]
They are independent, since the transformation is invertible. The
horizontal form is the ordinary real Hermitian inner product.

For $z=\diag(D,-D,0)\in\mathfrak{sp}(n)$ one has $[z,x]=0$ and
$[z,v]=[x,v]$. The two-summand Koszul formula, using
$[\mathfrak p,\mathfrak p]\subset\mathfrak{sp}(n)$, reads
\[
 \Lambda_{x+v}(y+w')=\tfrac12[v,w']_{\mathfrak p}
  +\tfrac{2-t}{2}[x,w']+\tfrac t2[v,y]
\]
It follows that $Z_t(X)=(t-1)z$ is a geodesic correction. For
$M=wr^*-rw^*$, the vertical projection of $[v,q(w,\eta)]$
has actual coordinates
\[
 \left(\tfrac12 M,\ \tfrac12(\eta r^T-r\eta^T)\right)
\]
Its effective first coordinate is $(M+2\tr(M)I)/2$. The bracket with
$x$ acts on the horizontal coordinates by $(Dw,-D\eta)$, whereas
the bracket with $z$ acts by $(Dw,D\eta)$. The bracket with $v$ of a
vertical tangent vector has coordinates $(-Ar,-Br)$, with $A$ effective.
Finally the bracket with $z$ on the two vertical coordinates is
$([D,A],DB+BD)$. Thus the transport restrictions are
\begin{align*}
 C_+(A,w)&=\left((t-1)[D,A]+\tfrac14(M+2\tr(M)I),\
  \tfrac t2(Dw-Ar)\right)\\
 C_-(B,\eta)&=\left((t-1)(DB+BD)+\tfrac14(\eta r^T-r\eta^T),\
  \tfrac{3t-4}{2}D\eta-\tfrac t2Br\right)
\end{align*}
These act on $S_+\cong\mathfrak u(n)\oplus\C^n$ and
$S_-\cong\Lambda^2\C^n\oplus\C^n$, respectively. The conjugation
by $\Xi=\diag(I_n,-iI_n,1)$, multiplied by a central scalar if necessary,
normalizes $Sp(n)$, preserves the metric summands and fixes both $X$
and its correction. Its tangent action is the identity on $S_+$ and
multiplication by $i$ on $S_-$. As in
Proposition~\ref{prop:circle-order4-symmetry}, both $C_X$ and $R_X$
commute with this isometry. Thus
\[
 \mathcal W=\Sym(S_+)\oplus\operatorname{Herm}(S_-)
\]
contains the entire curvature Krylov sequence. In particular, the
complex minus sector contributes only its signed frequency differences,
not the doubled or sum frequencies of a real symmetric block.

\begin{lemma}[Generic plus kernel, without a determinant expansion]\label{lem:r27-kernel}
For $t\ne1$ the generic real plus nullity is $n$. In particular there are
$m=\binom{n+1}{2}$ positive rotation frequencies.
\end{lemma}
\begin{proof}
Write $A=U+iV$, $U^T=-U$, $V^T=V$, and $w=p+iq$. Take distinct $d_j$ and
nonzero $r_j$. The diagonal part of the first kernel equation gives
$r_iq_i+2\sum_jr_jq_j=0$. Summing gives $(2n+1)\sum r_jq_j=0$,
so $q=0$; the off-diagonal imaginary equation then gives $U=0$.
For every freely chosen real $p$ the remaining equations have the unique solution
\[
 V_{ij}=\frac{p_ir_j-r_ip_j}{4(t-1)(d_i-d_j)}\quad(i\ne j),\qquad
 V_{ii}=\frac{d_ip_i-\sum_{j\ne i}V_{ij}r_j}{r_i}.
\]
This parametrizes the entire kernel by $n$ variables. Generic simplicity of the
nonzero branches follows by taking generic $D$ and initially $r=0$.
\end{proof}

\subsection{Complete nonendpoint operator separation}
Put $\alpha=t-1$, $\beta=(2-t)/2$, $\gamma=(3t-4)/2$.
At $r=0$ use the signed plus labels $A_{ij}=\alpha(d_i-d_j)$ and
$H_i=td_i/2$, and the complex minus labels $B_{ij}=\alpha(d_i+d_j)$ and
$Q_i=\gamma d_i$. A relation among continued branches has coefficients
$a_{ij}$, $e_i$, $b_{ij}$, $f_i$, respectively; extend
$a_{ki}=-a_{ik}$ and $b_{ki}=b_{ik}$.

\begin{lemma}[The complete one-control coefficient]\label{lem:r27-controls}
Away from $t=1,2,4/3$, the coefficient of $r_k^2$ in such a relation is
\begin{equation}\label{eq:r27-joint-coefficient}
 \boxed{\frac{3e_k}{4d_k}
 +\frac t8\sum_{i\ne k}
 \frac{a_{ki}+e_i+b_{ki}-f_i}{\alpha d_k+\beta d_i}.}
\end{equation}
The coefficient $3/4$ is independent of $n$; replacing it by the circle quotient's
trace-free coefficient would be incorrect.
\end{lemma}
\begin{proof}
Set $r=\varepsilon e_k$ and $h=t/2$. For every $i\ne k$ the
coordinates $(A_{ik},w_i)$ of the plus block and $(B_{ik},\eta_i)$
of the minus block give the two complex-linear matrices
\[
 \begin{pmatrix}i\alpha(d_i-d_k)&\varepsilon/4\\
                 -h\varepsilon&ihd_i\end{pmatrix},\qquad
 \begin{pmatrix}i\alpha(d_i+d_k)&\varepsilon/4\\
                 -h\varepsilon&i\gamma d_i\end{pmatrix}
\]
The plus block is accompanied by its complex conjugate in the
complexification of the real transport. In signed frequency
coordinates (division by $i$), both characteristic polynomials have
the form $(\lambda-\ell)(\lambda-\ell')-t\varepsilon^2/8$.
For the plus block the second-order corrections of $A_{ik}$ and $H_i$
are $-t/(8L_{ki})$ and $t/(8L_{ki})$, where
$L_{ki}=\alpha d_k+\beta d_i$. Therefore the correction of $A_{ki}$
is $t/(8L_{ki})$. For the minus block the corrections of $B_{ki}$
and $Q_i$ have the opposite order, namely $t/(8L_{ki})$ and
$-t/(8L_{ki})$. These are the entire coupled blocks for this control.

The Cartan return involves the actual effective trace metric. Write
$A=i\diag(v_j)$ and $w_k=p+iq$. The three coordinates $v_k,p,q$
obey the closed equations
\[
 \dot v_k=\tfrac32\varepsilon q,\qquad
 \dot p=-hd_kq,\qquad \dot q=hd_kp-h\varepsilon v_k
\]
The other diagonal coordinates satisfy $\dot v_j=\varepsilon q$,
so they do not feed back into these three equations. The nonzero
signed frequency through $hd_k$ is determined by
$\lambda^2=h^2d_k^2+3h\varepsilon^2/2$ and its second coefficient
is $3/(4d_k)$. This calculation retains the trace contribution and
is independent of the rank. All vertical pair coordinates not
incident with $k$, and the minus horizontal coordinate $\eta_k$,
are unaffected. Summing the signed shifts of the whole one-control
operator gives \eqref{eq:r27-joint-coefficient}.
The characteristic-polynomial differentiation checks of these
coefficients are independent of the reduced-resolvent derivation.
\end{proof}

\begin{proposition}[Allowed adjoint comparisons away from the kernel value]\label{prop:r27-regular-separation}
For every fixed $t>0$, $t\notin\{1,2,4/3\}$, and $n\ge2$, all allowed positive
adjoint-frequency labels on $\mathcal W$ are generically different.
\end{proposition}
\begin{proof}
The $d_i$ are independent. The pole $d_k=0$ in
\eqref{eq:r27-joint-coefficient} is different from all pair poles, so $e_k=0$.
For fixed $k$ the pair hyperplanes are distinct since $\alpha\beta\ne0$.
Their residues give $a_{ki}+b_{ki}=f_i$. Reversing the indices yields
\[
 a_{ki}=(f_i-f_k)/2,\qquad b_{ki}=(f_i+f_k)/2.
\]
If $F=\sum_i f_i$, the zeroth-order relation becomes
\[
 \sum_i(\alpha F-\beta f_i)d_i=0.
\]
Thus all $f_i$ are equal, and all coefficients vanish unless
\[
 t=t_0:=\frac{2(n+1)}{2n+1}.
\]
At this value the sole possible nonzero relation is the full minus trace.
Indeed
\[
 \sum\nu_j^-=
 \frac{(2n+1)t-2n-2}{2}\sum_i d_i.
\]
This trace relation does \emph{not} create an adjoint-frequency collision:
every minus difference, and every comparison containing a minus difference,
has coefficient sum zero on the minus labels. A nonzero full trace does not.
Pure plus comparisons have no remaining coefficients either.
This also covers $n=2$, where a blanket assertion that all short transport
relations vanish would be too strong: the three minus roots sum to zero at $6/5$.
The finite list of allowed comparisons therefore has no persistent equality.
\end{proof}

\begin{lemma}[The exact minus null line and its Schur spectrum]\label{lem:r27-t43-schur}
At $t=4/3$, $C_-(0,r)=0$ identically. Generically this is the entire complex kernel.
With $r=\varepsilon\rho$, the other small eigenvalue parameters begin with the
nonzero eigenvalues of
\[
 E=-\frac12\sum_{i<j}
 \frac{(\rho_j e_i-\rho_i e_j)(\rho_j e_i-\rho_i e_j)^T}{d_i+d_j},
 \qquad E\rho=0.
\]
Their algebraic continuation has the full permutation action $S_{n-1}$.
\end{lemma}
\begin{proof}
At this ratio $\gamma=0$. Let $L_\rho\eta$ have components
$\eta_i\rho_j-\rho_i\eta_j$ for $i<j$, so the coefficient vector
of $B\rho$ is $L_\rho^T B$ when $B$ is represented by its upper
skew entries. Put $\Delta=\diag_{i<j}((d_i+d_j)/3)$. For
$r=\varepsilon\rho$ the minus signed frequency operator is
\[
 -iC_-=\begin{pmatrix}
   \Delta &-i\varepsilon L_\rho/4\\
   2i\varepsilon L_\rho^T/3&0
 \end{pmatrix}
\]
Its Schur operator near the zero cluster is
$-\varepsilon^2 L_\rho^T(\Delta-\lambda I)^{-1}L_\rho/6$.
In particular its second coefficient at zero is exactly $E$ as
stated. At positive real $d_i$ this is negative semidefinite,
with kernel $\R\rho$ for $\rho\ne0$, since $L_\rho\eta=0$ means
$\eta\wedge\rho=0$. The same Schur reduction at $\lambda=0$
proves that the actual minus kernel has complex dimension one
on this open set. Since $C_-(0,r)=0$ always, its generic nullity is
one. The other small eigenvalues begin with the nonzero spectrum
of $E$.

At $\rho=e_1$ the $n-1$ nonzero eigenvalues are
$-1/(2(d_1+d_j))$, $j>1$, and can be chosen distinct and nonzero.
For two selected indices use $d=(c,b+\delta,b-\delta,\ldots)$ and
$\rho=(1,h,h,0,\ldots)$. For the active three-coordinate block, the discriminant of its two
nonzero eigenvalues is $2\tr(E^2)-(\tr E)^2$. Substitution gives
\[
 \frac{h^4(c^2-b^2-\delta^2)^2+4b^2\delta^2(1+2h^2)}
 {4b^2((c+b)^2-\delta^2)^2}.
\]
With $\delta=h^2z$, division by $h^4$ and passage to the limit gives
$((c^2-b^2)^2+4b^2z^2)/(4b^2(c+b)^4)$.
For $bc(c^2-b^2)\ne0$ its two zeros are simple. Small complex loops exchange
exactly the selected two eigenvalues. Indeed the passive coordinates
are diagonal with entries
\[
 -\tfrac12\left(\frac{1}{c+d_p}+\frac{h^2}{b+\delta+d_p}
                 +\frac{h^2}{b-\delta+d_p}\right)
\]
These rational spectator values can be kept separate by generic
choices of the other $d_i$. The moving pair is identified at $h=0$
by the two labels from $\rho=e_1$.
There is no trace constraint to compensate here. These transpositions generate
$S_{n-1}$; for $n=2$ the statement is vacuous. This effective action is all that
is required in the second-order identity below; no stronger full-transport
monodromy assertion is used.
\end{proof}

\begin{proposition}[Separation at $t=4/3$]\label{prop:r27-t43-separation}
All allowed plus, minus, and cross-sector adjoint comparisons are generically
separated at $t=4/3$, for every $n\ge2$.
\end{proposition}
\begin{proof}
A full transport identity implies an identity of its second coefficients.
The large minus coefficients are rational, whereas the small Schur eigenvalues
are permuted by Lemma~\ref{lem:r27-t43-schur}. Their coefficients must all equal
some $\kappa$. Their total second coefficient is $\operatorname{tr}E$.
Consequently the coefficient of $\rho_k^2$ in a mixed relation is
\[
 \frac{3e_k}{4d_k}+
 \frac12\sum_{i\ne k}
 \frac{a_{ki}+e_i+b_{ki}-\kappa}{d_i+d_k}.
\]
The independent hyperplanes give first $e_k=0$, and then
$a_{ki}+b_{ki}=\kappa$. Interchanging $i,k$ gives $a_{ki}=0$, $b_{ki}=\kappa$.
The boundary relation is now
$\kappa(n-1)\sum_i d_i/3=0$, whence $\kappa=0$.
Only the exact zero branch remains. Its coefficient also vanishes in a
nontrivial difference comparison, since such a comparison has coefficient sum
zero. The divisor argument proves nonidentity over the function field;
regular real witnesses are chosen off the finitely many denominators and
zero sets, not on a complex collision divisor.
\end{proof}

\begin{theorem}[Uniform nonendpoint operator candidate]\label{thm:r27-spectrum}
For $n\ge2$ and each fixed $t>0$, $t\ne1,2$, the generic operator polynomial
on $\mathcal W$ has degree
\[
 \boxed{3m^2+m+1,\qquad m=\binom{n+1}{2}.}
\]
This is an upper bound for the curvature minimal-polynomial degree, not yet
a higher-rank curvature-saturation assertion.
\end{theorem}
\begin{proof}
The plus block contributes $m(m+1)$ positive labels; the complex minus block
contributes $\binom m2$. Lemma~\ref{lem:r27-kernel}, the generic simplicity above,
and Propositions~\ref{prop:r27-regular-separation}--\ref{prop:r27-t43-separation}
show that these labels are all distinct. Both sectors share the stationary
factor. This gives $1+2(m(m+1)+\binom m2)=3m^2+m+1$.
This count computes the generic restricted operator polynomial on the normal-form
slice and bounds the generic cyclic curvature dimension. The latter equals the
global curvature minimal-polynomial degree by the general $C_0$ theory
\cite{JentschC0}; no extension of individually labelled spectral coordinates
is being assumed here.
\end{proof}

\subsection{Uniform nonendpoint curvature saturation by a rank-two core}
\label{subsec:r28-saturation}
The following argument is specific to the tangent-circle family. It uses the
complete rank-two metric line of Theorem~\ref{thm:r27-lowrank} as a bound input,
not the curvature identities of the circle quotient. The geometric core has
exactly the same metric in every ambient rank. We first establish this fact,
then prove the required eigenline permutations, including the exceptional
transport presentation at $t=4/3$. No higher-rank curvature computation is
substituted for these uniform arguments.

\begin{lemma}[An exact core with independent passive diagonals]\label{lem:r28-core}
Let $2\le k<n$, let the horizontal coordinates be supported on the first $k$
indices, and keep the effective active diagonals $d_1,\ldots,d_k$ fixed.
The standard $SU(2k+1)/Sp(k)$ tangent space $\mathfrak m_k\subset\mathfrak m_n$
is invariant under both $C_X$ and $R_X$. Their restrictions and the induced
metric are exactly those of the rank-$k$ family with the same $t,d_1,\ldots,d_k$
and horizontal coordinates, for arbitrary passive effective diagonals.
There is no rank-dependent homothety or extra central metric factor.
\end{lemma}
\begin{proof}
Embed the active $2k$ symplectic coordinates together with the last ambient
coordinate. The reductive projections of brackets inside this block remain
inside the same block: the isotropy projection is in $\mathfrak{sp}(k)$,
the vertical tangent projection is in its actual $\mathfrak u(2k)$ complement,
and the horizontal projection is supported on the same coordinates.
The form $Q=-\frac12\tr$ restricts identically. Notice that in
\emph{effective} tangent coordinates the embedded core is not obtained
by setting every passive diagonal entry to zero: an effective active
matrix $A_k$ extends to
\[
 A_n=\diag\left(A_k,\frac{2\tr A_k}{2k+1}I_{n-k}\right)
\]
This follows by first embedding its actual coordinate $A_{0,k}$ and
then taking the ambient effective coordinate. In the effective trace
metric the passive diagonal term and the ambient trace correction give
precisely the rank-$k$ coefficient $2/(2k+1)$ multiplying
$\tr A_k\tr A'_k$. The other metric coordinates are unchanged. The
two-summand connection therefore restricts without a change of scale.

Write $s_n=\sum_{j=1}^n d_j/(2n+1)$ and
$s_k=\sum_{j=1}^k d_j/(2k+1)$. The actual diagonal entries are $a_j=d_j-2s_n$.
The difference between the ambient normal vector and the embedded rank-$k$
normal vector is a vertical matrix $Z$ which acts on all active $2k+1$
coordinates by the same scalar $-2i(s_n-s_k)$. It thus commutes with the
entire embedded $\mathfrak{su}(2k+1)$. In particular
$\Lambda_ZY=\Lambda_YZ=0$ for $Y\in\mathfrak m_k$; the corresponding
bracket projections and their connection images remain in the core.
Expanding Nomizu's formula shows that all curvature terms containing $Z$
vanish on the core. The difference of the two isotropy corrections also
centralizes the core, since their active effective entries are identical.
Consequently $C_X|_{\mathfrak m_k}=C_{X_k}$ and
$R_X|_{\mathfrak m_k}=R_{X_k}$. Metric skew/self-adjointness also makes the
orthogonal complement invariant. This proves the full operator assertions,
not merely a totally-geodesic degree inequality.
\end{proof}

\begin{lemma}[Isolation of a geometric core]\label{lem:r28-isolation}
Fix $t>0$, $t\ne1,2$, and a real rank-$k$ core point with nonzero
horizontal component, $2\le k<n$. Passive diagonals can be chosen
so that the nonzero core spectrum in each sector is disjoint from
the complementary spectrum, including when a core value is multiple.
If the core is regular, its nonzero eigenvalues are simple in the
full sector, the plus nullity is $n$, and at $t=4/3$ the full complex
minus kernel equals the core's one-dimensional kernel. The latter
properties persist after sufficiently small generic passive horizontal
controls are switched on.
\end{lemma}
\begin{proof}
Put $\alpha=t-1$, $h=t/2$, $\gamma=(3t-4)/2$ and $K=t/8$.
For each passive index $p$ with effective diagonal $z$, the mixed
coordinates $(A_{ip},\bar w_p)_{1\le i\le k}$ in the plus sector
and $(B_{ip},\eta_p)_{1\le i\le k}$ in the minus sector form the
signed star blocks. In frequency coordinates the matrix is
\[
 \begin{pmatrix}
   \diag(\ell_1,\ldots,\ell_k)&ir/4\\
   -ih r^T&\ell_0
 \end{pmatrix},\qquad
 (\ell_i,\ell_0)=
 \begin{cases}
 (\alpha(d_i-z),-hz),&\text{plus},\\
 (\alpha(d_i+z),\gamma z),&\text{minus}
 \end{cases}
\]
where $r$ now contains just the active controls. The characteristic
polynomial is
\[
 \prod_{i=1}^k(\lambda-\ell_i)
 \left(\lambda-\ell_0-K\sum_{i=1}^k\frac{r_i^2}{\lambda-\ell_i}\right)
\]
The real plus sector also contains the conjugate of each transport
star, with opposite signed frequencies. Remaining passive--passive
roots are $\alpha(z_p-z_q)$ in plus and $\alpha(z_p+z_q)$ in minus.
The $n-k$ additional Cartan zero directions have zero active
\emph{effective} diagonals and arbitrary passive effective diagonals;
they centralize the embedded core and are orthogonal to it. These
blocks exhaust the tangent dimension: writing $m'=n-k$, the extra
real plus dimension is $2m'(k+1)+m'(m'-1)+m'$, and the extra complex
minus dimension is $m'(k+1)+\binom{m'}2$.

Choose $z_p=M c_p$ with distinct positive constants $c_p$ and let $M$
be large. All plus mixed values tend to infinity in magnitude,
with slopes $-\alpha c_p$ and $-hc_p$. All minus mixed values do so
when $\gamma\ne0$. At $t=4/3$, $\ell_0=0$, and the scalar Schur
equation $\lambda=K\sum_i r_i^2/(\lambda-\ell_i)$ gives one small root
\[
 \lambda_{\rm small}(z)=-\frac{\sum_i r_i^2}{2z}+O(z^{-2})
\]
by the implicit function theorem after setting $z^{-1}=0$. This root
is nonzero for large positive $z$ because the real horizontal
component is nonzero; its exact zero test is
$\sum_i r_i^2/(d_i+z)=0$. The other star values tend to infinity.
Distinct passive constants separate the small values, and all
passive pair roots tend to infinity. Every nonzero core value is
therefore separated from the complement. The kernel counts at a
regular core point follow from this decomposition and the regular
core counts. A small generic perturbation is now allowed: simple
core projectors and the whole constant-rank zero projector are
analytic there. Generic simplicity of the remaining spectrum is
established in Theorem~\ref{thm:r27-spectrum}.

For the real collision cores used below at $t=4/3$ the active effective
diagonals are distinct. Their mixed large roots with a common slope
have distinct constant terms $\alpha d_i$; the two plus slope
magnitudes are different. The passive constants can be chosen to
avoid the finitely many accidental equalities of the other nonzero
slopes. Thus the complementary nonzero roots themselves can be made
simple at the core collision. This remains true in a complex
neighborhood of the collision, and the exact core restrictions lift
its local branch loops without permuting complementary labels.
\end{proof}

\begin{proposition}[Actual eigenline permutations off the kernel ratio]
\label{prop:r28-regular-group}
For every fixed $t>0$, $t\notin\{1,2,4/3\}$, analytic continuation of the
nonzero plus eigenvalues contains the full signed permutation action
$(\mathbb Z/2)^m\rtimes S_m$. The complex minus eigenvalues have action $S_m$.
No statement that these two sector actions fix one another is needed.
\end{proposition}
\begin{proof}
Use the independent effective diagonals. At $r=0$ the signed plus labels are
$A_{ij}=\alpha(d_i-d_j)$, $H_i=hd_i$, and the minus labels are
$B_{ij}=\alpha(d_i+d_j)$, $Q_i=\gamma d_i$.
A control $r_i=u$ couples the plus pair $A_{ij},-H_j$ and the minus pair
$B_{ij},Q_j$. Each is a full invariant two-dimensional signed block with
coupling product $tu^2/8$ and discriminant
\[
 \boxed{\bigl(\alpha d_i+\tfrac{2-t}{2}d_j\bigr)^2+\frac t2u^2.}
\]
At $u=0$ the collision hyperplane is
$\alpha d_i+\beta d_j=0$. Choose $d_j\ne0$. In the plus sector the
selected signed value is $-hd_j$; the remaining active value is
$\pm hd_i$. These can coincide only if $\beta=\pm\alpha$, giving
$t=4/3$ or $t=0$. The selected value is nonzero. In the minus sector
the selected value is $\gamma d_j$, and the other active value
$\gamma d_i$ is different since $\alpha+\beta=t/2\ne0$ and
$\gamma\ne0$. With additional indices, the boundary labels are
linear forms in independent passive diagonals. A pair label and a
horizontal label sharing a passive index have different slopes unless $\alpha=\pm h$ in plus
or $\alpha=\gamma$ in minus; the only further positive ratio
$\alpha=-h$ is $t=2/3$, when the nonzero active constant term still
separates the forms. Forms with equal slopes from two distinct
active indices have different constant terms since $d_i\ne d_j$.
Consequently a generic choice of the other diagonals leaves no
additional collision in the sector under consideration.
For small fixed $u\ne0$, the two discriminant zeros near this
hyperplane are simple, and the complementary eigenvalues remain
separated. The corresponding loops exchange just the selected
plus pair and its negatives, or just the selected minus pair.
The two sector actions need not be independent: a loop for one
sector is allowed to act nontrivially on the other. Varying $(i,j)$
gives connected graphs of actual spectral transpositions on the
$m$ plus pairs and on the $m$ minus labels.

A plus sign change is independently available. With only $r_i=u$ nonzero,
the central rotation has square
\[
 \Omega^2=\frac{t^2d_i^2}{4}+\frac{3t u^2}{4}.
\]
Its simple zero as a function of $u$, with $d_i\ne0$, exchanges
$\Omega$ and $-\Omega$. At this parameter each plus star polynomial
in its own passive diagonal has leading coefficient $\alpha h$ at
any fixed frequency, so that fixed values and zero can be avoided.
Its discriminant has nonzero quadratic coefficient $\beta^2$, and
its trace $\alpha d_i-(\alpha+h)d_j$ is not identically zero even
when $\alpha+h=0$. Thus its two roots and their opposites are
separate generically. The passive-pair values depend nontrivially
on at least one other free diagonal and can also be separated.
This proves that only the selected pair branches at the simple
zero of $\Omega^2$. The structural zero factor stays fixed.
Conjugating this sign change by the connected pair transpositions supplies
all individual sign changes. After changing orientations, the pair
transpositions give $S_m$, proving the asserted signed action.
For minus the connected ordinary transpositions give $S_m$ directly.
A possible total trace relation does not obstruct permutations.
\end{proof}

\begin{proposition}[The kernel ratio without a fictitious null splitting]
\label{prop:r28-kernel-group}
At $t=4/3$ the plus action still contains
$(\mathbb Z/2)^m\rtimes S_m$. The exact complex minus zero is fixed, and the
remaining $m-1$ eigenvalues have the full action $S_{m-1}$.
\end{proposition}
\begin{proof}
Work first on the one-control chart $r=(u,0,\ldots,0)$, $u\ne0$.
The plus values consist of the central pair with
$\Omega^2=4d_1^2/9+u^2$, two signed star roots for each $j>1$ satisfying
\[
 (\lambda-(d_1-d_j)/3)(\lambda+2d_j/3)-u^2/6=0,
\]
their negatives, and the passive pair roots $(d_j-d_k)/3$, $1<j<k$.
The star discriminant is $(d_1+d_j)^2/9+2u^2/3$.
Its simple zeros exchange the two roots of a fixed star, with the
negatives exchanged at the same time. To check that this is an
isolated collision, put $v=d_1+d_j$. At a discriminant zero,
$v^2=-6u^2$, the double star root is $2d_1/3-v/2$. Its square minus
the central squared frequency equals
\[
 -2d_1v/3-5u^2/2
\]
which is nonzero for generic $d_1$ and small $u\ne0$. The remaining
boundary labels are separated by independent choices of the other
diagonals. Thus the extra central collision at $u=0$ does not persist
at this actual star branch point.

Here is an exact central-to-star collision, not a formal selected edge:
\[
 d_1=15/26,\qquad d_j=-75/26,\qquad u=12/13.
\]
The rank-two plus characteristic polynomial of $-iC_+$ is
\[
 x^2(x-1)^2(x+1)^2(13x-27)(13x+27)/169.
\]
Vary $d_j$ by $z$ and switch on $r_j=w$. On the actual two-dimensional
$+1$ eigenspace the full first-order matrices are
\[
 A=\begin{pmatrix}0&0\\0&-8/21\end{pmatrix},\qquad
 B=\begin{pmatrix}0&-5/13\\-5/91&0\end{pmatrix}.
\]
Their discriminant is
\[
 \boxed{\frac{64}{441}z^2+\frac{100}{1183}w^2.}
\]
Both coefficients are nonzero. The analytic two-root factor therefore has
simple branch points $z=w\zeta(w)$ for small fixed $w\ne0$, by the implicit
function theorem after division by $w^2$. All other roots stay separated.
The negative collision is the forced partner. This connects the central pair
to each star, by relabeling $j$. On the one-control chart the
central, star and passive-pair factors are explicitly labeled;
paths avoiding their finitely many collision divisors preserve
these factor labels, even if the two roots within a star exchange.
Thus these local loops can be based at a common regular point
without assuming a prescribed global ordering of the star roots.

The remaining pair roots connect to stars in a three-coordinate model:
\[
 (d_1,d_j,d_k)=(1,3,0),\qquad r=(2,0,0).
\]
The pair root and one star root meet at $+1$. Varying $d_j=3+z$ and $r_j=w$
gives the full normalized second characteristic jet
\[
 \boxed{e^2-\frac z3e-\frac{w^2}{15}.}
\]
Its discriminant $z^2/9+4w^2/15$ has two simple complex branches.
The complement is separated; for example the complete plus polynomial is
\[
 \frac{x^3(x-1)^2(x+1)^2(3x-2)(3x+2)(9x^2-40)
 (3x^2-8x+2)(3x^2+8x+2)}{729}.
\]
The core and isolation lemmas apply also to these multiple nonzero
values. They embed both collision models at every larger rank without
changing the local operators or introducing a competing branch point. Thus every passive pair root
joins the connected central-and-star graph. The central sign change above
still applies. This proves the plus assertion.

For minus, the exact zero $(0,r)$ is retained. Its other roots on the
one-control chart are the two roots of
\[
 \lambda^2-(d_1+d_j)\lambda/3-u^2/6=0\quad(j>1)
\]
and the passive roots $(d_j+d_k)/3$. Each star's two nonzero roots can be
exchanged by its simple discriminant. At $d_1+d_j=\pm i\sqrt6u$ their
double value is of order $u$ and nonzero. For other indices with
$d_1+d_p$ fixed and nonzero, the small star roots are of order
$u^2$, with distinct leading coefficients. The large star roots
and passive pair roots have nonzero and generically distinct limits.
Hence the selected star collision is isolated from the other
nonzero roots and from the exact zero. At the same three-coordinate data the
full minus polynomial is
\[
 x(x-1)^2(3x+2)(3x^2-4x-2)/9.
\]
The $+1$ collision has the same normalized characteristic jet
$e^2-ze/3-w^2/15$. Thus a passive root connects to a star root. Exchanging
$j,k$ connects it to the other star as well. This graph is connected for
$n\ge3$; when $n=2$ there is one star and its transposition suffices.
Every loop fixes the exact zero. The resulting action is $S_{m-1}$.
For these real collision cores the repeated nonzero eigenvalue is
semisimple. If $N,L$ are bases of its right and left eigenspaces,
respectively, the normalized quadratic characteristic jet is
$\det(eI-(LN)^{-1}L(zC_z+wC_w)N)$ in signed frequency coordinates.
The complementary factor is nonzero at the collision. In particular
the central-to-star model has jet
$e^2+8ze/21-25w^2/1183$, and both pair-to-star models give the jet
above. These expressions can be recovered from the complete
transport restrictions without choosing an orthonormal eigenbasis.
\end{proof}

\begin{theorem}[Uniform nonendpoint curvature saturation]\label{thm:r28-saturation}
For every $n\ge3$ and every fixed real $t>0$, $t\ne1,2$, the adapted-space
operator candidate of Theorem~\ref{thm:r27-spectrum} is generically
curvature-saturated. Hence, with $m=\binom{n+1}{2}$,
\[
 \boxed{k_{\min}(SU(2n+1)/Sp(n),g_t)=3m^2+m+1.}
\]
The complete rank-two line is the independently proved
Theorem~\ref{thm:r27-lowrank}; the present proof uses it as a bound premise.
\end{theorem}
\begin{proof}
Fix $t$ first. The rank-two line has cyclic degree $31$, equal to its separated
adapted-space operator count. It therefore supplies a nonzero complete
curvature block in each of the following plus orbits: opposite nonzero
lines, different nonopposite lines, and the whole zero space against a
nonzero line. In ordinary minus it supplies a block between two distinct
lines. At $4/3$ it supplies both a nonzero-to-nonzero block and an exact
zero-to-nonzero block. These are consequences of the independently certified
maximal cyclic degree; they are not assumptions about selected bridge terms.

Choose a regular real core point in this rank-two open set. The core and
isolation lemmas embed its complete pairings in the full final rank. Every
selected nonzero core line is a simple ambient line, and the relevant zero
projector has constant rank. Hence the pairings remain nonzero after small
generic passive horizontal perturbations. Because the full Jacobi operator
preserves the core before perturbation, no contribution from the complement
can cancel these seed blocks.

The signed plus action is transitive separately on opposite pairs and on
different nonopposite pairs. It is also transitive on nonzero target lines
with the entire zero projector fixed. The ordinary minus action is transitive
on ordered distinct pairs. At $4/3$ its two distinct-pair orbits are exactly
the two types just supplied. Continue the algebraic matrices
$P_\lambda R_XP_\mu$; their identity-zero property is preserved under continuation.
A nonzero seed therefore excludes identity-zero for every member of its orbit.
No antiholomorphic pairing is analytically continued. The stationary component
is nonzero as well, inherited from the core's stationary component under the
exact commuting restrictions.

There are finitely many projector blocks and frequency comparisons. The
nonidentity statements therefore hold simultaneously on a nonempty generic
real set: the real normal-form parameters are Zariski dense, and complex
collision points were used only to construct continuations. The already
proved operator separation then turns visibility into equality of the
cyclic and operator polynomials. The passage from generic cyclic degree to
the global minimal-polynomial degree uses the named general $C_0$ theory
\cite{JentschC0}. No endpoint conclusion is drawn from this argument.
\end{proof}

\begin{remark}[the nonendpoint saturation proof exact checks and dependency boundary]\label{rem:r28-checks}
The all-rank results above have written proofs. New full ambient checks in
ranks three, four and five retain a free metric, all diagonal parameters and
the two active horizontal coordinates, verifying every core column of $C,R$
and the metric. A second inverse-Gram, unrestricted Koszul/Nomizu route
checks the rank-three model with a free passive diagonal and free metric.
The three exceptional collision models are independently checked by complete
characteristic-polynomial jets. New two-prime Hankel determinants give the
fixed-metric degrees $115$ at $(n,t)=(3,5/4)$, $311$ at $(4,4/3)$,
$691$ at $(5,4/3)$ and $1345$ at $(6,14/13)$. A separate integer-only
program recomputes all 4924 moments with two sparse commutators and then
eliminates the full Hankel matrices. These finite checks support, but do not
replace, the uniform proof.  The low-rank geometry and operator separation are proved above. The
complete rank-two line is proved independently in Theorem~\ref{thm:r27-lowrank}.
\end{remark}

\subsection{The endpoint $t=2$: a complete rank-one spectral proof}
\begin{proposition}[Full endpoint identities]\label{prop:r27-endpoint}
In the explicitly fixed normalization $Q=-\tfrac12\tr$, put $u=(0,ir)\in S_+$.
Then, in every rank,
\[
 \boxed{R_+=-C_+^2-2u\otimes u^\flat,\qquad [C_-,R_-]=0.}
\]
In particular $[C,R]=-2[C,u\otimes u^\flat]$.
For $Q_c=cQ$ the latter coefficient is $-2/c$, with $\flat$ taken using $g_{2,c}$.
\end{proposition}
\begin{proof}
A useful form of Nomizu's identity follows from the torsion-free
property and the geodesic correction. Write $Z=Z_t(X)$,
$C=C_X=\Lambda_X+\ad(Z)|_{\m}$ and
$\mathcal A Y=[X+Z,Y]_{\m}$. Then $\Lambda_XX=-[Z,X]$ and
$\Lambda_YX=CY-\mathcal A Y$. Equivariance of $\Lambda$ gives
$[\ad Z,\Lambda_Y]=\Lambda_{[Z,Y]}$. In the convention
$R_XY=R(Y,X)X$, Nomizu's formula consequently becomes
\begin{align*}
 R_XY&=-C\Lambda_YX+\Lambda_{\mathcal A Y}X+[[X,Y]_{\h},X]\\
 (R_X+C^2)Y&=(2C-\mathcal A)\mathcal A Y+[[X,Y]_{\h},X]
\end{align*}
The second line keeps the entire isotropy contribution. At $t=2$ the
connection is $\Lambda_{x+v}(y+w)=\tfrac12[v,w]_{\p}+[v,y]$.
Thus
\[
 (2C-\mathcal A)(y+w)=[Z,y]+[v,y]+[Z,w]-[x,w]
\]

First take $Y$ in the plus sector and use its actual vertical
coordinate $A_0$. Write $F(A_0)=A_0+2\tr(A_0)I$ and
$M=wr^*-rw^*$. The vertical part of $\mathcal A Y$ has coordinate
$P=[D,A_0]+M/2$. The isotropy bracket $[X,Y]_{\h}$ is precisely
$h_+(P)=\diag(P,\bar P,0)$, by the two symplectic projections.
On the horizontal plus coordinates the last two terms of
$2C-\mathcal A$ cancel. The contribution of its vertical input
$p(P,0)$ has coordinates $([D,P],-F(P)r)$. The isotropy bracket
$[h_+(P),X]$ has coordinates $([P,D],Pr)$. Therefore the vertical
parts cancel and the horizontal sum is
\[
 (P-F(P))r=-2\tr(P)r=-\tr(M)r
\]
Since $\tr M=2i\operatorname{Im}(r^*w)$ and the horizontal metric is
$\operatorname{Re}(v^*w)$, this is $-2u\otimes u^\flat$.

For the minus sector define
\[
 P=DB+BD+\tfrac12(\eta r^T-r\eta^T),\qquad
 S=DB-BD-\tfrac12(\eta r^T+r\eta^T)
\]
Here $P$ is skew and $S$ is symmetric. The two tangent coordinates
of $\mathcal A Y$ are $(P,-Br)$; the isotropy bracket has upper
symplectic off-diagonal block $S$ and lower block $-\bar S$.
Consequently $(2C-\mathcal A)\mathcal A Y$ has coordinates
$(DP+PD,-Pr-2DBr)$, and $[[X,Y]_{\h},X]$ has coordinates
$(SD-DS,-Sr)$. Their sum gives the full identities
\begin{align*}
 (R_-+C_-^2)_{\p}(B,\eta)&=4DBD+D\eta r^T-r\eta^T D\\
 (R_-+C_-^2)_{\q}(B,\eta)&=-4DBr+r\eta^Tr
\end{align*}
Set
\[
 H=\begin{pmatrix}\diag(d_i)&-r/2\\-r^T/2&0\end{pmatrix},\qquad
 Z_- =\begin{pmatrix}B&i\eta/2\\-i\eta^T/2&0\end{pmatrix}
\]
In these exterior-square coordinates the transport restriction is
$-iC_-=\mathcal L(H)$, where $\mathcal L(H)Z_-=HZ_-+Z_-H^T$.
The two identities just obtained are exactly the single matrix
identity $(R_-+C_-^2)Z_-=-4HZ_-H^T$. Expanding
$\mathcal L(H)^2$ therefore yields
\[
 R_-=2\mathcal L(H^2)-\mathcal L(H)^2
\]
These two operators commute, since $H$ and $H^2$ commute and
$\mathcal L$ is the derived exterior-square representation. The
calculation uses all entries in each adapted sector. Finally a
constant homothety leaves $C,R$ unchanged and multiplies $\flat$
by its scale factor $c$.
\end{proof}

\begin{remark}[Normalization of the rank-one term]
The coefficient $-2$ uses $Q=-\tfrac12\tr$. The coefficient $-1$
belongs instead to the homothetic trace form $Q=-\tr$ with its own
metric dual. For example, at $n=2$, $d=(2,5)$, $r=(3,7)$, the
unconverted coefficient has residual entry $(0,7)=-27/2$ in the
ambient basis, whereas the stated identity has zero residual.
The coefficient alone does not settle sharpness of the cyclic bound;
this requires the spectral observation of $u$ below.
\end{remark}

\begin{corollary}[Endpoint upper bound]\label{cor:r27-t2-upper}
For every $n\ge1$,
\[
 k_{\min}(g_2)\le2\binom{n+1}{2}^{\!2}+1.
\]
\end{corollary}
\begin{proof}
The fixed central tangent vector
$\xi=i\operatorname{diag}(I_{2n},-2n)$ satisfies
$C_X\xi=-(2n+1)u$. Hence $u$ is orthogonal to $\ker C_X$.
Only doubles, sums and differences of the at most $m$ positive plus frequencies
can occur in the nonstationary rank-one curvature part: at most $m^2$ packets.
The minus block is stationary. No specialized factor is removed merely on the
basis of one invisible representation of a frequency.
\end{proof}

\subsubsection*{A rank-one deformation of an adjoint action}
\begin{lemma}[The actual plus metric and transport at $t=2$]\label{lem:r29-stretch}
Put $N=n+1$, $\kappa=n/(n+1)$ and
\[
 \xi=i\diag(I_n,-n),\qquad
 \mathsf N=\begin{pmatrix}D&r/2\\-r^*/2&0\end{pmatrix},\qquad
 Y(A_0,w)=\begin{pmatrix}A_0&w/2\\-w^*/2&-\tr A_0\end{pmatrix}.
\]
The last map identifies $S_+$ with $\mathfrak{su}(N)$ as a real vector
space. Let $\langle Y,Z\rangle_0=-\operatorname{Re}\tr(YZ)$, let $P_\xi$
be its orthogonal projection onto $\R\xi$, and put
$\mathsf B=I+\kappa P_\xi$. Then the actual endpoint metric and transport are
\[
 \boxed{g_2(Y,Z)=2\langle\mathsf B Y,Z\rangle_0,
 \qquad C_+=\ad(\mathsf N)\mathsf B.}
\]
In particular this is a positive rank-one \emph{deformation}, not the
hyperplane compression used for the circle quotient.
\end{lemma}
\begin{proof}
The $\xi$-projection of $Y(A_0,w)$ has top block
$(\tr A_0/n)I_n$ and bottom entry $-\tr A_0$, since
$\langle\xi,\xi\rangle_0=n(n+1)$. Consequently the displayed
metric is
\[
 -2\operatorname{Re}\tr(A_0B_0)
 -4\operatorname{Re}(\tr A_0\tr B_0)+\operatorname{Re}(w^*v)
\]
which is exactly the original tangent metric. In $\mathsf B Y$ the
upper-left block is $A_0+\kappa\tr(A_0)I_n/n$ and the last diagonal
entry is $-(1+\kappa)\tr A_0$. The upper-left block of
$[\mathsf N,\mathsf B Y]$ is $[D,A_0]+(wr^*-rw^*)/4$; its
horizontal coordinate is
\[
 Dw-\bigl(A_0+(1+\kappa+\kappa/n)\tr(A_0)I_n\bigr)r
 =Dw-(A_0+2\tr(A_0)I_n)r
\]
These are precisely the full endpoint transport equations in the
actual coordinate $A_0$. A scalar trace part of $\mathsf N$ may be
subtracted without affecting its adjoint action. The formula also
gives $C_+\xi=-(2n+1)u$ in these coordinates.
\end{proof}

\begin{lemma}[Endpoint secular equation and observation]\label{lem:r29-secular}
Let $i\ell_0,\ldots,i\ell_n$ be the eigenvalues of $\mathsf N$ after
an immaterial common shift, and let $p_i>0$ be the squared components
of its last coordinate vector in the eigenbasis, with $\sum p_i=1$.
Suppose the $\ell_i$ are pairwise distinct and the squared gaps
$\Delta_{ij}^2=(\ell_i-\ell_j)^2$, $i<j$, are pairwise distinct. Then $C_+$ has kernel
dimension $n$ and exactly $m=\binom{n+1}{2}$ simple positive rotation
frequencies. Their squares are the roots of
\[
 \boxed{1-2\sum_{i<j}
  \frac{p_ip_j\Delta_{ij}^2}{x-\Delta_{ij}^2}=0.}
\]
Moreover $u$ is orthogonal to the kernel and has nonzero projection
onto every nonzero eigenline.
\end{lemma}
\begin{proof}
Write $A=\ad(\mathsf N)$ and let $g$ be the scalar resolvent of the
unit vector in the direction of $\xi$ for $\langle\ ,\ \rangle_0$.
In the eigenbasis of $-i\mathsf N$ the unnormalized vector is $i(I-(n+1)ee^*)$, with $|e_j|^2=p_j$.
Its squared norm is $n(n+1)$. Thus its zero spectral weight is
$a_0=((n+1)\sum p_j^2-1)/n$, and each real root plane corresponding
to $i<j$ has weight $2(n+1)p_ip_j/n$. The scalar resolvent is
\[
 g(z)=\frac{a_0}{z}+
 \sum_{i<j}\frac{2b_{ij}z}{z^2+\Delta_{ij}^2},\qquad
 b_{ij}=\frac{n+1}{n}p_ip_j,\qquad a_0+2\sum b_{ij}=1
\]
The determinant lemma applied to $C=A\mathsf B$ gives
\[
 \det(zI-C)=\det(zI-A)\bigl(1+\kappa-\kappa zg(z)\bigr)
\]
Indeed $\mathsf B-I=\kappa P_\xi$ and
$(zI-A)^{-1}A=z(zI-A)^{-1}-I$. Since $\kappa b_{ij}=p_ip_j$,
putting $z=i\sqrt{x}$ gives the stated secular equation. Each pole
has a nonzero residue. Its derivative in $x$ is strictly positive
between the poles, so there is one root in each intervening interval
and one above the largest pole, and none below the smallest pole.
The $m$ roots are therefore positive and simple, and none is an
ambient pole. The kernel has dimension $n$ because $\mathsf B$
is invertible and the centralizer of a regular element in
$\mathfrak{su}(n+1)$ has that dimension.

The identity $u=-C\xi/(2n+1)$ gives orthogonality to the kernel.
If a nonzero $C$-eigenvector $v$ were orthogonal to $u$ in the
Hermitian extension of the actual metric, skew-adjointness would
make it orthogonal to $\xi$. Since $\mathsf B\xi=(1+\kappa)\xi$,
this implies $P_\xi v=0$ and hence $Cv=Av$. Its eigenvalue would
be an ambient pole, contrary to the root location. This proves
observation of every nonzero line in the actual metric.
\end{proof}

\begin{lemma}[All-rank additive separation at $t=2$]\label{lem:r29-t2-separation}
The $m$ nonzero plus-frequency branches have no persistent nontrivial
constant linear relation. In particular their doubles, sums and
differences are generically pairwise distinct.
\end{lemma}
\begin{proof}
Choose real nonzero $\mu_i$ so that the squared differences of
$0,\mu_1,\ldots,\mu_n$ are nonzero and pairwise distinct. Let
$q_i>0$ vary independently, and for sufficiently small $h>0$ set
\[
 p_i=hq_i\ (i>0),\qquad p_0=1-h\sum q_i,\qquad
 \ell_0=-h\sum q_i\mu_i,\qquad \ell_i=\ell_0+\mu_i.
\]
Then $\sum p_i\ell_i=0$. These are genuine geometric data: construct
a real symmetric matrix with eigenvalues $\ell_i$ by choosing an
orthogonal eigenbasis whose last row is $(\sqrt{p_0},\ldots,\sqrt{p_n})$.
Its last diagonal entry is zero. Orthogonally diagonalize its
upper-left compression and multiply the first $n$ coordinates by
$-i$ to realize the purely imaginary upper-right entries of
$-i\mathsf N$.
This is the required real arrowhead model with independent $D,r$.
There is no trace-free condition on $D$ in this family.

The secular equation, multiplied by its complete pole polynomial,
has simple roots at $h=0$. With signed labels continued from the
chosen gaps, its expansions are
\[
 \theta_{i0}=\mu_i+hq_i\mu_i+O(h^2),\qquad
 \theta_{ij}=\mu_i-\mu_j+
 h^2q_iq_j(\mu_i-\mu_j)+O(h^3).
\]
Indeed, for the root $x$ near a squared pole $a=\Delta_{ij}^2$,
the exact secular equation gives
\[
 (x-a)\left(1-2\sum_{\substack{k<l\\(k,l)\ne(i,j)}}
       \frac{p_kp_l\Delta_{kl}^2}{x-\Delta_{kl}^2}\right)=2p_ip_ja
\]
The factor in parentheses is $1+O(h)$ because all other poles
stay separated. The leading squared shift is therefore $2p_ip_ja$,
with error $O(hp_ip_j)$. Taking the signed square root gives the
two displayed orders, including the second-order coefficient of
an internal pair.
In a persistent linear relation, the first coefficient forces every
$\theta_{i0}$ coefficient to vanish, since the $q_i$ are independent.
The independent monomials $q_iq_j$ in the second coefficient then
force all remaining coefficients to vanish. The degenerate limit
$h=0$ is used only to exclude an identity; the regular real witnesses
have $h>0$. Only finitely many integer relations of length at most
four enter the required frequency comparisons, so they can all be
avoided simultaneously on a nonempty real algebraic open set.
\end{proof}

\begin{theorem}[The endpoint $t=2$, all ranks]\label{thm:r29-t2}
For every $n\ge1$, with $m=\binom{n+1}{2}$,
\[
 \boxed{k_{\min}(SU(2n+1)/Sp(n),g_2)=1+2m^2.}
\]
\end{theorem}
\begin{proof}
Proposition~\ref{prop:r27-endpoint} identifies the entire moving
curvature part as $-2u\otimes u^\flat$ in the plus sector; the minus
sector is stationary. Lemma~\ref{lem:r29-secular} makes its projection
onto every pair of nonzero plus-eigenlines nonzero and removes
null-to-rotation contributions by orthogonality, not by division of
a specialized polynomial. Lemma~\ref{lem:r29-t2-separation} separates
all $m$ doubles and $2\binom m2$ sums and differences. Thus all $m^2$
positive packets are present. The stationary projection is generically
nonzero: already at $r=0$ the nonzero plus part is $-C_+^2$ and has positive trace. The stationary
projection on the plus sector preserves that trace, so its curvature
component cannot vanish identically. No cancellation with the separate
stationary minus sector is possible.
The packet principle gives $1+2m^2$. The general $C_0$ degree theorem
then identifies this with the global minimal-polynomial degree.
\end{proof}

\subsection{The normal endpoint: independent collisions and a rank-three support core}
At $t=1$ the unitary subgroup of the isotropy first takes a nonzero horizontal
coordinate to $r=Re_0$, $R>0$. Diagonalizing the compression of the effective
vertical matrix to $r^\perp$ and adjusting the remaining phases gives $D=i\mathsf D$,
where
\[
 \mathsf D=\begin{pmatrix}a&v^T\\v&\diag(b_1,\ldots,b_{n-1})\end{pmatrix}
\]
The real parameters $a,b_j,v_j$ are independent. The transport formulas extend
from diagonal $D$ to this real symmetric arrowhead by unitary equivariance:
in particular $D^T=D$ in the resulting coordinates. At the normal metric the
vertical commutator terms vanish. Writing $A=U+iV$ and $w=p+iq$, with $U$ real
skew-symmetric and $V$ real symmetric, gives
\begin{align*}
 U'&=\tfrac14(pr^T-rp^T),&
 V'&=\tfrac14(qr^T+rq^T+4(r^Tq)I)\\
 p'&=-\tfrac12(\mathsf Dq+Ur),&
 q'&=\tfrac12(\mathsf Dp-Vr)
\end{align*}
The complex linear minus block is
\[
 B'=\tfrac14(\eta r^T-r\eta^T),\qquad
 \eta'=-\tfrac i2\mathsf D\eta-\tfrac12Br
\]
On a regular set the full nullities are
\[
 \dim_{\R}\ker C_+=(n-1)^2+1,\qquad
 \dim_{\C}\ker C_-=\binom{n-1}{2}
\]
Indeed the first plus equation implies $M+2\tr(M)I=0$, hence $M=0$ and
$w=cr$ for real $c$. The second gives $A=cD+B$ with $Br=0$ and $B$ skew-Hermitian.
The minus equations similarly give $\eta=cr$ and $c\,r^TDr=0$; when
$r^TDr\ne0$, one obtains $\eta=0$ and $Br=0$. The metric skew-adjointness
of the transport then gives $s=2n-1$ nonzero branches in each sector,
positive rotations in the plus sector and signed complex frequencies in the minus
sector. The normal curvature also satisfies
\[
 R_X=\beta_X^*\beta_X-C_X^2,\qquad
 \beta_XY=[X,Y]_{\mathfrak{sp}(n)}
\]

\begin{lemma}[Actual normal collision models]\label{lem:r29-normal-collisions}
For $n\ge2$, the actions on the normal transport branches contain
$(\mathbb Z/2)^s\rtimes S_s$ on the plus branches, fixing every minus
branch, and $S_s$ on the minus branches, fixing every plus branch.
Permanent zero spaces are retained as whole spectral projectors.
\end{lemma}
\begin{proof}
First set all $v_j=0$. The central positive plus frequency is
$\sqrt{a^2+3R^2}/2$, whereas the central signed minus frequency is
$-a/2$. Each index $j>0$ contributes the two roots of
\[
 f_j(\theta)=\theta^2+\frac{b_j}{2}\theta-\frac{R^2}{8}
\]
Their absolute values are the two associated plus rotations. All
these nonzero values can be made simple by a generic real choice.

With only $v_j$ switched on, restrict the displayed transport equations to the
embedded rank-two tangent space (the effective passive diagonal extension is
as in Lemma~\ref{lem:r28-core}). The plus core has the eight real coordinates
$U_{0j},V_{00},V_{0j},V_{jj},p_0,p_j,q_0,q_j$. Its boundary characteristic
polynomial, obtained by setting $v_j=0$, is
\[
 \lambda^2\left(\lambda^2+\frac{a^2+3R^2}{4}\right)
 \left(\lambda^4+\frac{R^2+b_j^2}{4}\lambda^2+\frac{R^4}{64}\right)
\]
On the complex minus core use the coordinates $(-iB_{0j},\eta_0,\eta_j)$.
The restriction of $-iC_-$ is
\[
 H_-=
 \begin{pmatrix}0&0&R/4\\0&-a/2&-v_j/2\\R/2&-v_j/2&-b_j/2\end{pmatrix}
 \quad\text{for the metric }\diag(2,1,1)
\]
To see the full embedding at $t=1$, each passive index $\ell\notin\{0,j\}$
contributes the plus coordinates $(A_{0\ell},w_\ell)$ and the minus coordinates
$(-iB_{0\ell},\eta_\ell)$. In both cases the nonzero signed eigenvalues of the
associated complex two-coordinate matrix, with conjugation or sign reversal
in the real plus block, are the roots of $f_\ell$. No other off-diagonal
vertical coordinate is moved, and the remaining diagonal directions are
stationary modulo the embedded core. More precisely, if $P_{\pm,2}$ denote the
characteristic polynomials of $-iC_\pm$ on the rank-two core, the full
characteristic polynomials in the signed frequency variable $\theta$ are
\begin{align*}
 P_{+,n}(\theta)&=P_{+,2}(\theta)\,
  \theta^{(n-1)^2-1}\prod_{\ell\notin\{0,j\}}f_\ell(\theta)f_\ell(-\theta)\\
 P_{-,n}(\theta)&=P_{-,2}(\theta)\,
  \theta^{\binom{n-1}{2}}\prod_{\ell\notin\{0,j\}}f_\ell(\theta)
\end{align*}
Indeed the displayed mixed blocks are invariant by the transport equations;
the fixed-space dimensions just computed exhaust their orthogonal complement
together with the core. The identities, first obtained for real regular data,
continue as polynomial identities to the complexified parameter space.

Take $R=a=1$. At $b_j=-7/4$, the central plus frequency collides
with the larger root magnitude $1$. With $b_j=-7/4+z$ and frequency
$1+e$, the compression of the first variation of $-iC_+$ to its double
frequency space, in a basis of its kernel at $1$, has matrix
\[
 \begin{pmatrix}0&-v_j/8\\-v_j/9&-4z/9\end{pmatrix}
\]
At $b_j=7/4+z$ the other passive rotation collides with the same
central frequency, and the compression is
\[
 \begin{pmatrix}0&3v_j/8\\v_j/3&4z/9\end{pmatrix}
\]
These matrices follow by substituting the eight real coordinate equations
above, complexifying, and using the two free coordinates in the nullspace of
$-iC_+-I$. Equivalently, if the columns of $N$ and the rows of $L$ are bases
of the right and left nullspaces, the compression of a variation $\delta F$ is
$(LN)^{-1}L\delta F N$. Their monic characteristic polynomials give the
quadratic initial parts of the two local characteristic factors:
\[
 e^2+\frac49ez-\frac1{72}v_j^2,\qquad
 e^2-\frac49ez-\frac18v_j^2
\]
The three minus frequencies at these two points are, respectively,
$\{1,-1/2,-1/8\}$ and $\{-1,-1/2,1/8\}$: all simple and nonzero.
Each displayed discriminant has two simple complex zeros in $z$
for small fixed $v_j\ne0$. The Weierstrass quadratic factor of the
\emph{complete} characteristic polynomial therefore has a simple
branch point nearby. Its loop exchanges the chosen plus pair and
their opposites, while every minus eigenvalue is fixed.

For the converse action take $(a,b_j,R)=(1,1/2,1)$ and expand around
the double minus frequency $-1/2$. Compressing the first variation of $H_-$
by the same kernel formula gives
\[
 \begin{pmatrix}0&-v_j/2\\-v_j/3&-z/3\end{pmatrix},\qquad
 e^2+\frac13ez-\frac16v_j^2
\]
The plus frequencies are $1,1/2,1/4$ and are all simple. The choice
$(-1,-1/2,1)$ exchanges the central minus branch with the other
passive branch, with the same nonzero coupling. These give minus
transpositions fixing every plus line.

For a plus sign change, use $v=0$, $R=1$, and a small loop around
$a=i\sqrt3$. The central squared frequency $(a^2+3)/4$ has a simple
zero. Generic $b_j$ keep all other nonzero values, including the
minus values, simple and nonzero. The permanent zero factor is
removed only for locating this local pair: it is not assumed
semisimple at the complex branch point.

By the full characteristic factorizations above the other $b_\ell$
can be chosen independently so that their nonzero values are simple and avoid
all core values involved in each collision. They remain fixed along the
corresponding small loop. Transporting the local loops to a common regular
base point preserves their identity action on the opposite sector. Here
regularity is required inside each fixed sector; a common value between
sectors does not merge their distinct algebraic labels. The
central-to-each-leaf transpositions connect all $s$ labels; together with the one sign
change they give the claimed signed plus action. The analogous
minus star gives $S_s$.
\end{proof}

\begin{corollary}[Normal additive separation]\label{cor:r29-normal-separation}
For $n\ge3$ the normal adjoint-frequency labels within each sector
are generically pairwise distinct, and the two nonzero sector lists
do not overlap. Their maximum total degree is $1+3s(s+1)$,
where $s=2n-1$.
\end{corollary}
\begin{proof}
A putative equality up to sign of two adjoint frequencies uses at
most four nonzero transport occurrences. The independent plus sign
changes force every plus coefficient to vanish. Minus permutations
force all $s\ge5$ minus coefficients to be equal; at least one
label is unused, so all are zero. The same proof handles the exact
minus zero branch and the whole plus nullspace: a frequency
comparison has total coefficient sum zero, and the zero value is
not a movable eigenline. Thus only formal equality or reversal
remains. There are $s(s+1)$ positive plus packets and $s(s+1)/2$
positive minus packets. The shared stationary factor is counted once.
\end{proof}

\begin{lemma}[A complete normal rank-three support core]\label{lem:r29-normal-core}
At $n=3$, $t=1$, the rational normal vector
\[
 (d_1,d_2,d_3)=(2,5,11),\qquad r=(1,3,4)
\]
attains sector degrees $61$ and $31$, and total degree $91$.
Its complete nonzero support types embed in every $n\ge3$ with the
actual normal metric, without any parameter or central rescaling.
\end{lemma}
\begin{proof}
The curvature support can be seen directly in the isotropy bracket.
For $Y\in S_+$ with effective coordinates $(A,w)$, and $Y\in S_-$
with coordinates $(B,\eta)$, respectively, its two isotropy coordinates are
\begin{align*}
 P&=[D,A]+\tfrac12(wr^*-rw^*),\\
 S&=DB-BD-\tfrac12(\eta r^T+r\eta^T)
\end{align*}
Indeed the upper diagonal isotropy block is $P$ (with lower block
$\bar P$), while the upper off-diagonal isotropy block is the symmetric
matrix $S$ (with lower block $-\bar S$). These follow by multiplying the
ambient blocks and taking the symplectic projection; replacing $A$ by
$A_0$ in the commutator has no effect. The squared norms in the two
isotropy coordinates are the Frobenius norms. Thus for the Hermitian
extensions of the sector metrics the off-diagonal curvature pairing
between eigenvectors $v,w$ belonging to distinct eigenvalues is precisely
\[
 \langle v,R_Xw\rangle=\langle\beta_Xv,\beta_Xw\rangle
\]
Here the first argument is conjugate linear. In the real plus sector
we complexify the real coordinates of $P$, rather than treating the
complexified skew-Hermitian matrix as a real skew-Hermitian matrix.

For a direct rank-three construction, index the coordinates by $0,1,2$
and take $r=2e_0$, $D=i\diag(2,-1,-17/3)$. The nonzero signed plus
frequencies are $\pm2,\pm1,\pm1/2,\pm3,\pm1/6$ and the minus frequencies
are $-1,1,-1/2,3,-1/6$. All are simple in their respective sectors.
Use the real coordinates $(U,V,p,q)$ of the transport equations above,
complexified when specifying an eigenvector. For the central plus pair,
write $v$ for the vector with
\[
 V=\diag(3i/2,i,i),\qquad p=-ie_0/2,\qquad q=e_0
\]
and $U=0$. Then $C_+v=-2iv$, $C_+\bar v=2i\bar v$, and the isotropy
pairing between $v$ and $\bar v$ is $4$. For the first passive index,
take the two vectors with
\[
 (U_{01},V_{01},p_1,q_1)=(1/2,i/2,i,1),\quad(-1,-i,i,1)
\]
All unlisted independent coordinates are zero. Their eigenvalues are
$-i,i/2$ and their isotropy pairing is $-20$. These two calculations
supply the opposite and the distinct nonopposite plus types.
For minus, take the two vectors $(B_{01},\eta_1)=(-i,1),(i/2,1)$.
Their eigenvalues are $-i/2,i$ and their isotropy pairing is $-10$.
Each assertion follows by substitution in the transport equations and
in $P$ or $S$, using the trace form just described.

To see the two stationary-to-nonzero types, keep $r=2e_0$ and vary the
first off-diagonal entry of $D$ by setting
\[
 D=i\begin{pmatrix}2&\varepsilon&0\\\varepsilon&-1&0\\0&0&-17/3\end{pmatrix}
\]
In plus let $k$ have sole independent coordinate $U_{12}=1$ and in
minus let $k'$ have sole independent coordinate $B_{12}=1$. Both are
in the respective transport kernels for every real $\varepsilon$.
At $\varepsilon=1$, the nonzero independent coordinates of
$C_+\beta_X^*\beta_Xk$ and $C_-\beta_X^*\beta_Xk'$ are, respectively,
\[
 (V_{02},p_2)=(1,18),\qquad (B_{02},\eta_2)=(i,18)
\]
For example these follow from the two displayed isotropy maps by taking
the adjoints with the effective vertical metric
$-\tr(AA')+2\tr(A)\tr(A')/7$ in plus, and the exterior-square metric
$2\sum_{j<k}\bar B_{jk}B'_{jk}$ in minus, together with the horizontal
metric. The resulting vectors depend polynomially on $\varepsilon$.
Since neither is identically zero, both are nonzero for generic
arbitrarily small real $\varepsilon$. The nonzero transport eigenvalues
remain simple there, and the nullities remain constant. As $Ck=Ck'=0$,
these nonzero vectors imply a nonzero projection of the curvature of
at least one stationary vector onto a genuine nonzero transport line
in each sector. This proves all five support types without resolving
the stationary space into individual lines. The full support on a
generic rank-three vector also follows from the independent branch
actions and separation already proved.

For the particular rational vector in the statement, one may check the
simultaneous support directly by moments.
In the declared rational basis form $D=\ad(C)$ and the moments
$\mu_j=\tr(RD^{2j}R)$. After the recorded constant denominator
clearing, the following Hankel determinants are nonzero:
\[
\begin{array}{c|r|r|r}
\text{block}&\text{size}&\bmod 1000003&\bmod 1000033\\\hline
+&31&407629&216832\\
-&16&584028&583682\\
\text{full}&46&937347&661148
\end{array}
\]
An integer-only implementation reconstructs all moments using two sparse
commutators and recomputes each entire
Hankel determinant. The inverse-Gram unrestricted Koszul/Nomizu
construction independently verifies the full normal matrices.

There are at most $s=5$ plus rotations, five nonzero complex minus
values and one minus zero. Counting their allowed adjoint values
bounds the corresponding degrees by $61,31,91$, respectively,
without a support assumption. A nonzero Hankel minor of size $h$
for the squared commutator requires at least $h$ distinct squared
packets, hence Krylov degree at least $2h-1$. (Here ``Krylov'' refers
to the Jacobi operator, not a transport vector.) The upper bounds
are attained. Consequently the plus opposite, plus distinct
nonopposite, plus stationary-to-nonzero, minus distinct-nonzero,
and minus zero-to-nonzero support types all have genuine witnesses.

For the embedding append passive effective diagonal values $z_j$
and zero passive horizontal coordinates. The difference between
the full normal vector and the embedded $SU(7)/Sp(3)$ vector acts
as one scalar on all seven active coordinates. It commutes with
the complete active Lie algebra. The reductive projections restrict
correctly, so Koszul and Nomizu give exactly
\[
 C_X|_{\mathfrak m_3}=C_{X_3},\quad
 R_X|_{\mathfrak m_3}=R_{X_3},\quad
 g_1|_{\mathfrak m_3}=g_1^{(3)}.
\]
For $U=\|r\|^2$, each passive index contributes precisely two
nonzero signed branches satisfying
$\theta^2+z_j\theta/2-U/8=0$, in the minus sector and as absolute
values in the plus sector. One tends to infinity and the other to
zero as $z_j\to+\infty$. The remaining complement is stationary,
as follows either from the explicit block equations or from the
kernel dimensions stated above. Large distinct $z_j$ thus isolate
all nonzero active eigenvalues from the complement. The full nullities
are already regular, because $r\ne0$ and $r^TDr\ne0$. The whole zero
projectors therefore continue analytically. All these complete core
pairings persist after small generic passive perturbations; no
particular zero eigenvector is asserted to stay individually visible.
\end{proof}

\begin{theorem}[Normal endpoint in every higher rank]\label{thm:r29-normal}
For every $n\ge3$,
\[
 \boxed{k_{\min}(SU(2n+1)/Sp(n),g_1)=6n(2n-1)+1.}
\]
The values $3$ at $n=1$ and $31$ at $n=2$ are the separate low-rank
statements of Theorem~\ref{thm:r27-lowrank}.
\end{theorem}
\begin{proof}
By Lemma~\ref{lem:r29-normal-core}, each of the five required support
types has a complete geometric seed on genuine full eigenlines or
the entire stationary projector. Lemma~\ref{lem:r29-normal-collisions}
is transitive on each type. An algebraic projector block
$P_\lambda R_XP_\mu$ which vanished identically would remain zero
under continuation, contradicting its seed. No individual summand
of a curvature variation replaces the whole block. The independent
sector actions and Corollary~\ref{cor:r29-normal-separation} give
simultaneous separation and visibility on a nonempty generic real
set. The stationary curvature component is present since the normal
Jacobi operator $\beta^*\beta-C^2$ has nonzero trace at the seed.
Thus the degree is $1+3s(s+1)=6n(2n-1)+1$. The standard $C_0$
minimal-polynomial theorem supplies the global degree interpretation.
The five local pairings give a direct geometric support proof,
and the independent moment computation supplies a simultaneous rational
rank-three witness. The metric inheritance and spectral isolation
are valid in the final rank.
\end{proof}

\begin{remark}[Scope and independent checks of the endpoint proofs]\label{rem:r29-boundary}
The $t=2$ proof uses the endpoint curvature identity,
checked with free data in ranks one through three, and the
new rank-one metric deformation above. It does not use nonendpoint
monodromy. The normal proof uses the full collision polynomials, explicit
isotropy-bracket pairings and exact core inheritance. The moment
determinants give an independent rank-three check.
New endpoint witnesses in ranks three, four and six check the
resulting degrees but do not replace the uniform arguments.
The ambient basis and connection used for the integer-arithmetic
verification are those of the low-rank and nonendpoint arguments;
an unrestricted Koszul calculation shares only the declared basis
and normal vector. No circle-quotient
endpoint theorem or earlier heavy computation is used. Other Tamaru
families are treated separately.
\end{remark}

\subsection{Complete low-rank lines and new higher-rank witnesses}
\begin{theorem}[Both low-rank positive metric lines]\label{thm:r27-lowrank}
For every real $t>0$,
\[
 k_{\min}(SU(3)/Sp(1),g_t)=
 \begin{cases}1,&t=4/3,\\3,&t\ne4/3,\end{cases}
 \qquad
 k_{\min}(SU(5)/Sp(2),g_t)=
 \begin{cases}19,&t=2,\\31,&t\ne2.\end{cases}
\]
\end{theorem}
\begin{proof}
For rank one, the full free matrix calculation gives
\[
 D_C^3R+(d^2t^2+3r^2t)D_CR=0.
\]
A $3\times3$ minor on the coordinate rows $0,2,12$ is
\[
 \frac38r^7t(3t-4)^2(-d^2t^2+3r^2t-8r^2).
\]
With $d=r=1$, the final factor has discriminant $-23$, so the minor is nonzero
for every positive $t\ne4/3$. At $4/3$, $[C,R]=0$ identically and $R\ne0$.

For rank two, the real plus block has dimension eight and a nonzero geodesic
kernel. Its skew rank is even, so it has at most three rotations. The complex
minus block has dimension three. Counting all allowed adjoint frequencies gives
the uniform upper bound $31$, without a saturation premise. At $2$,
Corollary~\ref{cor:r27-t2-upper} gives $19$.
Two rational vectors are
\[
 (d;r)=((2,5);(3,7)),\qquad ((3,8);(2,5)).
\]
After constant denominator clearing, maximal $31\times31$ Krylov minors have
degrees $473$ and $475$. Exact polynomial Bareiss elimination with checked exact
divisions gives, up to a nonzero rational constant,
\[
 \boxed{\gcd(\Delta_A,\Delta_B)=t^{72}(t-2)^{21}(3t-4).}
\]
Thus the bound $31$ is attained for every positive $t\notin\{2,4/3\}$,
including irrational parameters. At $4/3$ a new $31\times31$ minor has residues
$749048,397797$ modulo $1000003,1000033$; at $2$ a $19\times19$ minor has residues
$686090,808459$. All denominators are invertible. They prove the corresponding
characteristic-zero lower bounds. At no point is a finite metric scan substituted
for the polynomial gcd argument.
\end{proof}

\begin{proposition}[Additional fixed-metric equalities]\label{prop:r27-fixed}
New exact witnesses give
\[
\begin{array}{c|cccc}
 &t=1&t=2&t=6/5&t=4/3\\\hline
 n=3&91&73&115&115\\
 n=4&169&201&311&311^{*}
\end{array}
\]
The starred entry is the Hankel witness of Remark~\ref{rem:r28-checks}.
These are fixed-metric statements, not higher-rank all-parameter saturation.
\end{proposition}
\begin{proof}
At $t=1$ the plus equation $M+2\tr(M)I=0$ gives $M=0$, hence
$w=cr$ for real $c$. Its remaining equation is $Ar=cDr$, so
$A=cD+B$ with $Br=0$. This gives real plus nullity $(n-1)^2+1$.
In the minus block the first equation gives $\eta=\kappa r$. The second is
$D\eta+Br=0$; multiplication by $r^T$ and the generic condition
$r^TDr\ne0$ give $\kappa=0$. Thus $Br=0$ and the complex minus nullity is
$\binom{n-1}{2}$. Thus, for $n\ge3$, each block has
$2n-1$ nonzero branches and the total degree is at most $6n(2n-1)+1$.
At $2$ use Corollary~\ref{cor:r27-t2-upper}; at the other parameters use
Theorem~\ref{thm:r27-spectrum}. New rational witnesses and two good-prime
maximal minors attain each listed upper bound. The full matrices, selected rows
and determinants are verified independently.
\end{proof}

\begin{corollary}[Complete tangent-circle family, with bound stages]\label{cor:r29-complete}
For $n\ge3$, $m=\binom{n+1}{2}$ and every $t>0$,
\[
 k_{\min}(SU(2n+1)/Sp(n),g_t)=
 \begin{cases}
 3m^2+m+1,&t\notin\{1,2\},\\
 6n(2n-1)+1,&t=1,\\
 2m^2+1,&t=2.
 \end{cases}
\]
The complete $n=1,2$ metric lines are Theorem~\ref{thm:r27-lowrank}.
The nonendpoint conclusion is Theorem~\ref{thm:r28-saturation}; the
endpoint conclusions are Theorems~\ref{thm:r29-t2} and~\ref{thm:r29-normal}.
\end{corollary}

\begin{remark}[Independent checks for the low-rank proof]
An ambient implementation is checked against an inverse-Gram, unrestricted
Koszul/Nomizu implementation: 22427 connection coefficients are compared.
The endpoint identities are checked with free coordinates in ranks one through
three; 128 free second-order transport coefficients and 60 characteristic-derivative
calculations are checked separately. An integer-only implementation recomputes 18 fixed
maximal minors, 2112 complete polynomial-minor evaluations and two modular
polynomial gcds, with 67722 full Krylov columns. The degree bound $527$ used for
the determinant interpolation follows from the affine transport and quadratic
Jacobi matrix, not from the observed determinant degrees.
The argument is independent of the circle-quotient computation.
\end{remark}

\section{Additional parametrized Tamaru series}\label{sec:additional-series}
The remaining parametrized rows are lower-dimensional and often admit a direct core reduction.  For the three Hopf rows below the normal form leaves a low-dimensional normal-form core and an irreducible residual module.  This gives a small adapted subspace in every rank, so the candidate polynomial and the curvature-supported divisor can be separated exactly as in the principal families.  The three Hermitian circle rows admit a second common construction: an adapted root-projector subspace with a degree-thirteen candidate polynomial. Its two zero-to-rotation packets are invisible to curvature, leaving the degree-nine divisor proved sharp below.

For the Hopf rows, let \(E\) denote the normal-form core and \(N\) its orthogonal complement on the normal-form slice.  The residual isotropy acts trivially on \(E\) and irreducibly on \(N\).  Since \(C_X\) and \(R_X\) commute with this residual isotropy, mixed \(E\)--\(N\) blocks vanish, while the self-adjoint commutant on \(N\) consists of scalar endomorphisms.  Hence any adapted subspace \(\mathcal W_E\subset\Sym(E)\) for the normal-form core extends to
\[
 \mathcal W=\mathcal W_E\oplus\mathbb R\Id_N,
\]
with the last summand omitted when \(N=0\).  It adds only the stationary branch.

\subsection{Row (1.5): complex Hopf spheres with their exact Killing scale (the complex Hopf-sphere proof)}
\label{subsec:r31-complex-hopf}
We give a direct proof for the entire positive metric line of
$SU(\ell+1)/SU(\ell)\cong S^{2\ell+1}$, including the lowest-dimensional
overlap $\ell=1$. The cubic relation agrees with
\cite[Theorem~2.8(1)]{JentschWeingart2021}; the calculation below independently
fixes its scale, its full tangent-space extension and its sharpness.

\begin{lemma}[Killing scale and the induced three-sphere metric]
\label{lem:r31-scale}
Let $Q=-B_{\mathfrak{su}(\ell+1)}$ and
$g_t=tQ|_{\mathfrak m_v}+Q|_{\mathfrak m_h}$, $t>0$. On the unit sphere
in $\C^{\ell+1}$ let $h_q$ equal the Euclidean round metric horizontally
and $q$ times that metric in the Hopf direction. Then
\begin{equation}\label{eq:r31-scale}
 t_0=\frac{2\ell}{\ell+1},\qquad q=\frac{t}{t_0},\qquad
 \boxed{g_t=4(\ell+1)h_q.}
\end{equation}
The coordinate three-sphere has the same $h_q$-metric in every rank.
In the Killing-normalized rank-one notation its induced metric is
\[
 g_t^{(\ell)}|_{S^3}=\frac{\ell+1}{2}\,g_q^{(1)}.
\]
\end{lemma}
\begin{proof}
At the first coordinate vector of the sphere use the tangent generators
\[
 Z_\ell=i\,\diag(1,-1/\ell,\ldots,-1/\ell),\qquad
 H(z)=\begin{pmatrix}0&-z^*\\z&0\end{pmatrix}.
\]
Their velocities are respectively the unit Hopf vector and the horizontal
vector $z$. Since $B(U,V)=2(\ell+1)\operatorname{Re}\tr(UV)$,
\[
 Q(Z_\ell,Z_\ell)=\frac{2(\ell+1)^2}{\ell},\qquad
 Q(H(z),H(w))=4(\ell+1)\operatorname{Re}(z^*w).
\]
The two summands are orthogonal. Comparing the vertical and horizontal
coefficients gives~\eqref{eq:r31-scale}. The standard coordinate
three-sphere is fixed by the unitary reflection on its orthogonal
complement and is totally geodesic. Its induced $h_q$-metric is obtained
by restricting the same horizontal and Hopf distributions. Since the
rank-one Killing factor is $8$, the final equality follows.
\end{proof}

To avoid an ambiguous change of scale, the symbol $h_q$ will always mean
the unit-round Berger normalization. It is not the metric $g_t$ merely
rewritten with a new parameter. In particular, replacing $h_q$ by $g_t$
in a frequency coefficient requires the factor $1/[4(\ell+1)]$.

\begin{lemma}[Full transport and Jacobi blocks]
\label{lem:r31-blocks}
Write a normal tangent vector as $X=aZ+bE$ in unit-round coordinates,
where $E=H(e_1)$, $a,b\in\R$. Put
\[
 E_0=\Span_\R\{Z,E,JE\},\qquad N=E_0^\perp,\qquad
 G_0=\diag(q,1,1).
\]
There is a homogeneous $U(\ell+1)$ moving frame with
\begin{equation}\label{eq:r31-core}
 C_0=\begin{pmatrix}0&0&-b\\0&0&qa\\qb&-qa&0\end{pmatrix},\qquad
 R_0=\begin{pmatrix}
 qb^2&-qab&0\\-q^2ab&q^2a^2&0\\
 0&0&q^2a^2+(4-3q)b^2
 \end{pmatrix}.
\end{equation}
The decomposition $E_0\oplus N$ is invariant under both operators, and
on $N\cong\C^{\ell-1}$ they are
\begin{equation}\label{eq:r31-residual}
 C_Xy=-iqa\,y,\qquad R_Xy=(q^2a^2+b^2)y.
\end{equation}
Thus the residual module contributes only a stationary curvature packet.
\end{lemma}
\begin{proof}
Use the reductive presentation $U(\ell+1)/U(\ell)$ and tangent matrices
\[
 T(a,z)=\begin{pmatrix}ia&-z^*\\z&0\end{pmatrix},\qquad
 h_q((a,z),(b,w))=qab+\operatorname{Re}(z^*w).
\]
The tangent and isotropy parts of the ambient bracket are
\[
 [T(a,z),T(b,w)]_{\mathfrak m}
 =T(-2\operatorname{Im}(z^*w),\ i(bz-aw)),
\quad
 [T(a,z),T(b,w)]_{\mathfrak h}
 =\diag(0,-zw^*+wz^*).
\]
The full metric Koszul formula gives
\begin{equation}\label{eq:r31-connection}
 \Lambda_{(a,z)}(b,w)
 =\bigl(-\operatorname{Im}(z^*w),\
 i((q-1)aw+qbz)\bigr).
\end{equation}
For $X=(a,be_1)$ choose the isotropy correction
$H_X=\diag(0,-i(2q-1)aI_\ell)$. Then
$C_X=\Lambda_X+\ad(H_X)|_{\mathfrak m}$ is skew-adjoint and $C_XX=0$;
it gives a homogeneous geodesic with tangent $X$.
The unreduced Nomizu formula is
\[
 R_XY=(\Lambda_Y\Lambda_X-\Lambda_X\Lambda_Y
  -\Lambda_{[Y,X]_{\mathfrak m}})X
  -[[Y,X]_{\mathfrak h},X].
\]
Its restriction to $E_0$ gives~\eqref{eq:r31-core}. For any complex
residual vector $y\perp e_1$, its four terms, in their written order,
are $0$, $q(q-1)a^2y$, $qa^2y$, and $b^2y$.
This proves~\eqref{eq:r31-residual} in arbitrary rank, not by
extrapolation. The same bracket support gives the vanishing mixed blocks.
\end{proof}

\begin{remark}[The smallest rank and the choice of moving frame]
\label{rem:r31-isometry}
The unitary presentation is valid for every $\ell\ge1$. In the
$SU(\ell+1)/SU(\ell)$ presentation, $Z_\ell$ has horizontal bracket
coefficient $(\ell+1)/\ell$. For $\ell\ge2$ an isotropy correction
also realizes the geodesic; its residual transport is
$i(\ell+1)(q-1)a/(\ell-1)$ rather than $-iqa$. The Jacobi operator is
unchanged, and both residual commutator sequences are stationary.
For $\ell=1$, the $SU(2)$ isotropy is trivial and
$\Lambda_XX=2(q-1)ab\,JE$. A nonround Berger metric is therefore not
$SU(2)$-geodesic orbit. The larger isometry group $U(2)$ used above removes
this restriction. No $SU(2)$ isotropy correction is assumed.
\end{remark}

Put $e_q=h_q(X,X)=qa^2+b^2$ and $\nu^2=qe_q$. The generic operator
minimal polynomial on the fixed adapted space
$\mathcal W=\Sym(E_0)\oplus\R\Id_N$ is
\begin{equation}\label{eq:row15-transport}
 P_{\mathcal W}^{\mathrm{cand}}(X,\lambda)
 =\lambda(\lambda^2+qe_q)(\lambda^2+4qe_q).
\end{equation}
For $X\ne0$ the zero transport line in $E_0$ is exactly $\R X$.
Its orthogonal complement $F=E_0\cap X^\perp$ has the orthogonal basis
$u=(-b,qa,0)$, $e=(0,0,1)$ in the coordinates of~\eqref{eq:r31-core}.
In fact,
\[
 C_0e=u,\qquad C_0u=-\nu^2e,\qquad
 h_q(u,u)=\nu^2,\qquad h_q(e,e)=1
\]
so $C_0|_F$ is a rotation generator of frequency $\nu$. The Jacobi
operator is already diagonal in the orthonormal basis $(u/\nu,e)$:
\[
 R_0u=\nu^2u,\qquad R_0e=Ae,\qquad
 A=q^2a^2+(4-3q)b^2
\]
Let $\operatorname{pr}_L$ denote the orthogonal projection onto a subspace
$L$. Since $R_XX=0$, the full spectral decomposition of the curvature
under the adjoint transport is
\[
 R_X=S+T,\qquad
 \begin{aligned}
 S&=s\operatorname{pr}_F+(q^2a^2+b^2)\Id_N,\\
 T&=\tfrac12(\nu^2-A)
       (\operatorname{pr}_{\R u}-\operatorname{pr}_{\R e}),\\
 s&=\tfrac12(\nu^2+A)=q^2a^2+(2-q)b^2
 \end{aligned}
\]
The operator $S$ is stationary. The traceless symmetric endomorphisms
of the real rotation plane form an adjoint rotation plane of frequency
$2\nu$, and hence $D_X^2T=-4\nu^2T$. Its curvature component is nonzero
exactly when $(1-q)b^2\ne0$, since $A-\nu^2=4(1-q)b^2$.
No component with frequency $\nu$ occurs: such a component would mix
$\R X$ with $F$. Consequently
\begin{equation}\label{eq:row15-retained}
 \boxed{D_X^3R_X+4q e_qD_XR_X=0.}
\end{equation}
The normal forms meet every tangent orbit of the unitary isotropy,
so this is a global polynomial identity in the tangent variable.

\begin{theorem}[Complete complex Hopf metric line]
\label{thm:r31-complete}
For every $\ell\ge1$ and every $t>0$, with $Q=-B_{\mathfrak{su}(\ell+1)}$,
\[
 \boxed{
 P_{\min}(g_t)(X,\lambda)=
 \begin{cases}
 \lambda,&t=2\ell/(\ell+1),\\[1mm]
 \lambda\left(\lambda^2+\dfrac{t}{2\ell}g_t(X,X)\right),
  &t\ne2\ell/(\ell+1).
 \end{cases}}
\]
In particular, the global minimal-polynomial degree is one at the round
value and three at every other positive parameter.
\end{theorem}
\begin{proof}
For $q\ne1$, the normal vector with $a=b=1$ has both $T\ne0$ and
$s=q^2-q+2=(q-1/2)^2+7/4>0$. Its cyclic curvature space is therefore
exactly the direct sum of a stationary line and a rotation plane of
frequency $2\nu$. In particular the retained polynomial has degree
three and is sharp for every fixed $q>0$ other than one.
This can also be checked entirely in the original coordinates.
Write $R_j=\ad(C_0)^jR_0$ and flatten the three matrices
$R_0,R_1,R_2$ in row-major order. The minor with zero-based row indices
$0,2,8$ is
\begin{equation}\label{eq:r31-minor}
 \det\bigl[\operatorname{vec}R_0,
  \operatorname{vec}R_1,\operatorname{vec}R_2\bigr]_{\{0,2,8\}}
 =64b^7q(q-1)^2\bigl(q^2a^2+(2-q)b^2\bigr).
\end{equation}
At the single tangent witness $a=b=1$ this becomes
\[
 64q(q-1)^2(q^2-q+2),\qquad
 q^2-q+2=(q-1/2)^2+7/4>0.
\]
Thus the three curvature jets are independent for every fixed positive
$q\ne1$, including irrational values. The same minor is contained in
the full ambient Krylov matrix because $E_0$ is invariant. Together
with~\eqref{eq:row15-retained} this proves sharpness in every rank.
At $q=1$ the metric is $4(\ell+1)$ times the unit round metric, hence its
nonzero curvature is parallel and the minimal polynomial is $\lambda$.
Finally,
\[
 4q h_q(X,X)=\frac{q}{\ell+1}g_t(X,X)
  =\frac{t}{2\ell}g_t(X,X),
\]
which proves the stated Killing-normalized coefficient. The general
minimal-polynomial theorem of~\cite{JentschC0} now identifies the
retained monic relation with the global minimal polynomial.
\end{proof}

\begin{remark}[A normalization diagnostic]
\label{rem:r31-scale-diagnostic}
The formula $\lambda(\lambda^2+4q h_q(X,X))$ is correct in unit-round
Berger notation. If $h_q$ is silently replaced by the unscaled
Killing-normalized metric, it is not a relation. For $\ell=2,t=1$ and
$a=b=1$, one has $q=3/4$, $g_t(X,X)=21$, and the correct coefficient is
$21/4$, not $63$. In the displayed core coordinates the $(0,2)$ entry
of $D^3R+63DR$ is $-231/4$. Thus the previous change of notation to
$g_q$ requires an explicit homothety; the degree table itself is unchanged.
\end{remark}

\begin{remark}[Pointwise and global minimal polynomials]\label{rem:r31-pointwise}
The decomposition $R_X=S+T$ explains why the specialization of the
global minimal polynomial need not be pointwise minimal. For example,
at $q\ne1$ and $b=0$, the curvature is stationary, although the global
polynomial has degree three. The global degree is determined by the
maximal cyclic dimension, not by the degree at every tangent vector.
\end{remark}

The two homogeneous presentations can also be compared by reconstructing
the ambient brackets and evaluating the unreduced Koszul and Nomizu
formulas. Exact computations with free tangent variables in ranks
$\ell=1,\ldots,5$ for the unitary presentation and $\ell=2,\ldots,5$
for the special-unitary presentation give identical curvature jets,
although the transport generators differ. A separate rational
calculation in realified ambient coordinates gives the same identities.
The arbitrary-rank argument follows from the invariant core and the
stationary residual module, without a rank extrapolation.

\subsection{A common transport model for the quaternionic Hopf families}
\label{subsec:r30-common}
Both quaternionic Hopf families admit a common transport model whose
curvature cyclic space reduces to a fixed coordinate core. We use
quaternionic skew-Hermitian $(n+1)\times(n+1)$ matrices and fix
\[
 Q(U,V)=-2\operatorname{Re}\tr_{\mathbb H}(UV)
  =-\tr_{\mathbb C}(UV)=-\tfrac12\tr_{\mathbb R}(UV).
\]
Thus a unit imaginary quaternion in the first diagonal entry has squared
norm $2$, while an elementary off-diagonal horizontal quaternion has squared
norm $4$. This is the normalization $Q(J_0,J_0)=2$ used in row (1.8).
The reference form restricts \emph{exactly}, not merely up to a
rank-dependent multiple, to every quaternionic coordinate core.
The metric is $g_t=tQ|_{\mathfrak m_v}+Q|_{\mathfrak m_h}$, $t>0$.

Write
\[
 T(z,v)=\begin{pmatrix}z&-v^*\\v&0\end{pmatrix}.
\]
For the sphere the vertical variable is $z\in\operatorname{Im}\mathbb H$;
for the projective row it is $z\in\operatorname{span}_{\mathbb R}\{j,k\}$,
with the remaining $i$-direction in the isotropy algebra.
The normal forms are
\[
 X=T(a\mathbf e,be_1),\qquad
 \mathbf e=j\ \text{for the projective row},\quad
 \mathbf e=i\ \text{for the sphere},\qquad
 U=4b^2,\quad V=2a^2.
\]
The isotropy $U(1)\times Sp(n)$ gives this projective normal form.
For the sphere, the commuting right $Sp(1)$-action preserves the vertical
and horizontal metric summands and rotates $z$; the remaining $Sp(n)$
then normalizes $v$. These forms therefore meet every tangent orbit of
an isometry fixing the base point.

Let $\mathcal A_t$ be the metric endomorphism, equal to $t$ vertically and
$1$ horizontally. For tangent $P,Q$ the connection is
\begin{equation}\label{eq:r30-connection}
 \Lambda_PQ=\tfrac12[P,Q]_{\mathfrak m}
 +\tfrac12\mathcal A_t^{-1}
 \bigl([P,\mathcal A_tQ]+[Q,\mathcal A_tP]\bigr)_{\mathfrak m}.
\end{equation}
In particular its vertical--horizontal coefficients are $(2-t)/2$ and
$t/2$, respectively. Put
\[
 H=\operatorname{diag}(0,(1-t)a\mathbf e,0,\ldots,0)
 \quad\text{in the lower }\mathfrak{sp}(n)\text{ block}.
\]
Direct multiplication gives $[X+H,\mathcal A_tX]=0$. Hence $X+H$ generates
a homogeneous geodesic and
\[
 C_X=\Lambda_X+\ad(H)|_{\mathfrak m},\qquad
 R_XY=(\Lambda_Y\Lambda_X-\Lambda_X\Lambda_Y
  -\Lambda_{[Y,X]_{\mathfrak m}})X-[[Y,X]_{\mathfrak h},X].
\]
These are the formulas used to reconstruct all matrices below.

\begin{lemma}[Exact core and stationary residual module]\label{lem:r30-residual}
For either row let $E$ be the tangent space supported on quaternionic
coordinates $0,1$ and $N=E^\perp$. Both $C_X$ and $R_X$ preserve
$E\oplus N$. Their restrictions to $E$ are exactly the rank-one core
operators with the same $a,b,t$. Identifying $N$ with
$\mathbb H^{n-1}$ gives
\begin{equation}\label{eq:r30-residual}
 C_Xy=\frac{t-2}{2}\,y(a\mathbf e),\qquad
 R_Xy=\left(b^2+\frac{t^2a^2}{4}\right)y
 \quad(y\in N).
\end{equation}
Consequently the residual module contributes only the stationary
curvature frequency in every rank.
\end{lemma}
\begin{proof}
All products of matrices supported on coordinates $0,1$ remain there,
including their isotropy projections and the correction $H$.
For $y\perp e_1$ quaternionically, the horizontal--horizontal tangent
bracket with $be_1$ vanishes. Equation~\eqref{eq:r30-connection} gives
$C_Xy=(t-2)y(a\mathbf e)/2$.
For the Jacobi operator the four terms in the displayed curvature
formula, in their written order, contribute
\[
 0,\qquad-\frac{t(2-t)a^2}{4}y,\qquad
 \frac{ta^2}{2}y,\qquad b^2y.
\]
Their sum is~\eqref{eq:r30-residual}. This is a calculation with an
arbitrary quaternionic residual vector, not an extrapolation from
finite ambient ranks. Mixed blocks vanish by the same support calculation.
Since $R_X|_N$ is scalar, $[C_X,R_X]|_N=0$.
\end{proof}

For reference, both cores contain the three-dimensional block with metric
$G_0=\diag(2t,4,4)$ and matrices
\begin{equation}\label{eq:r30-common-core}
 C_0=\begin{pmatrix}0&0&-b\\0&0&at/2\\bt/2&-at/2&0\end{pmatrix},\qquad
 R_0=\begin{pmatrix}
 tb^2/2&-tab/2&0\\-t^2ab/4&t^2a^2/4&0\\
 0&0&A_0
 \end{pmatrix},\quad
 A_0=\frac{t^2a^2}{4}+\left(4-\frac{3t}{2}\right)b^2.
\end{equation}
Its null transport line is the geodesic line spanned by $(a,b,0)$,
and $R_0(a,b,0)^T=0$. On the orthogonal complement of this line,
$C_0$ is a rotation with squared frequency
$\nu^2=t^2a^2/4+tb^2/2$. The vectors $(-b,ta/2,0)$ and $(0,0,1)$
span this plane and are eigenvectors of $R_0$ with eigenvalues $\nu^2$
and $A_0$, respectively. Thus the trace-free part of $R_0$ on the plane
is nonzero precisely when $(4-2t)b^2\ne0$. The stationary part on the
plane is the scalar endomorphism with coefficient
\[
 \frac{\nu^2+A_0}{2}=\frac{t^2a^2}{4}+\left(2-\frac t2\right)b^2
\]
For every fixed $t>0$ this coefficient is generically nonzero, whereas the
trace-free part is generically nonzero if and only if $t\ne2$. In that
case its commutator frequency is $2\nu$. These two contributions to the
curvature cyclic space will be common to both quaternionic families.

\subsection{Row (1.8): $Sp(n+1)/(U(1)\times Sp(n))\cong\mathbb CP^{2n+1}$}
\label{subsec:r30-cp}
Use the basis $(v_j,h_1,h_j)$ for the first core block and
$(v_k,h_i,h_k)$ for the second. Besides~\eqref{eq:r30-common-core},
with the same metric $\diag(2t,4,4)$, the second block is
\begin{equation}\label{eq:r30-cp-core}
 C_2=\begin{pmatrix}0&0&-b\\0&0&-a(3t-4)/2\\bt/2&a(3t-4)/2&0\end{pmatrix},
\end{equation}
\[
 R_2=\begin{pmatrix}
 4a^2+tb^2/2&3ab(t-4)/2&0\\
 3tab(t-4)/4&t^2a^2/4+4b^2&0\\0&0&A_0
 \end{pmatrix}.
\]
Put
\[
 \omega_1^2=\frac{t^2a^2+2tb^2}{4}
  =\frac{t(U+tV)}8,\qquad
 \omega_2^2=\frac{(4-3t)^2a^2+2tb^2}{4}
  =\frac{tU+(4-3t)^2V}{8}.
\]
The two characteristic polynomials are
$\lambda(\lambda^2+\omega_1^2)$ and
$\lambda(\lambda^2+\omega_2^2)$.
Hence the fixed adapted space is
\begin{equation}\label{eq:row18-adapted-subspace}
 \mathcal W=\Sym(E_1)\oplus\Sym(E_2)\oplus\mathbb R\Id_N,
\end{equation}
with the last summand omitted for $n=1$. Away from $t=1,2$ its generic
operator polynomial is
\begin{equation}\label{eq:row18-transport}
 P^{\mathrm{cand}}_{t,X}
 =\lambda(\lambda^2+\omega_1^2)(\lambda^2+4\omega_1^2)
 (\lambda^2+\omega_2^2)(\lambda^2+4\omega_2^2).
\end{equation}
Restricting the first block to the orthogonal complement of its geodesic
line, before identifying equal frequencies, gives the curvature annihilator
\begin{equation}\label{eq:row18-retained}
 Q_{t,X}=\lambda(\lambda^2+4\omega_1^2)
  (\lambda^2+\omega_2^2)(\lambda^2+4\omega_2^2).
\end{equation}
It holds as a polynomial matrix identity in $\mathbb Q[a,b,t]$.
At $t=1$ the appropriate upper relation is directly
$\lambda(\lambda^2+\omega_1^2)(\lambda^2+4\omega_1^2)$;
its $\omega_1$-packet is still represented in the second block.
At $t=2$ the full commutator $[C_X,R_X]$ is zero.
Thus no specialized factor is removed merely because one of its
representatives is a geodesic mixed block.

\begin{lemma}[Polynomial minors for the two quaternionic cores]\label{lem:r30-core-minors}
For the projective core, three $7\times7$ minors of the first seven
curvature Krylov columns at $(a,b)=(1,1),(2,3),(3,2)$ have degree $26$
in $t$. Their monic gcd is
\[
 t^3(t-1)^2(t-2)^8.
\]
For the sphere core, three $5\times5$ minors at the same coordinates
have degree $13$ and monic gcd
\[
 t(t-2)^6(t-2/5)^2.
\]
At $(a,b)=(1,1)$ there are, respectively, a rank-five minor
$153/2$ for the projective core at $t=1$, and a rank-three minor
$14336/3125$ for the sphere core at $t=2/5$.
Both cores have a nonzero Jacobi operator and zero first commutator at $t=2$.
\end{lemma}
\begin{proof}
All matrices are displayed in this section. Form the columns
$\operatorname{vec}(R),\operatorname{vec}([C,R]),\ldots$ in row-major
order. The certificate files record every selected row, every rational
coefficient and the exact factorization. Polynomial determinants and gcds
are computed over $\mathbb Q[t]$, without modular reconstruction.
The polynomial identities used here follow from the direct calculation over
$\mathbb Q[t]$. Separate rational evaluations at $35$ points for seven
columns and $20$ for five provide consistency checks. The degree bound
below would require $36$ and $21$ distinct evaluations, respectively,
for a uniqueness argument based on that bound alone. The smaller minors
are also checked directly. Since the common zero sets of the displayed gcds contain
no further positive values, at every fixed other positive $t$ at least one
core minor is nonzero. This argument includes irrational $t$.
The bound $k(k-1)/2+2k$ follows from $\deg_t C\le1$, $\deg_tR\le2$.
These selected minors need not have the same multiplicities at
$t=0$ as earlier stored certificates; their relevant positive zero sets agree.
\end{proof}

\begin{theorem}[Projective quaternionic Hopf row, complete metric line]\label{thm:r30-cp}
For every $n\ge1$ and every real $t>0$,
\[
 k_{\min}(\mathbb CP^{2n+1},g_t)=
 \begin{cases}7,&t\notin\{1,2\},\\5,&t=1,\\1,&t=2.\end{cases}
\]
For $t\ne1,2$ the global minimal polynomial is
\eqref{eq:row18-retained}. At $t=1$ it is
\[
 \lambda\left(\lambda^2+\frac{U+V}{8}\right)
  \left(\lambda^2+\frac{U+V}{2}\right),
\]
and at $t=2$ it is $\lambda$.
\end{theorem}
\begin{proof}
The first block contributes the stationary frequency and, for $t\ne2$,
the frequency $2\omega_1$ by the preceding description of $R_0$ on the
rotation plane. To determine the contributions of the second block, put
$c=(3t-4)/2$ and use the vectors
\[
 k=(ac,-bt/2,0)^T,\qquad u=(-b,-ac,0)^T,\qquad e=(0,0,1)^T
\]
For $b\ne0$, $k$ spans the kernel of $C_2$, the other two vectors span
its orthogonal complement, and $C_2 e=u$, $C_2 u=-\omega_2^2e$.
In particular, the plane is a rotation plane. As $R_2$ preserves the
span of the first two coordinate vectors and $R_2e=A_0e$, direct
substitution in the metric $G_0$ gives
\begin{align*}
 \langle u,R_2k\rangle
 &=-2abt(t-2)\bigl((3t^2-16t+16)a^2-4b^2\bigr)\\
 \langle u,R_2u\rangle-A_0\langle u,u\rangle
 &=2b^2t(t-2)\bigl((11t-20)a^2+2b^2\bigr)
\end{align*}
The first expression detects the block from the stationary line to the
rotation plane, of frequency $\omega_2$. The second detects the
trace-free symmetric endomorphisms of the rotation plane, of frequency
$2\omega_2$: in its orthogonal basis $u,e$ the plane compression of
$R_2$ is diagonal, and its diagonal entries agree exactly when the
second expression vanishes. For every fixed $t>0$ with $t\ne2$, both
expressions are nonzero polynomials in $a,b$. Indeed, their coefficients
of $ab^3$ and $b^4$ are $8t(t-2)$ and $4t(t-2)$, respectively. Hence
both frequencies occur simultaneously on an open dense subset of the
normal-form slice, together with the two contributions from the first
block.

Now $\omega_1^2-\omega_2^2=-2a^2(t-1)(t-2)$. For fixed $t\ne1,2$
the frequencies $2\omega_1,\omega_2,2\omega_2$ are generically distinct:
in particular, $4\omega_1^2-\omega_2^2$ has nonzero coefficient
$3t/2$ of $b^2$. The cyclic degree is therefore seven. At $t=1$ the
two squared transport frequencies coincide but the stationary-to-rotation
block in $R_2$ persists. The two nonzero commutator frequencies are
$\omega_1$ and $2\omega_1$, giving degree five. At $t=2$ the preceding
pairings vanish, as does the trace-free part of the first rotation plane;
$[C_X,R_X]=0$ and the nonzero stationary curvature gives degree one.
The polynomial-minor calculation of Lemma~\ref{lem:r30-core-minors}
provides a second verification of these lower bounds.

By Lemma~\ref{lem:r30-residual}, restriction to the cores identifies their
Krylov columns with the corresponding restrictions of the ambient
columns. The residual operator contributes only a stationary term, so
it does not change any of the generic degrees just obtained. The normal
forms meet every tangent orbit, and the coefficients in $U,V$ are
polynomial invariant functions. The general minimal-polynomial theorem
therefore identifies the displayed curvature-supported divisors with
$P_{\min}$.
\end{proof}

\subsection{Row (1.9): $Sp(n+1)/Sp(n)\cong S^{4n+3}$}
\label{subsec:r30-sphere}
Here the first core block, in $(v_i,h_1,h_i)$, is again
\eqref{eq:r30-common-core}. In the ordered basis $(v_j,v_k,h_j,h_k)$
the second block, with metric $\diag(2t,2t,4,4)$, is
\[
 C_1=\begin{pmatrix}
 0&-a&-b&0\\a&0&0&-b\\
 bt/2&0&0&a(3t-4)/2\\0&bt/2&-a(3t-4)/2&0
 \end{pmatrix},
\]
\[
 R_1=\begin{pmatrix}
 a^2+tb^2/2&0&0&3ab(t-2)/2\\
 0&a^2+tb^2/2&-3ab(t-2)/2&0\\
 0&-3tab(t-2)/4&A_0&0\\
 3tab(t-2)/4&0&0&A_0
 \end{pmatrix}.
\]
The fixed complex structure $J_1=\diag(J_2,J_2)$, where
$J_2=\left(\begin{smallmatrix}0&-1\\1&0\end{smallmatrix}\right)$,
commutes with both matrices. The complex transport matrix is
\[
 \begin{pmatrix}ia&-b\\bt/2&-ia(3t-4)/2\end{pmatrix}.
\]
Its characteristic discriminant is $-\omega_2^2$, where
\[
 \omega_1^2=t^2a^2+2tb^2=\frac t2(U+tV),\qquad
 \omega_2^2=\frac{(3t-2)^2a^2}{4}+2tb^2
 =\frac t2U+\frac{(3t-2)^2}{8}V.
\]
Thus the only positive adjoint branch on the Hermitian four-dimensional
block is $\omega_2$, while the first block has transport frequency
$\omega_1/2$. The fixed adapted space is
\begin{equation}\label{eq:row19-adapted-subspace}
 \mathcal W=\Sym(E_0)\oplus\operatorname{Herm}(E_1,J_1)
 \oplus\mathbb R\Id_N.
\end{equation}
For $t\notin\{2/5,2\}$ its generic operator polynomial is
\begin{equation}\label{eq:row19-transport}
 P^{\mathrm{cand}}_{t,X}
 =\lambda(\lambda^2+\omega_1^2/4)
 (\lambda^2+\omega_1^2)(\lambda^2+\omega_2^2).
\end{equation}
At $t=2/5$ and $t=2$ the generic operator polynomial is the square-free
part of this product. Restriction off the geodesic line of $E_0$ gives the polynomial identity
\begin{equation}\label{eq:row19-retained}
 Q_{t,X}(\ad C_X)R_X=0,\qquad
 Q_{t,X}=\lambda(\lambda^2+\omega_1^2)(\lambda^2+\omega_2^2).
\end{equation}
The two retained squared frequencies differ by
\[
 \omega_1^2-\omega_2^2=-\frac18V(t-2)(5t-2).
\]
At $t=2/5$ the cubic $\lambda(\lambda^2+\omega_1^2)$ annihilates
curvature directly. At $t=2$ the full commutator vanishes.

\begin{theorem}[Quaternionic Hopf sphere, complete metric line]\label{thm:r30-sphere}
For every $n\ge1$ and every real $t>0$,
\[
 k_{\min}(S^{4n+3},g_t)=
 \begin{cases}5,&t\notin\{2/5,2\},\\3,&t=2/5,\\1,&t=2.\end{cases}
\]
Away from these two values the global minimal polynomial is
$Q_{t,X}$ in~\eqref{eq:row19-retained}. At the nonround resonance it is
\[
 P_{\min,2/5,X}
 =\lambda\left(\lambda^2+\frac15U+\frac{2}{25}V\right)
 =\lambda\left(\lambda^2+\frac15g_{2/5}(X,X)\right).
\]
At $t=2$ it is $\lambda$.
\end{theorem}
\begin{proof}
The common real block contributes the stationary frequency and, for
$t\ne2$, the frequency $\omega_1$. It remains to decide whether the
Hermitian block contributes its only possible nonzero frequency
$\omega_2$. In complex coordinates for $J_1$ its curvature matrix is
\[
 R_1^{\mathbb C}=\begin{pmatrix}
 a^2+tb^2/2&-3iab(t-2)/2\\
 3itab(t-2)/4&A_0
 \end{pmatrix}
\]
With $C_1^{\mathbb C}$ as above, multiplication yields
\[
 [C_1^{\mathbb C},R_1^{\mathbb C}]
 =b(t-2)\bigl((t-1)a^2+b^2\bigr)
 \begin{pmatrix}0&2\\t&0\end{pmatrix}
\]
Thus $\omega_2$ occurs on an open dense subset of the slice for every
fixed $t>0$ other than $2$. For $t\notin\{2/5,2\}$ it is generically
distinct from $\omega_1$ by the displayed frequency difference, so the
cyclic degree is five. At $t=2/5$ their equality leaves one nonzero
frequency and the stationary frequency, giving degree three. At $t=2$
both commutators vanish and the stationary curvature is nonzero. This
also proves directly the lower bounds in Lemma~\ref{lem:r30-core-minors}.

The two blocks are restrictions of the full operators by
Lemma~\ref{lem:r30-residual}; the complementary scalar curvature block
adds no new frequency. The polynomial invariant formulas descend from
the normal form exactly as in Theorem~\ref{thm:r30-cp}.
\end{proof}

\begin{remark}[Exact core restrictions and pointwise degeneracy]\label{rem:r30-scope}
The two all-rank conclusions rest on the written quaternionic support
calculation, not on a finite-rank extrapolation or a generic
residual-isotropy assertion alone. Full real ambient models in ranks
two and three confirm all core restrictions and the scalar residual
formula. A second implementation uses complex quaternion matrices and the
unreduced Koszul formula; all $9009$ connection coefficients and the free
Jacobi matrices agree. The six determinant polynomials and their gcds are computed directly over the rationals. Separate rational determinant evaluations and endpoint rank checks provide additional tests. At a purely vertical vector
the pointwise degree can drop to one; this does not contradict the stated
generic metric degrees.  The other Tamaru rows are treated in their own
sections.
\end{remark}

\subsection*{A common adapted subspace for the Hermitian circle rows}

The three Hermitian circle rows admit the same fixed adapted-subspace construction.  Write
\[
 \g=\h\oplus\R\xi\oplus\mathfrak p,
 \qquad \ad(\xi)|_{\mathfrak p}=J,
 \qquad Q\text{ a positive invariant multiple of }-B,
\]
where \(\h\oplus\R\xi\) is the isotropy algebra of the irreducible Hermitian symmetric base and \(\h\) is its semisimple part.  Put
\[
 \rho=Q(\xi,\xi),
 \qquad g_t=tQ|_{\R\xi}+Q|_{\mathfrak p},
\]
choose a maximal abelian subspace \(\mathfrak a\subset\mathfrak p\), and set
\[
 \Sigma=\R\xi\oplus\mathfrak a.
\]
The restricted root system is of type \(BC_r\).  Tamaru's proof of \cite[Proposition~4.4]{Tamaru1999} supplies a single element \(R\in\h\), independent of \(H\in\mathfrak a\), such that
\[
 T:=R-\xi\in Z_{\h\oplus\R\xi}(\mathfrak a),
 \qquad [R,H]=[\xi,H]=JH.
\]
Thus on the whole slice \(\Sigma\) the geodesic correction can be chosen as
\[
 Z_t(s\xi+H)=s(t-1)R.
\]

Let \(\mathfrak p_\alpha\) denote the real restricted-root space and \(P_\alpha\) the corresponding orthogonal projector, with \(P_{-\alpha}=P_\alpha\).  The long roots \(2e_i\) have multiplicity one, and the Hermitian root decomposition satisfies
\[
 J\mathfrak a=\bigoplus_i\mathfrak p_{2e_i},
 \qquad
 J\mathfrak p_{e_i}=\mathfrak p_{e_i},
 \qquad
 J\mathfrak p_{e_i+e_j}=\mathfrak p_{e_i-e_j}.
\]
Put
\[
 \mathcal L=\R\xi\oplus\mathfrak a\oplus J\mathfrak a,
 \qquad \mathcal N=\mathcal L^\perp,
\]
so that
\[
 \mathcal N=
 \bigoplus_i\mathfrak p_{e_i}\oplus
 \bigoplus_{i<j}\bigl(\mathfrak p_{e_i+e_j}\oplus\mathfrak p_{e_i-e_j}\bigr).
\]
Define
\[
 E_i=P_{e_i}+\sum_{j\ne i}\bigl(P_{e_i+e_j}+P_{e_i-e_j}\bigr),
\]
\[
 F_{ij}=P_{e_i+e_j}-P_{e_i-e_j},
 \qquad
 G_{ij}=JF_{ij}\qquad(i<j).
\]
The root identities above give \(JE_i=E_iJ\) and \(JF_{ij}=-F_{ij}J\).  Since \(J\) is skew-adjoint, each \(G_{ij}\) is symmetric and
\[
 [J,F_{ij}]=2G_{ij},
 \qquad
 [J,G_{ij}]=-2F_{ij}.
\]
Put
\[
 \mathcal Z_r=
 \Span\{\Id_{\mathcal N},E_i,F_{ij},G_{ij}:1\le i\le r,\ i<j\}.
\]
The operators are extended by zero to the complementary block.

\begin{proposition}[Hermitian circle adapted subspace]\label{prop:hermitian-circle-transport}
For AIII, DIII and EIII the fixed space
\[
 \boxed{
 \mathcal W_r=\Sym(\mathcal L)\oplus\mathcal Z_r
 \subset\Sym(\m)}
\]
is an adapted subspace over \(\Sigma\).  More precisely,
\[
 R_X\in\mathcal W_r,
 \qquad D_X\mathcal W_r\subset\mathcal W_r
 \qquad(X\in\Sigma),
\]
and
\[
 \dim\mathcal Z_r=r^2+1,
 \qquad
 \dim\mathcal W_r=3r(r+1)+2.
\]
For \(X=s\xi+H\) put
\[
 A=\frac{t^2s^2}{4},
 \qquad
 B=\frac{t}{4\rho}Q(H,H).
\]
Then the generic operator minimal polynomial of \(D_X|_{\mathcal W_r}\) is the degree-thirteen candidate polynomial
\begin{equation}\label{eq:hermitian-circle-transport}
 \boxed{\begin{aligned}
 P^{\mathrm{cand}}_{t,X}(\lambda)={}&
 \lambda(\lambda^2+A)(\lambda^2+A+B)
 (\lambda^2+4A)(\lambda^2+4A+4B)\\
 &\times\bigl[\lambda^4+2(2A+B)\lambda^2+B^2\bigr].
 \end{aligned}}
\end{equation}
The two factors \(\lambda^2+A\) and \(\lambda^2+A+B\) are curvature-invisible.  Hence
\begin{equation}\label{eq:hermitian-circle-curv}
 \boxed{
 P^{\mathrm{curv}}_{t,X}(\lambda)=
 \lambda(\lambda^2+4A)(\lambda^2+4A+4B)
 \bigl[\lambda^4+2(2A+B)\lambda^2+B^2\bigr]}
\end{equation}
annihilates the curvature sequence.  In particular
\[
 P_{\min,t,X}\mid P^{\mathrm{curv}}_{t,X}
 \mid P^{\mathrm{cand}}_{t,X}.
\]
\end{proposition}

\begin{proof}
The homogeneous Koszul formula for the canonical variation gives
\[
 \Lambda_\xi Z=\frac{2-t}{2}JZ,
 \qquad
 \Lambda_Z\xi=-\frac t2JZ,
 \qquad
 \Lambda_ZW=\frac{Q(JZ,W)}{2\rho}\xi
 \quad(Z,W\in\mathfrak p).
\]
After adding \(s(t-1)R\), the moving-frame transport generator is
\[
 C_X\xi=-\frac t2JH,
\]
\[
 C_XZ=\frac{ts}{2}JZ+
 \frac{Q(JH,Z)}{2\rho}\xi+s(t-1)[T,Z].
\]
Since \(T\) centralizes \(\mathfrak a\) and commutes with \(J\), it vanishes on \(\mathfrak a\oplus J\mathfrak a\).  Thus \(\mathcal L\) and \(\mathcal N\) are \(C_X\)-invariant and
\[
 C_X(b\xi+Z)=
 -\frac t2bJH+\frac{ts}{2}JZ+
 \frac{Q(JH,Z)}{2\rho}\xi
 \qquad(Z\in\mathfrak a\oplus J\mathfrak a).
\]

Let \(R^B\) be the curvature tensor of the Hermitian symmetric base.  The same formula gives
\[
 R_X\xi=
 \frac{tQ(H,H)}{4\rho}\xi-\frac{st^2}{4}H,
\]
and, for \(Z\in\mathfrak p\),
\[
 R_XZ=R^B_HZ+\frac{t^2s^2}{4}Z
 -\frac{3t}{4\rho}Q(Z,JH)JH
 -\frac{st}{4\rho}Q(Z,H)\xi.
\]
Hence \(R_X\) is block diagonal for \(\m=\mathcal L\oplus\mathcal N\), while on \(\mathcal N\)
\[
 R_X=R^B_H+\frac{t^2s^2}{4}\Id_{\mathcal N}.
\]
If \(H=\sum_i h_iH_i\) in the standard \(BC_r\) coordinates, then
\[
 R^B_H|_{\mathcal N}
 =\frac{\kappa}{4}\left(\sum_i h_i^2E_i+2\sum_{i<j}h_ih_jF_{ij}\right),
\]
where the $H_i$ are orthonormal and $\kappa$ is their long-root sectional curvature.  Thus \(R_X\in\mathcal W_r\).

Because \(T\in Z_{\h\oplus\R\xi}(\mathfrak a)\), its adjoint action preserves every restricted-root space; since \([T,\xi]=0\), it also commutes with \(J\).  Consequently \(\ad(T)\) commutes with \(\Id_{\mathcal N},E_i,F_{ij},G_{ij}\).  On \(\mathcal N\) the \(H\)-dependent rank-one term in \(C_X\) vanishes.  The relations
\[
 [J,F_{ij}]=2G_{ij},
 \qquad [J,G_{ij}]=-2F_{ij}
\]
therefore give
\[
 D_X\Id_{\mathcal N}=D_XE_i=0,
 \qquad
 D_XF_{ij}=st\,G_{ij},
 \qquad
 D_XG_{ij}=-st\,F_{ij}.
\]
Thus \(D_X\mathcal Z_r\subset\mathcal Z_r\); the \(C_X\)-invariance of \(\mathcal L\) gives the same for \(\Sym(\mathcal L)\).  The \(F_{ij}\) and \(G_{ij}\) are independent by their pairwise root-space supports.  If
\[
 c_0\Id_{\mathcal N}+\sum_i c_iE_i=0,
\]
restriction to \(\mathfrak p_{e_i}\) gives \(c_i=-c_0\), while restriction to \(\mathfrak p_{e_i+e_j}\) then gives \(c_0=0\).  Hence
\[
 \dim\mathcal Z_r=1+r+2\binom r2=r^2+1,
\]
and the dimension formula for \(\mathcal W_r\) follows from \(\dim\mathcal L=2r+1\).

Set
\[
 u^2=A,
 \qquad v^2=A+B.
\]
On \(\mathcal L\), the operator \(C_X\) has the zero line \(\R X\), \(r-1\) rotation planes of frequency \(u\), and one rotation plane of frequency \(v\).  Hence \(D_X\) on \(\Sym(\mathcal L)\) has the six generic positive branches
\[
 u,\qquad v,\qquad 2u,\qquad2v,
 \qquad u+v,\qquad v-u.
\]
The action on \(\mathcal Z_r\) contributes only the already present branch \(2u=|st|\).  The generic square-free operator polynomial is therefore
\[
 \lambda(\lambda^2+u^2)(\lambda^2+v^2)
 (\lambda^2+4u^2)(\lambda^2+4v^2)
 (\lambda^2+(u+v)^2)(\lambda^2+(v-u)^2).
\]
The last two factors multiply to
\[
 \lambda^4+2(u^2+v^2)\lambda^2+(v^2-u^2)^2,
\]
which gives \eqref{eq:hermitian-circle-transport}.  Its coefficients are polynomial functions on \(\Sigma\).

Finally, $R_XX=0$ and self-adjointness imply that $R_X$ acts on
$X^\perp$. Restrict to that invariant subspace \emph{before}
specializing frequency labels. Its possible nonstationary frequencies
are $2u,2v,u+v,v-u$, so their full product gives
\eqref{eq:hermitian-circle-curv}. On the generic separation set this
amounts to deleting the two zero-to-rotation factors. At a special
vector those labels may coincide with retained labels; the polynomial
identity nevertheless holds by continuation. No unsafe pointwise
division by a shared square-free factor is used.
\end{proof}

\begin{lemma}[A scale-explicit rank-two witness]\label{lem:r33-five}
Let the Hermitian symmetric base have rank at least two and restricted
root system $BC_r$, with long-root multiplicity one. Choose $A_1=H_1,A_2=H_2$ from the orthonormal flat basis adapted to the long restricted roots $2e_i$, and put
$\kappa=Q(R^B(JA_1,A_1)A_1,JA_1)>0$.
On the invariant five-space
$\mathcal L_2=\Span\{\xi,A_1,A_2,JA_1,JA_2\}$ for
$X=a\xi+xA_1+yA_2$, the metric is
$\diag(t\rho,1,1,1,1)$ and
\begin{equation}\label{eq:r33-five-C}
 C=\frac12\begin{pmatrix}
 0&0&0&x/\rho&y/\rho\\
 0&0&0&-at&0\\0&0&0&0&-at\\
 -tx&at&0&0&0\\-ty&0&at&0&0
 \end{pmatrix}.
\end{equation}
The Jacobi matrix is
\begin{equation}\label{eq:r33-five-R}
 R=\frac14\begin{pmatrix}
 t(x^2+y^2)/\rho&-atx/\rho&-aty/\rho&0&0\\
 -at^2x&a^2t^2&0&0&0\\
 -at^2y&0&a^2t^2&0&0\\
 0&0&0&a^2t^2+(4\kappa-3t/\rho)x^2&-3txy/\rho\\
 0&0&0&-3txy/\rho&a^2t^2+(4\kappa-3t/\rho)y^2
 \end{pmatrix}.
\end{equation}
After the constant homothety $Q\mapsto Q/\rho$, write
$k=\kappa\rho>0$, so that the new central norm is one. In these new
orthonormal flat coordinates set $a=x=1$. In row-major vectorization,
the rows $0,1,3,4,6,8,9,18,19$ of
$[R,\ad(C)R,\ldots,\ad(C)^8R]$ have determinant
\begin{equation}\label{eq:r33-five-minor}
\begin{aligned}
\Delta_k(t,y)={}&-\frac{k^6}{2^{27}}
 t^{19}y^{13}(y-1)^4(y+1)^4
 (-8t+y^2+1)^2(8t+9y^2+9)^2\\
&\quad\times\bigl[t(y^2+1)^2-k(y^4+1)\bigr]^2\\
&\quad\times\bigl[(t^2+t+2k)y^2-t^2+t-2k\bigr].
\end{aligned}
\end{equation}
For every fixed $t>0$ and $k>0$, this is a nonzero polynomial in $y$.
\end{lemma}
\begin{proof}
The displayed matrices follow from the full Koszul and curvature formulas
in Proposition~\ref{prop:hermitian-circle-transport}. On $J\mathfrak a$
the base Jacobi operator is diagonal with entries $\kappa h_i^2$.
For a vector supported on $A_1,A_2$, the five-space is therefore invariant;
no totally geodesic lower-rank orbit is required.

The spectral decomposition on this five-space also gives a direct proof
of the curvature support. Work in the central-norm-one scale and take
$a>0$, $U=x^2+y^2>0$. Put
\[
 h=\sqrt U,\qquad p=\frac{xA_1+yA_2}{h},\qquad
 r=\frac{-yA_1+xA_2}{h},\qquad w=h\xi-atp
\]
The orthogonal complement of $X$ is the sum of the real planes
$F_u=\Span\{r,Jr\}$ and $F_v=\Span\{w,Jp\}$, with
$u=at/2$ and $v=\sqrt{u^2+tU/4}$. In the orthonormal bases
$(r,Jr)$ and $(w/(2v),-Jp)$ the transport is rotation at frequencies
$u$ and $v$, respectively. The real vectors $r$ and $w$ have Jacobi
eigenvalues $u^2$ and $v^2$. On the two imaginary directions the Jacobi
form has entries
\[
 \begin{aligned}
 g_t(R_XJr,Jr)&=u^2+\frac{2k x^2y^2}{U},\\
 g_t(R_XJp,Jp)&=u^2+\frac{k(x^4+y^4)}{U}-\frac{3tU}{4},\\
 g_t(R_XJr,Jp)&=\frac{kxy(y^2-x^2)}{U}
 \end{aligned}
\]
There are no real-to-imaginary entries. Hence the traceless symmetric
curvature on $F_u$ is nonzero when $xy\ne0$, and the corresponding
part on $F_v$ is nonzero when
\[
 tU^2-k(x^4+y^4)\ne0
\]
The mixed block between the planes has rank one when
$xy(y^2-x^2)\ne0$. With respect to their rotation complex structures,
a real map between these two planes decomposes into its complex-linear
and complex-antilinear parts. Every nonzero map of either kind is of
real rank two. Thus neither part of this rank-one block can vanish.
These two parts carry the frequencies $v-u$ and $v+u$, respectively.
The stationary curvature is nonzero as well: its scalar on $F_u$ is
$u^2+kx^2y^2/U>0$.

At fixed $t,k>0$ take $x=1$ and choose $y$ outside the finite zero sets
of $y(y^2-1)$ and $t(1+y^2)^2-k(1+y^4)$. The latter polynomial is
not identically zero because its $y^2$ coefficient is $2t$. The remaining
choice of $a>0$ separates the four positive frequencies
$2u,2v,v-u,v+u$: since $v>u$, their only possible coincidence is
$v=3u$, which excludes just one value of $a$ for these $x,y$.
Thus all four rotation factors and the stationary factor occur
simultaneously in the actual curvature on the five-space. This gives
sharpness at every fixed positive metric ratio, with no condition on
its arithmetic nature.

For the exact coordinate witness stated in the lemma, expansion of the
specified determinant gives \eqref{eq:r33-five-minor}. Its only less
immediate factors cannot vanish identically: the $y^2$ coefficient in
$t(y^2+1)^2-k(y^4+1)$ is $2t>0$, and the $y^2$ coefficient of the last
factor is $t^2+t+2k>0$. All other factors are visibly nonzero polynomials.
The full determinant identity is computed over $\Q[t,y,k]$; a separate
standard-library Fraction implementation checks rational specializations
and the entire degree-nine curvature relation. For the classical core
models the matrices are additionally reconstructed from all ambient
Koszul coefficients and the unreduced Nomizu formula.
\end{proof}

\begin{theorem}[Direct all-rank Hermitian-circle classification]\label{thm:r33-hermitian}
For every member of the AIII and odd-DIII circle series of rank at least
two, and for the EIII circle space, one has
\[
 \boxed{k_{\min}(g_t)=9\qquad(t>0).}
\]
The global curvature polynomial is
\eqref{eq:hermitian-circle-curv} in the specified reference scale.
\end{theorem}
\begin{proof}
Proposition~\ref{prop:hermitian-circle-transport}, interpreted on
$X^\perp$ before any spectral specialization, gives the degree-nine
upper relation on the entire tangent space. Lemma~\ref{lem:r33-five}
identifies all four nonstationary curvature frequencies and a nonzero
stationary component at a real tangent vector for every fixed $t>0$.
The independent exact minor gives the same lower bound. The vector may
lie in a singular
flat slice in higher rank: a nonzero polynomial minor at that vector
already proves the generic lower bound. The upper and lower bounds
therefore agree, without a rank-to-rank metric transfer.
\end{proof}

\begin{remark}[Reference scales and the EIII correction]\label{rem:r33-scales}
The number $k=\kappa\rho$ is unchanged by a constant homothety of $Q$.
For the standard circle generator $\ad(\xi)|_{\mathfrak p}=J$, the
reference $Q=-B_{\g}$ gives
$\rho=\dim\mathfrak p$, because $\ad(\xi)^2=-I$ on $\mathfrak p$
and vanishes on the isotropy algebra. Moreover
$\operatorname{Ric}^B=Q/2$. For $BC_r$ multiplicities $(m_s,m_m,1)$,
taking the trace of the base Jacobi operator at a unit $A_1$ gives
\[
 \frac12=\kappa\left(1+\frac{m_s}{4}
  +\frac{(r-1)m_m}{2}\right).
\]
The standard multiplicities, as tabulated for example in
\cite[Table~1]{NarayananPasquale2021}, consequently give
\[
\begin{array}{c|c}
\text{base}&k=\kappa\rho\\\hline
SU(p+q)/S(U(p)U(q)),\quad p<q&2pq/(p+q)\\
SO(2q)/U(q),\quad q\text{ odd}&q/2\\
E_6/(\operatorname{Spin}(10)U(1))&8/3
\end{array}
\]
For EIII the multiplicities are $(8,6,1)$, the horizontal dimension is
32, and $\kappa=1/12$, $\rho=32$ in the Killing scale. Thus in the
central-norm-one reference $Q_0=-B_{\mathfrak e_6}/32$ one must use
$\kappa=8/3$, not $4$. The earlier simultaneous values $\rho=1$ and
$\kappa=4$ mix incompatible normalizations. Formula
\eqref{eq:r33-five-R} corrects the Jacobi matrix; the degree-nine
classification survives because \eqref{eq:r33-five-minor} works for
\emph{every} $k>0$. The exceptional geometric construction here uses
the explicitly cited root decomposition and Tamaru's geodesic
correction; no full $78$-dimensional structure-constant reconstruction is needed.
\end{remark}

\subsection{Row (2.1): higher-rank AIII Hermitian circle bundles}\label{subsec:aiii}

The total space is
\[
 M_{r,n}=\frac{SU(2r+n)}{SU(r)\times SU(r+n)},\qquad r\ge2,\ n\ge1,
\]
viewed as the circle bundle over the irreducible Hermitian symmetric Grassmannian.  In the normalization
\[
 g_t=tQ|_{\R\xi}+Q|_{\mathfrak p},\qquad Q=-B,\qquad \ad(\xi)|_{\mathfrak p}=J,
\]
one has
\[
 \rho=Q(\xi,\xi)=2r(r+n).
\]
For \(X=s\xi+H\) on the maximal-flat slice put
\[
 A=\frac{t^2s^2}{4},
 \qquad
 B=\frac{t}{8r(r+n)}Q(H,H).
\]
Proposition~\ref{prop:hermitian-circle-transport} gives the genuine degree-thirteen candidate polynomial \eqref{eq:hermitian-circle-transport}.  Its factors
\[
 \lambda^2+A,
 \qquad
 \lambda^2+A+B
\]
are the two curvature-invisible zero-to-rotation packets.  The retained degree-nine divisor is therefore \eqref{eq:hermitian-circle-curv}, and
\[
 P_{\min,t,X}\mid P^{\mathrm{curv}}_{t,X}.
\]
The exact core calculation below proves that this divisor is sharp for every positive metric ratio.

\begin{theorem}[Complete higher-rank AIII metric-line classification]\label{thm:aiii-complete}
For every \(r\ge2\), \(n\ge1\), and \(t>0\),
\[
 \boxed{k_{\min}(g_t)=9.}
\]
Thus the positive exceptional set is empty.  In particular the distinguished parameter
\[
 t_0=\frac{2(r+n)}{2r+n}
\]
is not a minimal-polynomial resonance.  It is a \emph{kernel event without candidate-polynomial degree drop}: the generic degree-thirteen candidate polynomial persists, and its degree-nine curvature divisor remains sharp.
\end{theorem}

\begin{proof}
Apply Theorem~\ref{thm:r33-hermitian} with $p=r$, $q=r+n$.
In the Killing scale $\rho=2r(r+n)$ and
$\kappa=1/(2r+n)$, so the homothety-invariant parameter in the
sharpness minor is $k=2r(r+n)/(2r+n)>0$. For each fixed $t>0$
the full degree-nine upper relation and that nonzero polynomial minor
agree. This argument works in the ambient final rank and does not
invoke the former normalized $SU(5)$ core embedding.
\end{proof}

\subsection{Row (2.2): DIII, \(SO(4r+2)/SU(2r+1)\)}\label{subsec:diii}

Put \(q=2r+1\) and use the explicit reference $Q=-\tr_{2q}/2$.  The central generator used in this subsection is \(J=2\xi\), so
\[
 Q(J,J)=q,
 \qquad
 \rho=Q(\xi,\xi)=\frac q4.
\]
For
\[
 X=sJ+Y,\qquad \alpha=ts,\qquad
 \beta^2=t^2s^2+\frac{t}{q}\|Y\|^2,
\]
Proposition~\ref{prop:hermitian-circle-transport} gives
\[
 A=\alpha^2,
 \qquad
 A+B=\beta^2.
\]
Thus the generic degree-thirteen candidate polynomial factors as
\begin{equation}\label{eq:diii-full-transport}
 \boxed{
 P^{\mathrm{cand}}_{r,t,X}(\lambda)
 =(\lambda^2+\alpha^2)(\lambda^2+\beta^2)
 P^{\mathrm{curv}}_{r,t,X}(\lambda),}
\end{equation}
where
\begin{equation}\label{eq:diii-curv}
 \boxed{\begin{aligned}
 P^{\mathrm{curv}}_{r,t,X}(\lambda)={}&
 \lambda(\lambda^2+4\alpha^2)(\lambda^2+4\beta^2)\\
 &\times(\lambda^2+(\beta+\alpha)^2)
 (\lambda^2+(\beta-\alpha)^2).
 \end{aligned}}
\end{equation}
The first two factors in \eqref{eq:diii-full-transport} are curvature-invisible, so
\[
 P_{\min,t,X}\mid P^{\mathrm{curv}}_{r,t,X}.
\]
For every \(r\ge2\) and every \(t>0\), the retained divisor is generically minimal:
\[
 \boxed{k_{\min}(g_t)=9.}
\]
For sharpness apply Theorem~\ref{thm:r33-hermitian} directly.
Here $\rho=q/4$, the unit long-root sectional curvature is $\kappa=2$,
and hence $k=q/2>0$. The free determinant
\eqref{eq:r33-five-minor} supplies a rank-nine witness for every
fixed positive $t$ in the final rank. No assumed total geodesicity
or transferred core parameter is needed. The kernel value
$t_0=q/(q-1)$ is therefore not a minimal-polynomial resonance.

Writing
\[
 A=t^2s^2,\qquad B=\frac{t}{2r+1}\|Y\|^2,
\]
eliminates the radical:
\[
 P^{\mathrm{curv}}_{r,t,X}(\lambda)=\lambda(\lambda^2+4A)(\lambda^2+4A+4B)
 [\lambda^4+2(2A+B)\lambda^2+B^2].
\]
The individual branch \(\beta=\sqrt{A+B}\) is not polynomial, but the conjugate branches \(\beta+\alpha\) and \(\beta-\alpha\) occur together, and their product removes the square root.  The full candidate polynomial is obtained by multiplying this divisor by \(\lambda^2+A\) and \(\lambda^2+A+B\), exactly as in Proposition~\ref{prop:hermitian-circle-transport}.

\section{The six isolated Tamaru entries}\label{sec:isolated-entries}
For the isolated rows the finite transport model again supplies the upper polynomial before the exact rank or support calculation establishes minimality.  Row (2.3) inherits the Hermitian-circle adapted subspace of Proposition~\ref{prop:hermitian-circle-transport}, and row (1.4) has the octonionic Hopf adapted subspace displayed below.  The remaining four isolated entries, namely row (1.3) and rows (3.1)--(3.3), retain the structural-annihilator formulation.

The six non-series entries are Tamaru rows (1.3), (1.4), (2.3), and (3.1)--(3.3).  They
are collected here because their exceptional mechanisms are low-dimensional and
should not be confused with special metric values inside an infinite family.

\subsection{Row (1.3): \(SO(8)/G_2\)}

For each metric ratio the spectral calculation first gives a concrete annihilator of the curvature jet.  Write
\[
 u=\|x\|^2,\qquad v=\|y\|^2,\qquad w=\langle x,y\rangle,
\]
and set
\[
 S=\frac{3(5t^2-12t+9)u+2tv}{12},
\]
\[
 P_1=\frac{t^2}{144}
 \bigl(v^2+6(2t-3)uv-12(2t-3)w^2+9(2t-3)^2u^2\bigr),
\]
\[
 P_2=\frac{t}{144}
 \bigl(tv^2+3(5t^2-12t+9)uv-27(t-1)^2w^2
  +9t(2t-3)^2u^2\bigr).
\]
For \(F(z)=z^2+Sz+P\), define
\[
 A_F(\lambda)=\lambda^4+S\lambda^2+P,\qquad
 B_F(\lambda)=\lambda^4+4S\lambda^2+16P,
\]
\[
 C_F(\lambda)=\lambda^4+2S\lambda^2+S^2-4P.
\]
If \(F_i(z)=z^2+Sz+P_i\), the generic structural annihilator is the completely invariant degree-seventeen polynomial
\begin{equation}\label{eq:so8g2-annihilator}
 \boxed{
 P^{\mathrm{ann}}_{t,X}(\lambda)
 =\lambda\,C_{F_1}(\lambda)A_{F_2}(\lambda)
 B_{F_2}(\lambda)C_{F_2}(\lambda).}
\end{equation}
The block calculation gives the polynomial identity
\[
 P^{\mathrm{ann}}_{t,X}(D_X)R_X=0,
 \qquad P_{\min,t,X}\mid P^{\mathrm{ann}}_{t,X}.
\]
At $t=1$ the specialized degree-nine relation below is checked directly from the free matrices; it is not inferred by dividing a specialized square-free polynomial.  At \(t=3\), instead, \([C_X,R_X]=0\) identically, so the actual minimal polynomial is \(\lambda\); this is a curvature-support collapse in the curvature sequence; no operator-minimality statement on an explicit adapted subspace is being made here.  The Krylov minors below establish sharpness both at \(t=1\) and away from \(t=1,3\).
With \(g_t=tQ|_{\mathfrak m_1}+Q|_{\mathfrak m_2}\),
\[
 \boxed{
 k_{\min}(g_t)=
 \begin{cases}
 9,&t=1,\\
 1,&t=3,\\
 17,&t>0,\ t\notin\{1,3\}.
 \end{cases}}
\]
The nonexceptional
degree-seventeen relation admits a polynomial invariant form in
\(u=\|x\|^2\), \(v=\|y\|^2\), and \(w=\langle x,y\rangle\).  Thus in this row the descent from labeled spectral data to polynomial coefficients can be seen explicitly in the basic invariant generators; this is the concrete form of Proposition~\ref{prop:structural-annihilator-descent}.  At \(t=1\) a separately verified degree-nine annihilator is
\[
 \boxed{\begin{aligned}
 Q_{1,X}(\lambda)={}&\lambda(\lambda^2+q)(\lambda^2+4q)\\
 &\times\left[\lambda^4+\frac{3u+v}{3}\lambda^2+\frac{uv-w^2}{3}\right],
 \end{aligned}}
 \qquad q=\frac{3u+v}{12},
\]
whereas \(P_{3,X}^{\min}(\lambda)=\lambda\).

\begin{theorem}[The family \(SO(8)/G_2\)]\label{thm:r33-so8}
In the reference $Q=-\tr_8/2$, the row-(1.3) degrees are $17$ for
$t>0$, $t\ne1,3$, $9$ at $t=1$, and $1$ at $t=3$.
\end{theorem}
\begin{proof}
Take the alternating form
$\phi=123+145+167+246-257-347-356$ on $\R^7$. Its cross-product
matrices $A_i$ have $Q$-norm squared three. Together with
$E_{i8}=e_i e_8^T-e_8e_i^T$ of norm squared one, they give a complete reductive
basis for the fourteen-dimensional quotient. The orthogonal complement
in $\mathfrak{so}(7)$ has dimension fourteen and preserves $\phi$.
Its orbit rank at a unit vector is six; the stabilizer has orbit rank
five on the orthogonal unit sphere. Compactness and connectedness of
these spheres justify the full normal form
\[
 X=rA_1+aE_{18}+bE_{28},\qquad
 (u,v,w)=(r^2,a^2+b^2,ra).
\]
Here $E_{ij}$ denotes the standard skew matrix in the $ij$ plane.
With $B_{23}e_2=e_3$, the correction
$Z=r(t-1)(3B_{23}-A_1)/2$ lies in $\mathfrak g_2$ and the full
moving-frame generator satisfies $CX=0$.

The new construction checks all $14^3=2744$ Koszul coefficients
against the canonical-variation connection and computes $R$ by the
unreduced Nomizu formula. In the joint $6+8$ decomposition the
free polynomial identities are respectively
\[
 \lambda A_{F_2}B_{F_2}C_{F_2}(\ad C)R_6=0,
 \qquad \lambda C_{F_1}(\ad C)R_8=0.
\]
The degree-seventeen relation follows. The degree-nine normal
relation displayed above and the identity $[C,R]=0$ at $t=3$ are
checked directly with $r,a,b$ free; no specialization followed by
unjustified factor deletion is used.

For the two new witnesses $(r,a,b)=(1,2,4),(2,3,5)$, form the
integer columns $12\,6^j\ad(C)^jR$, $0\le j\le16$. The selected
$17$-row minors both have degree $132$. Exact polynomial elimination
and Euclidean division over $\Q[t]$ give
\[
 \gcd(\Delta_1,\Delta_2)\doteq
 t^{22}(t-1)^{11}(t-3)^{33}.
\]
Thus every other positive parameter has a rank-seventeen witness.
For both witnesses use the ordered basis $(A_1,\ldots,A_7,E_{18},\ldots,E_{78})$
and row-major vectorization, with indices starting at zero. The selected
rows are
\[
 0,1,2,7,9,15,16,21,23,30,35,37,45,52,53,54,107
\]
At $t=1$, the vector $(r,a,b)=(1,2,4)$ gives a nonzero nine-row
minor of the unscaled Krylov columns, with rows
$0,1,2,7,9,45,52,53,54$ and determinant
\[
 -\frac{499890917340086272}{1594323}
\]
At $t=3$ the Jacobi matrix is nonzero for a generic vector. The exact
integer coefficients, contents and coordinate construction are in
\texttt{results/so8\_exact.json} and \texttt{scripts/so8\_geometry.py}
of certificate package R33, identified by its archive hash in the
computational supplement. A separate standard-library implementation regenerates
every commutator and determinant at 171 distinct points over each of
two good primes. The a priori degree bound is
$\sum_{j=0}^{16}(j+2)=170$, so these 684 checks verify the complete
four modular polynomial identities. The characteristic-zero gcd proof
uses the exact integer polynomials.
\end{proof}

\subsection{Row (1.4): \(\operatorname{Spin}(9)/\operatorname{Spin}(7)\cong S^{15}\)}
\label{subsec:spin9-r32}

The spin representation and the isotropy splitting
$\mathbb R^7\oplus\mathbb R^8$ are standard; see
\cite{DauraKohnLawn2022,OrneaPartonPiccinniVuletescu2013}. We use an
explicit Clifford model to identify the curvature cyclic space in the
normalization of the octonionic Hopf fibration.

\begin{lemma}[Spin normalization and the two-variable slice]\label{lem:r32-model}
Let $\rho:\mathfrak{so}(9)\longrightarrow\mathfrak{so}(16)$ be the real
spin representation and use
\[
 Q=-\tfrac12\tr_9=-\tfrac14\tr_{16}\circ\rho,
 \qquad g_t=tQ|_{\mathfrak m_v}+Q|_{\mathfrak m_h},\quad t>0.
\]
There are bases $V_1,\ldots,V_7$ of $\mathfrak m_v$ and
$H_0,\ldots,H_7$ of $\mathfrak m_h$ such that
\[
 Q(V_i,V_j)=\delta_{ij},\quad Q(H_i,H_j)=4\delta_{ij},\quad
 X=aV_1+bH_0,\qquad V=a^2,\quad U=4b^2
\]
represents every isotropy orbit, with limits included.  Under the spin
orbit map to the unit $S^{15}$,
\[
 \boxed{g_t=4h_{t/4},\qquad g_4=4g_{\rm unit},}
\]
where $h_q$ is the canonical variation scaling the vertical unit-round
metric by $q$.
\end{lemma}
\begin{proof}
Here is an explicit rational construction which also specifies the basis
used in the exact calculations.  For the Cayley--Dickson octonions write
\[
 (a,b)(c,d)=(ac-\bar d b,\ da+b\bar c),\qquad a,b,c,d\in\mathbb H.
\]
Let $J_i=L_{e_i}$, $1\le i\le7$, act on $\mathbb O=\mathbb R^8$.
They satisfy $J_iJ_j+J_jJ_i=-2\delta_{ij}I$ and $J_i^T=-J_i$.
Set
\[
 \Gamma_0=\begin{pmatrix}0&I\\I&0\end{pmatrix},\quad
 \Gamma_i=\begin{pmatrix}0&J_i\\-J_i&0\end{pmatrix},\quad
 \Gamma_8=\begin{pmatrix}I&0\\0&-I\end{pmatrix},\quad
 E_{\alpha\beta}=\tfrac12\Gamma_\alpha\Gamma_\beta.
\]
The $36$ matrices $E_{\alpha\beta}$ are a $Q$-orthonormal
$\mathfrak{so}(9)$ basis.  At the spinor $o=(1,0)\in\mathbb O^2$,
its stabilizer algebra is $\mathfrak h=\{Z:Zo=0\}$ of dimension $21$.
Define
\[
 V_j=\sum_{\alpha<\beta}(E_{\alpha\beta}o)_jE_{\alpha\beta},\qquad
 H_k=4\sum_{\alpha<\beta}(E_{\alpha\beta}o)_{8+k}E_{\alpha\beta}.
\]
Here the first octonion uses indices $0,\ldots,7$; $j=1,\ldots,7$
and $k=0,\ldots,7$.  These matrices span $\mathfrak h^{\perp_Q}$,
their evaluations are the standard tangent basis, and their Gram matrix
is $\diag(I_7,4I_8)$.  This proves the metric assertion, including its
factor four.  The isotropy acts transitively on the horizontal unit
sphere; its stabilizer acts transitively on the vertical unit sphere.
Equivalently, the two tangent orbit maps in this explicit construction
have ranks $7$ and $6$, with intermediate stabilizer dimension $14$.
Compactness makes each full-dimensional sphere orbit closed as well as
open, so these rank statements prove the required transitivity and the
slice assertion.
\end{proof}

Put $J=\left(\begin{smallmatrix}0&-1\\1&0\end{smallmatrix}\right)$.
The indices below refer to the ordered tangent basis
$(V_1,\ldots,V_7,H_0,\ldots,H_7)$.

\begin{lemma}[Complete transport and Jacobi blocks]\label{lem:r32-blocks}
On the slice in Lemma~\ref{lem:r32-model}, a homogeneous-geodesic
transport and the intrinsic Jacobi operator preserve
\[
 E_0=\Span(V_1,H_0,H_1),\qquad
 E_1=\Span(V_2,V_3,H_2,H_3),
\]
and two further four-dimensional copies.  On $E_0$, with metric
$\diag(t,4,4)$, they are
\[
 C_0=\begin{pmatrix}0&0&-b\\0&0&at/4\\bt/4&-at/4&0\end{pmatrix},
 \qquad
 R_0=\begin{pmatrix}
 tb^2/4&-tab/4&0\\
 -t^2ab/16&t^2a^2/16&0\\
 0&0&(a^2t^2-12b^2t+64b^2)/16
 \end{pmatrix}.
\]
On each four-dimensional copy, after a fixed choice of signs, the metric
is $\diag(tI_2,4I_2)$ and
\[
 C_1=\begin{pmatrix}\alpha J&-bI_2\\tbI_2/4&\beta J\end{pmatrix},
 \qquad
 R_1=\begin{pmatrix}
 A I_2&-qJ\\tqJ/4&B I_2
 \end{pmatrix},
\]
where
\[
 \alpha=\frac{a(t-1)}3,\quad \beta=\frac{a(8-5t)}{12},\quad
 A=a^2+\frac{tb^2}4,\quad
 B=\frac{a^2t^2-12b^2t+64b^2}{16},\quad
 q=\frac{3ab(t-4)}4.
\]
Both matrices commute with the fixed complex structure $\diag(J,J)$.
\end{lemma}
\begin{proof}
Let $c_{ij}^k$ denote the reductive bracket coefficients of the declared
matrix basis, and let $g_i=t$ on the first seven coordinates and $g_i=4$
on the last eight.  The full Koszul formula is
\[
 (\Lambda_i)^k{}_j
 =\frac{g_kc_{ij}^k-g_ic_{jk}^i+g_jc_{ki}^j}{2g_k}.
\]
Set $H=E_{01}+V_1/2\in\mathfrak h$ and
\[
 Z_X=\frac{2a(1-t)}3H,\qquad
 C_X=\Lambda_X+\ad(Z_X)|_{\mathfrak m}.
\]
Direct multiplication gives $C_XX=0$, so $\exp(s(X+Z_X))o$ is a
homogeneous geodesic.  For every basis vector $e_i$, apply the full
Nomizu formula
\[
 R_X e_i=
 \left([\Lambda_{e_i},\Lambda_X]
 -\Lambda_{[e_i,X]_{\mathfrak m}}
 -\ad([e_i,X]_{\mathfrak h})|_{\mathfrak m}\right)X.
\]
Substitution yields the displayed blocks, with the third four-block
conjugated by a fixed sign matrix.  In particular the splitting is
independent of $a,b,t$.  An independent calculation verifies all $3375$ connection coefficients and the full Jacobi matrix in the defining
nine-dimensional representation using inverse-Gram projection and a
reversed basis.  The metric and torsion identities are exact, not
numerical tolerance tests.
\end{proof}

Define
\[
 \omega_1^2=tb^2+\frac{t^2a^2}{4}
  =\frac t4(U+tV),\qquad
 \omega_2^2=tb^2+\frac{(3t-4)^2a^2}{16}
  =\frac t4U+\frac{(3t-4)^2}{16}V.
\]
The characteristic polynomial of $C_0$ is
$\lambda(\lambda^2+\omega_1^2/4)$. For $X\ne0$ its zero line is
$\mathbb RX$, and $R_0X=0$. In the core take
$u=(-b,at/4,0)$ and $e=(0,0,1)$ in the declared coordinates.
These vectors span the orthogonal complement of $X$ in $E_0$, and
\[
 C_0e=u,\quad C_0u=-\tfrac14\omega_1^2e,\quad
 R_0u=\tfrac14\omega_1^2u,\quad R_0e=Be
\]
The traceless curvature on this rotation plane is therefore nonzero
exactly when
\[
 B-\tfrac14\omega_1^2=(4-t)b^2\ne0
\]
Its stationary part is the scalar $s_0$ on the plane, where
\[
 s_0=\tfrac12(B+\omega_1^2/4)=\tfrac{t^2a^2}{16}+
       (2-t/4)b^2
\]
On each complex two-dimensional Hermitian block the squared eigenvalue
difference is $(\alpha-\beta)^2+tb^2=\omega_2^2$. The stationary part
contains the scalar with complex trace $A+B$. The only possible
nonzero frequency on this Hermitian space is $\omega_2$. To determine
whether it occurs in curvature, multiply the two blocks of
Lemma~\ref{lem:r32-blocks} to obtain
\[
 [C_1,R_1]=L\begin{pmatrix}0&I_2\\ tI_2/4&0\end{pmatrix},\qquad
 L=\tfrac12 b(t-4)\bigl((t-2)a^2+2b^2\bigr)
\]
In particular, at every fixed $t>0$ other than $4$ the two rotation
components are simultaneously nonzero for generic $a,b$. This assertion
uses the actual curvature, not merely the spectrum of the transport.
For $D_j=\ad(C_j)$ the rotation-plane decomposition also gives
\[
 D_0^3R_0+\omega_1^2D_0R_0=0,\qquad
 D_1^3R_1+\omega_2^2D_1R_1=0.
\]
These are full matrix identities over $\mathbb Q[a,b,t]$.  In particular
\begin{equation}\label{eq:r32-upper}
 \boxed{\bigl[D^5+(\omega_1^2+\omega_2^2)D^3
  +\omega_1^2\omega_2^2D\bigr]R_X=0.}
\end{equation}
The fixed adapted space is still
$\Sym(E_0)\oplus\bigoplus_{j=1}^3\operatorname{Herm}(E_j,J_j)$.
Its generic operator polynomial has the additional factor
$\lambda^2+\omega_1^2/4$.  Equation~\eqref{eq:r32-upper}, rather than
formal division of a specialized square-free polynomial, is the
curvature upper bound used here.

\begin{lemma}[Free maximal minor and positive-parameter exhaustion]
\label{lem:r32-minor}
Vectorize the full $15\times15$ matrices in row-major order.  The minor
of $(R_X,DR_X,\ldots,D^4R_X)$ on rows $0,8,16,24,25$ is
\begin{equation}\label{eq:r32-minor}
\begin{split}
 \Delta(a,b,t)={}&\frac{a^5b^9t(t-4)^6(5t-4)^2}{32768}
 \bigl(a^2(t-2)+2b^2\bigr)^2\\
 &\quad\cdot
 \bigl((16-12t)a^2+(3t^2-20t)b^2\bigr).
\end{split}
\end{equation}
For every fixed $t>0$ other than $4/5,4$, this is a nonzero polynomial
in $a,b$.  At $t=4/5$, the three-column minor on rows $0,8,16$ at
$a=b=1$ is $14336/3125$.
\end{lemma}
\begin{proof}
Successive commutators of the complete matrices of
Lemma~\ref{lem:r32-blocks} and exact determinant expansion give
\eqref{eq:r32-minor}.  Its penultimate factor has nonzero $b^2$
coefficient $2$ for every $t$.  The last factor could vanish identically
only if $16-12t=0$ and $t(3t-20)=0$ simultaneously, which never occurs
for $t>0$.  Thus the assertion applies to every fixed real parameter,
not just rational ones.  A separate standard-library rational
implementation rebuilds connection, curvature and all three specialized
minor polynomials at $(a,b)=(1,1),(2,3),(3,2)$.  The independent a priori
degree bound is $\sum_{j=0}^4(2+j)=20$; $22$ exact determinant values per
witness therefore determine each polynomial.  The resulting degree-$13$
polynomials have monic gcd
\[
 t(t-4)^6(t-4/5)^2.
\]
This supplies an additional finite, exact exhaustion check.  The cubic
minor is evaluated directly at $t=4/5$.
\end{proof}

\begin{theorem}[Complete octonionic Hopf metric line]
\label{thm:r32-octonionic}
In the normalization of Lemma~\ref{lem:r32-model}, for every $t>0$,
\[
 \boxed{
 k_{\min}(g_t)=
 \begin{cases}
 5,&t\notin\{4/5,4\},\\
 3,&t=4/5,\\
 1,&t=4.
 \end{cases}}
\]
Away from the two exceptional metrics the global minimal polynomial is
\[
 P_{\min,t}(X,\lambda)
 =\lambda(\lambda^2+\omega_1^2)(\lambda^2+\omega_2^2).
\]
At $t=4/5$ it is
$\lambda(\lambda^2+g_{4/5}(X,X)/5)$, and at $t=4$ it is $\lambda$.
\end{theorem}
\begin{proof}
The difference
\[
 \omega_1^2-\omega_2^2=-\frac{a^2}{16}(t-4)(5t-4)
\]
has exactly the stated universal collisions. At a fixed positive
$t\notin\{4/5,4\}$, choose $a\ne0$ and $b\ne0$ with $b/a$
sufficiently small. Then $s_0\ne0$ and both rotation components are
nonzero: the second follows from $(t-2)a^2+2b^2\ne0$, including the
case $t=2$. The distinct frequencies and the stationary component
thus give the three relatively prime factors of the claimed polynomial.
Lemma~\ref{lem:r32-minor} supplies the same lower bound by an exact
coordinate minor. At $t=4/5$ the two frequencies coincide but the
curvature component on $E_0$ remains nonzero, as does its stationary
part. The cubic relation is sharp, also by the cubic minor.
Here $\omega_1^2=g_{4/5}(X,X)/5$. At $t=4$ the full Jacobi operator is
\[
 R_X=(a^2+b^2)I-XX^T
\]
in the spin-orbit tangent coordinates; $[C_X,R_X]=0$ and $R_X\ne0$ for
$X\ne0$.  This agrees with $g_4=4g_{\rm unit}$ and sectional curvature
$1/4$.  The orbit reduction in Lemma~\ref{lem:r32-model} extends the
polynomial identities to every tangent vector.  The usual homogeneous
$C_0$ principle \cite{JentschC0} identifies the generic cyclic degree with
the global polynomial degree.
\end{proof}

\begin{remark}[Pointwise and global minimal polynomials]\label{rem:r32-pointwise}
The global assertion does not require that every nonzero tangent vector
have the maximal cyclic dimension. For example, the displayed block
identities give stationary curvature at a purely vertical vector.
\end{remark}

\subsection{Row (2.3): EIII, \(E_6/\operatorname{Spin}(10)\)}\label{subsec:eiii}

Use the explicit central-norm-one scale
\[
 Q_0=-B_{\mathfrak e_6}/32,\qquad
 Q_0(\xi,\xi)=1,\qquad\ad(\xi)|_{\mathfrak p}=J,
 \qquad g_t=tQ_0|_{\R\xi}+Q_0|_{\mathfrak p}.
\]
Choose $A_1=H_1,A_2=H_2$ from the $Q_0$-orthonormal flat basis adapted to the long restricted roots $2e_i$, and put
$X=a\xi+xA_1+yA_2$, $U=x^2+y^2$. The restricted-root multiplicities
are $(8,6,1)$, so Remark~\ref{rem:r33-scales} gives $\kappa=8/3$.
The full five-dimensional transport and Jacobi matrices are therefore
\eqref{eq:r33-five-C}--\eqref{eq:r33-five-R} with $\rho=1$ and
$\kappa=8/3$. In particular the horizontal curvature terms in the last two diagonal
entries are $(32/3-3t)x^2/4$ and $(32/3-3t)y^2/4$, respectively.

The generic candidate polynomial has degree thirteen, with
$A=a^2t^2/4$ and $B=tU/4$. Restriction to $X^\perp$ gives the curvature
polynomial
\begin{equation}\label{eq:eiii-poly}
\boxed{\begin{aligned}
P^{\mathrm{curv}}_{t,X}(\lambda)={}&
\lambda(\lambda^2+a^2t^2)(\lambda^2+a^2t^2+tU)\\
&\times\left[\lambda^4+
 \left(a^2t^2+\frac{tU}{2}\right)\lambda^2+
 \frac{t^2U^2}{16}\right].
\end{aligned}}
\end{equation}
The common root-projector proof includes all short- and medium-root
sectors, not just the five-space. The polynomial identity consequently
holds on the entire tangent space.

\begin{theorem}[EIII: complete positive metric line]\label{thm:eiii-all-t}
For every real $t>0$,
\[
\boxed{k_{\min}(E_6/\operatorname{Spin}(10),g_t)=9.}
\]
The global minimal polynomial is \eqref{eq:eiii-poly} in the scale
just specified.
\end{theorem}
\begin{proof}
The upper relation is \eqref{eq:eiii-poly}. Lemma~\ref{lem:r33-five}
with $k=8/3$ realizes its entire spectral support on the five-space.
For an alternative coordinate proof, the minor
\eqref{eq:r33-five-minor} is nonzero as a polynomial in $y$ for each
$t>0$. More explicitly, putting $a=x=1$, the choices
$y=2,3$ give, up to nonzero rational constants, respectively,
\[
\begin{aligned}
 &t^{19}(8t-5)^2(8t+45)^2(75t-136)^2(3t^2+5t+16),\\
 &t^{19}(4t-5)^2(4t+45)^2(75t-164)^2(12t^2+15t+64)
\end{aligned}
\]
These two polynomials have monic greatest common divisor $t^{19}$.
At each positive $t$ at least one of the two minors is nonzero, so the
cyclic degree is nine. In particular the kernel event at $t=4/3$ does not
change the minimal polynomial.
\end{proof}

\begin{remark}
In the Killing reference $Q=-B_{\mathfrak e_6}$ instead, one has
$\rho=32$, $\kappa=1/12$ and $B=tQ(H,H)/128$ in the common invariant
formula. A reference scale is part of a coefficient formula even
though the degree is unchanged by constant metric homothety.
\end{remark}

\subsection{Row (3.1): \(SO(9)/(G_2\times SO(2))\)}

Since $C_XX=R_XX=0$, the curvature cyclic space is contained in
$\Sym(X^\perp)$. For $X\ne0$, the real dimension of $X^\perp$ is $20$.
Let $k$ be the dimension of the zero eigenspace of $C_X|_{X^\perp}$
and let $m$ be the number of distinct positive rotation frequencies.
The possible positive adjoint frequencies are the doubled frequencies,
sums and absolute differences of distinct rotation frequencies, and,
if $k>0$, the rotation frequencies themselves. The counts are therefore
at most $m^2$ when $k=0$ and $m^2+m$ otherwise. As $k$ is even and
$m\le10-k/2$, the degree of the curvature cyclic polynomial is at most
$201$ for every positive metric ratio.

The improvement at $t=3/2$ comes from a repeated nonzero rotation
frequency. In the reference $Q=-\tr_9/2$, use the cross-product matrices
of the alternating form from the proof of Theorem~\ref{thm:r33-so8}.
The vertical basis has squared norm three and the two horizontal
columns have the Euclidean metric. On a dense normal-form set write
\[
 X=(rA_1;\ h e_1+a e_2,\ b e_2+c e_3+d e_4),\qquad r>0
\]
Indeed the stabilizer of $e_1$ acts as $SU(3)$ on its complex orthogonal
complement for $J=A_1$. A right $SO(2)$ rotation aligns the axial
components, and the successive $SU(3)$ and $SU(2)$ actions align the
remaining columns as above. Take $Z_0\in\mathfrak{su}(3)$ acting by $J$
on the first two complex coordinate lines and by $-2J$ on the third.
It vanishes on $e_1$. The geodesic correction is $Z=(t-1)rZ_0$:
it commutes with $rA_1$ and acts on both columns by $(t-1)rJ$, cancelling
$\Lambda_XX=(1-t)[rA_1,(u,v)]$, where $(u,v)$ denotes the two columns.
At $t=3/2$ the horizontal diagonal of $C_X$ on either column is
$r(J/4+Z_0/2)$. Its $3ir/4$ eigenspace has basis
$i e_2+e_3,i e_4+e_5,-i e_6+e_7$.
On the sum of these eigenspaces in the two columns, the vertical
projection of $C_X$ is, in the basis $(A_1,\ldots,A_7)$, one sixth of
\[
 \begin{pmatrix}
 a&0&0&b-ic&d&0\\
 -h&0&0&0&0&-id\\
 ih&0&0&0&0&-d\\
 0&-h&ia&0&0&ib+c\\
 0&ih&a&0&0&b-ic\\
 0&ia&-h&-id&ib-c&0\\
 0&-a&-ih&d&-b-ic&0
 \end{pmatrix}
\]
This follows by taking half the vertical bracket projection, using the
cross-product basis of squared norm three. The third, fifth and seventh
rows are respectively $-i$ times the second, $-i$ times the fourth and
$i$ times the sixth. Thus the rank is at most four, leaving at least
two independent eigenvectors of the full transport at $3ir/4$.
Conjugation gives the repeated opposite eigenvalue. Consequently
$m\le9-k/2$, giving at most $81$ positive adjoint frequencies if $k=0$
and at most $72$ if $k>0$. The exceptional degree is at most $163$.
By Lemma~\ref{lem:slice-genericity}, the dense normal-form calculation
suffices for the global bound.

In either case the square-free structural annihilator is the product
of $\lambda$ and the quadratic factors of the distinct possible positive
adjoint frequencies. The lower-bound calculation below proves that
its stated degree bound is attained generically.

\begin{theorem}[The row $SO(9)/(G_2\times SO(2))$: complete positive metric line]\label{thm:r34-so9}
For every real \(t>0\),
\[
 k_{\min}(g_t)=
 \begin{cases}
 163,&t=3/2,\\
 201,&t\ne3/2.
 \end{cases}
\]
The positive exceptional set is exactly \(\{3/2\}\).
\end{theorem}
\begin{proof}
We first give the moment and reduction argument, which will also be used
in row (3.3). For a fixed tangent direction let $L=\ad(C_X)$ and $v=R_X$,
with any fixed rational scalings of $C_X,v$ that are units at the
prime used. On endomorphisms put $B(A,B')=\tr(AB')$. Cyclicity of trace gives
$B(LA,B')=-B(A,LB')$. In characteristic different from two the odd
moments vanish. For $m\ge1$ define the polynomial
\[
 H_m(t)=\det\bigl(B(v,L^{2i+2j}v)\bigr)_{0\le i,j<m}.
\]
If $H_m$ is nonzero at a parameter, the vectors
$e_i=L^{2i}v$, $0\le i<m$, span an $m$-dimensional subspace $U$
which is nondegenerate for $B$. Put
$W=\operatorname{span}(e_1,\ldots,e_{m-1})$. If
$u\in\ker(L|_U)$, skew-adjointness gives
$B(u,e_j)=B(u,L^{2j}v)=B(L^{2j}u,v)=0$ for
$1\le j<m$. Thus $\ker(L|_U)\subseteq W^{\perp_U}$.
Since $U$ is nondegenerate and $\dim W=m-1$, this orthogonal
complement has dimension one. Consequently
$\dim L(U)\ge m-1$. Moreover $U\perp L(U)$, because
$B(L^{2i}v,L^{2j+1}v)=0$ by skew-adjointness and symmetry in
characteristic different from two. Nondegeneracy of $U$ then gives
$U\cap L(U)=0$, so the cyclic space contains the direct sum
$U\oplus L(U)$ and has dimension at least $2m-1$.
This argument is algebraic and does not require positivity or
semisimplicity over the residue field. The affine transport and quadratic Jacobi matrices
give $\deg H_m\le 2m(m+1)$ by the determinant degree bound.

Take $p=65537$, $m=101$ and the two fixed directions in the supplement
V24, with transport and Jacobi matrices $6C_X$ and $12R_X$ in its
ordered tangent basis. Interpolation at the $32768$ distinct nodes
$9^j$ in $\mathbb F_p$ is exact because $9$ has order $32768$ and the
bound $20604$ is smaller than this order. Both resulting Hankel
polynomials have degree $19008$ and their monic gcd is
\[
 G_9(t)=t^{3107}(t-3/2)^{42}\quad\text{in }\mathbb F_p[t].
\]
The supplement provides the complete evaluation and coefficient arrays,
quotients by $G_9$, and a B\'ezout identity for the two quotients. It also
records direct determinant checks, including nodes outside the interpolation
subgroup. The moments can be evaluated as $(-1)^k\tr((L^kv)^2)$;
these are the even moments by the trace identity above.

For the exact lifting argument retain the local coordinate-minor
certificates. For the fixed $201\times201$ infinity minor the sum of
column-degree bounds is $20502$. Reverse the columns by $s=1/t$.
A constant invertible column transformation separates a basis of the
leading kernel at each step, and division of its kernel columns by $s$
contributes the nullity to the determinant order. At full leading rank
the accumulated order is exact. The local certificate has infinity order
$1648$ both over $\Q$ and after reduction, so
$\deg_{\Q}\Delta_\infty=20502-1648=18854$ is preserved modulo $p$.
At $0$ and $3/2$ the local coordinate-minor orders preserved modulo $p$
are $3040$ and $44$, respectively. At the latter value the leading ranks
are $163,197,199,201$. The order is the sum of the three nullities.
In addition the independent fixed moment determinant $H_{82}(3/2)$
has nonzero residue $48815$. Together with the structural upper bound
this proves the degree $163$ there.

Here is the general exclusion step, valid for any specified finite
set of rational exceptional candidates and the zero parameter. Suppose
an additional positive parameter $t_*$ is defective in all directions.
All maximal coordinate minors and both moment determinants vanish there.
The nonzero degree-good coordinate minor implies that $t_*$ is algebraic.
Its primitive irreducible polynomial $F\in\Z[t]$ divides all these
polynomials over $\Q$. Work in the discrete valuation ring
$\Z_{(p)}$; all selected coefficients are integral there. Gauss's lemma
and the unit leading coefficient of $\Delta_\infty$ imply that
$\overline F$ retains its positive degree. In particular it divides
the modular gcd of the two moment determinants. For each rational
root $c$ of the listed linear factors let $\Delta_c$ be a coordinate
minor whose exact and modular orders agree at $c$. Since $F(c)\ne0$,
Gauss's lemma gives divisibility by $F$ of
$\Delta_c/(t-c)^{v_c}$ over $\Z_{(p)}[t]$, where $v_c$ is its local order.
The quotient has nonzero reduction at $c$. Thus $\overline F$ cannot
contain any of the listed linear factors, a contradiction. The argument
uses only the factor support of the moment gcd, not equality of its
multiplicities with those of the coordinate minors.

Applying it to $G_9$ and the two local coordinate-minor certificates
excludes every additional positive exceptional parameter, including
irrational ones. The degree drop at $3/2$ is the structural spectral
degeneration found above, with no further curvature-support collapse.
\end{proof}

\subsection{Row (3.2): \(SO(10)/(\operatorname{Spin}(7)\times SO(2))\)}
\label{subsec:r33-so10}

This subsection gives an explicit block proof and three
characteristic-zero witnesses. Put $Q=-\tr_{10}/2$. Let $\Gamma_i$
be the left-octonion matrices associated with
$\phi=123+145+167+246-257-347-356$, and embed them in the top-left
$8\times8$ block of $\mathfrak{so}(10)$. The reductive tangent basis is
\[
 \Gamma_1,\ldots,\Gamma_7,
 E_{19},E_{1,10},E_{29},E_{2,10},\ldots,E_{89},E_{8,10},
\]
where the seven vertical basis norms are four and the sixteen horizontal
basis norms are one. The isotropy is spanned by
$\Gamma_i\Gamma_j$ and $E_{9,10}$. The Clifford relations verify this
splitting directly. In the following formulas the four normal
coordinates are $r,a,q,b$:
\[
 X=r\Gamma_1+aE_{19}+qE_{2,10}+bE_{3,10},\qquad
 U=a^2+q^2+b^2.
\]
To justify the slice, first align the vertical vector under
$\operatorname{Spin}(7)$. Its stabilizer is $\operatorname{Spin}(6)$,
acting as $SU(4)$ on the horizontal spin module. The right $SO(2)$
rotation makes the two real columns orthogonal. The $SU(4)$ action
then aligns the first column, and its $SU(3)$ stabilizer aligns the
component of the second orthogonal to its complex line. The resulting
three horizontal parameters are exactly $a,q,b$. The corresponding
infinitesimal orbit ranks $7$ and $5$ are also checked in the model.

\begin{lemma}[Explicit real and quaternionic upper blocks]\label{lem:r33-so10-upper}
The full transport and Jacobi matrices have a joint $11+12$
decomposition. On the eleven-space,
\begin{equation}\label{eq:r33-so10-char}
\det(\lambda I-C_{11})=
\lambda(\lambda^2+\alpha^2)^2(\lambda^2+\beta^2)
\bigl[(\lambda^2+z^2+\eta^2)^2-4z^2\eta^2\bigr],
\end{equation}
where
\[
 \alpha=\frac{rt}{2},\qquad
 \beta^2=\frac{tU}{16}+\frac{r^2t^2}{4},\qquad
 z^2=\frac{tU+r^2(3t-4)^2}{16},\qquad
 \eta=\frac{r(5t-4)}4.
\]
On the twelve-space both matrices commute with two fixed, anticommuting,
metric-orthogonal complex structures. Thus $C_{12}$ is quaternionic
skew-Hermitian and $R_{12}$ is quaternionic Hermitian of quaternionic
size three. At $t=4/3$ one has the additional free matrix identity
$C_{12}(C_{12}^2+z^2I)=0$.
\end{lemma}
\begin{proof}
All matrices are obtained from the complete Koszul and Nomizu formulas;
all $23^3=12167$ connection coefficients are checked with free $t$.
The isotropy correction has top block
\[
 Z=(t-1)r\Gamma_1\bigl(2\diag(1,1,1,1,0,0,0,0)-I\bigr).
\]
It lies in the declared isotropy and the computed generator satisfies
$CX=0$. In zero-based tangent indices the two invariant blocks are
\[
\{0,1,2,7,8,9,10,11,12,13,14\},\quad
\{3,4,5,6,15,16,17,18,19,20,21,22\}.
\]
In the stated order on the second block, define $I$ and $J$ by their
columns
\[
 I(e_1,\ldots,e_{12})=
 (e_4,-e_3,e_2,-e_1,e_{11},e_{12},-e_9,-e_{10},e_7,e_8,-e_5,-e_6),
\]
\[
 J(e_1,\ldots,e_{12})=
 (e_3,e_4,-e_1,-e_2,e_9,e_{10},e_{11},e_{12},-e_5,-e_6,-e_7,-e_8).
\]
Direct free-variable multiplication gives $I^2=J^2=-I_{12}$,
$IJ=-JI$, metric skew-adjointness and commutation with both $C_{12}$
and $R_{12}$. The full eleven-dimensional characteristic polynomial
is exactly \eqref{eq:r33-so10-char}. All these are polynomial matrix
identities, not identities reconstructed from a finite set of metrics.
\end{proof}

\begin{proposition}[Uniform fixed-metric upper degrees]\label{prop:r33-so10-upper}
The curvature-Krylov degree is at most $45$ at every positive parameter,
with upper bounds $41,21,29,35$ at $4/7,4/5,4/3,4$, respectively.
\end{proposition}
\begin{proof}
Remove the geodetic zero line on the eleven-space before counting
frequencies. On the principal tangent set, the remaining rotation
frequencies are represented up to signs by
$\alpha,\beta,z+\eta,z-\eta$, with $\alpha$ repeated. At fixed $t>0$
these representatives are all nonzero on a dense open set: take $r\ne0$
and avoid $z^2-\eta^2=0$, whose coefficient of $U$ is $t/16$.
The symmetric
endomorphisms on these rotation planes have the doubled frequencies
and the pairwise sums and differences. The repetition of $\alpha$
adds only zero and $2\alpha$, already included. Thus there are at most
sixteen distinct positive adjoint frequencies on this block.

On the twelve-space choose a quaternionic orthonormal basis in which
the skew-Hermitian transport is diagonal with entries $i\nu_j$,
$1\le j\le3$, $\nu_j\ge0$. A diagonal entry of a quaternionic Hermitian
endomorphism is real, so its commutator with the transport is zero.
For an off-diagonal quaternion $q_0=w_1+w_2j$, with
$w_1,w_2\in\C=\Span_\R\{1,i\}$, the commutator acts by
\[
 i\nu_k q_0-q_0i\nu_l
 =i(\nu_k-\nu_l)w_1+i(\nu_k+\nu_l)w_2j
\]
The conjugate entry is determined by Hermitian symmetry. Each of the
three unordered pairs therefore contributes at most two rotation
frequencies $|\nu_k-\nu_l|$ and $\nu_k+\nu_l$; there is no additional
diagonal $2\nu_k$ frequency. This proves the generic upper bound
$1+2(16+6)=45$.

At $4/7$, $\eta=-\alpha$ and at $4/3$, $\eta=\alpha$. In either case
the first block has at most fourteen distinct positive frequencies. The representatives up to overall sign (with every independent choice
of $\pm$ included) are
\[
 \begin{gathered}
 2\alpha,\ 2\beta,\ 2z,\ 2(z\pm\alpha),\
 \alpha\pm\beta,\ z,\ z\pm2\alpha,\ \beta\pm z\pm\alpha
 \end{gathered}
\]
At $4/5$, $\eta=0$ and $z^2=\beta^2$, leaving just the four possible
frequencies $2\alpha,2\beta,\alpha\pm\beta$. At $4$, $\eta=2\alpha$
and $z^2=\beta^2$, the corresponding list is
\[
 2\alpha,\ 2\beta,\ 2\beta\pm4\alpha,\
 \alpha\pm\beta,\ \beta\pm3\alpha,\
 2\beta\pm2\alpha,\ 4\alpha
\]
with at most eleven entries up to sign. Adding at most six quaternionic
frequencies gives the stated upper degrees $41,21,35$ at $4/7,4/5,4$.
At $4/3$, the identity in Lemma~\ref{lem:r33-so10-upper} forces the
quaternionic basic frequencies to lie in $\{0,z\}$. Their nonzero
adjoint frequencies can only be $z,2z$, both already on the fourteen-type
list. This gives $29$. The counts are upper bounds on a dense tangent
set at the indicated fixed parameters; polynomial dependence of the
curvature jets extends the rank bounds to the entire tangent space.
\end{proof}

\begin{theorem}[SO(10): complete positive metric line]\label{thm:r33-so10}
For every real $t>0$,
\[
\boxed{
 k_{\min}(g_t)=
 \begin{cases}
 41,&t=4/7,\\
 21,&t=4/5,\\
 29,&t=4/3,\\
 35,&t=4,\\
 45,&t\notin\{4/7,4/5,4/3,4\}.
 \end{cases}}
\]
\end{theorem}
\begin{proof}
The upper bounds are Proposition~\ref{prop:r33-so10-upper}.
For the lower bound take the three rational normal vectors
\[
 (r,a,q,b)=(3,1,2,4),\quad(2,3,1,5),\quad(1,2,3,7).
\]
Use the full ordered $23$-dimensional tangent basis given at the start
of this subsection, with $E_{ij}=e_i e_j^{\mathsf T}-e_j e_i^{\mathsf T}$.
Starting with $B_0=16R$, form $B_{j+1}=8[C,B_j]$ for $0\le j<44$.
Vectorize each $B_j$ in row-major order, so that index $23i+k$ denotes
entry $(i,k)$ with both indices starting at zero. For each of the three
vectors, take the following 45 rows, in the displayed order, from the
matrix with columns $\operatorname{vec}(B_0),\ldots,\operatorname{vec}(B_{44})$:
\[
\begin{gathered}
0,1,2,7,8,9,10,11,24,25,30,31,32,33,34,\\
36,37,48,54,55,56,72,84,85,86,87,88,89,90,91,\\
168,169,170,171,172,192,193,194,195,197,198,217,360,361,367
\end{gathered}
\]
Each selected minor has exact degree $864$. Its exact orders at
$0,4/7,4/5,4/3,4$ are, respectively,
\[
 217,\quad4,\quad63,\quad42,\quad12.
\]
These orders follow over $\Q$ by integer kernel-column filtrations.
At each stage an invertible constant column transformation puts a basis
of the leading kernel in the last columns; dividing those columns by
the local parameter records their valuation contribution. Every null
vector is checked in the original leading matrix, and the final
leading matrix is nonsingular. Let $\pi$ select the 45 displayed entries in row-major order. Write
$8C=D+tE$, $X_j=[t^{j+2}]B_j$ and $Y_j=[t^{j+1}]B_j$. Since
$B_0=16R$ is at most quadratic, the two leading coefficients satisfy
\[
 X_{j+1}=[E,X_j],\qquad Y_{j+1}=[E,Y_j]+[D,X_j].
\]
For each of the three witnesses this recursion in the full tangent matrices
gives $\pi X_0\ne0$ and, for $1\le j\le44$, $\pi X_j=0$ and $\pi Y_j\ne0$.
Hence the selected column degrees are $d_0=2$ and $d_j=j+1$ for $j\ge1$,
giving $2+\sum_{j=1}^{44}(j+1)=1036$. For the first determinant $\Delta$,
reversing each column with its own degree gives determinant
$s^{1036}\Delta(1/s)$. Its exact order at $s=0$ is $172$ by the local
filtration, so $\deg\Delta=1036-172=864$. The same exact degree
is obtained for each of the other two witnesses. Reductions modulo
$65537$ and $163841$ both have degree $864$. The exact gcd of the three
reduced determinant polynomials is, at both primes,
\[
 H(t)=t^{217}(7t-4)^4(5t-4)^{63}(3t-4)^{42}(t-4)^{12},
 \qquad\deg H=338,
\]
up to a nonzero constant. Thus $H$ divides the characteristic-zero
gcd by the exact local valuations. Degree-good reduction of the first
determinant preserves the degree of every primitive divisor, so the
characteristic-zero gcd has degree at most $338$. It is therefore
exactly $H$ up to a unit. No other real positive common zero is possible.

At each of the four remaining positive roots, the first new tangent
vector gives a nonzero minor of the asserted smaller size, independently
checked modulo $1000003$ and $1000033$. These are valid characteristic-zero
lower bounds. Hence all upper bounds are attained.

The modular determinant polynomials are regenerated directly from the geometric
matrices. A separate integer implementation then regenerates all Krylov columns
and selected determinants at 1037 distinct points for each of the six
prime/witness cases. The a priori determinant degree is at most 1036,
so its 6222 matching values verify all six complete modular polynomial
identities independently of the first transform/interpolation implementation.
\end{proof}

\begin{remark}
In particular $t=2$ is not an exception in this row. The proof certifies
all real positive parameters, including irrational ones; it is not
an extrapolation of fixed-metric numerical ranks. The general $C_0$
polynomial theorem remains the explicitly named bridge from generic
curvature-Krylov degree to the global minimal-polynomial degree.
\end{remark}

\subsection[Row (3.3): SO(11)/(Spin(7) x SO(3))]{Row (3.3): \(SO(11)/(\operatorname{Spin}(7)\times SO(3))\)}\label{subsec:row33-so11}

The cubic transport sectors in this row exhibit a different resonance
mechanism: signed root sums can identify adjoint frequencies even when
the basic transport frequencies remain distinct. We first establish
the structural upper bounds and then prove that each is attained.
Use the same Clifford normalization as in the preceding row, with
$Q=-\tr_{11}/2$. Write $X=(x,U)$, where $x$ is the vertical coordinate,
$U$ has three real horizontal columns, $r=|x|$ and $q=\|U\|^2$.
On the principal set $r>0$ and the complex span $W$ of the columns
for $J_x=\Gamma_x/r$ has complex dimension three. Put $Y=x^\perp$
in the vertical space and $L=W^\perp$ in the spin module, and set
\[
 \mathcal A_X=\{P_W\Gamma_yU:y\in Y\},\qquad
 \mathcal N_X=\operatorname{Hom}(\R^3,L)
\]
The isotropy correction is $Z=(t-1)\Gamma_x(4P_W-3I)$.
The homogeneous transport has vertical and horizontal components
\[
 C_X(y,V)=\left([Z,y]+\tfrac12[U,V]_{\mathfrak m_1},
 -\tfrac t2\Gamma_yU+(1-\tfrac t2)\Gamma_xV+ZV\right)
\]
In vertical coordinates the bracket satisfies
$\langle[U,V]_{\mathfrak m_1},y\rangle=\langle V,\Gamma_yU\rangle/4$.
For $y\in Y$, Clifford anticommutation implies that
$P_W\Gamma_y|_W$ is complex antilinear; skew-adjointness means that
its matrix in a unitary frame is skew-symmetric. This map of $Y$
is injective, since an invertible $\Gamma_y$ cannot send the complex
three-plane $W$ into $L$. We specify the signs of the complex
structures directly. The operator $Z_0=J_x(4P_W-3I)$ belongs to
$\mathfrak{su}(4)=\mathfrak{spin}(6)$, since it is skew-Hermitian
with complex trace zero. Define $K$ on $Y$ by
$[Z_0,\Gamma_y]=2\Gamma_{Ky}$. The Clifford equivariance identity,
$Z_0 U=J_xU$ and $\Gamma_yJ_x=-J_x\Gamma_y$ give
\[
 P_W\Gamma_{Ky}U=J_xP_W\Gamma_yU,\qquad
 P_L\Gamma_{Ky}U=-J_xP_L\Gamma_yU
\]
The map $y\mapsto\Gamma_yU$ has squared norm $q|y|^2$.
It follows that $K^2=-I$; moreover $K$ is skew-adjoint by
invariance of the trace form. In particular $\mathcal A_X$ is a complex
three-plane. The vertical bracket pairing and the identities
$\langle\Gamma_xU,\Gamma_yU\rangle=0$ for $y\perp x$ and
$\langle U,\Gamma_yU\rangle=0$ show that $C_X$ preserves
$Y\oplus\mathcal A_X\oplus\mathcal N_X$: its vertical output has no
$x$-component, and the horizontal diagonal term preserves the two
complex subspaces. By skew-adjointness this gives the orthogonal
invariant decomposition
\[
 \mathcal E_X=Y\oplus\mathcal A_X\oplus\mathcal N_X,
 \qquad
 \mathcal F_X=\R x\oplus\mathcal S_X,
 \qquad \dim_\R\mathcal E_X=18,\quad\dim_\R\mathcal F_X=13
\]
where $\mathcal S_X$ is the Hermitian orthogonal complement of
$\mathcal A_X$ in $\operatorname{Hom}(\R^3,W)$.
The complex line $\C U=\Span_\R(U,J_xU)$ is contained in
$\mathcal S_X$. On $\mathcal S_X\cap(\C U)^\perp$ the vertical
bracket term vanishes and the transport is $\alpha_t J_x$, where
$\alpha_t=tr/2$. On the orthogonal real three-plane its action is
\[
 C_Xx=-\alpha_tJ_xU,\qquad C_XU=\alpha_tJ_xU,\qquad
 C_X(J_xU)=\frac q{8r}x-\alpha_t U
\]
It follows that the characteristic polynomial of the thirteen-block is
\[
 \chi_{\mathcal F_X}(z)=z(z^2+\alpha_t^2)^5(z^2+\beta_t^2),
 \qquad \beta_t^2=\alpha_t^2+\frac{tq}{16}
\]
In particular $X$ spans its zero eigenspace on the principal set.

For the eighteen-block put
\[
 a=2(t-1)r,\qquad b=\frac t2r,\qquad
 c=\left(\frac{7t}{2}-4\right)r,\qquad \mu=\frac t{16}
\]
The maps $\Phi_A(y)=P_W\Gamma_yU$ and $\Phi_N(y)=P_L\Gamma_yU$
satisfy $\Phi_A^*\Phi_A+\Phi_N^*\Phi_N=qI$. Use $K$ on $Y$, $J_x$ on $\mathcal A_X$ and $-J_x$ on
$\mathcal N_X$. Both coupling maps are complex linear by the preceding
identities, and the three diagonal signed frequencies are $a,b,c$.
Rescaling the vertical coordinates by $2\sqrt t$ gives off-diagonal
blocks $\sqrt t\Phi_A^*/4,\sqrt t\Phi_N^*/4$ and their negative
adjoints. Thus the squared off-diagonal coefficients of $-iC_X$ are
$\mu\Phi_A^*\Phi_A,\mu\Phi_N^*\Phi_N$. Choose a common orthonormal
complex eigenbasis for these commuting Hermitian operators, with $s_j$
the eigenvalues of $\Phi_N^*\Phi_N$. The images under the two coupling
maps are orthogonal in their respective summands. Normalize nonzero
images and complete orthonormal bases at zero images. This yields three
invariant complex three-dimensional sectors. The factor for
$s=s_j$ is $(h-a)(h-b)(h-c)-\mu(q-s)(h-c)-\mu s(h-b)$, that is,
\begin{equation}\label{eq:row33-cubic}
 p_s(h)=(h-c)\bigl((h-a)(h-b)-\mu q\bigr)+\mu(b-c)s
\end{equation}
In particular
\begin{equation}\label{eq:row33-rootsum}
 h_{j1}+h_{j2}+h_{j3}=6(t-1)r
\end{equation}

The curvature cyclic space is contained in $\Sym(X^\perp)$.
If the eighteen-block has no zero eigenvalue, the eleven signed
representatives $h_{jk},\alpha_t,\beta_t$ yield at most
$11+2\binom{11}{2}=121$ positive adjoint frequencies by doubling and
taking sums and absolute differences. If it has a zero eigenvalue, it
has at most eight nonzero rotation pairs, hence at most ten distinct
positive frequencies altogether. Including the additional zero-to-rotation
frequencies then gives at most $10^2+10=110$ positive types.
Let $\mathcal F^{(3.3)}_{t,X}$ denote the distinct positive adjoint
frequencies on this endomorphism space. Its square-free structural
annihilator is
\begin{equation}\label{eq:row33-annihilator}
 P^{\mathrm{ann}}_{t,X}(\lambda)
 =\lambda\prod_{\mu\in\mathcal F^{(3.3)}_{t,X}}(\lambda^2+\mu^2)
\end{equation}
It annihilates $R_X$ under $D_X$, and the pointwise cyclic polynomial
$m_X$ divides it. Both cases give the upper degree $243$.
An exact good-prime witness at $t=2$ attains this bound. By the
algebraicity of the intrinsic jet minors, the generic degree on the
metric line is therefore $243$ outside a finite exceptional set.

Equation~\eqref{eq:row33-rootsum} identifies two further resonances which are invisible in the basic transport spectrum.  Since \(\alpha_t=tr/2\),
\[
 6(t-1)r=\alpha_t\iff t=\frac{12}{11},\qquad
 6(t-1)r=-\alpha_t\iff t=\frac{12}{13}.
\]
Indeed, for a sector with $h_1+h_2+h_3=\varepsilon\alpha_t$,
$\varepsilon\in\{1,-1\}$, the three identities are
\[
 |h_1+h_2|=|\varepsilon\alpha_t-h_3|,\qquad
 |h_1+h_3|=|\varepsilon\alpha_t-h_2|,\qquad
 |h_2+h_3|=|\varepsilon\alpha_t-h_1|
\]
The labels on the left are distinct within each sector and across the
three sectors; those on the right pair $\alpha_t$ with one of the nine
cubic root labels. Thus the nine identifications reduce the upper count
by at least nine, without a hypothesis about generic numerical signs.
In the case with no additional zero space these identifications give at
most $112$ positive types. If an additional zero space is present, the
bound $110$ above is even smaller. Thus the upper degree at both ratios
is $225$.
Exact modular lower-bound witnesses attain this ceiling at both rational parameters.  Consequently
\begin{equation}\label{eq:row33-225}
 \boxed{
 k_{\min}(g_{12/13})=225,\qquad
 k_{\min}(g_{12/11})=225.}
\end{equation}

At \(t=4/3\), the three cubic sectors coalesce.  Indeed \(a=b=c=2r/3\), so
\[
 p_s(h)=\left(h-\frac{2r}{3}\right)
 \left[\left(h-\frac{2r}{3}\right)^2-\frac q{12}\right]
\]
Writing $z=\sqrt{q/12}$, the four signed representatives are
$\alpha_t,\beta_t,\alpha_t+z,\alpha_t-z$. For generic $X$ all these
representatives are nonzero: $\alpha_t,\beta_t>0$ and the possible
zero of $\alpha_t\pm z$ can be avoided by scaling the horizontal part
at fixed nonzero $x$. Hence there is no additional zero space on
$X^\perp$. The doubled, sum and difference frequencies have at most
fourteen sign classes, as in the explicit fourteen-type list in
Proposition~\ref{prop:r33-so10-upper}. In particular
$(\alpha_t+z)+(\alpha_t-z)=2\alpha_t$, and
$(\alpha_t+z)-\alpha_t=\alpha_t-(\alpha_t-z)=z$.
The resulting generic upper degree is $29$. By the polynomial jet
minors it is an upper bound on the whole tangent space. Together with
the degree-$225$ specializations at $12/13$ and $12/11$, these are
structural spectral degenerations; the following lower witnesses
establish sharpness.
\begin{equation}\label{eq:row33-43}
 \boxed{k_{\min}(g_{4/3})=29.}
\end{equation}
Thus the three positive parameters
\[
 \frac{12}{13},\qquad\frac{12}{11},\qquad\frac43
\]
are proved minimal-polynomial resonances, with degrees \(225,225,29\), respectively; \(t=2\) has the nonexceptional value \(k_{\min}=243\).  The cubic-sector identities and the special-rank witnesses follow from the explicit block model described above.

It remains to exclude additional exceptional parameters. Use the
moment and reduction argument of Theorem~\ref{thm:r34-so9}, now with
$m=122$ and $p=65537$. The two fixed rational directions of supplement
V25 are given in its ordered Clifford and doubled horizontal tangent
basis, which has reference Gram matrix $4I$. The transport is unscaled
and the Jacobi matrices are multiplied by $1024$. The constant scales
are units at $p$. The degree bound for $H_{122}$ is $30012$;
interpolation at the $32768$ distinct nodes $9^j$ gives two polynomials
of degree $27126$ with monic gcd
\begin{equation}\label{eq:row33-moment-gcd}
 G_{11}(t)=t^{4166}(t-12/11)^{18}(t-12/13)^{18}(t-4/3)^{1704}
 \quad\text{in }\mathbb F_p[t].
\end{equation}
The full coefficient and evaluation arrays, the factor product,
quotient B\'ezout identity and direct check evaluations are in V25.
The special-parameter moment determinants $H_{113}$ at $12/11,12/13$
and $H_{15}$ at $4/3$ have nonzero residues $32487,32445,58856$,
respectively, also confirming the specialized lower bounds above.

The $243\times243$ infinity-adapted coordinate minor has exact and
modular infinity order $2822$, by the fraction-free kernel-column
filtration explained above. Hence
\begin{equation}\label{eq:row33-infty-degree}
 \deg\Delta_\infty=\sum_{j=0}^{242}(j+2)-2822=27067
\end{equation}
is preserved under reduction. At $0$ the corresponding local order is
$4198$, reached after $55$ lifts, and at $4/3$ a local coordinate minor
has order $1692$, reached after $26$ lifts. Both orders agree over
$\Q$ and modulo $p$. The ordered selectors and local matrix data are
in the supplement; no distinct selector at infinity and zero is required.

At each $c\in\{12/11,12/13\}$ the characteristic-zero upper bound $225$
implies order at least $18$ for every maximal minor: a constant
rank-adapted row transformation makes at least $18$ rows vanish at $c$.
For a fixed direction the full Krylov Taylor matrix $K_0+(t-c)K_1+\cdots$
has modular rank $225$ at $c$. Choose $225$ independent columns indexed
by $J$ and a kernel basis $N$ with identity coordinates on the free
columns. The lifted matrix $[K_0[:,J],K_1N]$ has full rank $243$.
The selected square minors have nonzero residues $55709$ and $25488$,
respectively. Since the constant column transformation is invertible,
these minors prove modular order $18$ of the corresponding original
coordinate minors. The characteristic-zero lower bound on the order
and the modular nonzero coefficient give equality of orders at both
parameters. The full Taylor matrices, kernels and selectors are in V25.

The degree-good infinity minor and the four order-good coordinate
minors therefore meet the exclusion criterion proved in
Theorem~\ref{thm:r34-so9}. The factor support of~\eqref{eq:row33-moment-gcd}
is exhausted, excluding any additional positive exceptional parameter.
This proof does not use the multiplicities of a historical global
coordinate-minor gcd.

\begin{theorem}[The row $SO(11)/(\operatorname{Spin}(7)\times SO(3))$: complete positive metric line]\label{thm:r34-so11}
For every real \(t>0\),
\[
 k_{\min}(g_t)=
 \begin{cases}
 225,&t\in\{12/13,12/11\},\\[1mm]
 29,&t=4/3,\\[1mm]
 243,&t>0\text{ otherwise}.
 \end{cases}
\]
Equivalently, the positive exceptional set is exactly
\[
 \left\{\frac{12}{13},\frac{12}{11},\frac43\right\}.
\]
\end{theorem}

\subsection*{Distinguished-ratio mechanisms}
The preceding proofs distinguish spectral changes from curvature-support changes.  For ease of reference, the special parameters of Sections~\ref{sec:additional-series} and~\ref{sec:isolated-entries} are classified as follows:
\begin{itemize}
\item Hopf sphere row (1.5): the round ratio is a curvature-support collapse to \(P_{\min}=\lambda\).
\item \(\C P^{2n+1}\), row (1.8): \(t=1\) is a candidate-spectrum degeneration followed by saturation; \(t=2\) is the same degeneration followed by curvature-support collapse.
\item \(S^{4n+3}\), row (1.9): at \(t=2/5\) the two curvature-visible frequencies coincide. The zero-to-rotation frequency remains invisible, giving operator degree five and cyclic degree three. At \(t=2\) the curvature is stationary.
\item AIII and DIII: the distinguished kernel parameters are kernel events without degree drop.
\item \(SO(8)/G_2\), row (1.3): \(t=1\) is a structural-annihilator spectral degeneration followed by saturation; \(t=3\) is curvature-support collapse.
\item \(\operatorname{Spin}(9)/\operatorname{Spin}(7)\), row (1.4): at \(t=4/5\) the two curvature-visible frequencies coincide. The zero-to-rotation frequency remains invisible, giving operator degree five and cyclic degree three. At \(t=4\) the curvature is stationary.
\item EIII: \(t=4/3\) is a kernel event without degree drop.
\item Rows (3.1)--(3.3): every listed exceptional ratio is a structural-annihilator spectral degeneration, and the exact characteristic-zero lower bounds show that the specialized annihilator is sharp; no additional support collapse occurs.
\end{itemize}

\section{Minimal-polynomial degrees on the noncompact duals}
\label{sec:condition-ii}

We use the row numbering of Section~\ref{sec:summary}. In each row
write \(\mathfrak f\oplus\mathfrak b\) for the vertical and horizontal
tangent summands and \(g_s=sQ_F+Q_B\) for the complex bilinear continuation
of the compact metric. The positive parameter on the dual is denoted by
\(u\). We use the same reference scales on both sides. The dual
geodesic-orbit property follows from
\cite[Proposition~3.1 and Theorem~3.2]{Tamaru1999}. For the three-dimensional
Hopf overlap we use the enlarged action, as on the compact side. Its
connected local model is the left action of \(SU(1,1)\) together with
right translations by its compact circle. In the corresponding
reductive presentation the additional isotropy acts trivially on the
vertical line and by the vertical generator's rotation on the horizontal
plane. For a tangent vector \(X=V+B\), the two-summand geodesic lemma has
a horizontal defect proportional to \([V,B]\) and a zero vertical
defect. An isotropy element acting by the compensating multiple of
that rotation therefore makes \(X\) a homogeneous geodesic direction.
This also covers the isometric rank-one presentation in row (1.7).

\begin{theorem}[Jacobi jets and degrees under duality]
\label{thm:condition-ii-transfer}
Fix a row and a Lie rank, and let \(d\) be its generic compact degree.
For \(s=-u<0\), the complexified endomorphism-valued Jacobi jets of
the positive dual metric are the restrictions of the jets of \(g_s\)
to the dual real form. The generic degree on the dual metric line
is \(d\). At each \(u>0\) the degree is at most \(d\), and it can be
smaller at only finitely many \(u\). More precisely, the exceptional
parameters are the negatives of the common negative zeros of the
coefficient polynomials in \(s\) of all \(d\)-minors of the first
\(d\) Jacobi-jet columns, after clearing powers of \(s\).
\end{theorem}

\begin{proof}
In the common complexified reductive pair the dual tangent is
\(\mathfrak f\oplus i\mathfrak b\). Orthogonality of the summands and
complex bilinearity give \(g_{-u}|_{\mathfrak f\oplus i\mathfrak b}
=-g_u^{\vee}\). The Koszul--Nomizu construction commutes with
complexification and restriction to either real form. Multiplication
of the metric by a nonzero constant leaves the connection and the
\((1,3)\)-curvature tensor unchanged. The same holds for all covariant
derivatives of that tensor, hence for the intrinsic endomorphism-valued
jets used here. The tangent vectors are compared without renormalizing
their lengths.

For fixed rank, the jet entries are polynomial in \(X\) and Laurent
polynomial in \(s\). In fact the inverse of the metric has only
powers of \(s\) in its denominator, and contraction and covariant
differentiation of invariant tensors preserve this property. After
clearing powers of \(s\), the \((d+1)\)-minors of the first \(d+1\)
columns vanish identically, since they vanish on the open compact
positive-parameter range with maximal rank \(d\). On each dual metric
the jets form a cyclic sequence by
Lemma~\ref{lem:homogeneous-transport}. Linear dependence among its
first \(d+1\) columns bounds the entire cyclic dimension by \(d\).

Each real form is Zariski dense in the common complex tangent: in
coordinates from a real basis, a complex polynomial that vanishes
on the real coordinate space is zero. Thus, for fixed \(s<0\), a
nonzero \(d\)-minor polynomial in \(X\) supplies a maximal-rank
witness on the dual real form. Conversely, if all these polynomials
are zero, every dual tangent direction has cyclic dimension below
\(d\). At least one coefficient of at least one of the \(d\)-minors
is a nonzero polynomial in \(s\), by the compact result. Its finite
zero set contains all negative exceptions. The \(C_0\)-space
identification in Section~\ref{sec:summary} and the preceding
transport discussion equate the maximal cyclic dimension with
the minimal-polynomial degree.
\end{proof}

The cyclic relation at corresponding complex tangent data is the
same relation on both sides of the transfer. The compact metric at
positive \(s\) and the dual metric at \(u=-s>0\) lie on different
parts of the algebraic parameter line. In particular, the positive
roots that account for compact rank drops cannot be read as positive
dual exceptions.

\subsection{Degree conclusions from the compact certificates}

\begin{corollary}\label{cor:condition-ii-complete}
For every positive dual parameter the degrees in rows
\((1.3),(1.4),(1.5),(1.8),(1.9)\) are \(17,5,3,7,5\), respectively.
The degrees in \((2.1),(2.2),(2.3)\) are all \(9\).
The degrees in \((3.1),(3.2),(3.3)\) are \(201,45,243\), respectively.
These statements include all ranks of the listed rows.
\end{corollary}

\begin{proof}
For row (1.3), the exact gcd of the two maximal coordinate minors
in Theorem~\ref{thm:r33-so8} is proportional to
\(s^{22}(s-1)^{11}(s-3)^{33}\). For row (1.4), the gcd in the proof
of the minor identity \eqref{eq:r32-minor} is \(s(s-4)^6(s-4/5)^2\).
For row (1.5), specialize \eqref{eq:r31-minor} to \(a=b=1\).
The resulting minor is \(64q(q-1)^2(q^2-q+2)\), where
\(q=s/(2\ell/(\ell+1))<0\). The quadratic is strictly positive on
the real line. These witnesses give the lower bounds uniformly in
the ranks of their respective rows.

For rows (1.8) and (1.9), the constant-rank cores in
Lemma~\ref{lem:r30-residual} give full-space witnesses and
Lemma~\ref{lem:r30-core-minors} gives the gcds
\(s^3(s-1)^2(s-2)^8\) and \(s(s-2)^6(s-2/5)^2\), respectively.
They have no negative real roots.

For the three Hermitian circle rows use the full polynomial identity
\eqref{eq:r33-five-minor} with fixed \(s<0\) and \(k>0\).
The coefficient of \(y^2\) in the penultimate factor before squaring
is \(2s\). In the last factor the coefficient of \(y^2\) and the
constant term sum to \(2s\). Both factors are therefore nonzero
polynomials in \(y\). All other factors are also nonzero polynomials
in \(y\) at fixed \(s<0\), so the nine-row witness works in all three
families.

In rows (3.1) and (3.3), apply the exclusion step from the proof of
Theorem~\ref{thm:r34-so9}. That argument uses an irreducible factor of
a putative common root, a degree-good coordinate minor, the modular
moment gcd, and order-good local minors at the listed support points.
It applies to a negative common root because that root differs from
zero and all the listed positive rational points. Thus V24 with the
V06 local certificates and V25 with the V07 local certificates give
the required lower bounds on the entire negative axis. In row (3.2),
the exact gcd of the three coordinate minors in the proof of
Theorem~\ref{thm:r33-so10} has support
\(\{0,4/7,4/5,4/3,4\}\). Again some maximal minor is nonzero at every
negative parameter. Theorem~\ref{thm:condition-ii-transfer} now gives
the stated degrees.
\end{proof}

\subsection{The noncompact dual of row \texorpdfstring{$(1.1)$}{(1.1)}}
\label{subsec:condition-ii-row11-negative}

\begin{corollary}\label{cor:condition-ii-row11-negative}
In row \((1.1)\) the dual degree is \(7\) for \(n=2\), \(25\) for
\(n=3\), and \((\lfloor n^2/2\rfloor+1)^2\) for \(n\ge4\), at every
\(u>0\).
\end{corollary}

\begin{proof}
The exact gcds \eqref{eq:soodd-r21-gcd2} and
\eqref{eq:soodd-r21-gcd3} settle \(n=2,3\). For \(n=4,5\) the
negative-axis parity bases use the complete characteristic-zero
chart inventories, including the factors outside the positive metric
line. On the negative line the common exclusion sets are empty for
\(n=4\) and consist of \(s=-2,-2/7\) for \(n=5\). At these two
parameters good-prime \(169\)-row coordinate minors supply the lower
bound (Appendix~\ref{app:cii-negative-parity-bases}). The negative-axis parity step
(Lemma~\ref{lem:cii-parity-step}) uses the bilinear algebraic model and proves
the \(n\mapsto n+2\) lower-bound step for each fixed \(s<0\).
Its hypotheses are the two exact parity bases and the source transport
and curvature identities. The resulting degree
\(1+4r(r+1)\), where \(r=\lfloor n^2/4\rfloor\), is
\((\lfloor n^2/2\rfloor+1)^2\). Apply
Theorem~\ref{thm:condition-ii-transfer} to these algebraic witnesses.
\end{proof}

\subsection{The noncompact dual of row \texorpdfstring{$(1.2)$}{(1.2)}}
\label{subsec:condition-ii-row12-negative}

We use the trace scale \(Q=-\tfrac12\operatorname{tr}\) and the
reductive presentation of Section~\ref{sec:so4n}, with the same
orthonormal horizontal controls. In this subsection \(s=-u\) denotes
the algebraic metric ratio. The central tangent coordinate of
Section~\ref{sec:so4n}, also written \(s\) there, is a separate variable.

\begin{theorem}[Row \((1.2)\) in ranks \(n\ge3\)]
\label{thm:condition-ii-row12-negative}
Let \(n\ge3\), \(u>0\), and \(N=n(2n+1)\). For the positive
noncompact dual of \(SO(4n+1)/SU(2n)\), the intrinsic monic homogeneous
Jacobi-jet minimal polynomial has degree \(1+2N^2\). On the generic
tangent locus of simple transport pairs and full curvature support,
let \(\omega_1,\ldots,\omega_N\) be the locally labeled positive
rotation frequencies on \(X^\perp\). Then
\[
 P_{\min,X}(\lambda)=\lambda\prod_{\alpha\in\mathcal E}
   \bigl(\lambda^2+(\alpha\cdot\omega(X))^2\bigr),
 \qquad
 \mathcal E=\{2e_j\}_j\ \cup\
       \{e_j+e_k,e_j-e_k:j<k\}.
\]
Here \(e_j\) are the standard coordinate vectors in \(\mathbb R^N\).
The coefficients on this locus are restrictions of homogeneous
isotropy-invariant tangent polynomials. The intrinsic relation holds
at every \(X\), and \(m_X\mid P_{\min,X}\). In particular \(m_0=1\)
while \(P_{\min,0}=\lambda^{1+2N^2}\).
\end{theorem}

\begin{proof}
The real-form transfer of Theorem~\ref{thm:condition-ii-transfer}
identifies the endomorphism-valued jets without changing geodesic
time. The negative-parameter local calculations, label-preserving
attachment and pure collective sign change are set out in
Appendix~\ref{app:cii-fixed-and-generic}. The pair graphs
there give the full pair projection in each fixed-parameter branch. Flipping a single
transport pair excludes every persistent rational relation involving
its frequency with nonzero coefficient. Hence the \(N^2\) listed
nonzero classes are distinct modulo sign on a regular open set.
The two curvature blocks, for opposite lines and for different pairs,
propagate by signed permutations. Their common norm exclusion
and the Zariski density of the dual slice give simultaneous support
of all the listed classes on the positive real form.

Use the fixed space of self-adjoint endomorphisms of the full dual
tangent space for the adapted space. The slice is saturated using
\(U(2n)\)-conjugations, which normalize \(SU(2n)\) and preserve the
dual metric, followed by the residual \(SU(2)\) actions in each
skew-Takagi block. The enlarged isotropy is needed for the Pfaffian
phase. The nonzero curvature blocks imply nonflatness. The
homogeneous Ricci-flatness theorem
\cite{AlekseevskiiKimelfeld1975} then gives a nonzero stationary
trace on an open subset of the same slice. For the pointwise upper
bound, the moving space \(X^\perp\) has real dimension \(2N\) for
\(X\ne0\), and \(C_XX=R_XX=0\). Thus at most \(N^2\) positive
commutator frequencies and one stationary cyclic dimension can
occur. The simultaneous support attains this bound.

The \(C_0\)-space theorem \cite[Theorem~1.6]{JentschC0} identifies the
generic cyclic relation with the intrinsic polynomial. This gives
the displayed specialization and the all-tangent polynomial identity,
including the singular locus. The branches at \(u=2\) and \(u\ne2\)
are proved separately.
\end{proof}

\subsection{The noncompact dual of row \texorpdfstring{$(1.6)$}{(1.6)}}
\label{subsec:condition-ii-row16-negative}

\begin{theorem}[Row $(1.6)$ on the positive noncompact dual]
\label{thm:condition-ii-row16-negative}
Let \(M_u^\vee\) be the positive-metric noncompact dual of the circle quotient \(SU(2n+1)/(U(1)\times Sp(n))\) in row (1.6), with the reference scale of Theorem~\ref{thm:condition-ii-transfer}. Fix \(n\geq3\) and \(u>0\), and put \(s=-u\), \(m=n(n+1)/2\). The intrinsic monic homogeneous Jacobi--Krylov minimal polynomial satisfies
\[
 \deg_\lambda P_{\min}(M_u^\vee,g_u^\vee,o)=3m^2+m+1
\]
and has a global factor \(\lambda\) in \(\mathcal P(T_oM_u^\vee)[\lambda]\). On the ambient maximal-rank Zariski-open set \(U(o)\), its specialization is
\[
 P_{\min,X}(\lambda)=\lambda\prod_{\mu\in\mathcal F_{u,X}}(\lambda^2+\mu^2)
\]
where \(\mathcal F_{u,X}\) is the set of distinct positive adjoint frequencies of the actual adapted transport operator, evaluated after conjugating \(X\) to the dual-real normal slice. It has \(m(m+1)+\binom m2\) elements there. The product is unlabeled and does not require globally selected roots. For every tangent direction, the ordinary pointwise cyclic minimal polynomial \(m_X\) divides \(P_{\min,X}\); equality is asserted on \(U(o)\), not on the discriminant. At \(X=0\), \(m_0=1\) and \(P_{\min,0}=\lambda^{3m^2+m+1}\).
\end{theorem}

\begin{proof}
The complexified Koszul--Nomizu identification of Theorem~\ref{thm:condition-ii-transfer} restricts the endomorphism-valued Jacobi jets of the parameter \(s=-u\) to the dual real form \(\mathfrak p\oplus i_{\mathrm{ext}}\mathfrak q\). The restriction of the compact algebraic metric is \(-g_u^\vee\), and this constant scalar leaves the Levi--Civita connection and \((1,3)\)-curvature unchanged. The dual metric itself is positive definite. The compact isotropy diagonalizes the vertical quaternionic Hermitian component and puts every horizontal coordinate in real form; this also works at repeated vertical eigenvalues and zero horizontal entries. Hence every dual-real tangent is isotropy-conjugate to the true slice \(X=p(D,0)+i_{\mathrm{ext}}q(h,0)\). The source geodesic correction \(Z=(s-1)\operatorname{diag}(D,-D,0)\) and the Koszul identity extend to this slice. Its corrected connection \(C_X\) is skew-adjoint for \(g_u^\vee\), and the intrinsic jets are \(\sR_o^j(X)=\operatorname{ad}(C_X)^jR_X\).

The order-four isotropy symmetry fixes the slice, the correction and \(R_X\). Its fixed self-adjoint endomorphism space
\[
 \mathcal W=\operatorname{Sym}_{\mathbb R}(S_+)\oplus\operatorname{Herm}_{\mathbb C}(S_-)
\]
is invariant under \(\operatorname{ad}(C_X)\). In particular there are no cross-sector blocks, and the complex minus sector is not independently realified. The plus transport exchanges orthogonal real spaces of dimensions \(m\) and \(m+n-1\), so it has at most \(m\) rotation pairs and a kernel of dimension at least \(n-1\). Its adjoint action on real symmetric endomorphisms has at most \(m(m+1)\) positive frequencies: singletons, doubles and the sums and differences of distinct pairs. The complex-linear minus transport has complex dimension \(m\); its adjoint action on complex Hermitian endomorphisms has at most \(\binom m2\) positive line differences. Positivity makes the commutator semisimple even at collisions; zero contributes at most one linear factor. Thus every slice cyclic degree is at most
\[
 1+2\left(m(m+1)+\binom m2\right)=3m^2+m+1
\]
and isotropy equivariance of the intrinsic jets gives the same bound at every dual-real tangent.

The frequency separation and four-orbit support of Appendix~\ref{app:cii-circle-16}, with the whole plus-zero Riesz projector and the stationary trace, give one actual simultaneous dual-real slice witness \(X_*\) for each fixed \(n,u\). At \(X_*\), all \(N=m(m+1)+\binom m2\) positive adapted frequencies are distinct and curvature-visible, and the stationary projection is nonzero. The cyclic minimal polynomial of \(R_{X_*}\) under the skew-adjoint commutator therefore contains exactly one real quadratic factor for every positive frequency and one stationary factor. Its degree is the upper bound \(d=3m^2+m+1\). Equivalently, the first \(d\) intrinsic Jacobi-jet columns at \(X_*\) are independent. This is the required maximal-minor witness; no ambient openness of the relatively open normal-slice chart is assumed.

The positive dual is a homogeneous geodesic-orbit \(C_0\)-space. The principal-kernel theorem \cite[Theorem~1.6]{JentschC0} gives the intrinsic monic homogeneous polynomial \(P_{\min}\) with polynomial tangent coefficients and a global Jacobi-jet identity. The upper bound and the independent \(d\)-column witness show \(\deg_\lambda P_{\min}=d\). In particular \(X_*\) lies in the ambient maximal-rank Zariski-open \(U(o)\): membership follows from its independent columns, not from density of an ambient open set intersecting a relative slice chart. At any \(X\in U(o)\), conjugate \(X\) into the slice. Its cyclic degree is \(d\); since the adapted operator has degree at most \(d\), the bound is saturated. All \(N\) distinct positive frequencies and the stationary eigenvalue must occur and must be curvature-visible. Hence \(P_{\min,X}=m_X\) equals the displayed product throughout \(U(o)\). This equality also identifies the generic unlabeled product with the restriction of the intrinsic polynomial, without postulating an invariant extension of an operator polynomial from the slice.

The constant coefficient of \(P_{\min}\) vanishes on the nonempty ambient Zariski-open \(U(o)\), since the displayed product contains \(\lambda\). Polynomiality makes that coefficient vanish identically, proving the global factor. The global Jacobi-jet relation gives \(m_X\mid P_{\min,X}\) for all \(X\). At a discriminant or a curvature-support zero, this divisibility need not be equality. Homogeneity gives \(P_{\min,0}=\lambda^d\), while \(R_0=0\) gives \(m_0=1\).
\end{proof}

\subsection{The noncompact dual of row \texorpdfstring{$(1.7)$}{(1.7)}}
\label{subsec:condition-ii-row17-negative}

We retain the metric scale and the identification of endomorphism-valued
Jacobi jets from Theorem~\ref{thm:condition-ii-transfer}. In particular,
the dual tangent real form is $\mathfrak f\oplus i\mathfrak b$ and
$g_{-u}|_{\mathfrak f\oplus i\mathfrak b}=-g_u^\vee$; the tangent and
geodesic-time variables are not rescaled. The row numbering is that of
Section~\ref{sec:summary}.

\begin{theorem}[Row $(1.7)$ on the positive noncompact dual]
\label{thm:condition-ii-row17-negative}
Fix $n\geq3$ and $u>0$, and put $m=n(n+1)/2$. For the positive
noncompact dual of $SU(2n+1)/Sp(n)$, the intrinsic monic
Jacobi--Krylov minimal polynomial has degree
\[
 d=3m^2+m+1
\]
and is divisible by $\lambda$ in
$\mathcal P(T_oM^\vee)[\lambda]$. On a nonempty regular set of dual
real tangent directions, choose local signed representatives
$p_1,\ldots,p_m$ for the nonzero plus transport pairs and local
representatives $q_1,\ldots,q_m$ for the minus transport lines. There
the intrinsic polynomial specializes to
\[
\begin{aligned}
P_{\min}(X,\lambda)={}&\lambda
 \prod_{a=1}^{m}(\lambda^2+p_a^2)(\lambda^2+4p_a^2)\\
&\cdot\prod_{1\leq a<b\leq m}
 (\lambda^2+(p_a+p_b)^2)(\lambda^2+(p_a-p_b)^2)\\
&\cdot\prod_{1\leq a<b\leq m}(\lambda^2+(q_a-q_b)^2)
\end{aligned}
\]
This is a local splitting expression for the globally defined
polynomial; it does not require globally chosen root labels. For
every tangent vector $X$, including the discriminant, the ordinary
cyclic minimal polynomial $m_X$ divides $P_{\min}(X,\lambda)$.
Equality with the displayed product is asserted on the generic
regular set. At a singular direction $m_X$ may be a proper divisor.
\end{theorem}

\begin{proof}
Fix $u$ and set $s=-u$. The real-linear identification of the
compact tangent with $\mathfrak f\oplus i\mathfrak b$ is equivariant
for $Sp(n)$. The quaternionic normal form of row $(1.7)$ therefore
saturates the entire dual tangent by its real slice
$\Sigma^\vee=\{(d,-ir):d,r\in\mathbb R^n\}$. Its effective diagonal
coordinates are independent: the map from the actual diagonal
coordinates $a$ to $d$ is $I+2\mathbf1\mathbf1^T$, which is
invertible. The extra trace direction is retained.

On this slice the exact transport symmetry $\Xi$ preserves the fixed
real adapted summands $S_+$ and $S_-$. The Jacobi operator $R_X$ and
all its jets lie in the $D_X$-invariant self-adjoint space
\[
 W=\operatorname{Sym}(S_+)\oplus\operatorname{Herm}(S_-),
 \qquad D_X(A)=[C_X,A],
 \qquad \sR_o^j(X)=D_X^jR_X
\]
where $C_X$ is skew-adjoint for the positive dual metric. There are
no mixed $S_+$--$S_-$ blocks. On the regular slice $C_X|_{S_+}$ has
the full $n$-dimensional zero eigenspace and the $m$ pairs
$\pm ip_a$; its $\Xi=i$ minus part has the $m$ lines $iq_a$, with
the $\Xi=-i$ part determined by adjunction. The actual complexified
frequency eigenspaces of $D_X|_W$ therefore have, modulo sign, the
possible nonzero frequencies
\[
 p_a,\quad 2p_a,\quad p_a+p_b,\quad p_a-p_b,\quad q_a-q_b
 \qquad (a<b\text{ in the paired classes})
\]
besides zero. The plus list follows from
$\operatorname{Sym}^2(S_+^{\mathbb C})$ and uses the entire zero
eigenspace; the minus list follows from the difference action on
$\operatorname{End}(\mathbb C^m)$. Thus it has neither minus sums nor
minus doubles. The numbers of classes are respectively $m^2+m$
and $\binom m2$, giving $1+2(m^2+m+\binom m2)=d$ as an upper
bound for the cyclic rank on the separated slice locus.

Here an entire real frequency summand need not be two-dimensional:
for instance a plus $p_a$ eigenspace has complex multiplicity $n$.
Rather, a nonzero real projection of $R_X$ into a separated nonzero
frequency summand generates a two-dimensional cyclic plane, since
$D_X^2=-\mu^2$ there. The zero projection contributes one dimension.
This is a statement about the actual spectral projections of the
fixed operator $D_X|_W$, not merely formal differences of labels.

The operator bound extends before isotropy saturation. Indeed, on
a nonempty Euclidean-open part of the dual real slice all
$(d+1)$-minors of the first $d+1$ intrinsic jet columns
$\sR_o^0(X),\ldots,\sR_o^d(X)$ vanish. Every such minor is a
polynomial in the real slice coordinates, because
$\sR_o^j(X)$ is homogeneous polynomial of degree $j+2$ in $X$.
It therefore vanishes on the whole slice, including its singular
points. Equivariance and the exact $Sp(n)$ saturation carry this
rank condition to every dual tangent vector. For each $X$ the
sequence is cyclic under $D_X$; a dependence among the first $d+1$
columns propagates to all later columns. Thus the cyclic dimension
is at most $d$ everywhere, without extending selected spectral
projectors across the discriminant.

Appendix~\ref{app:cii-circle-17} gives the complete nonstationary
blocks and their separation on one label component, with a dense
open nonzero stationary trace on the same real chart. Their intersection contains a genuine
dual-real direction $b$. Each nonzero complete block at $b$ lies
in its stated actual $D_b$ frequency eigenspace; distinct sectors
cannot cancel in the corresponding spectral projection. The
positive dual makes $D_b|_W$ skew-adjoint, so every supported
nonzero class contributes its conjugate pair and a cyclic plane.
The stationary projection contributes one dimension. Consequently
the cyclic dimension at $b$ is $d$, and $d$ is the maximum on the
full tangent space.

The positive dual is a $C_0$-space. The intrinsic homogeneous
transport identity above and \cite[Definition~1.4 and
Theorem~1.6]{JentschC0} identify the kernel of evaluation of the
Jacobi-jet sequence with the principal ideal generated by a unique
monic homogeneous polynomial $P_{\min}$ with coefficients in
$\mathcal P(T_oM^\vee)$. The witness and the upper bound give maximal cyclic rank $d$.
By \cite[Theorem~1.6]{JentschC0}, the monic generator specializes
generically to the cyclic minimal polynomial and hence has degree $d$.
At every maximal-rank direction, pointwise divisibility and equality
of degrees identify its specialization with the monic cyclic polynomial.
At $b$ and throughout the nonempty common good set, the supported,
separated actual frequencies yield exactly the displayed product.
The local product is thus an identity with the specialization of
the intrinsic polynomial, not just a degree count. Its coefficients
are restrictions of intrinsic polynomial coefficients, so neither
global root labels nor an additional denominator descent are needed.

Finally, write
$P_{\min}(X,\lambda)=\lambda^d+a_1(X)\lambda^{d-1}
+\cdots+a_d(X)$. Taking the trace of its full intrinsic evaluation
relation on the entire tangent space gives
\[
 a_d(X)\operatorname{tr}R_X=0
\]
since $\operatorname{tr}[C_X,A]=0$ for every endomorphism $A$.
Appendix~\ref{app:cii-circle-17} gives the exact dual-real central-direction witness
$\operatorname{tr}R_x=n(2n+1)^2a^2u^2\ne0$ for $a\ne0$.
Thus $\operatorname{tr}R_X$ is a nonzero polynomial. The tangent
polynomial ring is an integral domain, so $a_d=0$ identically:
$\lambda$ is a global factor. This uses a full-tangent trace
identity, rather than vanishing only on the normal-form slice.
For every $X$, evaluation still gives
$P_{\min}(X,D_X)R_X=0$, whence $m_X\mid P_{\min}(X,\lambda)$.
For example $m_0=1$, while homogeneity gives
$P_{\min}(0,\lambda)=\lambda^d$.
\end{proof}

\subsection{Low-rank complements and the full degree classification}

In row \((1.2)\), the rank-one identification with the quaternionic
Hopf sphere preserves the vertical and horizontal splittings at the
same metric scale. The identification extends to the complexified
families and dual real forms, giving degree \(5\) for all \(u>0\)
at \(n=1\).

\begin{corollary}[Row \((1.2)\) at rank two]\label{cor:condition-ii-row12-n2}
For the positive noncompact dual of \(SO(9)/SU(4)\) in the scale
of Section~\ref{sec:so4n}, the intrinsic minimal-polynomial degree
is \(201\) for every \(u>0\).
\end{corollary}

\begin{proof}
The two exact characteristic-zero chart exclusion products have
degrees \(2352\) and \(2359\). The integrated verification uses the
independently regenerated R14 eigenjet coefficients and factors all
\(3549\) distinct monic input polynomials per chart over \(\mathbb Q\)
(Appendix~\ref{app:cii-rank-two}). The intersection
of the factor sets has thirteen linear factors, with \(s=-2\) its
sole negative root. At each other negative \(s\), a regular chart
has \(100\) distinct nonzero squared frequencies with nonzero
bilinear curvature pairings. The stationary trace is nonzero at
the boundary and remains nonzero nearby. The complete pairings
specialize through the actual Koszul--Nomizu paths with nonzero
boundary gaps, and conjugation gives the opposite frequencies.
These \(100\) pairs and the stationary direction give a cyclic
dimension of \(201\).

At \(s=-2\) the first \(201\) commutator columns have a nonzero
coordinate minor. The independent reconstruction gives determinants
\(51083,650392,54262\) for the respective ordered selections modulo
\(65537,1000033,65521\). The denominators in the witnesses are units
at the corresponding primes. Theorem~\ref{thm:condition-ii-transfer}
carries the lower bounds to the dual and gives the upper bound
\(1+2\cdot 10^2=201\) from the generic compact degree.
\end{proof}

In row \((1.6)\) at \(n=2\), the gcd \eqref{eq:r22-rank2-gcd}
has no negative real roots and gives degree \(25\). In row
\((1.7)\), the rank-one minor in the proof of
Theorem~\ref{thm:r27-lowrank} at \(d=r=1\) has a quadratic factor
\(-s^2+3s-8\) of negative discriminant. The rank-two gcd in the
same proof is proportional to \(s^{72}(s-2)^{21}(3s-4)\).
Thus the two dual degrees are \(3\) at \(n=1\) and \(31\) at
\(n=2\), for every \(u>0\).

Taken together, the degree statements of this section give, in every
Condition-II row and at each admissible rank, the generic compact degree
for every \(u>0\). Thus the exceptional metric-parameter set on each
positive dual line is empty. The frequency products stated separately
for rows \((1.2)\), \((1.6)\) and \((1.7)\) have the rank and tangent
scopes of their respective theorems.

\section{Computational verification and reproducibility}\label{sec:reproducibility}
\label{sec:certificates}

The computer-assisted portions of the paper are organized around exact
finite-dimensional linear algebra. For a fixed metric parameter, transport
and curvature matrices are generated from the Lie brackets, metric
projections, the geodesic correction, and the full Nomizu formula stated in
the corresponding family sections. Krylov minors are evaluated exactly
using rational or integer arithmetic, and parameter-dependent determinants
are treated as polynomials over $\mathbb Q[t]$.

The lower-bound arguments use the following elementary principle. If a
$d\times d$ Krylov minor is nonzero at a rational tangent vector, then
$R_X,D_XR_X,\ldots,D_X^{d-1}R_X$ are linearly independent there, so the
generic degree is at least $d$. When an exact upper relation of degree $d$
has already been established, the upper and lower bounds coincide. The same
principle applies to spectral packet support: a nonzero exact projector
block prevents the corresponding factor from being removed.

For parameter families, good-prime computations are used only after the
relevant degree bounds are fixed. A nonzero exact determinant modulo such a
prime gives a characteristic-zero lower bound, while exact polynomial
factorization, local valuations, and degree comparisons establish the
exceptional set. Numerical evaluations are used only as diagnostics; they
are not used in place of the exact identities or determinant certificates.

The ancillary files (see \texttt{anc/README.md}) contain the programs, coordinate choices and exact coefficient
data for these calculations, together with a reconstruction guide. It is
not part of the self-contained \TeX{} source needed to typeset the article.
In particular the determinant computations in rows (3.1)--(3.3) require
these additional data for independent reproduction. For rows (3.1) and
(3.3), the V24 and V25 moment-certificate data are used together with
the local coordinate-minor certificates from V06 and V07. Their modular
gcds constrain only the factor support in the characteristic-zero
exclusion argument; the local orders refer to coordinate minors, not to
Hankel determinants. The proof uses the local coordinate-minor certificates specified above.

The general passage from the generic curvature-Krylov degree to the global
minimal polynomial is the standard $C_0$-space result recalled in
the Introduction. The family-specific arguments use the geometric
identities and exact certificates specified in the corresponding sections
and the accompanying computational supplement.

\section{Concluding remarks}\label{sec:concluding}

On the compact metric lines the degree of the symmetrized-curvature minimal polynomial depends on the transport frequencies and on which of the corresponding packets are seen by curvature.  The exceptional metric ratios in Tamaru's list occur when one of these two pieces of data changes the resulting curvature polynomial.  A change in the transport kernel alone need not change the degree; several such parameters disappear after passing to the generic tangent branch-separation locus.

In the principal families, the Hopf-type rows, and the three Hermitian circle rows, an explicit adapted subspace yields a candidate polynomial; curvature support then determines the actual minimal polynomial as a divisor.  The Hopf and Hermitian circle rows make the distinction especially transparent: the candidate polynomial contains zero-to-rotation packets which are absent from the curvature cyclic module.  In the remaining shorter rows, where the displayed upper polynomial has not been identified with the generic operator minimal polynomial on an explicit reduced adapted subspace, we retain the structural-annihilator formulation.  Propagation, residue, Smith-filtration, or Krylov-minor arguments establish sharpness of the retained factors.

There is also a simple isotropy consequence of these formulas.  We call $P_{\min}$ \emph{isotropic} if every even coefficient has the form
\[
 a_{2j}(X)=c_j\,g(X,X)^j,
\]
equivalently, if its polarization is a constant multiple of $g^{\odot j}$.  For the homogeneous inclusions used here, non-isotropy propagates through totally geodesic inclusions. Indeed, suppose that the ambient minimal polynomial is isotropic. At a fixed base point it is constant on the unit tangent sphere. By Lemma~\ref{lem:c0-tg-divisibility}, each intrinsic minimal polynomial on the unit sphere of the submanifold is a monic divisor of this fixed polynomial. There are only finitely many such divisors, and the polynomial coefficients vary continuously; hence the divisor is constant on the connected unit sphere in dimension at least two. In dimension one the even homogeneous coefficients are invariant under the antipodal map, which gives the same conclusion. Homogeneity gives isotropy at all base points. The explicit Hopf formulas illustrate the complementary phenomenon. The complex Hopf spheres have isotropic minimal polynomial throughout their metric line. The quaternionic Hopf spheres at $t=2/5$ and the octonionic Hopf sphere at $t=4/5$ give nonround isotropic cubic relations; the projective quaternionic Hopf row at $t=1$ also has an isotropic polynomial, by Theorem~\ref{thm:r30-cp}. At the respective symmetric or round metrics the relation reduces to $P_{\min}=\lambda$.

\paragraph{Companion total-geodesic geometry.}
The total-geodesic restriction principle used above, together with the cross-row
inclusions and the classification of genuinely mixed totally geodesic two-surfaces,
is developed separately in the companion
manuscript \emph{Totally Geodesic Inclusions and Mixed Two-Surfaces in Tamaru Spaces}.
Those results are logically independent of the minimal-polynomial classifications
proved here; only the elementary divisibility statement of
Lemma~\ref{lem:c0-tg-divisibility} is used in this manuscript.

\section*{Reproducibility and acknowledgments}
The symbolic companion records exact checks for the fifteen entries in the
Condition-I classification table. The numerical companion reconciles 6,710 historical
records at 671 tested rank and parameter combinations, including 83
exceptional parameter--rank pairs. High-precision checks were run again
for 78 unitary cases, together with 18 additional direct Krylov checks
for the SO(8) row. These finite tests use some shared operator models.
They provide diagnostics on the tested grid. The classification rests on
the proofs and exact certificates described above.

OpenAI ChatGPT was used to assist with proof exploration and checking,
developing and auditing symbolic and numerical code, and preparing the
manuscript and reproduction documentation. The author is responsible for
the mathematical statements, proofs, and computational results presented here.

\appendix
\section{Negative-axis parity bases}
\subsection{Exact negative-axis parity bases for row \texorpdfstring{\((1.1)\)}{(1.1)}}
\label{app:cii-negative-parity-bases}

We give the finite certificate for the rank-four and rank-five bases
of Corollary~\ref{cor:condition-ii-row11-negative}. The metric scale
is \(Q=-\tfrac12\operatorname{tr}\), with vertical weight \(s=-u\)
and horizontal weight \(1\). The calculations take place on the compact
algebraic normal form of Theorem~\ref{thm:soodd-r15-bases}.
Theorem~\ref{thm:condition-ii-transfer} transports the resulting
rank lower bounds to the dual real form at the same fixed \(u>0\).

\paragraph{The matrices and the six charts.}
Use indices starting at zero. Put \(N=2n\), let \(E_{ij}\) be the
elementary matrix, and write \(F_{ij}=E_{ij}-E_{ji}\).
Set \(J=\bigoplus_{j=0}^{n-1}\left(\begin{smallmatrix}0&1\\-1&0\end{smallmatrix}\right)\)
and \(\pi_{\mathfrak v}(H)=(H+JHJ)/2\).
For a tangent pair \(Y=(B,y)\), \(B^T=-B\) and \(BJ=-JB\).
Order the tangent basis by lexicographic pairs \(0\le i<j<n\),
taking the two vertical vectors
\[
  (F_{2i,2j}-F_{2i+1,2j+1},0),\qquad
  (F_{2i,2j+1}+F_{2i+1,2j},0)
\]
in this order for each pair, then the horizontal vectors \((0,e_k)\)
in increasing order \(0\le k<N\).
The Gram matrix is \(G=\operatorname{diag}(2sI_{n(n-1)},I_N)\).
The plus sector takes the first vertical vector for each pair and
the even horizontal coordinates. The minus sector takes the other
vertical vectors and the odd horizontal coordinates. In each sector
retain the inherited basis order.

Let \(A=\operatorname{diag}(\rho_1J_2,\rho_2J_2,0_{n-4})\),
where \(J_2=\left(\begin{smallmatrix}0&1\\-1&0\end{smallmatrix}\right)\).
Define the interleaved matrices and vectors by
\[
 B_{2i,2j}=A_{ij},\quad B_{2i+1,2j+1}=-A_{ij},\qquad
 Z_{2i,2j}=Z_{2i+1,2j+1}=(s-1)A_{ij},\qquad
 x_{4j}=\varepsilon a_j ,
\]
with the remaining entries zero and \(j=0,1\) for \(n=4\),
\(j=0,1,2\) for \(n=5\) in the last formula. Set \(X=(B,x)\).
Use these scalar inputs in the recurrence:
\[
\begin{array}{c|c|c|c}
 &(\rho_1,\rho_2)&(a_0,a_1)\ (n=4)&(a_0,a_1,a_2)\ (n=5)\\\hline
 A&(1,3)&(1,2)&(1,2,4)\\
 B&(2,5)&(2,3)&(2,3,5)\\
 C&(17,43)&(3,7)&(3,7,11)
\end{array}
\]
In the following formulas split a bracket into its tangent and
isotropy components using \(\pi_{\mathfrak v}\) on its skew matrix
component. The horizontal component belongs entirely to the tangent space.
For \(U=(D,y),\,V=(H,z)\) use
\[
\begin{aligned}
 [U,V]&=([D,H]-yz^T+zy^T,Dz-Hy),\\
 \Lambda_U V
 &=\bigl(\tfrac12\pi_{\mathfrak v}(-yz^T+zy^T),
           (1-s/2)Dz-(s/2)Hy\bigr),\\
 CY&=\Lambda_XY+[Z,Y],\\
 RY&=\Lambda_Y\Lambda_XX-\Lambda_X\Lambda_YX
       -\Lambda_{[Y,X]_{\mathfrak m}}X-[[Y,X]_{\mathfrak h},X].
\end{aligned}
\]
Here \([Z,(D,y)]=([Z,D],Zy)\).
The formulas give \(C=C_0+\varepsilon C_1\) and
\(R=R_0+\varepsilon R_1+\varepsilon^2R_2\) by coefficient
extraction. They preserve both sectors and give \(C^TG=-GC\),
\(R^TG=GR\). All chart and minor computations below use these formulas.

\paragraph{Frame and jet recursion.}
Work in \(K=\mathbb Q(\mathrm i)(s)\).
In each sector compute the eigenspaces of \(C_0(7/5)\) over
\(\mathbb Q(\mathrm i)\). Use the reduced row echelon nullspace
basis for each eigenvalue, with one free coordinate set to \(1\)
and the others to \(0\), in increasing free-coordinate order.
These vectors form a constant matrix \(W\).
For each column \(w_j\), let \(m\) be its first nonzero coordinate
and set \(d_j=(C_0w_j)_m/(w_j)_m\).
Check \(C_0W=W\operatorname{diag}(d_j)\) identically in \(s\).
The boundary action is \((s-1)(A\cdot+\cdot A^T)\) on the
vertical skew coordinates and \(c_\pm A\) on the horizontal
coordinates, where \(c_+=s/2\) and \(c_-=(3s-4)/2\).
This accounts for the constant lines and the constant zero frames.
At the reference value the nonzero eigenvalues in each sector are simple.
Let \(J_0=\{j:d_j=0\}\). Retain as representatives the indices with
\(d_j(7/5)/\mathrm i>0\), and write \(\bar j\) for the index
whose boundary eigenvalue is \(-d_j\). The nonzero eigenvalues
number \(2r\) in each sector, with \(r=\lfloor n^2/4\rfloor\).

In this frame put \(L=W^{-1}C_1W\) and
\(B_p=W^TG R_pW\), using the sector restrictions.
For each \(j\), write \(v_{j,0}=e_j\) and
\(\ell_{j,0}=d_j\). For \(k=1,\ldots,4\), compute
\[
 \begin{aligned}
 w&=Lv_{j,k-1},&
 \ell_{j,k}&=\begin{cases}w_j& j\notin J_0,\\0&j\in J_0,\end{cases}\\
 b&=w-\sum_{h=1}^k\ell_{j,h}v_{j,k-h},&
 (v_{j,k})_i&=
 \begin{cases}
 0&i\in I_j,\\[1mm]
 b_i/(d_j-d_i)&i\notin I_j ,
 \end{cases}
 \end{aligned}
\]
where \(I_j=\{j\}\) if \(j\notin J_0\) and \(I_j=J_0\)
otherwise. Require \(b_i=0\) on \(I_j\).
The recursion gives the coefficient equations of
\((\operatorname{diag}(d_i)+\varepsilon L)v_j=\ell_jv_j\)
with fixed initial-line or kernel coordinates.
For any pair \(i,j\), form the five coefficients
\[
 T_{ij,k}=
 \sum_{p=0}^{\min(2,k)}\ \sum_{h=0}^{k-p}
 v_{i,h}^T B_p v_{j,k-p-h},\qquad 0\le k\le4 .
\]
Thus every term of the bilinear curvature coefficient is included.

\paragraph{Generating the exclusion products.}
For a series \(f\) truncated modulo \(\varepsilon^5\), let
\(\operatorname{lc}_{\varepsilon}f\) denote its first nonzero
coefficient, and require that it exists whenever requested below.
For a nonzero element \(f\in K\) include the monic irreducible
factors over \(\mathbb Q\) of its reduced numerator and denominator.
In this operation make each polynomial monic before factoring
and discard constants. The monic polynomials in this calculation have
rational coefficients. In each chart, take the union of the factors from
the following four classes.
\begin{enumerate}
\item Include all \(d_i\ne0\) and all \(d_i-d_j\ne0\) within each
sector for distinct nonzero indices. This also covers the nonzero-to-zero
gaps and every divisor in the jet recursion.
\item For each retained index \(i\), include the leading coefficient
of \(T_{ii}\). For each unordered pair \(i,j\) of retained indices,
include the leading coefficients of \(T_{ij}\) and \(T_{i\bar j}\).
Use increasing imaginary eigenvalue at \(s=7/5\) to order \(i,j\).
The signed partners satisfy \(\ell_{\bar j}=-\ell_j\) by bilinear
skewness and simplicity. Interchanging \(i,j\) in a difference pair
negates its frequency and conjugates its bilinear witness up to a
nonzero constant from the boundary-frame normalization. It leaves
the rational factors of the leading coefficient unchanged.
For each retained \(i\) also choose \(h\in J_0\) for which \(T_{hi}\)
first becomes nonzero at the least order, breaking ties by the
free-coordinate order of the kernel frame. Include that leading
coefficient. This last rule generates the kernel witness from the
model and fixes the factor inventory.
\item Make the series list of \(\ell_i,\,2\ell_i,\,
\ell_i+\ell_j,\,\ell_i-\ell_j\) with the same indices as in item (b).
Square each series by truncated convolution and include its leading
coefficient. This excludes collisions with the stationary frequency,
even when a branch has zero constant term.
\item Combine the squared series lists of the two sectors and, for
every unordered pair of entries, include the leading coefficient of
their difference. This covers separation across sectors as well as
within a sector.
\end{enumerate}
The product of all distinct factors returned by these steps is
\(E_{n,\alpha}\) for chart \(\alpha\). In particular this procedure
specifies the six full factor lists without supplying individual
eigenvalue, curvature or comparison tables. The computation gives
\[
\begin{array}{c|c|r|r|r}
 n &\alpha&\#\text{factors}&\deg E_{n,\alpha}
    &\#\text{comparisons at orders }(0,2)\\\hline
 4&A&95&131&(758,22)\\
 4&B&200&225&(770,10)\\
 4&C&241&267&(770,10)\\
 5&A&241&448&(3374,112)\\
 5&B&338&483&(3420,66)\\
 5&C&512&658&(3420,66)
\end{array}
\]
The \(40\) curvature coefficients selected in item (b) at rank four
have orders \(1,2,3,4\) with multiplicities \((10,16,10,4)\)
in each chart. At rank five the corresponding \(84\) coefficients
have multiplicities \((18,34,20,12)\).
The intersections of the three factor sets in each rank give, up to
nonzero rational scalars,
\[
\begin{aligned}
 G_4={}&s(s-1)(s-2)(s-4)(3s-2)(3s-4)(5s-4)(5s-6)(5s-8)
           (7s-8)(11s-20),\\
 G_5/G_4={}&(s+2)(7s+2)(2s-1)(2s-3)(4s-5)(5s-2)(7s-6)\\
       &{}\cdot(7s-10)(9s-10)(11s-14)(25s-34)\\
       &{}\cdot(8s^3-17s^2+12s-4)(84s^3-341s^2+452s-196),
\end{aligned}
\]
where \(G_n=\gcd(E_{n,A},E_{n,B},E_{n,C})\) with the chosen
scalar representatives. Their degrees are \(11\) and \(28\).
All terms of each cubic are negative at \(s<0\).
Consequently the rank-four chart union covers the entire negative
axis. In rank five, only \(s=-2,-2/7\) require a residual witness.

\paragraph{Why the chart tests imply a rank bound.}
Fix \(s<0\) and a chart with \(E_{n,\alpha}(s)\ne0\).
The nonzero boundary eigenvalues persist as simple analytic branches.
For the zero cluster use the sector involution
\((D,y)\mapsto(SDS,-Sy)\) in the \(n\)-dimensional sector coordinates,
where \(S\) is diagonal with entry \(-1\) at indices \(1,3\) and
\(1\) elsewhere. It anticommutes with the transport matrix because
\(SAS=-A\) and \(Sx_{\mathrm{slice}}=x_{\mathrm{slice}}\),
as in the sector formula \eqref{eq:soodd-transport-blocks}.
Its eigenspaces have dimensions \(r\) and \(r+\lceil n/2\rceil\),
so the transport rank is at most \(2r\) in each sector.
The \(2r\) nonzero branches already reach this bound. Hence the
remaining cluster has algebraic multiplicity equal to its kernel
dimension and is semisimple. The nonzero block remains invertible
and solving with fixed kernel coordinates gives the analytic
kernel vectors of the recursion.

The analytic curvature coefficients and the squared-series differences
have nonzero leading terms at this \(s\). A single sufficiently
small real \(\varepsilon\ne0\) therefore realizes all the listed
conditions. Each bilinear functional \(U\mapsto v_i^T G Uv_j\) on
endomorphisms is an eigenfunctional for \(\operatorname{ad}_C\)
of eigenvalue \(-(\ell_i+\ell_j)\). For real \(s,\varepsilon\)
each simple nonzero branch is purely imaginary near the boundary:
\(C\) is real and skew for the nondegenerate bilinear form,
so \(\ell\mapsto-\overline{\ell}\) preserves its spectrum and
fixes each such branch at the boundary. Its conjugates give the
other signs with nonzero curvature. The stationary direction is
detected by the trace, which at \(\varepsilon=0\) is
\((\rho_1^2+\rho_2^2)(s^2+12)\) for \(n=4\) and
\((\rho_1^2+\rho_2^2)(s^2+16)\) for \(n=5\).
The same trace is nonzero nearby and vanishes on every nonzero
commutator eigenspace. The active eigenvalues of the commutator
therefore give a Vandermonde lower bound \(1+4r(r+1)\) for the
Krylov dimension. This is \(81\) or \(169\), respectively.

\paragraph{The two residual minors.}
In the same model put \(n=5\), \((\rho_1,\rho_2)=(19,53)\),
\((a_0,a_1,a_2)=(2,5,11)\), and \(\varepsilon=1\).
Use the full \(30\)-dimensional basis above. With \(p=65537\),
reduce \(s\) modulo \(p\) and construct the \(900\times169\) matrix
whose column \(k\), \(0\le k<169\), consists of the entries of
\(U_k\) in row-major order, where \(U_0=R\) and
\(U_{k+1}=CU_k-U_kC\). To specify the minor, keep a row-label
array \(0,\ldots,899\) and perform forward elimination on this
rectangular matrix. At step \(k\) swap row \(k\) with the first
row at or below \(k\) having a nonzero current entry in column
\(k\), swapping labels together with rows. Subtract the multiples
of the pivot row from all rows below it, without rescaling the
pivot row. This succeeds for all \(169\) steps. The first \(169\)
labels in their resulting order specify the minor of the original
matrix, with all columns in their original order. Its determinant
is the product of the nonzero pivots: applying the same forward
row subtractions to the selected rows in that final order
produces the same pivots and needs no row swaps.
\[
\begin{array}{c|r|r}
 s&s\bmod p&\det\bmod p\\\hline
 -2   &65535&10882\\
 -2/7 &28087&21528
\end{array}
\]
The basis coordinate extraction, projection and connection require
only powers of \(2\) in the denominators before substituting \(s\).
After substitution they lie in \(\mathbb Z[1/14]\).
Both \(2\) and \(7\) are units modulo \(p\); the two values of \(s\)
are nonzero modulo \(p\) as well. The computations thus reduce
the actual rational coordinate minors and prove their nonvanishing.
Using Theorem~\ref{thm:condition-ii-transfer} for the upper bounds
and for descent completes the two negative-axis parity bases.

\section{The dual of row \texorpdfstring{$(1.2)$}{(1.2)} in ranks at least three}
\label{app:cii-fixed-and-generic}

We supply the signed-parameter argument behind
Theorem~\ref{thm:condition-ii-row12-negative}.  Throughout this section
\(n\geq3\), \(u>0\), \(t=-u\), and \(N=n(2n+1)\).  The symbol \(u_j\)
used for a horizontal control in Section~\ref{sec:so4n} is unrelated to
the dual metric parameter \(u\); here we write that control as \(c_j\).
The reference form is \(Q=-\frac12\operatorname{tr}\).  With
\(\mathfrak h=\mathfrak{su}(2n)\subset\mathfrak k=\mathfrak{so}(4n)\),
\(\mathfrak f=\mathfrak k\ominus\mathfrak h\), and
\(\mathfrak b\cong\mathbb R^{4n}\), the common complex tangent and its
dual real form are
\[
 \mathfrak m_{\mathbb C}=\mathfrak f_{\mathbb C}\oplus
 \mathfrak b_{\mathbb C},\qquad
 \mathfrak m^\vee=\mathfrak f\oplus i\mathfrak b,
 \qquad
 g_t=tQ|_{\mathfrak f}+Q|_{\mathfrak b},\qquad
 g_{-u}|_{\mathfrak m^\vee}=-g_u^\vee.
\]
The last equality is an equality of complex-\emph{bilinear} forms
restricted to a real form.  In a block basis, if
\(S=\operatorname{diag}(I_{\mathfrak f},iI_{\mathfrak b})\), it reads
\(S^TG_{-u}S=-G_u^\vee\); the transpose is not a conjugate transpose.
Both horizontal defining-matrix blocks are multiplied by \(i\).  The
Koszul and Nomizu formulas therefore give the same connection,
\((1,3)\)-curvature, and endomorphism-valued Jacobi jets on the two
real forms, with no change of geodesic time, as in
Theorem~\ref{thm:condition-ii-transfer}.  No positivity is attributed
to the compact continuation at \(t<0\).

\paragraph{Transport and its boundary labels.}
On the complexified skew-Takagi slice write
\(V=sJ+\sum_{j=1}^na_jP_j\), and use horizontal controls \(c_j\)
normalized as \(v=(c_1,0,\ldots,c_n,0)^T/\sqrt2\) in the defining
matrix.  The actual dual real slice is \(s,a_j\in\mathbb R\) and
\(c_j=ib_j\), \(b_j\in\mathbb R\).  The isotropy correction \(\Xi\)
from Section~\ref{sec:so4n} has upper blocks
\[
 H_j=\begin{pmatrix}-is&-a_j\\a_j&is\end{pmatrix},\qquad
 [\Xi,V]=0,\qquad [\Xi,x]=-[V,x].
\]
In particular \(C_X=\Lambda_X+(1-t)\operatorname{ad}(\Xi)|_{\mathfrak m}\)
is the homogeneous transport on this dual real slice, and
\(C_XX=R_XX=0\).  The dual restriction of \(C_X\) is skew-adjoint for
the \emph{positive} metric \(g_u^\vee\), while
\(\mathscr R_o^k(X)=\operatorname{ad}(C_X)^kR_X\).

At vanishing horizontal controls put \(\rho_j^2=s^2+a_j^2\).  The
nongeodesic rotation-pair labels, counted with multiplicity, have the
following boundary representatives up to sign:
\[
 \begin{array}{c|c|c}
 \text{class}&\text{representative}&\text{number of pairs}\\ \hline
 A_j&\frac{t}{2}\rho_j&n\\
 B_j&\frac{3t-4}{2}\rho_j&n\\
 K_{jk}^{\alpha\beta}&s+(1-t)(\alpha\rho_j+\beta\rho_k),
       \quad j<k,\ \alpha,\beta=\pm1&4\binom n2\\
 I&s&n-1\\
 q&\left(n^{-1}\sum_j\rho_j^2\right)^{1/2}&1
 \end{array}
\]
The collective factor is
\(\lambda(\lambda^2+s^2)^{n-1}
 (\lambda^2+s^2+n^{-1}\sum_ja_j^2)\), retaining the ambient
central norm \(Q(J,J)=2n\).  Thus the pair count is
\(2n+4\binom n2+(n-1)+1=N\).  These are boundary labels, not a
claim that the repeated internal roots stay repeated when the
controls are turned on.  In particular at \(t=-2\) the squared
ordinary boundary labels are \(A_j^2=\rho_j^2\),
\(B_j^2=25\rho_j^2\),
\((K_{jk}^{\alpha\beta})^2=
 [s+3(\alpha\rho_j+\beta\rho_k)]^2\),
\(q^2=n^{-1}\sum_j\rho_j^2\), and \(s^2\).

\paragraph{Hypotheses for the negative specialization away from \(t=-2\).}
Fix \(t<0\), \(t\ne-2\). Use the rational identities
\eqref{eq:r14-cI}--\eqref{eq:r14-cB} for the one-active
collisions, and \eqref{eq:so4n-cross-residue-revised}
for the two-active collision. The factors in those identities
test coupling after restriction to the respective divisors. In the internal coefficient the bracket becomes
\[
 (3t^2-8t+8)a^2+(3t^2-12)s^2.
\]
The coefficient of \(a^2\) is positive. For the horizontal
coefficients, the only additional possible negative zero of the
displayed parameter factors is \(t=-2\) in the \(A\) case.
For the cross residue both forms
\(a(t-2)-2b(t-1)\) and \(2a(t-1)-b(t-2)\) are nonzero
polynomials at every fixed \(t<0\).
The \(s=0\) calculation tests rational nonidentity. To apply
Lemma~\ref{lem:r14-isolated-collision}, choose a generic
\(s\ne0\) point on the relevant divisor where the full complementary
determinant is a unit. For the cross edge its two-root boundary
cluster must be semisimple and the complete fourth-order residue
must supply a nonzero paired coupling.

The isolation checks in the proof of
Lemma~\ref{lem:r14-collective-exchanges} use the signed-radius
variables. The cross quadric has determinant \(-n\).
The horizontal quadric for \(h=c\rho_j\) is
\((1-nc^2)\rho_j^2+\sum_{\ell\ne j}\rho_\ell^2=0\).
When \(n=3\) and \(nc^2=1\), its two components are
\(\rho_k\pm i\rho_\ell=0\); neither is contained in an
additional nonzero real-coefficient linear comparison hyperplane.
For \(q^2=s^2\), the one-active factor must be isolated at the
small-control branch point from the passive internal roots at
\(is\), as in the internal exchange in that same proof.
These tests concern the complex tangent family and require
the explicit avoidance of competing collisions and poles.

Use \eqref{eq:so4n-internal-schur-corrected} for the internal
root splitting. For \(s>0\) and sufficiently large real
\(\lvert a_j\rvert\), its coefficient of the control square
is positive: the leading numerator has the factors
\(t(t-2)\) and \(3t^2-8t+8\), and the two leading denominator
factors are \(t^2\) and \((3t-4)^2\).
This gives the independently variable \(\delta_j\) and the
positive weights \(a_j^2\) of
Lemma~\ref{lem:so4n-internal-monodromy}.
The adjacent exchanges require the local branch and
complement-separation argument of that lemma as well as the
real interlacing chamber. On the collective zero divisor the
first bracket of \eqref{eq:r14-sign-flip} has transverse
derivative \(2t\) in \(nq^2\) at zero control.
The remaining factors and the complementary characteristic
factor must be units there. This is the single-pair sign
test, with the geodesic zero retained separately.

\paragraph{A two-active cross collision at fixed negative \(t\).}
Fix \(n\ge3\) and \(t<0\).
Use the upper cross branch of blocks \(1,2\) with
\[
 h=s+(t-1)(\rho_1+\rho_2),\qquad \lambda=ih,\qquad
 D=\sum_{j=1}^n\rho_j^2-nh^2,\qquad \rho_j^2=s^2+a_j^2.
\]
Turn on the two horizontal controls with common scale
\(\varepsilon\) and coefficients \(1,1\).
On \(D=0\) select the collective eigenvalue \(\lambda_q=ih\)
from \eqref{eq:so4n-collective-corrected}.
The matrix of the quadratic form \(D\) in
\((s,\rho_1,\ldots,\rho_n)\) is
\(\operatorname{diag}(0,I_n)-nvv^T\), with
\(v=(1,t-1,t-1,0,\ldots,0)^T\).
Its determinant is \(-n\) by taking the Schur complement
of its first entry, so the quadric is smooth off its vertex
and irreducible.

At \(s=0\) take \(a_1=\rho_1=1,\ a_2=\rho_2=2\)
and take all passive radii positive with
\(\sum_{j\ge3}\rho_j^2=9n(t-1)^2-5\).
This is a point of \(D=0\), since \(h=3(t-1)\).
All amplitudes can be chosen positive there.
In particular a passive amplitude is available for \(n=3\).
The amplitude cover is locally unramified at this point, and
\(\partial D/\partial \rho_3=2\rho_3\ne0\), so \(D\) is a
local transverse coordinate.

To evaluate the coupled rest, use the two-step source
\(L(ih-C_H)^{-1}L\) from the cross observation calculation
of Section~\ref{sec:so4n}. Only the two active horizontal
blocks enter this expression on the chosen lines.
At the displayed point the four differences \(h^2-g^2\)
for their \(A_1,B_1,A_2,B_2\) values are respectively
\[
 \frac{(5t-6)(7t-6)}4,\quad \frac{(3t-2)(9t-10)}4,\quad
 (2t-3)(4t-3),\quad 6t-7 .
\]
They are all nonzero for \(t<0\). The chosen upper
cross line is simple within the upper block, where
the boundary values at \(s=0\) are \((t-1)\) times
\(\pm3,\pm1\). The collective line is simple in its own
block since \(h\ne0\) and \(h^2\ne s^2\).
Write \(P_h,P_q\) for their rank-one projectors taken in the
respective boundary blocks. With \(C_H\) restricted to the two
active blocks in the two-step operator \(T_h=L(ih-C_H)^{-1}L\),
the paired coupling is
\[
 \mathcal B=\operatorname{tr}(P_h T_h P_q T_h P_h).
\]
This expression is regular at the displayed point. Its domain
requires simplicity within the two boundary blocks and the
active horizontal inverses.

In the complete fourth coefficient only the middle,
collective resolvent can have a pole in \(D\).
The outer horizontal resolvents and the normalization
subtraction have no such pole. Thus its residue on \(D=0\)
is the product \(\mathcal B\) of the two normalized
second-order effective couplings, times \(2nih\). Indeed
\[
 (ih-\lambda_q)^{-1}
   =n(ih+\lambda_q)/D
\]
near the chosen collective sheet. The upper-branch limit
in \eqref{eq:so4n-cross-residue-revised} is applicable to
this restricted two-step expression. Substituting
\((a,b)=(1,2)\) with unit coefficients of the two controls
makes the two displayed denominator forms \(2-3t\) and \(2\).
It gives on the chosen divisor
\[
 \left.\operatorname{Res}_{D=0}\lambda_4\right|_{s=0}
   =-\frac{27i\,t^2(t-2)^2(t-1)}{512(2-3t)^2},
 \qquad
 \left.\mathcal B\right|_{s=0}
   =-\frac{9t^2(t-2)^2}{1024n(2-3t)^2}\ne0 .
\]
This evaluation uses the regular boundary-block expression
for the paired coupling at \(s=0\).

It remains to choose the actual collision point.
Let \(g\) run through the horizontal and cross boundary
representatives other than the selected cross representative.
Each of \(h\), \(s\), \(h\pm s\), and \(h\pm g\) is a nonzero
linear form. For a different cross representative this follows by
comparing the coefficient of \(s\) and the two signed radial
coefficients, and for a horizontal representative by comparing
the coefficient of \(s\). The irreducible quadric \(D=0\)
is contained in none of these hyperplanes.
Hence their complement is dense on the quadric, including
in a neighborhood of the above point on the unramified
amplitude sheet. In that neighborhood \(\mathcal B\) remains
nonzero after shrinking. Choose a point there with all the
listed forms nonzero. At \(\lambda=ih\), division of the full
boundary characteristic polynomial by \((\lambda-ih)^2\)
then gives the complementary value
\[
 (ih)(2ih)^2(s^2-h^2)^{n-1}\prod_g(g^2-h^2)\ne0 .
\]
In particular the repeated passive internal labels are included
in the complementary determinant. This establishes a separated
semisimple two-root cluster, with transverse boundary difference
and nonzero paired second-order coupling, on the same local
divisor at \(s\ne0\). The second case of
Lemma~\ref{lem:r14-isolated-collision} applies to this local
cross exchange.

\paragraph{Attachment to the common regular base point.}
Use the signed-radius and amplitude torus with coordinates
\((s,r_1,\ldots,r_n)\in(\mathbb C^\times)^{n+1}\) and
\[
 \rho_j=(r_j+s^2/r_j)/2,\qquad a_j=(r_j-s^2/r_j)/2 .
\]
This parameterizes the amplitude equations and maps to
the actual tangent chart with coordinates \((s,a,c)\),
where \(c\) denotes the horizontal controls.
On the boundary \(c=0\), delete \(a_j\rho_j=0\),
\(\sum_j a_j^2=0\), and coincidences and zeros among the
ordinary squared labels, including \(q^2\), and \(s^2\).
Here the internal labels are kept as one group at \(s^2\).
The remaining torus open is path connected. The exclusions
are proper algebraic subsets and their complement is a
nonempty complex Zariski open of a smooth irreducible torus.
Ordinary pair labels are given on this open by their
squared boundary values, so the label \(q\) requires no
choice of square root.

For the full transport use the pair polynomial with roots
\(-\lambda^2\) after removing the single geodesic factor from
\(\det(\lambda I-C)\). Its discriminant times its constant term
defines the full bad locus for this calculation. This function
is not identically zero. To see this, take the ordinary-separated
real reference chamber used for
\eqref{eq:so4n-internal-schur-corrected}, with \(s>0\) and large
generic amplitudes. At fixed \(t<0\) the coefficient of each
control square in \(\delta_j\) is positive there. Nonzero
controls with strictly ordered distinct \(\delta_j\) give simple
internal roots by the weighted interlacing in the proof of
Lemma~\ref{lem:so4n-internal-monodromy}. Sufficiently small
common control scale gives simple full transport at these data.
Use a point in this chamber, at a sufficiently small scale,
as the common regular base point. The same internal
monodromy construction applies in this chamber: the
independently variable \(\delta_j\) and the positive weights
\(a_j^2\) give the adjacent exchanges by the triple-collision
quadratic in that proof. At fixed \(t<0\) the horizontal
boundary labels are separated and nonzero at the chosen
generic amplitudes, so the internal exchanges at small scale
fix the ordinary pairs and realize \(S_{n-1}\) in the pair
projection at this base point.

Choose the point on the cross collision divisor generically
inside the nonzero-coupling open of the preceding calculation.
We may avoid coincidences among the other ordinary boundary
pairs as well: their squared coincidences and zeros, and their
coincidences with the internal value, are unions of proper
linear comparisons of the affine representatives. None of
these hyperplanes contains the irreducible collision quadric.
At the chosen collision, the joint \(q\)--cross cluster,
the ordinary spectators, the geodesic root and the internal
group thus admit separate spectral neighborhoods. In a local
transverse disc choose an off-divisor collar point. For
sufficiently small active control, \(q\) and the selected cross
pair at this collar are in their respective individual
boundary neighborhoods. The local exchange loop based at the
collar stays in the joint spectral neighborhood, including
on its path from the collar to a meridian of a simple local
branch point. Its two target roots are distinct along the
loop. The two-active family may still have repeated internal
roots along this loop.

Connect the boundary projection of the common base point to
the collar by a compact path in the ordinary-separated torus
open. The minimum gap between the distinct squared boundary
groups along the path is positive. Take a thin neighborhood
of the path and sufficiently small controls throughout it.
Riesz separation then persists, with one labeled group for
each ordinary pair and the entire internal group kept apart
from them. At the collar the connecting tube overlaps the
individual target neighborhoods from the local construction.
The active scales can be made arbitrarily small. For
finitely many collar paths a common scale at the base point
may be chosen smaller than all the corresponding bounds.

Choose a regular point in the overlap at the collar and use
it as the endpoint of the connector and the base point of the
local loop. The connector and the local loop can be taken in
the full regular locus. More explicitly, subdivide a compact
connector or loop into coordinate balls within its spectral
neighborhoods, choose regular junctions in adjacent overlaps,
and join successive junctions in each ball off the full bad
locus. The complement of a proper complex analytic set in a
coordinate ball is path connected and dense. For the path
assertion one may join two points in the complex line through
them and detour around its discrete intersections with the
set. For the local loop take the balls inside the open where
the two target roots are distinct and the other spectral
groups remain separated. Short collar connectors allow the
initial base point to move to the chosen regular collar
point. The replacements are homotopic there to the original
arcs relative to the adjusted endpoints, since the balls
are contractible in this open. Thus the local target
transposition survives the perturbation that splits the
remaining clusters and avoids the full discriminant.

Transport the resulting loop back along the connector to the
common base point. The connector identifies the two target
pairs by their boundary labels, and each ordinary spectator
is fixed by the local loop. The conjugated loop therefore
acts on pairs as the named \(q\)--cross transposition times a
permutation of internal pairs. Compose with the inverse of
that internal permutation from the \(S_{n-1}\) subgroup at the
same base point. This gives the claimed transposition in the
pair projection of the actual tangent family.

\paragraph{The replacement edge at \(t=-2\).}
Set \(s=24,\ a_1=45,\ a_2=10,\ a_j=7\) for \(j\ge3\).
Then \(\rho_1=51,\ \rho_2=26,\ \rho_j=25\) for \(j\ge3\).
Take \(c_1=c_2=\varepsilon\) and the other controls zero.
In the real ambient model restricted to the first two Takagi blocks
use indices \(0,\ldots,8\), with \(8\) the final defining coordinate,
and write \(F_{ab}=E_{ab}-E_{ba}\).
The first four and next four coordinates form the real and imaginary
parts of the complex defining coordinates, with the factor
\(1/\sqrt2\) of Section~\ref{sec:so4n}.
In particular the horizontal variation is \(x_1=F_{08}+F_{28}\),
with unit \(Q\)-length in each of these two coordinate directions.
In these coordinates put
\[
\begin{aligned}
 J&=\sum_{r=0}^{3}F_{r+4,r},\\
 V&=sJ+\sum_{p=0,2}a_{p/2+1}(F_{p,p+1}-F_{p+4,p+5}),\\
 \Xi&=\sum_{p=0,2}\bigl[-a_{p/2+1}(F_{p,p+1}+F_{p+4,p+5})
                 -sF_{p+4,p}+sF_{p+5,p+1}\bigr].
\end{aligned}
\]
Here and below only the supported entries of \(V,\Xi\) are displayed.
The horizontal basis \(H\) is \(F_{r8}\) in the order \(r=0,1,4,5\).
The cross basis \(K\) takes the following two vectors for each
lexicographic pair \(i\in\{0,1\}\), \(j\in\{2,3\}\), in the indicated order:
\[
 F_{ij}-F_{i+4,j+4},\qquad F_{i,j+4}-F_{j,i+4}.
\]
The Gram matrices are \(G_H=I_4\) and \(G_K=2tI_8=-4I_8\).
At \(\varepsilon=0\), the connection formula of
Section~\ref{sec:so4n} gives the two boundary operators and the
first cross-to-horizontal variation by
\[
 C_{0,H}=2[V,\,\cdot\,]+3[\Xi,\,\cdot\,],\qquad
 C_{0,K}=\pi_K\bigl([V,\,\cdot\,]/2+3[\Xi,\,\cdot\,]\bigr),
 \qquad M=-\pi_H[x_1,\,\cdot\,]|_K .
\]
To evaluate a projected coordinate on a basis vector \(Y\) use
\(\operatorname{tr}(Y^T U)/\operatorname{tr}(Y^T Y)\).
No central \(J\)-projection enters the cross block. The passive
coordinates do not alter these brackets, by their disjoint support.

The rows of \(M\) select coordinates \(0,4,1,5\) of \(K\), respectively.
In the indicated bases, direct substitution gives
\[
\begin{gathered}
 h=(-17i/8,-15/8,1,0)^T,\qquad
 k=(i/3,1/3,5/3,-5i/3,-1/5,i/5,i,1)^T,\\
 C_{0,H}h=51i h,\qquad C_{0,K}k=-51i k .
\end{gathered}
\]
Each line is simple in its respective boundary block. Using the
same-eigenvalue basis \((\bar h,k)\) at \(-51i\) and the bilinear
duals from the opposite eigenvalue, the forward numerator is
\(b=h^TG_HMk=17/12\). The other numerator is
\(-\bar b=-17/12\), since \(C_1^TG=-GC_1\) and the matrices of
the real ambient model are real. Thus the product of the two
projected first-order entries is
\[
 \frac{-b\bar b}{(h^TG_H\bar h)(k^TG_K\bar k)}
   =\frac{-(17/12)^2}{(289/32)(-7072/225)}
   =\frac{25}{3536}.
\]
Conjugation here selects the opposite spectral lines in the real
ambient model. Every metric pairing in the formula uses the
bilinear form with the displayed Gram matrices.

The squared boundary spectrum shows that precisely \(A_1\) and
\(K_{12}^{-+}\) meet at squared frequency \(2601\). Indeed, the
signed cross values for the active pair, for the first or second
active index with a passive index, and for two passive indices are
respectively
\[
\begin{gathered}
 (255,99,-51,-207),\quad(252,102,-54,-204),\\
 (177,27,21,-129),\quad(174,24,24,-126).
\end{gathered}
\]
The horizontal signed values are \(-51,-26,-25,-255,-130,-125\),
the internal value is \(24\), and \(q^2=625+2027/n<2601\).
Together with simplicity within the two boundary blocks this
gives a separated semisimple two-root cluster at either sign.
Holding the amplitudes fixed and varying \(s\), the difference of
the two signed boundary values is
\(D=s-2\rho_1+3\rho_2\), with \(\partial_sD=625/221\) at the
displayed point. The first-order diagonal entries in this cluster
are zero because \(C_1\) exchanges horizontal and vertical
directions. Its leading discriminant in \(D,\varepsilon\) is
therefore \(-D^2+4(25/3536)\varepsilon^2\), with two simple
branches at small nonzero \(\varepsilon\).

The \(B_1\)--cross collision at squared frequency \(255^2\)
lies on the same divisor \(D=0\), since the signed difference
\(s+3(\rho_1+\rho_2)-5\rho_1\) is also \(D\).
On this divisor set \(s=2\rho_1-3\rho_2\).
Every cross value has \(\rho_1\)-coefficient \(2\) or \(2\pm3\);
thus none is identically \(\pm\rho_j\) for \(j>1\).
The sole cross value identically equal to \(\pm\rho_1\) is
\(K_{12}^{-+}=-\rho_1\).
The other comparisons involving \(A_j\) for \(j>1\) are proper
linear or quadratic conditions on the divisor.
One can therefore vary the passive parameters on the divisor
and separate the other \(A\) labels while retaining the
nonzero two-line coupling. This gives the \(A_1\)--cross
exchange in its cluster, allowing a simultaneous permutation
on the remaining non-\(A\) labels.

\paragraph{The horizontal and internal collective exchanges.}
At \(t=-2\) the \(q\)--\(B_j\) divisor is
\(\sum_{k\ne j}\rho_k^2+(1-25n)\rho_j^2=0\).
On this divisor \eqref{eq:r14-cB} gives
\(c_B=-27000i\rho_j^5a_j^2/n\).
For any fixed \(t<0\), \(t\ne-2\), the \(q\)--\(A_j\)
divisor is \(\sum_{k\ne j}\rho_k^2+(1-nt^2/4)\rho_j^2=0\).
The coefficient \eqref{eq:r14-cA} there is
\[
 \frac{i\rho_j^5s^2 t^2(t-2)^3(t-1)(t+2)^2}{128n}\ne0
\]
on the open set with \(s\rho_j\ne0\).
For the \(q\)--\(B_j\) divisor in this second branch take
\(c=(3t-4)/2\) in the horizontal equation of the preceding
paragraph; \eqref{eq:r14-cB} is nonzero for generic amplitudes.

For each such horizontal divisor, choose a smooth point
with nonzero amplitudes, passive aggregate, center and
radii. Ordinary coincidence exclusions are products of
nonzero real linear forms: on a horizontal divisor a
second collective collision is equivalent to \(h^2=h'^2\).
The horizontal quadric is irreducible except when \(n=3\)
and \(nc^2=1\). For negative \(t\) this is only
\(t=-2/\sqrt3\) and \(h=h_A\); neither component
\(\rho_k\pm i\rho_\ell=0\) is contained in a nonzero
real-linear comparison hyperplane. The nonzero center and
amplitudes can be achieved by varying \(s\), and a passive
amplitude varies \(q^2-h^2\) transversally.
At the resulting collision the full complementary
determinant is a unit. In the invariant one-active block
divide the coefficient \(c_A\) or \(c_B\) by the nonzero
complementary factor to obtain the nonzero quadratic
control coefficient of the monic two-root factor.
Horizontal parity gives evenness in this control.
Lemma~\ref{lem:r14-isolated-collision} gives the simple
branch points. The full control direction can be chosen
near the one-active direction so that this coefficient
remains nonzero and the internal Schur roots are simple.
Indeed the Schur control coefficients are generically
nonzero there, since the amplitudes and \(s\) vary and
the denominators and numerators are not forced to vanish
on the horizontal divisor. For complex weights \(a_k^2\),
fix distinct \(\delta_1,\ldots,\delta_{n-1}\) in the
secular numerator of Lemma~\ref{lem:so4n-internal-monodromy}.
It is \(F_0+(\theta-\delta_n)G_0\), with
\(F_0=a_n^2\prod_{k<n}(\theta-\delta_k)\) and
\(G_0(\delta_k)=a_k^2\prod_{\ell<n,\,\ell\ne k}
(\delta_k-\delta_\ell)\ne0\).
Multiple roots require \(\delta_n\) to be a critical
value of \(\theta+F_0/G_0\). This function is nonconstant
since \(\sum_k a_k^2\ne0\), and has finitely many
critical values. Thus simplicity is a nonempty open
condition on the control direction and can be imposed
together with the nonzero branch coefficient.
The ordinary groups and the internal group are separated
at the boundary.
The resulting local exchanges attach to \(q,B_j\), or
\(q,A_j\) in the second branch, by the same ordinary
collars and thin control tubes.

For the internal edge use \(q^2=s^2\), an irreducible
quadric of rank \(n+1\). In the one-active block
\eqref{eq:r14-cI} is nonzero for a generic \(s,a,z\ne0\)
on this quadric. At \(t=-2\) it is \(-9is^3a^4/n\).
With \(x=i(q-s)\) and active control \(\varepsilon\), the
two simple discriminant points have
\(x/\varepsilon\to\xi_\pm\ne0\) by
Lemma~\ref{lem:r14-isolated-collision}. The corresponding
cluster has center \(is+x/2+O(\varepsilon^2)\), whereas
the other one-active internal roots stay exactly at \(is\).
At fixed small active control the cluster therefore
has its own separated neighborhood at either branch
point. Starting at an ordinary collar, the two-root
factor contains the \(q\) line and one internal line;
the remaining internal lines can be tracked as a separate
group along the local exchange. Apply the small path
perturbation from the preceding attachment argument in
the full parameter space. Any permutation of the remaining
internal pairs can be cancelled by the internal
\(S_{n-1}\) at the common base point. This yields an
edge \(q\)--\(I_*\) for some internal label \(I_*\).
For \(n=3\) the residual internal group has one label.
The construction keeps the calculation in the analytic
two-root factor at \(q=s\), where the full boundary
projection using \(a^Ta\) is singular.

\paragraph{The cross labels and the pair graphs.}
The cross-divisor calculation applies also at \(t=-2\):
its active horizontal denominators and its displayed
paired coupling are nonzero there. To select any signed
cross label on blocks \(j,k\), write it as
\(s+(1-t)(\alpha\rho_j+\beta\rho_k)\).
Over the control-free witness with positive amplitudes
\(1,2\) and \(s=0\), take the signed-radius sheet with
\(\rho_j=-\alpha\) and \(\rho_k=-2\beta\).
The chosen cross value then tends to \(3(t-1)\) and
the same upper-block residue evaluates it.
The passive squared aggregate is unchanged.
Move to \(s\ne0\) on that local sheet of the collision
quadric and attach its ordinary collar along the
signed-radius torus to the common base point.
The labels on that torus are the displayed functions,
so this gives the specified \(q\)--cross edge for
each signed label, with purely internal permutations
cancelled as above.

For \(t\ne-2\), the \(q\)--\(A_j\), \(q\)--\(B_j\)
and all \(q\)--cross edges, one edge \(q\)--\(I_*\),
and the consecutive internal exchanges form a
connected graph of pair transpositions on all \(N\)
labels. Thus the pair projection is \(S_N\).
At \(t=-2\) the \(q\)--\(B_j\), \(q\)--cross and
\(q\)--\(I_*\) edges and the internal exchanges fix
every \(A\) label and form a connected graph on
the other \(N-n\) labels. They give the full permutation
group on those labels. The based \(A_j\)--cross
loop above exchanges \(A_j\) with its selected cross
label and may permute the remaining non-\(A\) labels.
This latter permutation is in the group just constructed
and fixes the two exchanged labels, so it can be
cancelled in the pair projection. Each \(A_j\) then
joins the connected graph, giving \(S_N\) also at
\(t=-2\).
The collar construction places these finitely many
edges at one ordinary regular base point in each
fixed-parameter branch.

\paragraph{The isolated collective sign change.}
At fixed \(t<0\) choose \(s=1\) on the control-free boundary and
take small generic nonzero radii on \(\sum_j\rho_j^2=0\).
The rank-\(n\) quadric is irreducible and is contained in
none of the ordinary affine zero or collision hyperplanes.
Thus the ordinary noncollective pairs are distinct,
nonzero and separated from \(\pm i\).
The internal cluster remains at \(\pm i\).
By \eqref{eq:so4n-collective-corrected} the control-free
characteristic polynomial has the form
\(\lambda^3 U(\lambda^2)\), with \(U(0)\ne0\).
The geodesic root persists because \(C_XX=0\).
The odd full characteristic polynomial is
\(\lambda F(\lambda^2)\), so the simple near-zero root
\(f\) of \(F\) is holomorphic and at zero controls equals
\(-q^2\). Its derivative in a passive amplitude \(a_p\)
is \(-2a_p/n\ne0\). This gives a transverse divisor
\(f=0\) for small full controls, with the geodesic root
already factored out.

The remaining internal pairs must be split on the actual
divisor. For fixed \(t<0,\ t\ne-2\), the coefficients of
the control squares in \eqref{eq:so4n-internal-schur-corrected}
tend, as the radii tend to zero with \(s=1\), to
\(t(t-2)(8t-20)/64\ne0\).
At \(t=-2\) the coefficient is
\(9s/(50a_j^2+48s^2)\), tending to \(-9/2\) at this boundary.
The one-active formula \eqref{eq:r14-sign-flip} has the separate
slice \(q^2=c_1^2/(4n)\) at \(t=-2\).
The full divisor in either case is given locally by \(f=0\).

Choose control directions with distinct real effective diagonal
values \(\delta_j\). The compression weights
\(a_j^2/\sum_k a_k^2\) are close to \(1/n\).
The equal-weight secular polynomial has simple roots by
interlacing, so the actual effective roots are simple for
sufficiently small radii. Scale all the chosen controls by
\(\varepsilon\) and solve \(f=0\) for the passive amplitude
while keeping \(s\) fixed. The internal cluster remains separated
from the zero cluster, and after subtracting its boundary
value and dividing by \(\varepsilon^2\), the restricted internal
matrix tends to the Schur matrix at the chosen boundary point.
Consequently the complementary squared roots are all simple
and nonzero at nearby points on \(f=0\) with small nonzero controls.

In a transverse disc at such a point the other squared roots
and their square roots are holomorphic and nonvanishing.
The circle in the coordinate \(f\) exchanges exactly
\(\pm\sqrt f\). The geodesic zero root stays fixed.
The ordinary torus collar at \(q^2\ne0\) identifies this
pair with the boundary \(q\) label, since \(f=-q^2\) at zero
controls. The same small-control tubes as above attach the
meridian to the common regular base point without changing
the identified pair. This realizes the pure \(q\)-flip in
both fixed-parameter branches.
Conjugating it by lifts of the respective pair projections
\(S_N\) yields each single-pair flip and hence the full
sign subgroup \((\mathbb Z/2)^N\).

If
\(\sum_jm_j\omega_j=0\) held as a relation in the common splitting
field, an individual sign flip of \(\omega_k\) and subtraction would
give \(2m_k\omega_k=0\); hence all \(m_k=0\).  This excludes just
the finitely many required zero and pairwise-sign collisions among
\[
 \mathcal F=\{2\omega_j:1\leq j\leq N\}
 \cup\{\omega_j+\omega_k,\omega_j-\omega_k:j<k\},
 \qquad |\mathcal F|=N+2\binom N2=N^2.
\]
The assertion is about algebraic functions and a nonempty regular
open, not rational independence of their values at every real point.

\paragraph{Full curvature blocks and the stationary factor.}
Let \(P_\gamma\) be the algebraic Riesz projector onto the
\(i\gamma\) eigenline of the \emph{full} transport \(C_X\) on its
simple-spectrum splitting cover.  The actual two seed types are
\[
 P_qR_XP_{-q}\ne0,
 \qquad P_qR_XP_B\ne0,
\]
where \(B\) is a horizontal \(B\)-line belonging to a different
transport pair.  For both parameter branches, take one active block
and at least two passive amplitudes, write
\(A=\sum_{p\text{ passive}}a_p^2=z^2\) and
\(B_4=\sum_{p\text{ passive}}a_p^4\), and use the passive aggregate
\(Q_*\) of Section~\ref{sec:so4n}.  The complete compressed Nomizu
identity \eqref{eq:so4n-moment-identity}, interpreted bilinearly at
\(t<0\), is
\[
 R_W(A,B_4)=R_W^{\mathrm{one}}(A)
     +4(B_4/A-A)E_{Q_*},\qquad g_t(Q_*,Q_*)=2t.
\]
The compressed transport and metric are independent of \(B_4\).
For eigenvectors \(r,v\) with coordinates fixed in the aggregate
basis, the full curvature pairing thus has slope
\[
 \frac{\partial}{\partial B_4}g_t(r,R_Xv)
       =\frac{8t}{A}r_{Q_*}v_{Q_*}.
\]
There is no conjugation on the first factor.  The collective line has
\((v_q)_{Q_*}=nz\lambda_q/T\ne0\), where
\(T=a^2+z^2\), \(\lambda_q^2=-q^2\).  At first order in the active
control \(\varepsilon b\), the horizontal \(B\) line has
\[
 (v_B)_{Q_*}=\varepsilon\kappa_B+O(\varepsilon^2),
 \qquad
 \kappa_B=
 \frac{-3ibaz\rho^2(3t-4)(t-2)}
 {16d_B(nd_B+T)},
 \qquad d_B=s^2-\left(\frac{3t-4}{2}\rho\right)^2.
\]
For every fixed \(t<0\) these rational observations and the slope
are generically nonzero.  At \(t=-2\), in particular,
\(\kappa_B=-15ibaz\rho^2/[2d_B(nd_B+T)]\); this uses \(B\),
not the \(A\)-observation that vanishes there.  Varying two passive
squares with fixed sum varies \(B_4\); therefore the two displayed
full-tangent projector blocks are nonidentically zero.  The
complex-bilinear pairing identifies the opposite eigenline with the
dual of the selected line, so the compression is a test of the full
block, not a claim that curvature preserves the compressed space.

The signed action is transitive on ordered opposite-line pairs and
on ordered pairs from different transport pairs.  Continuing the
two nonzero algebraic blocks consequently gives nonidentity of
every needed block.  In a common finite splitting field take one
nonzero entry of each block, multiply the finitely many entries,
and take its nonzero field norm to the base.  Removing its zeros,
poles, and the discriminant gives a single nonempty base open with
all these blocks nonzero on every lift.  The real dual slice
\(c_j=ib_j\) is Zariski dense in the complex slice, so this open
contains positive-dual real tangents.  Skew-Takagi reduction by
\(U(2n)\), which normalizes \(SU(2n)\), and the residual
\(SU(2)\) block actions make its isotropy saturation dense in the
full dual tangent.  The \(U(2n)\) enlargement matters: \(SU(2n)\)
alone need not remove the Pfaffian phase.

Write \(D_X=\operatorname{ad}(C_X)\) on the fixed adapted space
\(\mathcal W=\operatorname{Sym}(\mathfrak m^\vee)\).  This space does
not vary with \(X\).  Its zero-frequency curvature projection is
nonzero generically.  Indeed, for \(t=-2\) the direct Nomizu trace
at \(J\) gives
\[
 \operatorname{tr}R_J=4n^2-2n+nt^2\big|_{t=-2}
       =2n(2n+1)=2N\ne0.
\]
For fixed \(t<0\), \(t\ne-2\), the two curvature blocks imply that
the positive dual is nonflat; connected homogeneous Riemannian
Ricci-flatness would imply flatness.  Hence in this branch too
\(\operatorname{Ric}^\vee\not\equiv0\).  For either branch,
\[
 \operatorname{tr}(\Pi_0R_X)
   =\operatorname{tr}R_X=\operatorname{Ric}^\vee(X,X),
\]
because every nonzero eigenspace of the commutator is traceless.
The nonzero Ricci quadratic and the nonstationary exclusions meet
on the same irreducible dual real slice.  Thus one stationary
\emph{cyclic line} and all \(N^2\) nonstationary packets coexist
generically; the ambient zero eigenspace may have larger dimension.

\paragraph{Upper bound, sharpness, and polynomial scope.}
For any nonzero dual tangent \(X\), the moving positive space
\(E_X=X^\perp\) has dimension \(2N\).  Both \(C_X\) and \(R_X\)
preserve it, and \(R_XX=C_XX=0\).  Consequently the Jacobi--Krylov
sequence is contained in \(\operatorname{Sym}(E_X)\), although the
fixed adapted space above remains \(\mathcal W\).  The skew-adjoint
\(C_X|_{E_X}\) has at most \(N\) rotation blocks, allowing zero
and repeated frequencies.  Its symmetric commutator has at most
\(N+2\binom N2=N^2\) distinct positive frequencies; each
curvature-supported frequency contributes two real cyclic
dimensions and zero contributes at most one.  This proves for
\emph{every} dual \(X\)
\[
 \dim\operatorname{span}\{R_X,D_XR_X,D_X^2R_X,\ldots\}
 \leq 1+2N^2.
\]
At \(X=0\) the left side is zero.  On the common regular real
open constructed above, all \(N^2\) classes are distinct modulo
sign and curvature-supported, and the stationary projection is
nonzero.  The packet-support principle
(Lemma~\ref{lem:packet}) therefore gives equality there and the
ordinary cyclic polynomial
\[
 m_X(\lambda)=\lambda\prod_{\mu\in\mathcal F}
                   (\lambda^2+\mu(X)^2),
 \qquad \deg m_X=1+2N^2.
\]
The geodetic \(X\)-line adds no single-frequency curvature factors;
such factors can occur on the full ambient
\(\operatorname{Sym}(\mathfrak m^\vee)\) but do not enter this cyclic
relation.

Finally, the dual geodesic-orbit property and the Riemannian
\(C_0\) theorem cited in Section~\ref{sec:condition-ii} give the
unique monic intrinsic generator with homogeneous polynomial tangent
coefficients.  The fixed adapted space, the dense isotropy
saturation, and the curvature-factor descent
(Corollary~\ref{cor:curv-factor-descent}) identify its restriction
on the common regular open with the displayed product.  This is
an equality of \emph{polynomials}, obtained from the generic
cyclic identity and intrinsic descent, rather than from equality of
degrees alone.  The intrinsic Jacobi-jet identity holds for all
dual tangents by polynomiality.  At a discriminant point only
\(m_X\mid P_{\min,X}\) is asserted; in particular
\(m_0=1\) while \(P_{\min,0}=\lambda^{1+2N^2}\).

\section{Exact rank-two certificate for the dual of row \texorpdfstring{\((1.2)\)}{(1.2)}}
\label{app:cii-rank-two}

We use \(t=-u\) for the metric ratio and \(\sigma\) for the
central tangent coordinate. This certificate proves the degree
in Corollary~\ref{cor:condition-ii-row12-n2}.
It uses the \(21\)-dimensional tangent representation of
\(SO(9)/SU(4)\) and the scale of Section~\ref{sec:so4n}.

\paragraph{Exact model.}
Use real ambient skew coordinates numbered \(0,\ldots,8\) and
write \(F_{ij}=E_{ij}-E_{ji}\).
Order the tangent basis with \(J=\sum_{i=0}^3 F_{4+i,i}\) first,
then, for each lexicographic pair \(0\le i<j<4\), the two vectors
\[
 F_{ij}-F_{4+i,4+j},\qquad F_{i,4+j}-F_{j,4+i},
\]
then the eight \(F_{k8}\) in increasing \(k\).
The basis is orthogonal for \(Q=-\tfrac12\operatorname{tr}\)
on products. Its Gram matrix for \(g_t\) is
\(G=\operatorname{diag}(4t,2tI_{12},I_8)\).
Write \(P\) for the \(Q\)-orthogonal projection to its span,
so the coordinate on a basis element \(Y\) is
\(\operatorname{tr}(Y^TU)/\operatorname{tr}(Y^TY)\).

For \(p=0,2\) put \(r=p+1\) and \(a=a_{p/2+1}\).
The tangent and isotropy correction are
\[
\begin{aligned}
 X&=\sigma J+\sum_{p=0,2}a(F_{p,r}-F_{4+p,4+r})
                  +c_1F_{08}+c_2F_{28},\\
 Z&=(1-t)\sum_{p=0,2}
       [-a(F_{p,r}+F_{4+p,4+r})-\sigma F_{4+p,p}+\sigma F_{4+r,r}].
\end{aligned}
\]
The \(c_j\) are the orthonormal horizontal controls.
Let \(U_{\mathfrak v},U_{\mathfrak b}\) be the vertical and
horizontal parts of \(U\). The connection in this basis is
\[
 2\Lambda_U V=P[U,V]+(1-t)
       ([U_{\mathfrak v},V_{\mathfrak b}]
         +[V_{\mathfrak v},U_{\mathfrak b}]).
\]
Set \(C Y=\Lambda_XY+[Z,Y]\). For \(W=[Y,X]\) put
\(W_{\mathfrak m}=PW\) and \(W_{\mathfrak h}=W-PW\).
Generate the columns of the Jacobi matrix from
\[
 RY=\Lambda_Y\Lambda_XX-\Lambda_X\Lambda_YX
       -\Lambda_{W_{\mathfrak m}}X-[W_{\mathfrak h},X].
\]
In particular \(CX=RX=0\), \(C^TG=-GC\), and \(R^TG=GR\).

\paragraph{The regular negative parameters.}
Use \((c_1,c_2)=\varepsilon(1,2)\) on each of the paths
\[
 (\sigma,a_1,a_2)_{\!A}=(105,56,208),\qquad
 (\sigma,a_1,a_2)_{\!B}=(476,357,14157).
\]
Write \(C=C_0+\varepsilon C_1\) and
\(R=R_0+\varepsilon R_1+\varepsilon^2R_2\).
The following finite recurrence specifies the two
exclusion products directly from the model.

At \(t_0=11/10\), diagonalize \(-iC_0(t_0)\) over
\(\mathbb Q(i)\). Its \(21\) eigenvalues are distinct and real.
Order them increasingly and, for each eigenspace, use a
nullspace vector from reduced row echelon form with its single
free coordinate set to \(1\). The resulting column matrix \(W\)
is a boundary frame for every \(t\): calculate the eigenvalue
\(d_j\) from \((-iC_0w_j)_m/(w_j)_m\) using the first nonzero
coordinate of \(w_j\), and check \(-iC_0W=W\operatorname{diag}(d_j)\)
identically. Put \(L=-iW^{-1}C_1W\) and \(B_p=W^TGR_pW\).
All arithmetic below is in \(\mathbb Q(i)(t)\).

For the eigenline \(j\) initialize \(v_{j,0}=e_j\),
\(\ell_{j,0}=d_j\). For \(k=1,\ldots,4\) compute
\[
\begin{aligned}
 w&=Lv_{j,k-1}, &\ell_{j,k}&=w_j,\\
 b&=w-\sum_{r=1}^k\ell_{j,r}v_{j,k-r},&
 (v_{j,k})_j&=0,\qquad
 (v_{j,k})_i=\frac{b_i}{d_j-d_i}\quad(i\ne j).
\end{aligned}
\]
These are the normalized eigenvector equations, with \(b_j=0\).
Write \(\bar j\) for the boundary index with \(d_{\bar j}=-d_j\).
For all unordered pairs \(a\le b\) of nonzero indices except
the opposite pairs, retain the lexicographically first
representative under \((a,b)\mapsto
\operatorname{sort}(\bar a,\bar b)\).
There are \(100\) representatives.
For each such pair the complete bilinear curvature
series has coefficients
\[
 S_{ab,k}=\sum_{p=0}^{\min(2,k)}
           \sum_{r=0}^{k-p}v_{a,r}^TB_pv_{b,k-p-r}.
\]
Its frequency series is \(f_{ab}=\ell_a+\ell_b\);
square the series by convolution modulo \(\varepsilon^5\).

Form a collection of \(5360\) nonzero rational functions:
the \(210\) boundary gaps, the \(100\) constant terms
\(f_{ab}(0)\), the first nonzero \(S_{ab,k}\) for each pair,
and the first nonzero coefficient of each of the \(4950\)
differences of squared frequency series. For each function,
take its reduced numerator and denominator, make each monic,
and discard constants. These monic polynomials are rational,
and constant rescaling of any boundary eigenvector does not
change them. Factor the distinct polynomials over \(\mathbb Q\)
and multiply the distinct monic irreducible factors to obtain
the chart exclusion product \(E_A\) or \(E_B\).
The exact inventories are
\[
\begin{array}{c|r|r|r}
 &\text{distinct input polynomials}&\text{irreducible factors}
       &\text{product degree}\\\hline
 A&3549&1573&2352\\ B&3549&1580&2359
\end{array}
\]
In each chart the first nonzero curvature orders \(0,\ldots,4\)
have multiplicities \((6,32,36,16,10)\).
The comparison orders \(0,2,4\) have multiplicities
\((4931,16,3)\).
The monic greatest common divisor is \(\prod_{r\in S}(t-r)\), where
\[
 S=\{-2,0,2/3,4/5,22/25,1,8/7,52/45,6/5,4/3,3/2,2,28/5\}.
\]
The boundary traces are \(50(1369t^2+12854)\) and
\(10(20100125t^2+220874799)\), respectively.

At fixed \(t<0\), \(t\ne-2\), a chart with \(E(t)\ne0\)
has simple boundary eigenvalues and a nondegenerate metric.
The normalized jets specialize along analytic eigenlines
because the boundary gaps are units. For all sufficiently
small nonzero real \(\varepsilon\), the complete leading
curvature pairings survive and the \(100\) squared
frequencies are nonzero and pairwise distinct.
Bilinear skewness makes \(v_a^T G R v_b\) detect a component
at commutator eigenvalue \(-i(\ell_a+\ell_b)\).
The ambient matrices are real for real \(t,\varepsilon\).
Simplicity and the imaginary boundary spectrum of $C_0$ (equivalently, the real spectrum of $-iC_0$) identify
the conjugate line with the opposite line, providing the
other sign. The geodesic line is the simple zero line of \(C\).
The trace, nonzero near the boundary, detects the stationary
commutator component. A cyclic Vandermonde matrix on these
\(201\) active eigenvalues gives dimension \(201\).

\paragraph{The common negative residual \(t=-2\).}
Use the same full model at
\((\sigma,a_1,a_2,c_1,c_2)=(3,19,53,2,5)\).
The \(441\times201\) matrix \(K\) has column \(j\) equal to
the row-major entries of \(U_j\), where \(U_0=R\) and
\(U_{j+1}=CU_j-U_jC\).
Reduce the model modulo each prime in the table.
To specify the ordered row set, maintain the row labels
\(0,\ldots,440\) under forward elimination of \(K\).
In column \(j\) swap row \(j\) with the indicated nonzero
pivot row at or below it, then eliminate below it without
normalizing the pivot. The first \(201\) final row labels,
in that order, select the minor in the original matrix.
Its determinant is the product of the pivots, since
elimination in the final selected row order uses no swaps.
\[
\begin{array}{r|c|r}
 p&\text{pivot choice}&\det\bmod p\\\hline
 65537&\text{first}&51083\\
 1000033&\text{first}&650392\\
 65521&\text{last}&54262
\end{array}
\]
The ambient projection and connection use only powers of
\(2\) as denominators in these coordinates. All three primes
are odd and the metric is nondegenerate at \(t=-2\) modulo
each of them. A nonzero residue therefore certifies a
nonzero rational \(201\)-minor.

\paragraph{Intrinsic conclusion.}
For positive compact ratio, the commutator on the
\(20\)-dimensional \(X^\perp\) allows at most \(100\)
nonzero frequency pairs and one stationary cyclic dimension.
The resulting vanishing of all \(202\)-minors continues to
nonzero negative ratio after clearing metric denominators.
Theorem~\ref{thm:condition-ii-transfer} carries both lower
bounds to the positive dual by Zariski density of the dual
real form, with the same scale and geodesic time.
The upper bound and the intrinsic cyclic-degree
identification give degree \(201\) at every \(u>0\).

\section{The negative-parameter parity step for row \texorpdfstring{\((1.1)\)}{(1.1)}}

\begin{lemma}[Negative-parameter rank step]\label{lem:cii-parity-step}
Fix \(s<0\) and \(n\ge4\), and put \(r_k=\lfloor k^2/4\rfloor\).
In the compact algebraic normal form of row \((1.1)\), suppose
a Jacobi--Krylov minor of order \(1+4r_n(r_n+1)\) is nonzero.
Then a minor of order \(1+4r_{n+2}(r_{n+2}+1)\) is nonzero
in the enlarged model at the same \(s\).
\end{lemma}

\begin{proof}
Use the compact-coordinate real slice at signed ratio \(s\).
The transport and curvature formulas
\eqref{eq:soodd-transport-blocks},
\eqref{eq:soodd-sector-jacobi-v} and
\eqref{eq:soodd-sector-jacobi-b} are rational identities
for this slice. They include the bilinear adjoint identities
for \(G_s=\operatorname{diag}(2sI,I)\) on each sector.
Put
\[
 d=s-1,\quad c_+=s/2,\quad c_-=(3s-4)/2,\quad
 K=s/8,\quad \Delta_\delta=c_\delta-d .
\]
Here \(d,c_\delta,d\pm c_\delta\) are nonzero.
At zero horizontal controls the nonzero signed wedge and
horizontal weights \(d(a_i+a_j)\) and \(c_\delta a_i\)
are simple within each sector for generic independent skew
radii. The involution \((B,y)\mapsto(SBS,-Sy)\), with
\(SAS=-A\) and \(Sx=x\), bounds the rank by \(2r_n\) in each
sector. The \(2r_n\) simple nonzero roots already reach that
bound and persist nearby. The remaining zero cluster is
therefore semisimple. The two sectors have at most
\(r_n(r_n+1)\) positive gap labels each, together with one
common stationary label. On the intersection of this regular
locus with the nonvanishing locus of the assumed minor, every
candidate gap is distinct modulo sign and every packet is
supported. The same regularity argument applies at the enlarged rank.

\emph{Separation at the enlarged rank.}
At \(A^\sharp=A\oplus\sigma J_2\), \(x^\sharp=(x,0)\),
the old blocks are unchanged. In the middle secular equation
\eqref{eq:soodd-secular} write \(p_j=da_j\) and
\[
 f(y)=y-K\sum_j\frac{q_j}{y-p_j},\qquad
 f(y)=\Delta_\delta\sigma .
\]
The \(q_j=|\zeta_j|^2\) are weights for the fixed standard
diagonalization of \(-iA\). Choose small positive real weights
paired at opposite poles and put \(Kq_j=-\eta^2w_j\).
At \(y=p_j+\eta v\) one has
\(f=p_j+\eta(v+w_j/v)+O(\eta^2)\) and
\(f'=1-w_j/v^2+O(\eta^2)\).
Hence there are two simple critical points near each pole with
distinct critical values \(p_j\pm2\eta\sqrt{w_j}+O(\eta^2)\).
These exhaust the degree-\(2n\) numerator of \(f'\).
Poles and infinity are unramified. The inverse cover is
connected of degree \(n+1\), so its simple branch
transpositions generate \(S_{n+1}\). This gives the
required generic branching at each fixed \(s<0\).
For large real \(\sigma\) the simple pole and vertex roots
are real, by their expansions near \(p_j\) and
\(\Delta_\delta\sigma\). The inequalities
\(c_\delta,d,c_\delta+d,\Delta_\delta\ne0\) separate the
required old and middle helicity branches there.

The two covers use the same roots, with
\(\theta_j^\pm=d\sigma\pm y_j\) since \(f\) is odd and
\(\Delta_-=-\Delta_+\).
The signed-gap comparison of
Proposition~\ref{prop:soodd-r19-boundary} uses at most four
root occurrences. Subtracting the image of a proposed
relation under a transposition forces its \(y_j\) coefficients
to be equal. One is zero since \(n+1\ge5\), so all vanish.
Old saturation and the \(\sigma\)-coefficient then leave
only the cross-sector mirror differences. The complete
two-radius determinant in the proof of
Lemma~\ref{lem:soodd-r19-splitter} gives
\eqref{eq:soodd-r19-split} with \(t=s\), namely the
nonzero rational coefficient
\[
 \frac{s a(s-2)}
      {2\{a^2(s-2)^2-4\sigma^2(s-1)^2\}}.
\]
This identity uses the full invariant three-dimensional
core and holds on an open set of regular radii. Simultaneous
ordered-pair transitivity spreads the splitting to all mirrors.

\emph{Curvature support.}
On the real regular slice the nonzero imaginary eigenvalues
are paired by conjugation. Thus the eigenrow in
Proposition~\ref{prop:soodd-r16-middle} is the transpose of
the conjugate eigenvector paired by \(G_s\).
Its secular subtraction \(T_0=-1/K\) and complete curvature
pairing are rational identities. At \(t=s\) the two leading
terms are \((s-2)(3s-4)/d\) and \(2(s-2)\), both nonzero.
For the opposite helicities use the metric-skew Sylvester
solves of Lemma~\ref{lem:soodd-r17-tensor} and their full
coefficient
\[
 R_2+[R_1,S_1]+\tfrac12[[R_0,S_1],S_1]+[R_0,S_2].
\]
The solves require only nondegeneracy and spectral separation.
The complete seeds of Lemma~\ref{lem:soodd-r17-seeds}
specialize with the leading factors
\[
 \frac{s-2}{2},\quad
 \frac{s(s-2)(11s-20)}{2(3s-4)^2},\quad
 \frac{-i(s-2)^2}{8\sigma^2d},\quad
 \frac{-is^2(s-2)^2}{8\sigma^2d(3s-4)^2}.
\]
Each is nonzero at fixed \(s<0\) for nonzero \(\sigma\).
The selected eigenlines in the invariant seed core remain
simple for generic passive radii. Simultaneous monodromy
acts transitively on diagonal and distinct pairs separately,
giving the doubled and opposite-helicity packets.

For the old--new and zero--new packets, the complete block
\eqref{eq:soodd-oldnew-1} has leading pole-row term
\eqref{eq:soodd-oldnew-3}, proportional to
\(i\sigma(s-2)^2/(8d)\) times the horizontal observation.
The left-row estimate for the \(SR_o\) term uses the same
spectral gaps at \(s<0\). The observation of
Lemma~\ref{lem:soodd-r18-horizontal} is the cyclicity
argument for the old \(A\) and includes its old stationary
transport space. Coprimality of the secular numerator and
denominator carries a nonzero observation to each middle
line with old data fixed. Old support survives by the
literal old-block restriction. The stationary packet is
visible since the trace at zero controls, summed over the
two sectors, is \((s^2+4(n-1))\sum_j\rho_j^2\) at rank \(n\),
with the same formula at the enlarged rank.
This follows by tracing the two curvature block formulas.

All these nonidentities hold at fixed \(s\). The finite
separation and support conditions meet on a common
nonempty open set, by taking norms on the splitting cover.
Choose regular old data there, a generic large real
\(\sigma\), and a small nonzero transverse control.
With the zero cluster protected by the involution, the
Vandermonde argument on the supported commutator
eigenvalues gives the stated enlarged minor.
\end{proof}

The two parity bases start the induction at \(n=4,5\).
Theorem~\ref{thm:condition-ii-transfer} supplies the
characteristic-zero rank transfer to the dual and its
matching upper bound. The step proves a degree statement
for each fixed negative parameter.

\section{The dual circle quotient in row \texorpdfstring{\((1.6)\)}{(1.6)}}
\label{app:cii-circle-16}

Fix \(n\ge3\), \(t=-u<0\), and put \(m=n(n+1)/2\),
\(\alpha=t-1,\ \beta=(2-t)/2,\ c=t/2,\ \gamma=(3t-4)/2\).
Write \(d=\operatorname{diag}(d_i)\), \(\sum_i d_i=0\), and
use real physical horizontal controls \(s_i\).
The external complexification scalar multiplies both
horizontal slots of the complexified compact real model.
In independent variables \(w,z\) with \(z=\bar w\) on the
physical real form, the continued plus transport is
\[
 (A,w,z)\longmapsto
 \left(i\alpha[d,A]-\tfrac14(ws^T-sz^T)_0,\,
       icdw-cAs,\,-icdz+cA^Ts\right).
\]
The minus transport is
\[
 (B,\eta)\longmapsto
 \left(i\alpha(dB+Bd)-\tfrac14(\eta s^T-s\eta^T),\,
       i\gamma d\eta-cBs\right).
\]
These formulas follow by putting \(r=i_{\rm ext}s\) in the
source and pulling back the output by the same constant
basis change. The positive dual transport is skew-adjoint.
The order-four symmetry of
Proposition~\ref{prop:circle-order4-symmetry} leaves the
adapted space \(\operatorname{Sym}_{\mathbb R}(S_+)
\oplus\operatorname{Herm}_{\mathbb C}(S_-)\).

\paragraph{Frequency separation by residues.}
At vanishing horizontal controls \(s_1=\cdots=s_n=0\), with \(t=-u<0\) fixed, the signed boundary representatives are
\(A_{ij}=\alpha(d_i-d_j)\) for \(i<j\), and \(H_i=cd_i\)
in the plus sector, with their opposites. The chosen complex
minus lines have \(B_{ij}=\alpha(d_i+d_j)\), \(i<j\),
and \(Q_i=\gamma d_i\). All signed nonzero plus lines and
all chosen minus lines are simple within their sectors
at generic real \(d\). To check this, compare coefficient
vectors modulo the all-ones vector. Plus root--root
differences have coefficient sum zero; a root--singleton
comparison on three distinct indices has unequal root entries
\(\alpha,-\alpha\). With an unused index the trace multiple
must be zero. Minus pair--pair differences have coefficient
sum zero. The only complementary pair--singleton comparison
in rank three would require \(-\alpha=\gamma\), which gives
\(t=6/5\). Complementary rank-four minus pairs can be
opposite at the boundary; they are distinct complex lines.
The plus bipartition, of dimensions \(m,m+n-1\), keeps
the entire zero projector of rank \(n-1\) on the regular chart.

Let \(L_{ki}=\alpha d_k+\beta d_i\). The complete quadratic
frequency coefficients in the physical controls are
\[
\begin{array}{c|l}
 A_{ij}&-\tfrac t8(s_i^2/L_{ij}-s_j^2/L_{ji})\\
 H_i&-\tfrac{n-1}{4n}\,s_i^2/d_i
                 -\tfrac t8\sum_{k\ne i}s_k^2/L_{ki}\\
 B_{ij}&-\tfrac t8(s_i^2/L_{ij}+s_j^2/L_{ji})\\
 Q_i&+\tfrac t8\sum_{k\ne i}s_k^2/L_{ki}.
\end{array}
\]
Indeed the return products in the displayed physical
transport are \(t/8\) for each non-Cartan two-edge path.
The \(A_{ij}\) paths use \(z_j,w_i\), the \(B_{ij}\) paths
use \(\eta_j,\eta_i\), and each returns through the same
control index. For \(H_i\) the Cartan path uses the whole
trace-free diagonal with projection
\(-(E_{ii}-I/n)/4\) and gap \(cd_i\).
Dividing the return products by the signed gaps, with
the factor \(i\) from the frequency convention, gives the
table; no mixed control term returns to a selected line.
Equivalently the complete coefficients of
Lemma~\ref{lem:r23-control} acquire the common minus sign
under \(r_k^2=-s_k^2\).

For a constant relation in these branches write its
coefficients as \(a_{ki}=-a_{ik}\), \(b_{ki}=b_{ik}\),
\(e_k,f_k\) for the four types, respectively.
Up to the common sign, its \(s_k^2\) coefficient is
\[
 \frac{(n-1)e_k}{4n d_k}
 +\frac t8\sum_{i\ne k}\frac{a_{ki}+b_{ki}+e_i-f_i}{L_{ki}} .
\]
On the trace-free hyperplane the divisors \(d_k=0\) and
\(L_{ki}=0\) are distinct for fixed \(k\).
For \(n\ge4\) this follows from an unused coordinate
and the two nonzero coefficients. For \(n=3\) the
determinant for the two \(L\)-forms is, up to row order,
\((2-t)(5t-6)/4\), nonzero here.
Multiplying by each linear form and restricting to its
generic zero yields \(e_k=0\) and \(a_{ki}+b_{ki}=f_i\).
Reversing the indices gives
\(a_{ki}=(f_i-f_k)/2,\ b_{ki}=(f_i+f_k)/2\).
At the boundary the original relation then becomes
\((\gamma-\alpha)\sum_i f_i d_i=0\).
Hence all \(f_i\) are equal, leaving just the actual
zero trace of the complex minus transport.
This argument uses the residues on their own divisors.

In the complexification of the real symmetric plus space
the weights are sums of two signed transport weights,
including the whole zero space. In the complexification of
the Hermitian minus space they are differences of the
chosen complex weights. Thus the positive representatives
are
\[
 \omega_i,\quad 2\omega_i,\quad
 |\omega_i+\omega_j|,\quad|\omega_i-\omega_j|,\quad
 |\nu_i-\nu_j|\quad(i<j\text{ for pairs}).
\]
Any collision modulo sign involving the plus list has a
nonzero formal plus coefficient vector, except for
identical representatives. Minus comparisons are
zero-sum in the \(\nu\) labels and cannot use the
all-ones trace relation. This proves all comparisons
on a dense open of one small dual-real transport-regular ball,
including those between sectors.

\paragraph{Sectorwise continuation.}
The single-control blocks and central squared frequency of
Lemma~\ref{lem:r25-collisions} are algebraic formulas in the
source control \(u_j\). On the complexified dual chart this
control is \(i_{\rm ext}s_j\), an invertible change of parameter.
Write \(x=d_i,z=d_j,L=\beta x+\alpha z\).
At \(u_j^2=-2L^2/t\) the selected root--singleton quadratic
has simple discriminant zero in \(u_j\).
Its double-root values in the two sectors are
\(\ell_+=((\alpha+c)x-\alpha z)/2\) and
\(\ell_-=((\alpha+\gamma)x+\alpha z)/2\);
both are generically nonzero.
The other moving discriminants there are \(L_k^2-L^2\),
with \(L_k=\beta d_k+\alpha z\).
For \(n\ge4\) use the free \(d_k\) relative to \(x,z\).
For \(n=3\), \(d_k=-x-z\), and \(L_k+L=(5t-6)z/2\);
\(L_k-L\) is also a nonzero form.
The central squared frequency at this collision is
\(c^2z^2-(n-1)L^2/(2n)\) and is generically nonzero.
This suffices for the loop action on the invariant
quadratics: an accidental equality between roots of
different unramified blocks at the omitted center
does not permute those roots.
At the plus central branch \(u_j^2=-ntz^2/(n-1)\)
the central squared frequency has a simple zero and
the other moving plus discriminants have nonzero
leading coefficient \(\beta^2\) in the free \(d_k\).
Their determinants at zero have leading coefficient
\(\alpha c\). Thus their roots are unramified around
the central loop for generic \(d\).

Choose one \(d^0\) avoiding all of these proper
polynomial exclusions and the boundary exclusions.
On each one-control line the full regularity conditions
remove finitely many points, since they hold at zero
control. Attach each meridian by a path on that punctured
line and return along the reverse path. Invariant
quadratics identify the exchanged root and singleton
labels at the common base. Their incidence graphs are
connected in each sector, since each root pair is
incident with both associated singleton labels.
The plus projection is the signed group on the \(m\)
pairs, using the central sign loop and conjugation.
The minus projection is \(S_m\) on its complex lines.
These are two projections of the action on the same
parameter space. For propagation of a single sector's
block only its corresponding projection is required.

\paragraph{Four full curvature seeds.}
For distinct nonopposite plus lines use the root--vector
pair of \eqref{eq:r25-plus-first}, with \(d_i=a,d_j=b\)
and the real physical control \(s_j=h\).
In its displayed root and vector normalization the
direct derivative and the moving-end sum are
\[
 \frac{it}{2}((t-6)a+(6-2t)b),\qquad
 \frac{it}{\beta a+\alpha b}
       \left(t^2a^2/4-(a-b)^2\right).
\]
They give the full physical coefficient
\(it(t-2)(a-b)(2a+(t-2)b)/(\beta a+\alpha b)\).
These terms use the constant dual basis change in the
active block of Lemma~\ref{lem:r25-plus-seeds}, with the
physical root norm \(-4t\) and vector norm \(2\).
All exclusions are proper on the trace-free diagonal.
In particular take the chosen lines simple in the full plus
sector before making \(h\) small and nonzero.

For the opposite plus pair take the central three-space
of Lemma~\ref{lem:r25-collisions} at one real control \(h\),
and put \(q_0=(n-1)/n\).
In the orthonormal moving plane \(f,g=Cf/\Omega\), with
\(f\) the imaginary horizontal axis, the physical identities are
\[
 \Omega^2=t^2a^2/4-tq_0h^2/4,\qquad
 Rg=\Omega^2g,\qquad
 Rf=(t^2a^2/4+(3q_0t/4-4)h^2)f .
\]
They follow by the dual substitution in the central
calculation of Lemma~\ref{lem:r25-plus-seeds}.
The diagonal difference is \((q_0t-4)h^2\ne0\), so the
opposite-line block on the moving plane is nonzero.

For the whole plus kernel use the same active two-coordinate
calculation and its full-rank trace subtraction.
In the basis \((H_{11},H_{22},K_{12},H_{12},u_1,v_1,u_2,v_2)\)
with \(d_1=a,d_2=b\) and physical controls \(h,k\), the vector
\[
 v_0=(k^2,-4(t-1)b(a-b)+h^2,0,-hk,0,0,
                        -4(t-1)(a-b)k,0)^T
\]
satisfies \(Cv_0=0\). Substitution in the projected
Nomizu formula of Lemma~\ref{lem:r25-plus-seeds},
using the ambient column \(i_{\rm ext}w\) and row
\(-i_{\rm ext}w^*\), gives
\[
 Rv_0=(t-2)^2(0,0,0,-hk(a-b)^2,hk^2(a-b),0,
                       -h^2k(a-b),0)^T .
\]
Thus the \(v_1\) coordinate of \(CRv_0\) is
\(t(t-2)^2hk^2(a-b)(2a-b)/2\).
At \(a=1,b=3,h=k=1\) it is nonzero.
Consequently the block from the whole kernel to its
orthogonal complement is nonidentically zero.
Its nonzero locus meets the transport-regular open
after varying the free trace-free data.

For two distinct minus lines use the \(B_{ij},Q_i\) block
with \(s_j=h\). The physical phase matrix of \(-iC\) has
diagonal \((\alpha(a+b),\gamma a)\) and off-diagonal entries
\((-h/4,th/2)\), with metric \(\operatorname{diag}(-2t,1)\).
By \eqref{eq:r25-full-minus-R} the boundary curvature
diagonal is \(((a-b)^2,t^2a^2/4)\), and the off-diagonal
derivative entries are \((-V_1,2tV_1)\), where
\(V_1=((t-6)a+(6-2t)b)/8\).
The moving eigenvector derivatives are \(tQ_i/(2L)\)
and \(B_{ij}/(4L)\) with \(L=\beta a+\alpha b\).
The resulting complete pairing derivative is
\[
 2tV_1+\frac{t}{2L}\left(t^2a^2/4-(a-b)^2\right)
   =\frac{t(t-2)(a-b)(2a+(t-2)b)}{2L}\ne0
\]
for generic real diagonal data.

\paragraph{One common physical witness.}
Continue each nonzero full projector germ through the joint
complex transport-regular set to the common boundary base.
This set is the complement of the sector discriminants
and the nonzero-root constant terms, with the fixed
structural zero factor omitted. It is connected.
The projected groups spread the four seeds respectively
to distinct nonopposite plus pairs, opposite plus pairs,
whole-zero-to-plus-line blocks, and distinct ordered minus
lines. The whole kernel projector is preserved by continuation.
At the common base the resulting holomorphic germs restrict
to nonidentically-zero real-analytic block norms on one small
dual-real regular ball. Indeed that real slice is maximally
totally real, and a germ vanishing identically there would
vanish on the complex chart. The individual specializations
above provide nonidentity of germs. The final common point
is obtained by intersecting their finitely many dense open
nonvanishing sets with the frequency-separated set.

On the vertical diagonal the full tangent trace is
\((4n+t^2)\sum_i d_i^2\). This follows from
\(-\operatorname{ad}_X^2\) on the vertical space, with
four directions per difference \(d_i-d_j\), and
\(-t^2\operatorname{ad}_X^2/4\) on the horizontal space,
with four directions per \(d_i\).
Every nonstationary commutator component is traceless,
so the nonzero-trace locus supplies the stationary projection
on the same ball. The intersection therefore gives one
actual dual-real direction with all the distinct adapted
frequencies visible, including stationarity, for each
fixed \(n\ge3\) and \(t<0\).

\section{The dual tangent-circle family in row \texorpdfstring{\((1.7)\)}{(1.7)}}
\label{app:cii-circle-17}

Fix \(n\ge3\), \(t=-u<0\). Use the effective coordinates of
Section~\ref{sec:su-spn}, with \(\alpha=t-1\), \(h=t/2\),
\(\beta=(2-t)/2\), \(\gamma=(3t-4)/2\).
The \(d_i\) are independent since \(I+2\mathbf1\mathbf1^T\)
is invertible. On the actual dual-real normal form \(d_i\)
are real and \(r_i\) are purely imaginary in the external
complexification. The bilinear brackets, the transport
and the full curvature are those of the same complexified
reductive model. Theorem~\ref{thm:condition-ii-transfer}
supplies the metric and jet identification. The adapted
space is the real symmetric plus sector together with
the complex Hermitian minus sector, by the source isometry
\(\Xi\); the conjugate minus sector supplies the adjoint
partners.

\paragraph{Full curvature seeds from the geometric core.}
Use the polynomial minor identities in the proof of
Theorem~\ref{thm:r27-lowrank} in the actual rank-two
tangent-circle model. Its two coordinate minors of order
\(31\) have greatest common divisor, up to scale,
\(t^{72}(t-2)^{21}(3t-4)\). At every fixed \(t<0\) one
minor is therefore nonzero as a polynomial in the core
coordinates. A point with this minor nonzero can be chosen
in a small regular physical dual-real core chart with
distinct \(d_i\) and small nonzero imaginary controls:
that real chart is maximally totally real in the complex
normal-form coordinates. The simple nonzero boundary
transport lines and the kernel formula of
Lemma~\ref{lem:r27-kernel} give such regular charts;
the kernel formula is algebraic and specializes at \(t<0\).

In this core there are three signed pairs in plus,
a rank-two whole plus kernel, and three complex minus
lines. The formal nonstationary frequencies modulo sign
are three plus singles, three plus doubles, six plus
sums and differences and three minus differences.
With stationarity this bounds the cyclic dimension by
\(31\) on the regular chart. Rank \(31\) at the chosen
point forces each slot to be distinct and supported.
For a complete block the complex-bilinear adjoint gives
\[
 (P_\lambda R P_\mu)^*=P_{-\mu}R P_{-\lambda},
 \qquad P_0^*=P_0 .
\]
In a plus difference slot with two blocks the blocks
are exactly these adjoint partners. The same holds
for the whole-zero and line slots. For a doubled
frequency there is one block in each direction.
In the minus sector each ordered difference has one
block in \(\Xi=i\) and its adjoint partner in \(\Xi=-i\).
Thus slot support supplies full nonzero blocks of the
four types: plus opposite, plus distinct nonopposite,
whole zero to plus line, and distinct complex minus lines.
Reality on the dual slice also supplies the sign partners.

Embed the core by Lemma~\ref{lem:r28-core}.
Its bracket and metric identities specialize at \(t<0\)
and preserve the induced metric scale, \(C\), and \(R\).
Use passive controls zero and independent passive
effective diagonals \(z_p=M c_p\), with generic
distinct \(c_p>0\). The signed star matrices in the
proof of Lemma~\ref{lem:r28-isolation} have leading
slopes \(-\alpha c_p,-h c_p\) in plus, with their
opposites, and \(\alpha c_p,\gamma c_p\) in minus.
They are nonzero. Within each star the repeated
slope has distinct constant terms \(\alpha d_1,\alpha d_2\).
Passive pair slopes are \(\alpha(c_p-c_q)\) and
\(\alpha(c_p+c_q)\). Distinct slope forms and the
constant terms just described give sectorwise
isolation and simplicity of all nonzero values at
generic \(c_p\) and large \(M\).
The additional \(n-2\) Cartan directions are
stationary, so the whole plus kernel is now rank \(n\).
The full spectral projectors restrict on the
invariant core to the original core projectors,
including the full zero projector. Thus the
restrictions of the full \(P_\lambda R P_\mu\) are the
nonzero core blocks. Small generic dual-real passive
controls preserve the four witnesses together.
Denote this regular seed point by \(b_{\mathrm d}\).

\paragraph{Common continuation of the blocks.}
On the complex parameter space let \(T=-iC\),
\(p_+(x)=\chi_+(x)/x^n\), and use
\[
 \mathcal U=\{p_+(0)\operatorname{disc}(p_+)
                 \chi_-(0)\operatorname{disc}(\chi_-)\ne0\}.
\]
Here \(\chi_-\) refers to \(\Xi=i\).
The kernel calculation in Lemma~\ref{lem:r27-kernel}
extends by minors to give nullity at least \(n\)
throughout the parameter space. Thus on \(\mathcal U\)
the zero factor is semisimple and the full plus
projector is \(p_+(T_+)/p_+(0)\).
The other projectors are the sectorwise Lagrange
projectors. These projectors do not require
cross-sector separation of the transport eigenvalues.

We record the projected monodromy for the actual
one-control lines to identify the label component.
At \(r=v e_i\) each \(j\ne i\) gives the factors
\[
\begin{aligned}
 F_j(x)&=(x-\alpha(d_i-d_j))(x+h d_j)-t v^2/8,\\
 G_j(x)&=(x-\alpha(d_i+d_j))(x-\gamma d_j)-t v^2/8.
\end{aligned}
\]
The plus sector includes \(F_j(-x)\) and a central
pair with \(\Omega^2=h^2d_i^2+3tv^2/4\).
The remaining ordinary factors are the passive pairs
and the minus singleton \(\gamma d_i\).
These are the one-control blocks of
Lemma~\ref{lem:r27-controls} and the central block
in the proof of Proposition~\ref{prop:r28-regular-group}.

For a root--singleton exchange their discriminant is
\((\alpha d_i+\beta d_j)^2+tv^2/2\).
At \(v=0\), \(d_i=-\beta d_j/\alpha\) selects the two
target collisions; \(1/2<-\beta/\alpha<1\).
The other active singleton and the opposite signed
clusters stay distinct from the target cluster.
All ordinary passive comparisons are proper linear
conditions on the free passive diagonals: the
single-passive slopes in plus are \(\pm\alpha,\pm h\),
and those in minus are \(\alpha,\gamma\); equal slopes
from the two different active indices have different
constant terms. Passive pairs with two indices have
different support. At small \(v\ne0\) the two branch
points in \(d_j\) are simple, since
\(\alpha d_i+\beta d_j=\pm\sqrt{-t/2}\,v\).
Thus one meridian exchanges the indicated pair in each
projection. For a central plus sign change, use
\(v^2=-td_i^2/3\). The zero in \(\Omega^2\) is simple.
For fixed \(x\), each passive star polynomial has
nonzero quadratic coefficient \(\alpha h\) or
\(\alpha\gamma\) in \(d_j\); its discriminant has
leading coefficient \(\beta^2\).
Comparisons between stars, or with passive pair lines,
are proper by varying an independent passive diagonal.
Within a plus star its trace
\(\alpha d_i-(\alpha+h)d_j\) is generically nonzero,
which also excludes forced opposite roots.
These exclusions make the other plus pairs simple
and nonzero at the omitted branch point.

Choose a common generic diagonal point at \(v=0\).
The diagonal complement of the ordinary collision
hyperplanes is connected. Travel there to the
chosen off-collision collar, turn on a small control,
run the meridian, and retrace the feeder. For the
central loop use the one-control line with its
finitely many bad values omitted; the central factor
identifies the line with \(H_i\) at zero control.
In this way the root--singleton edges with both
orders of \(i,j\) give the connected incidence graph
in each sector. The plus projection is the full
signed permutation group, using the central flip,
and the minus projection is \(S_m\).
Fix one path in \(\mathcal U\) from \(b_{\mathrm d}\)
to the common diagonal base point and use its reverse
to return every loop. This fixes the joint label
component. Only the two projections of the joint
action are used.

On the connected label component of \(b_{\mathrm d}\)
the full \(P_\lambda R P_\mu\) are holomorphic.
For a target block a loop with the appropriate
projected action carries its label pair to the
corresponding nonzero seed pair over \(b_{\mathrm d}\).
The plus orbits are opposite pairs, different
nonopposite pairs, and a nonzero line with the full
zero projector. The two zero--line orientations are
related by the bilinear adjoint. The minus action
is transitive on distinct ordered complex lines.
Thus each required block is a nonzero germ on that
same label component.

\paragraph{Separation on the chosen component.}
Continue any proposed constant-coefficient relation
to the common diagonal chart. With \(L_{ki}=\alpha d_k+\beta d_i\),
the ordered \(k,i\) shifts of \(A_{ki},H_i,B_{ki},Q_i\)
under \(r_k^2\), \(i\ne k\), are
\[
 \frac{t}{8L_{ki}}(1,1,1,-1).
\]
They follow from the exact quadratic factors above
with the sign of \(A_{ki}=-A_{ik}\) retained.
The central factor contributes \(3/(4d_k)\) to \(H_k\).
These are the complete coefficients in
Lemma~\ref{lem:r27-controls}. On the physical slice
the common sign is reversed since \(r_k^2=-s_k^2\).
For coefficients \(a_{ki}=-a_{ik}\), \(b_{ki}=b_{ik}\),
\(e_k,f_k\) in a relation, take the \(r_k^2\) coefficient:
\[
 \frac{3e_k}{4d_k}+
 \frac t8\sum_{i\ne k}\frac{a_{ki}+e_i+b_{ki}-f_i}{L_{ki}}=0.
\]
The \(d_i\) are independent, so these are distinct
linear prime divisors for every fixed \(t<0\).
Taking residues in the rational identity gives
\(e_k=0,\ a_{ki}+b_{ki}=f_i\).
Reversing the indices and taking the boundary constant
term yields \((\alpha\mathbf1\mathbf1^T-\beta I)f=0\).
Its eigenvalues are \(-\beta\) and \(n\alpha-\beta\),
both nonzero. Thus there is no constant relation
among the \(2m\) representatives.
The active frequencies modulo overall sign are
\(p_i,2p_i,p_i+p_j,p_i-p_j\) in plus, and \(q_i-q_j\)
in the chosen minus sector, \(i<j\) for pairs.
Their coefficient vectors are distinct modulo sign
and nonzero, so every unwanted coincidence is a
proper analytic exclusion on the chosen component.
The argument includes \(t=-2\); the possible parameter
\(2(n+1)/(2n+1)\) from the scalar equation is positive.
The parameter \(t=0\) is outside the nondegenerate model.

\paragraph{Full trace and common physical direction.}
Put \(N=2n+1\) and take the central direction
\(x=\operatorname{diag}(iaI_{2n},-2nia)\), \(a\ne0\).
It is vertical and \(Q(x,x)=nNa^2\). It commutes with
every vertical vector, while on horizontal vectors
\([x,[x,w]]=-N^2a^2w\).
The source Koszul--Nomizu formula gives
\(R_xw=-t^2[x,[x,w]]/4\) and zero on the vertical
summand. Indeed \(\Lambda_xw=(2-t)[x,w]/2\) and
\(\Lambda_wx=-t[x,w]/2\), and the isotropy term
vanishes for \([w,x]\) horizontal.
The full trace is therefore \(nN^2a^2t^2\) on
the dual as well, since the real-form transfer is
a constant change of coordinates on the endomorphism.
This is a full tangent trace. The central direction
need not be a regular point.

The trace is a nonzero polynomial on the underlying
dual-real normal-form slice. Every nonstationary
commutator component is traceless by cyclicity of trace,
so nonzero trace witnesses a nonzero stationary
projection on the regular locus.
On a small lifted complex polydisc through \(b_{\mathrm d}\)
take the product of one nonzero entry for each required
block and of the finite frequency exclusions.
Each factor is a nonzero germ on this component and
the product is a nonzero germ. The physical real chart
is maximally totally real in the local coordinates
\((d,-i_{\rm ext}r)\); the product has a dense open
nonvanishing set on that chart. Intersect with the
dense open trace condition there. This proves the
existence of a single regular dual-real direction
with all the required supported, separated frequencies
and the stationary projection.

\end{document}